\documentclass[a4paper,reqno,11pt,oneside]{amsart}
\usepackage{amsmath,amssymb,amsfonts,amsthm}
\usepackage[a4paper,margin=25mm]{geometry}
\usepackage[numbers,sort&compress]{natbib}

\usepackage[colorlinks=true,citecolor=blue,linkcolor=blue,urlcolor=blue]{hyperref}
\hypersetup{%
 pdftitle={Separation of clustered peaks in linearly coupled Schr\"odinger systems},
 pdfauthor={Qing Guo, Wenjing Li, and Shiyang Song},
 pdfsubject={Peak distances for fixed and vanishing linear couplings},
 pdfkeywords={Linearly coupled Schr\"odinger systems, semiclassical states, clustered peaks, peak separation, Lyapunov--Schmidt reduction}
}
\usepackage[T1]{fontenc}
\usepackage{lmodern}
\usepackage{microtype}
\newcommand{\doi}[1]{\href{https://doi.org/#1}{\nolinkurl{#1}}}

\allowdisplaybreaks[4]
\numberwithin{equation}{section}

\newtheorem{Thm}{Theorem}[section]
\newtheorem{Lem}[Thm]{Lemma}
\newtheorem{Prop}[Thm]{Proposition}
\newtheorem{Cor}[Thm]{Corollary}

\theoremstyle{definition}
\newtheorem{Ass}[Thm]{Assumption}

\theoremstyle{remark}
\newtheorem{Rem}[Thm]{Remark}

\newcommand{\eps}{\varepsilon}
\newcommand{\dd}{\,d}
\newcommand{\loc}{\operatorname{loc}}
\newcommand{\spn}{\operatorname{span}}
\newcommand{\diag}{\operatorname{diag}}
\newcommand{\dist}{\operatorname{dist}}
\newcommand{\norm}[1]{\left\lVert #1\right\rVert}
\newcommand{\ip}[2]{\left\langle #1,#2\right\rangle}

\newcommand{\en}[1]{\left\|#1\right\|_\eps}
\newcommand{\dn}[1]{\left\|#1\right\|_{\eps,*}}
\newcommand{\ipz}[2]{\left(#1,#2\right)_{0,\eps}}
\newcommand{\lp}[2]{\left\|#1\right\|_{#2,\eps}}
\begin{document}
\title[Separation of clustered peaks]{Separation of clustered peaks in linearly coupled Schr\"odinger systems}
\author{Qing Guo}
\address[Qing Guo]{College of Science, Minzu University of China, Beijing 100081, China}
\email[Qing Guo]{guoqing0117@163.com}
\author{Wenjing Li}
\author{Shiyang Song}


\date{}
\begin{abstract}
  We study the linearly coupled Schr\"odinger system
  \[
   -\varepsilon^{2}\Delta u_{i} + P_{i}(x)u_{i}
   = u_{i}^{3} + \sum_{j \neq i}\lambda_{ij}u_{j}
   \quad\text{in }\mathbb{R}^{3}, \qquad i = 1, 2, 3,
  \]
  where \(\lambda_{ij} = \lambda_{ji} \geq 0\).
  Suppose \(P_{1}\) and \(P_{2}\) agree at a common critical point \(x_{1}\)
  where \(P_{1} + P_{2}\) has a nondegenerate local maximum, and \(P_{3}\)
  has a nondegenerate local maximum at \(x_{2} \neq x_{1}\).
  Fix \(0 < \lambda_{12} < P_{1}(x_{1})\).
  Under suitable coercivity and nondegeneracy assumptions, we construct
  positive solutions by maximizing the reduced energy.
  For small \(\varepsilon > 0\) and \(\gamma = \lambda_{13} + \lambda_{23} \geq 0\),
  we can prescribe the number of peaks of \(|u|\) near each point.
  
  Suppose there are at least two peaks near \(x_{1}\).
  As \(\varepsilon, \gamma \to 0\), the third component tends to zero
  on bounded sets after rescaling about one such peak.
  This convergence gives no estimate at the nearest peak, whose
  rescaled distance tends to infinity. Put
  \(a = \sqrt{P_{1}(x_{1}) - \lambda_{12}}\) and \(b = \sqrt{P_{3}(x_{1})}\).
  If \(b < a\), the third component contributes a more slowly decaying
  term to the interaction between peaks, with coefficient of order
  \(\gamma^{2}\). For \(\gamma = \varepsilon^{\alpha}\) with fixed
  \(\alpha > 0\), we prove that the minimum distance \(d_{\varepsilon}\)
  between peaks near \(x_{1}\) satisfies
  \[
   \lim_{\varepsilon \to 0}
   \frac{d_{\varepsilon}}{2\varepsilon|\log\varepsilon|}
   = \max\left\{\frac{1}{a}, \frac{1 - \alpha}{b}\right\}.
  \]
  Thus the third component changes the leading term of the peak
  separation precisely when \(0 < \alpha < 1 - b/a\).
  \end{abstract}
\maketitle

\section{Introduction and main results}\label{sec:introduction}
We study positive solutions of the linearly coupled Schr\"odinger system
\begin{equation}\label{eq:system}
\left\{\begin{aligned}
-\varepsilon^{2} \Delta u_{1} + P_{1}(x)u_{1}&= u_{1}^{3} + \lambda_{1} u_{2} + \lambda_{2} u_{3}, \\
-\varepsilon^{2} \Delta u_{2} + P_{2}(x)u_{2}&= u_{2}^{3} + \lambda_{1} u_{1} + \lambda_{3} u_{3}, \\
-\varepsilon^{2} \Delta u_{3} + P_{3}(x)u_{3}&= u_{3}^{3} + \lambda_{2} u_{1} + \lambda_{3} u_{2},
\end{aligned}\right.\qquad (u_{1}, u_{2}, u_{3}) \in H^{1}(\mathbb{R}^{3})^{3},
\end{equation}
where \(\varepsilon > 0\) is the semiclassical parameter, \(P_{i}\) are
positive potentials and \(\lambda_{i} \geq 0\) for \(i = 1, 2, 3\).
We denote the coupling between components \(i\) and \(j\) by
\(\lambda_{ij} = \lambda_{ji}\), so
\((\lambda_{12}, \lambda_{13}, \lambda_{23}) = (\lambda_{1}, \lambda_{2}, \lambda_{3})\).

A peak of \(u = (u_{1}, u_{2}, u_{3})\) is a local maximum point of
\(|u| = (u_{1}^{2} + u_{2}^{2} + u_{3}^{2})^{1/2}\).
We prescribe the numbers of peaks in two disjoint neighborhoods.
At the peaks in the first we require \(u_{1} + u_{2} > u_{3}\), and in the
second \(u_{3} > u_{1} + u_{2}\). Let \(A_{1} = \{1, 2\}\) and \(A_{2} = \{3\}\)
be the index sets of the components on the larger side of each inequality.
We call the peaks in each neighborhood a cluster. For fixed
couplings they approach a common point, yet the distance between
any two of them tends to infinity after division by \(\varepsilon\).
When a cluster contains at least two peaks, how does their minimum
distance depend on the couplings?

For a scalar equation, A.~Floer and A.~Weinstein \cite{FloerWeinstein1986}
constructed states concentrating at a nondegenerate critical point of
the potential. M.~del Pino and P.~L.~Felmer \cite{delPinoFelmer1998}
obtained peaks at distinct prescribed local minima. A different
problem arises when several peaks approach the same point.
X.~Kang and J.~Wei \cite{KangWei2000} constructed positive solutions
with arbitrarily many peaks near a local maximum. T.~D'Aprile and D.~Ruiz
\cite{DAprileRuiz2011} obtained positive and sign-changing solutions
with peaks near a nondegenerate saddle point.

For a system one must also determine which components persist
after rescaling about each peak. The nonlinear coupling
\(u_{i} u_{j}^{2}\) studied by W.~Long and S.~Peng \cite{LongPeng2014}
vanishes with \(u_{i}\), whereas the term \(\lambda_{ij}u_{j}\)
in \eqref{eq:system} may remain nonzero.

For linear coupling, A.~Ambrosetti, E.~Colorado and D.~Ruiz
\cite{AmbrosettiColoradoRuiz2007} and A.~Ambrosetti, G.~Cerami and
D.~Ruiz \cite{AmbrosettiCeramiRuiz2008} studied multibump states.
C.~Wang and J.~Yang \cite{WangYang2015} and K.~Jin and L.~Wang
\cite{JinWang2023} constructed solutions with common peak locations
under conditions at infinity. On bounded domains K.~Jin and
Z.~Shen \cite{JinShen2021} and K.~Jin, Z.~Shen and L.~Wang
\cite{JinShenWang2021} studied multiplicity. K.~Jin, Z.~Shen and
L.~Wang \cite{JinShenWangSpikes2021} located spikes of least-energy
solutions under Dirichlet or Neumann conditions. For Neumann
problems K.~Jin \cite{Jin2023} obtained synchronized interior and
boundary peaks for constant coefficients excluding one coupling value,
and K.~Jin and L.~Wang \cite{JinWang2026} located boundary peaks
near extrema of the mean curvature for potentials equal and
constant near the prescribed points and locally constant coupling.

W.~Long and Q.~Wang \cite{LongWang2015} considered finitely many
components divided into groups. Within each group the potentials
agree at a common strict local maximum. They constructed synchronized
peaks for a single group. For several groups, concentration occurs
at distinct maxima when the couplings between groups are of order
\(\varepsilon^{\alpha}\) with
\(\alpha \geq \tfrac{1}{2} \min_{i}\{\theta_{i}, 1\}\), where \(\theta_{i}\) are the
H\"older exponents of the potentials. We ask how the distances
between peaks near each maximum change when the couplings between
groups tend to zero more slowly or remain fixed.

For nonlinear coupling the distances between peaks can
depend on interactions with other components. B.~Pellacci,
A.~Pistoia, G.~Vaira and G.~Verzini \cite{PellacciPistoiaVairaVerzini2024}
constructed two peaks in one component while the other did not
concentrate. Q.~Guo, A.~Pistoia and S.~Wen \cite{GuoPistoiaWen2026}
obtained polygonal configurations with mixed interactions.
In the Lotka--Volterra system of S.~Caputo and G.~Vaira
\cite{CaputoVaira2026}, the locations of the two peaks of the third
component depend both on their mutual distance and on their
distances from the peaks of the second component.

A smaller component may also decay more slowly. In the
one-dimensional system of J.~Yang \cite{Yang1998}, cancellation
between two exponentials determines the distance between pulses.
In \eqref{eq:system} both interaction terms have the same sign.
In the equation for the distance, their contributions add up to
balance the derivative of the energy loss as the peaks move apart.

We allow the couplings \(\lambda_{2}, \lambda_{3}\) in \eqref{eq:system}
to remain fixed as \(\varepsilon \to 0\).
To see how this affects the construction, take \(x_{1}\) with
\(P_{1}(x_{1}) = P_{2}(x_{1}) > \lambda_{1}\). With the potentials
evaluated at \(x_{1}\) and \(X = (x - x_{1})/\varepsilon\), the system
for \(\lambda_{2} = \lambda_{3} = 0\) has the solution \((U, U, 0)\), where
\[
 -\Delta U + (P_{1}(x_{1}) - \lambda_{1})U = U^{3},
 \qquad U > 0, \quad U \in H^{1}(\mathbb{R}^{3}).
\]
For fixed \(\lambda_{2} + \lambda_{3} > 0\), the same triple leaves
\(-(\lambda_{2} + \lambda_{3})U\) in the third equation.
Its \(L^{2}\) norm in \(X\) does not tend to zero with \(\varepsilon\).
At a second point \(x_{2} \neq x_{1}\), the triple \((0, 0, V)\), with
\(-\Delta V + P_{3}(x_{2})V = V^{3}\) and \(V > 0\) in \(H^{1}(\mathbb{R}^{3})\),
leaves \(-\lambda_{2}V\) and \(-\lambda_{3}V\) in the first two equations.
To cancel the residuals we solve all three equations with the
potentials evaluated at the proposed center of each peak.
We obtain radial solutions by continuing \((U, U, 0)\) and \((0, 0, V)\)
from \(\lambda_{2} = \lambda_{3} = 0\).

As \(\varepsilon \to 0\) and \(\lambda_{2} + \lambda_{3} \to 0\), the
third component tends to zero on bounded sets after rescaling
about a peak near \(x_{1}\). This gives no estimate at the next
peak, whose distance in these variables tends to infinity.
If \(P_{3}(x_{1}) < P_{1}(x_{1}) - \lambda_{1}\), the third
component can decay more slowly than \(U\) and determine the
leading term of the distance between peaks near \(x_{1}\).

\subsection{The potentials and limiting profiles}
Write \(\Lambda = (\lambda_{1}, \lambda_{2}, \lambda_{3})\) and put
\begin{equation}\label{eq:mass}
 B_{\Lambda} =\begin{pmatrix}0&\lambda_{1}&\lambda_{2}\\
 \lambda_{1}&0&\lambda_{3}\\ \lambda_{2}&\lambda_{3}&0\end{pmatrix},
 \qquad M_{\Lambda}(x) = \diag(P_{1}(x), P_{2}(x), P_{3}(x)) - B_{\Lambda} .
\end{equation}
If \(\lambda_{2} = \lambda_{3} = 0\), the third equation decouples from
the first two. After permuting indices, call each independent
subsystem that admits no further splitting an \emph{irreducible block}.
For three components there is just one block if and only if
\begin{equation}\label{eq:connected}
 \text{at least two of }\lambda_{12}, \lambda_{13}, \lambda_{23}
 \text{ are positive}.
\end{equation}

Near a center \(y\), the change of variables \(x = y + \varepsilon X\)
gives \(P_{i}(y + \varepsilon X) \to P_{i}(y)\) locally uniformly in \(X\).
Write \(\mathbf{P}(y) = (P_{1}(y), P_{2}(y), P_{3}(y))\). To differentiate
with respect to these values independently, take
\(\mathbf{a} = (a_{1}, a_{2}, a_{3}) \in (0, \infty)^{3}\) and consider
the constant-coefficient system for \(\mathbf{Q} = (Q_{1}, Q_{2}, Q_{3}) \in H^{1}(\mathbb{R}^{3})^{3}\)
\begin{equation}\label{eq:autonomous}
 -\Delta Q_{i} + a_{i} Q_{i}
 = Q_{i}^{3} + \sum_{j \ne i}\lambda_{ij}Q_{j}
 \quad\text{in }\mathbb{R}^{3}, \qquad i = 1, 2, 3.
\end{equation}
In vector form this reads
\[
 -\Delta \mathbf{Q} + M(\mathbf{a}, \Lambda)\mathbf{Q} = \mathbf{Q}^{3}, \qquad
 M(\mathbf{a}, \Lambda) = \diag(a_{1}, a_{2}, a_{3}) - B_{\Lambda},
 \qquad \mathbf{Q}^{3} = (Q_{1}^{3}, Q_{2}^{3}, Q_{3}^{3})^{T}.
\]
In particular \(M(\mathbf{P}(y), \Lambda) = M_{\Lambda}(y)\).
Vectors are columns. Powers, products and inequalities of vector
functions are componentwise unless a dot or transpose indicates
an inner product. For symmetric matrices, \(M \geq \mu I\) means
\(z^{T}Mz \geq \mu|z|^{2}\) for all \(z\).
The energy of \eqref{eq:autonomous} on \(H^{1}(\mathbb{R}^{3})^{3}\) is
\begin{equation}\label{eq:autonomous-energy}
 \mathcal{J}_{\mathbf{a}, \Lambda}(v)
 = \frac{1}{2}\int_{\mathbb{R}^{3}}
 \bigl(|\nabla v|^{2} + v^{T}M(\mathbf{a}, \Lambda)v\bigr)\dd X
 -\frac{1}{4}\sum_{i = 1}^{3}\int_{\mathbb{R}^{3}}v_{i}^{4}\dd X,
\end{equation}
where \(v = (v_{1}, v_{2}, v_{3})\) and
\(|\nabla v|^{2} = \sum_{i = 1}^{3}|\nabla v_{i}|^{2}\).

For \(c > 0\), let \(U_{c}\) be the positive radial solution, centered at zero, of
\begin{equation}\label{eq:scalar}
 -\Delta U + cU = U^{3}, \qquad U \in H^{1}(\mathbb{R}^{3}).
\end{equation}
We use the scalar uniqueness and spectral results of M.~K.~Kwong
\cite{Kwong1989}, M.~I.~Weinstein \cite{Weinstein1985} and
S.-M.~Chang, S.~Gustafson, K.~Nakanishi and T.-P.~Tsai
\cite{ChangGustafsonNakanishiTsai2007}. In our notation,
\begin{equation}\label{eq:scalar-spectrum}
 \begin{gathered}
 U_{c}(X) = \sqrt{c} \,U_{1}(\sqrt{c} \,X), \qquad L_{c} = -\Delta + c - 3 U_{c}^{2}, \\
 \ker L_{c} = \spn\{\partial_{X_{l}} U_{c} : 1 \leq l \leq 3\},
 \qquad \inf \sigma(L_{c}) = -c \nu_* .
 \end{gathered}
\end{equation}
The number \(-\nu_* < 0\) is the only negative eigenvalue of \(L_{1}\). It is
simple and its eigenfunction can be chosen positive and radial.

We write \(C_{b}^{3}(\mathbb{R}^{3})\) for functions whose derivatives of orders zero through three are bounded and continuous.

\begin{Ass}\label{ass:small}
The potentials belong to \(C_{b}^{3}(\mathbb{R}^{3})\) and \(0 < p_* \leq P_{i} \leq p^*\).
There are distinct points \(x_{1}, x_{2}\) such that
\begin{equation}\label{eq:small-data}
\begin{gathered}
 P_{1}(x_{1}) = P_{2}(x_{1}), \qquad \nabla P_{3}(x_{2}) = 0, \\
 \nabla P_{1}(x_{1}) = \nabla P_{2}(x_{1}) = 0, \\
 \det(D^{2} P_{1}(x_{1}) + D^{2} P_{2}(x_{1})) \neq 0, \quad
 \det D^{2} P_{3}(x_{2}) \neq 0 .
\end{gathered}
\end{equation}
The coefficient \(\lambda_{1}\) is fixed and satisfies
\begin{equation}\label{eq:lambda1}
 0 < \lambda_{1} < P_{1}(x_{1}), \qquad
 2\lambda_{1} \ne \nu_{*}\bigl(P_{1}(x_{1}) - \lambda_{1}\bigr).
\end{equation}
For some \(\mu_{12} > 0\),
\begin{equation}\label{eq:block}
 \begin{pmatrix}P_{1}(x)&-\lambda_{1}\\-\lambda_{1}&P_{2}(x)\end{pmatrix}
 \geq \mu_{12} I \qquad (x \in \mathbb{R}^{3}).
\end{equation}
\end{Ass}

With \(\lambda_{1}\) fixed, put
\begin{equation}\label{eq:base}
 \begin{gathered}
 \lambda = (\lambda_{2}, \lambda_{3}), \qquad \gamma = \lambda_{2} + \lambda_{3}, \\
 m_{1} = P_{1}(x_{1}) - \lambda_{1}, \quad m_{2} = P_{3}(x_{2}), \\
 \mathbf{Q}_{1}^{0} = (U_{m_{1}}, U_{m_{1}}, 0), \qquad \mathbf{Q}_{2}^{0} = (0, 0, U_{m_{2}}).
 \end{gathered}
\end{equation}
We use \(s\) for the location and \(i\) for the component, so
\(Q_{s, i}^{0}\) is the \(i\)-th entry of the solution \(\mathbf{Q}_{s}^{0}\)
of \eqref{eq:autonomous} at \(\mathbf{a} = \mathbf{P}(x_{s})\), \(\lambda = 0\).
At \(\mathbf{Q}_{1}^{0}\) the linearized operator acts as \(L_{m_{1}}\) on
\((h, h, 0)\) and as \(L_{m_{1}} + 2\lambda_{1}\) on \((h,-h, 0)\).
By \eqref{eq:scalar-spectrum}, the second operator has trivial kernel
precisely when \(2\lambda_{1} \ne \nu_{*}m_{1}\).
The third component gives the positive operator \(-\Delta + P_{3}(x_{1})\).
At \(\mathbf{Q}_{2}^{0}\) the first two components give a positive operator
by \eqref{eq:block} and the third gives \(L_{m_{2}}\).

Since the translation derivatives are nonradial, \eqref{eq:scalar-spectrum}
gives invertibility of both linearizations on the radial space.
For \(\mathbf{a}\) close to \(\mathbf{P}(x_{s})\) and \(\lambda\) small,
the implicit function theorem gives a unique radial solution
\(\mathbf{W}_{s}(\cdot\,;\mathbf{a}, \lambda)\) of \eqref{eq:autonomous}
near \(\mathbf{Q}_{s}^{0}\) in \(H^{1}\). For a peak centered at \(y\), set
\[
 \mathbf{Q}_{s}(X\,;y, \Lambda) = \mathbf{W}_{s}(X\,;\mathbf{P}(y), \lambda).
\]
The semicolon separates the spatial variable \(X\) from the parameters. We omit fixed parameters when convenient.
The energy of this profile is
\begin{equation}\label{eq:branch-energy}
 C_{s}(y, \lambda)
 = \mathcal{J}_{\mathbf{P}(y), \Lambda}
    \bigl(\mathbf{Q}_{s}(\cdot\,; y, \Lambda)\bigr).
\end{equation}
When \(\lambda_{1}\) varies we write \(C_{s}(y, \Lambda)\).
Since \(\mathbf{Q}_{s}\) is a critical point of
\(\mathcal{J}_{\mathbf{P}(y), \Lambda}\), only the derivatives of
\(P_{i}(y)\) contribute to the derivative of \eqref{eq:branch-energy} with respect to \(y\).
We obtain
\begin{equation}\label{eq:intro-gradient}
 \nabla_{y} C_{s}(y, \lambda)
 = \frac{1}{2}\sum_{i = 1}^{3}
   \|Q_{s, i}(\cdot\,; y, \Lambda)\|_{2}^{2}\,\nabla P_{i}(y).
\end{equation}
At \(y = x_{s}\) and \(\lambda = 0\), each term vanishes. For \(i \in A_{s}\)
we have \(\nabla P_{i}(x_{s}) = 0\), while for \(i \notin A_{s}\)
both the squared norm and its derivative vanish since \(Q_{s, i}^{0} = 0\).
Differentiating once more gives
\[
 D_{y}^{2}C_{s}(x_{s}, 0)
 = \frac{\|U_{m_{s}}\|_{2}^{2}}{2}\sum_{i \in A_{s}}D^{2}P_{i}(x_{s}).
\]
By \eqref{eq:small-data} this matrix is invertible. Hence for small
\(\lambda\) the energy \(C_{s}(\cdot, \lambda)\) has a unique critical
point \(\xi_{s}(\lambda)\) near \(x_{s}\).

By \eqref{eq:block} and the lower bound on \(P_{3}\), \(M_{\Lambda}(x)\)
is uniformly positive definite for small \(\gamma\). We therefore measure
the error in the original variables in the norm
\begin{equation}\label{eq:physical-norm}
 \norm{v}_{\varepsilon, \Lambda}^{2}
 = \int_{\mathbb{R}^{3}}\bigl(\varepsilon^{2}|\nabla v|^{2}
     +v^{T}M_{\Lambda}(x)v\bigr)\dd x.
\end{equation}

\subsection{The number of peaks and the distances between them}
We first consider peaks near local maxima of \(C_{s}(\cdot, \lambda)\).
Write \(Q_{s, i}(0)\) for \(Q_{s, i}(0\,; \xi_{s}(\lambda), \Lambda)\).
By continuity from \eqref{eq:base}, for small \(\gamma\) we have
\begin{equation}\label{eq:dominance}
 Q_{1, 1}(0) + Q_{1, 2}(0) > Q_{1, 3}(0), \qquad
 Q_{2, 3}(0) > Q_{2, 1}(0) + Q_{2, 2}(0).
\end{equation}
In our approximation each peak near \(x_{s}\) is represented
by a translate of \(\mathbf{Q}_{s}\). We choose its center \(y\) by imposing
\[
 \int R(x)\cdot(\partial_{X_{l}} \mathbf{Q}_{s})((x - y)/\varepsilon; y, \Lambda)\dd x = 0,
 \qquad 1 \leq l \leq 3,
\]
where \(R\) is \(u\) minus the sum of the translated profiles.
These centers need not be the local maxima of \(|u|\).

Let \(k_{s}\) be the number of peaks in the neighborhood of \(x_{s}\).
For \(k_{s} \geq 2\), denote by \(d_{s, \varepsilon}\) the minimum distance
between two of these local maxima of \(|u|\). We put
\(L = |\log\varepsilon|\) and \(T = L - \log L\).
The distance for fixed couplings depends on the exponential decay
rate \(\nu_{s}\) of the limiting profile. When \(\gamma = 0\) only the
components with indices in \(A_{s}\) are nonzero. For \(\gamma > 0\)
all three components are positive. Accordingly, set
\[
 \nu_{s} =
 \begin{cases}
 \sqrt{m_{s}}, &\gamma = 0, \\
 \sqrt{\lambda_{\min}\bigl(M_{\Lambda}(\xi_{s}(\lambda))\bigr)}, &\gamma > 0,
 \end{cases}
\]
where \(\lambda_{\min}\) denotes the least eigenvalue.

For fixed centers, we solve for \(R\) in the orthogonal complement
defined above, testing against functions in that same space.
The energy of the corrected sum as a function of the centers
is the reduced energy. When both \(C_{s}\) have nondegenerate
local maxima, we maximize it over centers in small disjoint closed
balls about \(x_{s}\) where \(C_{s}\) is strictly concave, requiring
a separation of at least \(\varepsilon\sqrt{L}\) within each ball.

\begin{Thm}\label{thm:cluster-main}
Suppose that Assumption~\ref{ass:small} holds and that
\[
 D^{2} P_{1}(x_{1}) + D^{2} P_{2}(x_{1}) < 0, \qquad D^{2} P_{3}(x_{2}) < 0 .
\]
Fix integers \(k_{1}, k_{2} \geq 1\). There are \(\gamma_{0}, \varepsilon_{0}, c, C > 0\)
such that for \(\lambda_{2}, \lambda_{3} \geq 0\), \(\gamma \leq \gamma_{0}\)
and \(0 < \varepsilon < \varepsilon_{0}\), system~\eqref{eq:system} has a positive solution
\begin{equation}\label{eq:cluster-main-solution}
 u_{\varepsilon, \lambda}(x)
 = \sum_{s = 1}^{2} \sum_{j = 1}^{k_{s}}
 \mathbf{Q}_{s} \left((x - y_{s, j})/\varepsilon; y_{s, j}, \Lambda \right) + \phi_{\varepsilon, \lambda}(x), \qquad
 \norm{\phi_{\varepsilon, \lambda}}_{\varepsilon, \Lambda} \leq C \varepsilon^{5/2}.
\end{equation}
\noindent\textup{(i)} The function \(|u_{\varepsilon, \lambda}|\) has
exactly \(k_{1} + k_{2}\) local maxima. They are strict and occur at
\(y_{s, j} + o(\varepsilon)\), where
\begin{subequations}
\begin{equation}\label{eq:cluster-main-centers}
 \begin{gathered}
 \max_{j}|y_{s, j} - \xi_{s}(\lambda)| \leq C \varepsilon| \log \varepsilon|, \\
 c \varepsilon| \log \varepsilon| \leq |y_{s, j} - y_{s, l}| \leq C \varepsilon| \log \varepsilon| \qquad (j \neq l).
 \end{gathered}
\end{equation}
\noindent\textup{(ii)} Uniformly for the couplings specified above,
\begin{equation}\label{eq:cluster-main-local}
 u_{\varepsilon, \lambda}(y_{s, j} + \varepsilon\,\cdot)
 -\mathbf{Q}_{s}(\cdot\,; \xi_{s}(\lambda), \Lambda)
 \longrightarrow 0 \quad\text{in } C^{2}_{\loc}(\mathbb{R}^{3})^{3}.
\end{equation}
The solution and its gradient satisfy
\begin{equation}\label{eq:cluster-main-decay}
 |u_{\varepsilon, \lambda}(x)| + \varepsilon| \nabla u_{\varepsilon, \lambda}(x)|
 \leq C \sum_{s, j} e^{-c|x - y_{s, j}|/\varepsilon}.
\end{equation}
\end{subequations}
At the peaks near \(x_{1}\) we have \(u_{1} + u_{2} > u_{3}\),
and at those near \(x_{2}\) we have \(u_{3} > u_{1} + u_{2}\).
Along any sequence
\(\varepsilon \rightarrow 0\), \(\lambda \rightarrow \bar \lambda\), the centers in cluster \(s\)
converge to \(\xi_{s}(\bar \lambda)\). In particular, for \(\gamma \rightarrow 0\),
\(y_{s, j} \rightarrow x_{s}\) and the local limits are \(\mathbf{Q}_{s}^{0}\).

\noindent\textup{(iii)} Fix the couplings and suppose \(k_{s} \geq 2\).
For the solutions obtained by maximizing the reduced energy,
\begin{equation}\label{eq:fixed-distance}
 d_{s, \varepsilon} = \frac{2 \varepsilon}{\nu_{s}}
  \big(L - \log L + O(1) \big).
\end{equation}
If \(k_{s} = 2\), every limit of the unordered pair
\[
 \left\{\frac{y_{s, 1} - \xi_{s}(\lambda)}{\varepsilon L},
        \frac{y_{s, 2} - \xi_{s}(\lambda)}{\varepsilon L}\right\}
\]
has the form \(\{\nu_{s}^{-1}e,-\nu_{s}^{-1}e\}\). The vector \(e\)
has unit length and belongs to the eigenspace of
\(-D_{y}^{2} C_{s}(\xi_{s}(\lambda), \lambda)\) associated with
its smallest eigenvalue.
\end{Thm}

The rate in \eqref{eq:fixed-distance} can jump at \(\gamma = 0\). At \(\Lambda^{0} = (\lambda_{1}, 0, 0)\), the components
with indices in \(A_{s}\) decay at rate \(\sqrt{m_{s}}\).
Those with indices in \(A_{s}^{c} = \{1, 2, 3\} \setminus A_{s}\) vanish
identically, but their linear equations may admit a smaller decay rate.

For index sets \(I, J\), write \(M[I, J] = (M_{ij})_{i \in I, \,j \in J}\)
and \(v_{I} = (v_{i})_{i \in I}\). In particular, \(M[I, I]\) is the
principal submatrix obtained by keeping the rows and columns in \(I\).
Let \(\omega_{s}\) be the least decay rate for the equations on
\(A_{s}^{c}\) at \(x_{s}\), and \(\tau_{s}(\lambda)\) the least rate
for the full linear system at \(\xi_{s}(\lambda)\). Both are positive and
\begin{equation}\label{eq:two-rates}
 \begin{aligned}
 \omega_{s}^{2} &=
   \lambda_{\min}\bigl(M_{\Lambda^{0}}(x_{s})[A_{s}^{c}, A_{s}^{c}]\bigr), \\
 \tau_{s}(\lambda)^{2} &=
   \lambda_{\min}\bigl(M_{\Lambda}(\xi_{s}(\lambda))\bigr).
 \end{aligned}
\end{equation}
Indeed, \(A_{1}^{c} = \{3\}\) and \(A_{2}^{c} = \{1, 2\}\), so
\[
 \omega_{1}^{2} = P_{3}(x_{1}), \qquad
 \omega_{2}^{2} = \lambda_{\min}\!
 \begin{pmatrix}
 P_{1}(x_{2}) & -\lambda_{1}\\
 -\lambda_{1} & P_{2}(x_{2})
 \end{pmatrix}.
\]
For \(\gamma > 0\) we have \(\nu_{s} = \tau_{s}(\lambda)\). If
\(\omega_{s} < \sqrt{m_{s}}\), this rate tends to \(\omega_{s}\) as
\(\gamma \to 0\), whereas the profile at \(\gamma = 0\) decays at
rate \(\sqrt{m_{s}}\). The coefficient of the slower exponential in
the interaction is of order \(\gamma^{2}\). This gives the term
\(\log\gamma\) in the next estimate, with \(\log 0 = -\infty\).

\begin{Thm}\label{thm:transition}
Under the hypotheses of Theorem~\ref{thm:cluster-main}, take a solution
obtained by maximizing the reduced energy. For \(k_{s} \geq 2\),
\begin{equation}\label{eq:uniform-distance}
 \frac{d_{s, \varepsilon}}{2 \varepsilon} =
 \begin{cases}
 T/\tau_{s}(\lambda) + O(1),&\omega_{s} \geq \sqrt{m_{s}}, \\[2 mm]
 \displaystyle \max \left\{\frac{T}{\sqrt{m_{s}}},
     \frac{T + \log \gamma}{\tau_{s}(\lambda)} \right\} + O(1),
     &\omega_{s} < \sqrt{m_{s}}.
 \end{cases}
\end{equation}
The remainder is uniform in \(\lambda_{2}, \lambda_{3} \geq 0\) with
\(0 \leq \gamma \leq \gamma_{0}\), after reducing
\(\gamma_{0}\) if necessary. In particular, if \(\gamma = \varepsilon^{\alpha}\)
for a fixed \(\alpha > 0\), then
\begin{equation}\label{eq:power-distance}
 \lim_{\varepsilon \rightarrow 0} \frac{d_{s, \varepsilon}}{2 \varepsilon| \log \varepsilon|}
 = \max \left\{\frac{1}{\sqrt{m_{s}}}, \frac{1 - \alpha}{\omega_{s}} \right\}.
\end{equation}
\end{Thm}

Suppose \(\omega_{s} < \sqrt{m_{s}}\). The two numbers in
\eqref{eq:power-distance} agree for
\(\alpha = \alpha_* := 1 - \omega_{s}/\sqrt{m_{s}}\).
Thus the components which vanish in the local limit change the
leading term of the distance precisely when \(0 < \alpha < \alpha_*\).

For instance, suppose \(P_{3}(x_{1}) = m_{1}/4\) and \(k_{1} \geq 2\).
Then \(\omega_{1} = \sqrt{m_{1}}/2\) and \(\alpha_* = 1/2\). For every \(\alpha > 0\) the first
cluster has the same local limit \((U_{m_{1}}, U_{m_{1}}, 0)\).
Nevertheless, for \(0 < \alpha < 1/2\) its minimum distance is larger
to leading order than at zero coupling, by the factor \(2(1 - \alpha)\).
For \(\alpha \geq 1/2\) the leading distances agree.

At \(\alpha = \alpha_{*}\) the equality in \eqref{eq:power-distance}
concerns only the coefficient of \(\varepsilon L\).
To resolve the next term for \(\omega_{s} < \sqrt{m_{s}}\), put
\(\gamma = (\varepsilon L)^{\alpha_{*}}L^{\sigma}\)
with \(\sigma \in \mathbb{R}\) fixed. Then
\(T + \log\gamma = (\omega_{s}/\sqrt{m_{s}})T + \sigma\log L\).
Since \(\xi_{s}\) is \(C^{1}\), \(M_{\Lambda}(\xi_{s}(\lambda))\) in \eqref{eq:two-rates}
differs from \(M_{\Lambda^{0}}(x_{s})\) by \(O(\gamma)\).
The minimum Rayleigh quotient and \(\omega_{s} > 0\) then give
\(\tau_{s}(\lambda) = \omega_{s} + O(\gamma)\).
As \(\gamma L = o(1)\), \eqref{eq:uniform-distance} gives
\begin{equation}\label{eq:transition-layer}
 \frac{d_{s, \varepsilon}}{2 \varepsilon} = \frac{T}{\sqrt{m_{s}}} + \frac{\max\{\sigma, 0\}}{\omega_{s}} \log L + O(1).
\end{equation}

For \(\gamma = \varepsilon^{\alpha_*}\), the second entry of the maximum
in \eqref{eq:uniform-distance} falls below the first by
\((\alpha_*/\omega_{s})\log L + o(1)\). When \(\gamma\) is comparable to
\((\varepsilon L)^{\alpha_*}\), their difference is bounded. We now
compute the correction of order \(\varepsilon\) in this range.

Fix \(s \in \{1, 2\}\) and put \(a = \sqrt{m_{s}}\), \(b = \omega_{s} < a\). Let
\[
 \kappa = \lambda_{\min}\bigl(-D_{y}^{2} C_{s}(x_{s}, 0)\bigr), \qquad
 J(r) = \int_{\mathbb{R}^{3}} e^{r X_{1}} U_{m_{s}}^{3}(X) \, \dd X \quad (0 < r \leq a).
\]
The positive unit eigenvectors of the matrix in \eqref{eq:block}
for its smaller eigenvalue are \((1, 1)/\sqrt{2}\) at \(x_{1}\)
and, say, \((v_{1}, v_{2})\) at \(x_{2}\). Their scalar products
with \((\lambda_{2}, \lambda_{3})\) are
\begin{equation}\label{eq:effective-link}
 \zeta_{1} = \frac{\lambda_{2} + \lambda_{3}}{\sqrt{2}}, \qquad
 \zeta_{2} = v_{1} \lambda_{2} + v_{2} \lambda_{3} .
\end{equation}
Define
\begin{equation}\label{eq:moment-constants}
 \mathcal{C}_{a} = \frac{|A_{s}|J(a)^{2}}{4 \pi}, \qquad
 \mathcal{C}_{b} = \frac{|A_{s}|J(b)^{2}}{4 \pi(a^{2} - b^{2})^{2}}, \qquad
 \eta_{s} = \frac{\zeta_{s}}{(\varepsilon L)^{1 - b/a}} .
\end{equation}
For \(q \geq 0\), the left-hand side of the following equation decreases
from \(+\infty\) to zero as \(t\) increases. Write \(t_{s}(q)\) for the
unique real solution \(t\) of
\begin{equation}\label{eq:critical-root}
 a \mathcal{C}_{a} e^{-at} + b \mathcal{C}_{b} q^{2} e^{-bt} = \frac{2 \kappa}{a^{2}}.
\end{equation}

\begin{Thm}\label{thm:critical-shift}
Under the hypotheses of Theorem~\ref{thm:transition}, suppose
\(k_{s} = 2\) and \(b < a\). For each solution obtained by maximizing
the reduced energy,
\begin{equation}\label{eq:critical-distance}
 d_{s, \varepsilon} = \frac{2 \varepsilon}{a}(L - \log L) + \varepsilon \,t_{s}(\eta_{s}) + o(\varepsilon)
\end{equation}
uniformly for \(0 \leq \eta_{s} \leq M\), for any fixed \(M > 0\).
The function \(t_{s}\) is strictly increasing on \([0, \infty)\).
The other neighborhood may contain any fixed positive number of peaks.
\end{Thm}

By \eqref{eq:effective-link}, the correction near \(x_{1}\) depends
only on \(\lambda_{2} + \lambda_{3}\). Near \(x_{2}\) the two weights differ
if \(P_{1}(x_{2}) \ne P_{2}(x_{2})\). For \(k_{1} = k_{2} = 2\) we give an example
with \(b/a = 1/2\) at both points and \((v_{1}, v_{2}) = (1, 2)/\sqrt{5}\).
When \(\lambda_{i} = \theta_{i}\sqrt{\varepsilon L}\) for fixed
\(\theta_{i} \geq 0\), \(i = 2, 3\), the two corrections determine
\[
 \eta_{1} = \frac{\theta_{2} + \theta_{3}}{\sqrt{2}}, \qquad
 \eta_{2} = \frac{\theta_{2} + 2\theta_{3}}{\sqrt{5}}
\]
by strict monotonicity of \(t_{1}, t_{2}\). These independent linear
combinations determine \(\theta_{2}, \theta_{3}\) separately, although
the local limits are independent of both coefficients.

\subsection{One peak in each neighborhood}
When \(k_{1} = k_{2} = 1\), the distance between the two peaks stays
bounded away from zero. Their interaction is exponentially small in
\(1/\varepsilon\), so we can locate each center to order
\(\varepsilon^{2}\) by solving the critical point equations.
This also allows nondegenerate minima and saddle points of
\(C_{s}(\cdot, \lambda)\).
\begin{Thm}\label{thm:small}
Under Assumption~\ref{ass:small} there are \(\gamma_{0}, \varepsilon_{0}, C > 0\) such
that for \(\lambda_{2}, \lambda_{3} \geq 0\), \(\gamma \leq \gamma_{0}\) and
\(0 < \varepsilon < \varepsilon_{0}\), the following assertions hold.
The critical points of \eqref{eq:branch-energy} near \(x_{s}\) are
nondegenerate and satisfy
\begin{equation}\label{eq:xi-small}
 \xi_{s}(\lambda) = x_{s} + O(\gamma^{2}), \qquad s = 1, 2 .
\end{equation}
System~\eqref{eq:system} has a positive solution
\begin{equation}\label{eq:small-solution}
 u_{\varepsilon, \lambda}(x)
 = \mathbf{Q}_{1}((x - y_{1})/\varepsilon; y_{1}, \Lambda) + \mathbf{Q}_{2}((x - y_{2})/\varepsilon; y_{2}, \Lambda) + R_{\varepsilon, \lambda}(x),
\end{equation}
where the centers \(y_{1}, y_{2}\) and the remainder satisfy
\begin{equation}\label{eq:small-estimates}
 |y_{1} - \xi_{1}(\lambda)| + |y_{2} - \xi_{2}(\lambda)| \leq C \varepsilon^{2}, \qquad
 \norm{R_{\varepsilon, \lambda}}_{\varepsilon, \Lambda} \leq C \varepsilon^{5/2}.
\end{equation}
For fixed \(\lambda\) and \(s = 1, 2\),
\[
 u_{\varepsilon, \lambda}(y_{s} + \varepsilon\,\cdot)
 \longrightarrow \mathbf{Q}_{s}(\cdot\,; \xi_{s}(\lambda), \Lambda)
 \quad\text{in }C^{2}_{\loc}(\mathbb{R}^{3})^{3}.
\]
The exponential bound \eqref{eq:cluster-main-decay} holds with \(k_{1} = k_{2} = 1\).
For each fixed \((\varepsilon, \lambda)\) the linearization of \eqref{eq:system} at this solution has trivial kernel
and the solution is locally unique in \(H^{1}(\mathbb{R}^{3})^{3}\).
\end{Thm}

The bounds in \eqref{eq:xi-small} and \eqref{eq:small-estimates}
are uniform for small \(\gamma\). They also locate the centers
when the couplings vary with \(\varepsilon\).

\begin{Cor}\label{cor:paths}
Let \(\lambda_{\varepsilon}\) satisfy the bounds of Theorem~\ref{thm:small}
and assume \(\lambda_{\varepsilon} \to \lambda_{*}\).
With \(\Lambda_{*} = (\lambda_{1}, \lambda_{*})\), the solution in
\eqref{eq:small-solution} satisfies
\[
 u_{\varepsilon, \lambda_{\varepsilon}}(y_{s} + \varepsilon\,\cdot)
 \longrightarrow \mathbf{Q}_{s}(\cdot\,; \xi_{s}(\lambda_{*}), \Lambda_{*})
 \quad\text{in }C^{2}_{\loc}(\mathbb{R}^{3})^{3}.
\]
In particular, if
\(\gamma_{\varepsilon} = \lambda_{2, \varepsilon} + \lambda_{3, \varepsilon} \to 0\), then
\[
 |y_{1} - x_{1}| + |y_{2} - x_{2}| \leq C(\varepsilon^{2} + \gamma_{\varepsilon}^{2}),
 \qquad
 u_{\varepsilon, \lambda_{\varepsilon}}(y_{s} + \varepsilon \, \cdot ) \rightarrow \mathbf{Q}_{s}^{0}
 \quad\text{in }C^{2}_{\loc}(\mathbb{R}^{3})^{3} .
\]
\end{Cor}

\subsection{Fixed coupling and prescribed radial solutions}
For fixed couplings we can start with any two positive radial
solutions of \eqref{eq:autonomous} satisfying the conditions below.
They need not be obtained by continuation from \(\lambda = 0\).
For a solution \(\mathbf{Q}\), the linearization acts on
\(\varphi = (\varphi_{1}, \varphi_{2}, \varphi_{3})\) by
\[
 (L_{\mathbf{Q}}\varphi)_{i} = -\Delta\varphi_{i}+
 (a_{i} - 3Q_{i}^{2})\varphi_{i}
 -\sum_{j \ne i}\lambda_{ij}\varphi_{j}, \qquad i = 1, 2, 3.
\]
Equivalently,
\(L_{\mathbf{Q}} = -\Delta + M(\mathbf{a}, \Lambda) - 3\diag(Q_{1}^{2}, Q_{2}^{2}, Q_{3}^{2})\).
For radial \(\mathbf{Q}\), nondegeneracy modulo translations means that
\begin{equation}\label{eq:finite-full-kernel}
 \ker L_{\mathbf{Q}} = \spn\{\partial_{X_{l}} \mathbf{Q} : 1 \leq l \leq 3\}
 \qquad\text{in }H^{1}(\mathbb{R}^{3})^{3}.
\end{equation}
We say that \(\mathbf{Q}\) is radially nondegenerate if
\begin{equation}\label{eq:radial-condition}
 \ker L_{\mathbf{Q}} \cap H^{1}_{\rm rad}(\mathbb{R}^{3})^{3} = \{0\},
\end{equation}
where \(H^{1}_{\rm rad}(\mathbb{R}^{3})^{3}\) consists of triples
whose components are radial about the origin.

\begin{Thm}\label{thm:finite}
Let \(P_{i} \in C_{b}^{3}(\mathbb{R}^{3})\), and fix a nonnegative coupling vector
\(\Lambda_*\) satisfying \eqref{eq:connected}. Suppose
\(M_{\Lambda_*}(x) \geq \mu I\) in \(\mathbb{R}^{3}\) for some \(\mu > 0\).
At two distinct points \(x_{1}, x_{2}\), let \(\mathbf{Q}_{s}^*\) be positive radial
solutions of \eqref{eq:autonomous} for \(\mathbf{a} = \mathbf{P}(x_{s})\) and \(\Lambda = \Lambda_*\)
satisfying \eqref{eq:finite-full-kernel}. Denote their radial
continuations near \(x_{s}\) by \(\mathbf{Q}_{s}(\cdot\,; y, \Lambda_*)\) and their energies by
\(C_{s}(y, \Lambda_*)\). Assume that
\begin{equation}\label{eq:finite-critical}
 \nabla_{y} C_{s}(x_{s}, \Lambda_*) = 0, \qquad
 \det D_{y}^{2} C_{s}(x_{s}, \Lambda_*) \neq 0 \qquad (s = 1, 2).
\end{equation}
For sufficiently small \(\varepsilon\), \eqref{eq:system} has a positive
solution of the form \eqref{eq:small-solution} with couplings
\(\Lambda_*\), centers \(y_{s} = x_{s} + O(\varepsilon^{2})\) and an error of order
\(\varepsilon^{5/2}\) in the norm \eqref{eq:physical-norm}. Its local limits
are \(\mathbf{Q}_{s}^*\), and \eqref{eq:cluster-main-decay} holds with \(k_{1} = k_{2} = 1\).
If \(\mathbf{Q}_{1}^{*}, \mathbf{Q}_{2}^{*}\) satisfy \eqref{eq:dominance}, then
\(u_{1} + u_{2} > u_{3}\) at \(y_{1}\) and \(u_{3} > u_{1} + u_{2}\) at \(y_{2}\).
\end{Thm}

For positive radial solutions under \eqref{eq:connected}, every element
of the kernel is the sum of a radial function and a linear combination
of the three translation derivatives.
It thus suffices to check the kernel on the radial space. One way
to obtain reference profiles is to minimize \(\mathcal{J}_{\mathbf{a}, \Lambda}\)
among the nonzero solutions of \eqref{eq:autonomous}.

\begin{Cor}\label{cor:finite-ground-criterion}\label{cor:finite-radial-criterion}
The conclusions of Theorem~\ref{thm:finite} hold with
\eqref{eq:radial-condition} in place of \eqref{eq:finite-full-kernel}.
For every positive definite \(M(\mathbf{a}, \Lambda)\) with nonnegative
couplings, \eqref{eq:autonomous} has a nonnegative radial least-energy
solution. Under \eqref{eq:connected} all its components are positive.
Such a solution can be used in Theorem~\ref{thm:finite} if it satisfies
\eqref{eq:radial-condition} and the energy satisfies \eqref{eq:finite-critical}.
\end{Cor}

\subsection{How the local profiles determine the peak locations}
For constant potentials and the opposite sign of the coupling,
C.-S.~Lin and S.~Peng \cite{LinPeng2014} continued solutions
supported in one component. In \eqref{eq:system}, moving the center
\(y\) also changes the profile through \(\mathbf{P}(y)\).
For example, at \(y = x_{1}\) the third component of the continuation
of \((U_{m_{1}}, U_{m_{1}}, 0)\) satisfies
\[
 Q_{1, 3}(\cdot\,;x_{1}, \Lambda)
 =\gamma(-\Delta + P_{3}(x_{1}))^{-1}U_{m_{1}} + O_{H^{1}}(\gamma^{3}).
\]
The linear term follows from the third equation of \eqref{eq:autonomous}.
The quadratic term vanishes since changing \(\lambda\) to \(-\lambda\)
changes the sign of \(Q_{1, 3}\) and leaves \(Q_{1, 1}, Q_{1, 2}\) unchanged
by local radial uniqueness. Using the full profile at \(y\), the
residual of a single peak in the variables \(x = y + \varepsilon X\) is
\[
 \big((P_{i}(y + \varepsilon X) - P_{i}(y))Q_{s, i}(X; y, \Lambda) \big)_{i = 1}^{3} .
\]
Its \(L^{2}\) norm is at most \(C\varepsilon\||X|\mathbf{Q}_{s}\|_{2} = O(\varepsilon)\)
by the exponential decay of the profile and the bounds on \(\nabla P_{i}\).

The dependence of the limiting energy on \(y\) is crucial for
locating the peaks. A.~Pomponio and M.~Squassina \cite{PomponioSquassina2005}
related concentration points for a weakly coupled system to critical
points of the ground energy in the sense of Clarke.
E.~Montefusco, B.~Pellacci and M.~Squassina
\cite{MontefuscoPellacciSquassina2008} used the limiting energy
for nonlinearly coupled Schr\"odinger equations.
In \eqref{eq:system} we follow the radial solutions \(\mathbf{Q}_{s}\),
which need not minimize the energy. With one peak in each region,
projection onto the translation derivatives gives
\(\nabla_{y} C_{s} = 0\) to leading order. By \eqref{eq:small-data}
and \eqref{eq:intro-gradient},
\[
 \begin{aligned}
 \nabla_{y}C_{1}(x_{1}, \lambda)
 &= \tfrac{1}{2}\|Q_{1, 3}(\cdot\,; x_{1}, \Lambda)\|_{2}^{2}
       \nabla P_{3}(x_{1}), \\
 \nabla_{y}C_{2}(x_{2}, \lambda)
 &= \tfrac{1}{2}\sum_{i = 1}^{2}\|Q_{2, i}(\cdot\,; x_{2}, \Lambda)\|_{2}^{2}
       \nabla P_{i}(x_{2}).
 \end{aligned}
\]
Each profile component on the right vanishes at \(\lambda = 0\) and is
\(O(\gamma)\) in \(L^{2}\). Hence both gradients are \(O(\gamma^{2})\).
Since the Hessians of \(C_{s}(\cdot, 0)\) at \(x_{s}\) are invertible,
the critical points move by \(O(\gamma^{2})\), as in \eqref{eq:xi-small}.
For fixed couplings we also distinguish two displacements of order
\(O(\varepsilon^{2})\). The reduced energy determines
\(y_{s} - \xi_{s}(\lambda)\). The first correction to the profile,
which is odd in \(X\), determines how far the maximum of \(|u|\)
lies from \(y_{s}\).

Suppose now that \(\xi_{s}(\lambda)\) is a nondegenerate local maximum
of \(C_{s}\). After division of the energy by \(\varepsilon^{3}\),
moving a peak away from \(\xi_{s}(\lambda)\) costs an amount quadratic
in its displacement. For fixed couplings the interaction at distance \(\varepsilon d\) is bounded above and below by
positive multiples of \(e^{-\nu_{s} d}/d\) for \(d\) of order \(L\).
Comparison with a configuration of minimum separation \(2\varepsilon T/\nu_{s}\)
gives \eqref{eq:fixed-distance}. Every limit of the centers scaled
by \(\varepsilon L\) about \(\xi_{s}\) minimizes
\[
 \frac{1}{2} \sum_{j = 1}^{k_{s}} z_{j}^{T}[-D_{y}^{2} C_{s}(\xi_{s}, \lambda)]z_{j}
 \quad\text{subject to}\quad |z_{j} - z_{l}| \geq 2/\nu_{s} \quad (j \neq l).
\]
Logarithmic separation also occurs for scalar sign-changing clusters
in the work of T.~D'Aprile and A.~Pistoia \cite{DAprilePistoia2009}.
In dimension three, the equation for the radius in
\cite{PellacciPistoiaVairaVerzini2024} balances a term linear in
the radius against a single exponential divided by the scaled radius.
This balance already accounts for a correction of order \(\varepsilon \log L\).

Suppose now that \(b = \omega_{s} < a = \sqrt{m_{s}}\). Consider two
centers within \(O(\varepsilon L)\) of \(\xi_{s}(\lambda)\) at distance
\(\varepsilon d\), with \(d\) of order \(L\).
When \(\gamma = 0\), the interaction is of order \(e^{-ad}/d\).
For fixed small \(\gamma > 0\) it is of order
\(e^{-\tau_{s}(\lambda)d}/d\). To see why neither estimate alone
suffices as \(\gamma \to 0\), put \(d = 2T/a + t\).
For bounded \(\eta_{s}\) we have \(| \tau_{s}(\lambda) - b|L = o(1)\), and
\[
 \frac{\zeta_{s}^{2} e^{-bd}}{e^{-ad}} = \eta_{s}^{2} e^{(a - b)t}.
\]
For bounded \(t\) and \(\eta_{s}\) tending to a positive limit, the two
terms have the same order. If \(\gamma = \varepsilon^{1 - b/a}\), then
\(\eta_{s} = O(L^{-(1 - b/a)})\) and the ratio tends to zero.

The difficulty is to compute both coefficients without assuming
the faster decay for all three components. In the Green representation
for \(-\Delta + M_\Lambda(y)\), the source has entries
\(Q_{s, i}(X\,;y, \Lambda)^{3}\). At \(\gamma = 0\),
its moment with weight \(e^{aX_{1}}\) gives the coefficient of
\(e^{-ad}/d\). For \(\gamma > 0\) this moment need not be finite.

Let \(w\) be the positive unit eigenvector for the least eigenvalue
of \(M_\Lambda\) at one of the two centers. We project the sources
at \emph{both} centers onto \(w\). At \(\gamma = 0\) the least eigenvalue
comes from \(A_{s}^{c}\). The gap \(a^{2} - b^{2} > 0\) gives
\(|w_{A_{s}}| = O(\gamma)\) for nearby centers. At either center \(y\),
write \(F_{y}\) and \(F_{y}^{0}\) for the sources at \(\Lambda\) and
\(\Lambda^{0}\), respectively. On \(A_{s}\) the profile is even under
\(\lambda \mapsto -\lambda\), so the cubes change by \(O(\gamma^{2})\).
On \(A_{s}^{c}\) the components are \(O(\gamma)\). Consequently,
\[
 w^{T} F_{y}^{0} = O(\gamma), \qquad
 w^{T}(F_{y} - F_{y}^{0}) = O(\gamma)\, O(\gamma^{2}) + O(\gamma^{3}) = O(\gamma^{3}).
\]
Taking the product of the two projections now gives an error of
order \(\gamma^{4}\), whereas a norm bound on the Green matrix alone
would give order \(\gamma^{2}\). The exponential estimates for the projected sources allow us
to take weighted moments after dividing each projection by \(\gamma\).
Restoring the factor \(\gamma^{2}/(4\pi)\) gives the
coefficient \(\mathcal{C}_{b}\zeta_{s}^{2} + o(\gamma^{2})\) of \(e^{-bd}/d\),
uniformly for all splittings of \(\gamma\) into nonnegative couplings
in the range of Theorem~\ref{thm:critical-shift}.

For \(k_{s} = 2\) the least quadratic loss at a given distance is attained
by placing the two centers symmetrically about \(\xi_{s}(\lambda)\)
along a direction of least curvature. Since
\((2T/a + t)^{2} - (2T/a)^{2} = 4Tt/a + t^{2}\), a bounded change \(t\)
in the scaled distance affects this loss at order \(\varepsilon^{2}L\).
Up to a constant independent of \(t\), the loss for this symmetric
configuration, including the interaction, is
\[
 \varepsilon^{2} L \left[\frac{\kappa}{a} t+
 \frac{a}{2} \big(\mathcal{C}_{a} e^{-at} + \mathcal{C}_{b} \eta_{s}^{2} e^{-bt} \big) \right] + o(\varepsilon^{2} L)
\]
uniformly for bounded \(t\) and \(\eta_{s}\). The expression in brackets
is strictly convex and has its minimum at \(t_{s}(\eta_{s})\).
Indeed, setting its derivative equal to zero gives
\eqref{eq:critical-root} with \(q = \eta_{s}\). Comparing the loss
for the maximizing pair with that for the symmetric pair at
\(t = t_{s}(\eta_{s})\) gives \eqref{eq:critical-distance} without
differentiating the remainder.

\begin{Rem}\label{rem:coupling-scope}
For a nonnegative solution of \eqref{eq:autonomous}, \(Q_{i}\equiv0\)
implies \(\sum_{j \ne i}\lambda_{ij}Q_{j} = 0\). Hence \(\lambda_{ij} = 0\)
for each \(j\) with \(Q_{j}\not\equiv0\).
\end{Rem}
\begin{Rem}
In \eqref{eq:intro-gradient} the gradients of two potentials can
cancel even when neither is zero. In that case the Hessian of
\(C_{s}\) also involves the derivatives of the weights \(\|Q_{s, i}\|_{2}^{2}\).

For concentration alone, we may relax the Hessian conditions in
Assumption~\ref{ass:small}. Suppose \(P_{1}, P_{2}\) have a shared
strict local maximum at \(x_{1}\) and \(P_{3}\) has a strict local
maximum at \(x_{2}\).
Fix a small closed ball about each \(x_{s}\) on which \(x_{s}\) is the
unique maximizer of \(C_{s}(\cdot, 0)\). When we maximize the
reduced energy, the centers in this ball converge to \(x_{s}\)
along paths with \(\gamma \to 0\). For fixed small couplings their
distances to the set of maximizers of \(C_{s}(\cdot, \lambda)\)
on the ball tend to zero.
We prove \eqref{eq:uniform-distance} under the nondegeneracy
assumption of Theorem~\ref{thm:cluster-main}.
\end{Rem}

\noindent\textbf{Organization of the paper.}
Section~2 constructs the radial solutions of \eqref{eq:autonomous}
and identifies the kernel of the linearization. Using these profiles,
Section~3 constructs the solution \eqref{eq:small-solution} of
\eqref{eq:system}, proves its local uniqueness for fixed
\((\varepsilon, \lambda)\) and determines the first changes in its
components as \(\gamma \to 0\).
Section~4 treats several peaks in each region for systems with
finitely many components. For the three equations of \eqref{eq:system}
we derive the separation laws
\eqref{eq:fixed-distance}, \eqref{eq:uniform-distance} and
\eqref{eq:critical-distance}.
Section~5 uses the two distance corrections to recover the leading
coupling coefficients and gives criteria for concentration, including
cancellation of nonzero potential gradients.
Appendix~A treats unequal couplings within a group and radial
degeneracy of synchronized solutions. Appendix~B computes the
displacements of the centers in \eqref{eq:small-solution} and of the
maxima of \(|u|\) relative to these centers.

\section{The constant-coefficient system}\label{sec:autonomous}
The profiles at the peaks solve \eqref{eq:autonomous} with the
potentials evaluated at the centers. To vary the centers we need
uniform bounds on the profiles and their parameter derivatives.
We prove these bounds, continue the solutions in \eqref{eq:base}
and locate the critical points of their energies. For
Theorem~\ref{thm:finite} we also construct least-energy profiles
and reduce the kernel condition to the radial space.

\subsection{The linearized operator}
We work with real functions on \(\mathbb{R}^{3}\). In estimates for
systems of \(n\) equations, we abbreviate \(H^{j}(\mathbb{R}^{3})^{n}\)
to \(H^{j}\) and use \(H^{-1}\) for the dual of \(H^{1}\).
The constants may depend on \(n\) and on the lower bound \(\mu > 0\)
for the eigenvalues of the coefficient matrix.
For the scalar equation, the radial uniqueness theorem
\cite[p.~243, whole-space case]{Kwong1989} and
\cite[Lemma~2.1]{ChangGustafsonNakanishiTsai2007} apply after scaling
to \(c = 1\), since \(1 < 3 < 5\). They give uniqueness of \(U_{c}\) and the kernel
in \eqref{eq:scalar-spectrum}. By rearrangement and compactness of
\(H^{1}_{\rm rad}(\mathbb{R}^{3}) \hookrightarrow L^{4}(\mathbb{R}^{3})\),
the quotient \(\int(|\nabla v|^{2} + cv^{2})/\|v\|_{4}^{2}\)
has a nonnegative radial minimizer. After multiplication by a
positive constant it solves \eqref{eq:scalar}. The maximum principle
and uniqueness identify it with \(U_{c}\).
Taking the second variation at fixed \(L^{4}\) norm and testing
\eqref{eq:scalar} by \(U_{c}\), respectively, we find
\[
 \langle L_{c} v, v \rangle \geq 0 \quad\text{if }\int U_{c}^{3} v = 0, \qquad
 \langle L_{c} U_{c}, U_{c} \rangle = -2 \int U_{c}^{4} < 0 .
\]
As \(U_{c}\) decays, the essential spectrum starts at \(c\).
The min--max principle thus gives a single simple negative eigenvalue.
Taking the absolute value preserves the Rayleigh quotient, so the
maximum principle gives a positive first eigenfunction. Simplicity
and rotation invariance make it radial.

Now let \(M\) be a constant symmetric \(n \times n\) matrix
with \(M \geq \mu I\). Suppose \(\mathbf{Q} = (Q_{i})_{i = 1}^{n} \in H^{1}\)
is a nonzero solution of \(-\Delta \mathbf{Q} + M\mathbf{Q} = \mathbf{Q}^{3}\).
Since \(\mathbf{Q}^{3} \in L^{2}\), elliptic regularity and bootstrapping give
\(\mathbf{Q} \in H^{2} \cap C^{\infty}\) and \(\mathbf{Q}(X) \to 0\) as \(|X| \to \infty\).
Writing \(\diag(Q_{i}^{2}) = \diag(Q_{1}^{2}, \ldots, Q_{n}^{2})\),
we have
\[
 L_{\mathbf{Q}} = -\Delta + M - 3\diag(Q_{i}^{2}), \qquad
 L_{\mathbf{Q}}Z_{l} = 0, \qquad
 Z_{l} = \partial_{X_{l}}\mathbf{Q}, \quad 1 \leq l \leq 3,
\]
where the kernel identity follows by differentiating the system.
In this section orthogonality refers to the \(L^{2}\) inner product.

\begin{Lem}\label{lem:fredholm}
The operator \(L_{\mathbf{Q}} : H^{1} \rightarrow H^{-1}\) is Fredholm of index zero. For radial
\(\mathbf{Q}\), the restriction to radial functions is invertible if its kernel
is trivial. Suppose now \(\ker L_{\mathbf{Q}} = \spn\{Z_{1}, Z_{2}, Z_{3}\}\). Then
\begin{equation}\label{eq:autonomous-inverse}
 \norm{\phi}_{H^{1}} \leq C \norm{L_{\mathbf{Q}} \phi}_{H^{-1}}
 \qquad (\phi \perp Z_{l}, \ 1 \leq l \leq 3).
\end{equation}
For \(f \in H^{-1}\) and \(d \in \mathbb{R}^{3}\) the system
\begin{equation}\label{eq:autonomous-augmented}
 L_{\mathbf{Q}}v - \sum_{l} b_{l} Z_{l} = f, \qquad \int v \cdot Z_{l} = d_{l} \quad (1 \leq l \leq 3)
\end{equation}
has a unique solution \((v, b) \in H^{1} \times \mathbb{R}^{3}\) satisfying
\begin{equation}\label{eq:autonomous-augmented-bound}
 \norm v_{H^{1}} + |b| \leq C(\norm f_{H^{-1}} + |d|).
\end{equation}
If the kernel consists only of the translation derivatives, the same
holds for nearby solutions \((M', \mathbf{Q}')\) in matrix norm and \(H^{1}\).
The constants in \eqref{eq:autonomous-inverse} and
\eqref{eq:autonomous-augmented-bound} are uniform on compact families
of such pairs \((M, \mathbf{Q})\).
\end{Lem}
\begin{proof}
By local compactness and decay, multiplication by \(\diag(Q_{i}^{2})\)
is compact from \(H^{1}\) to \(H^{-1}\). As \(-\Delta + M\) is invertible,
the Fredholm assertion follows, also on the radial subspace for radial \(\mathbf{Q}\).
The Gram matrix \(g = (\int Z_{k}\cdot Z_{l})_{kl}\) is positive
definite, since \(e\cdot\nabla \mathbf{Q} = 0\) with \(e \neq 0\) would make
\(\mathbf{Q}\) constant on lines parallel to \(e\), contrary to \(0 \neq \mathbf{Q} \in L^{2}\).
The operator in \eqref{eq:autonomous-augmented} differs from
\(L_{\mathbf{Q}} \oplus I_{\mathbb{R}^{3}}\) by a finite rank operator, so it also has index zero.
When \(f = 0\) and \(d = 0\), testing by \(Z_{k}\) gives \(gb = 0\).
Thus \(b = 0\) and, under the kernel hypothesis,
\(v \in \ker L_{\mathbf{Q}} \cap (\ker L_{\mathbf{Q}})^{\perp} = \{0\}\).
This proves invertibility and \eqref{eq:autonomous-augmented-bound}.
Taking \((v, b) = (\phi, 0)\) gives \eqref{eq:autonomous-inverse}.

If \((M_{n},\mathbf{Q}_{n}) \to (M,\mathbf{Q})\) in matrix norm and
\(H^{1}\), the elliptic estimate for the difference of the equations gives
\[
 \norm{\mathbf{Q}_{n} - \mathbf{Q}}_{H^{2}} \leq C \big(|M_{n} - M| \norm{\mathbf{Q}_{n}}_{2}+
 (\norm{\mathbf{Q}_{n}}_{6}^{2} + \norm{\mathbf{Q}}_{6}^{2}) \norm{\mathbf{Q}_{n} - \mathbf{Q}}_{6} \big) = o(1).
\]
Hence \(\partial_{l}\mathbf{Q}_{n} \to Z_{l}\) in \(H^{1}\) and
\(Q_{n,i}^{2} \to Q_{i}^{2}\) in \(L^{\infty}\). The operators in
\eqref{eq:autonomous-augmented} converge in norm and their inverses
are uniformly bounded for large \(n\). Subtracting the projection
onto the translations from any element of \(\ker L_{\mathbf{Q}_{n}}\)
gives a solution of the homogeneous system with \(b = 0\), hence zero.
A finite cover gives uniformity on compact families.
\end{proof}

\begin{Cor}\label{cor:autonomous-local-uniqueness}
If \(\ker L_{\mathbf{Q}} = \spn\{Z_{1}, Z_{2}, Z_{3}\}\), every solution
of \(-\Delta u + Mu = u^{3}\) with the same matrix \(M\) and
sufficiently close to \(\mathbf{Q}\) in \(H^{1}\) is a translate of \(\mathbf{Q}\).
\end{Cor}
\begin{proof}
For \(\mathbf{Q}_{\tau}(X) = \mathbf{Q}(X - \tau)\), the map
\[
 (u, \tau) \longmapsto
 \left(\int (u - \mathbf{Q}_{\tau})\cdot\partial_{X_{l}}\mathbf{Q}_{\tau}\right)_{l = 1}^{3}
\]
has derivative \(g\) in \(\tau\) at \((\mathbf{Q}, 0)\), where \(g\) is the
positive definite Gram matrix of the \(Z_{l}\).
The implicit function theorem therefore gives \(\tau = \tau(u) \to 0\)
as \(u \to \mathbf{Q}\) such that \(v = u(\cdot + \tau) - \mathbf{Q}\) is orthogonal to every \(Z_{l}\).
Subtracting the two equations and applying \eqref{eq:autonomous-inverse}, we get
\[
 L_{\mathbf{Q}}v = 3 \mathbf{Q}v^{2} + v^{3}, \qquad \norm v_{H^{1}} \leq
 C(\norm v_{H^{1}}^{2} + \norm v_{H^{1}}^{3}),
\]
so \(v = 0\) for \(u\) close to \(\mathbf{Q}\).
\end{proof}

\subsection{Decay and positivity}
To differentiate the energy with respect to the centers and couplings,
we need decay estimates for the derivatives of the profiles.
With \(\rho(X) = (1 + |X|^{2})^{1/2}\), set
\[
 H^{j}_{\sigma} = \{v : e^{\sigma\rho}v \in H^{j}\}, \qquad
 \|v\|_{H^{j}_{\sigma}} = \|e^{\sigma\rho}v\|_{H^{j}}.
\]
\begin{Lem}\label{lem:localization}
Let \(\theta\) range over a neighborhood of a compact subset of
a Euclidean space. Suppose the symmetric matrices \(M(\theta) \geq \mu I\)
and the radial solutions \(\mathbf{Q}(\cdot\,; \theta)\) of
\(-\Delta \mathbf{Q} + M(\theta)\mathbf{Q} = \mathbf{Q}^{3}\) are \(C^{2}\) in \(\theta\)
in matrix norm and in \(H^{1}\), respectively.
On the compact set, for some \(\sigma > 0\) and each integer \(j \geq 1\),
\begin{equation}\label{eq:localization}
 \sum_{| \alpha| \leq 2} \norm{\partial_{\theta}^{\alpha} \mathbf{Q}}_{H^{j}_{\sigma}} \leq C_{j} .
\end{equation}
The family is \(C^{2}\) in these weighted spaces, with uniform exponential
pointwise bounds on the indicated derivatives.
\end{Lem}
\begin{proof}
Put \(R_{j} = \partial_{\theta_{j}} \mathbf{Q}\), \(R_{jk} = \partial_{\theta_{j} \theta_{k}} \mathbf{Q}\)
and write \(M_{j}, M_{jk}\) for the derivatives of \(M\). We have
\begin{equation}\label{eq:parameter-equation}
 L_{\mathbf{Q}}R_{j} = -M_{j} \mathbf{Q}, \qquad
 L_{\mathbf{Q}}R_{jk} = -M_{jk} \mathbf{Q} - M_{j} R_{k} - M_{k} R_{j} + 6 \mathbf{Q} R_{j} R_{k} .
\end{equation}
Write the equations for \(u = \mathbf{Q}, R_{j}, R_{jk}\) as
\(-\Delta u + Vu = f\), with
\(V = M - \diag(Q_{i}^{2})\) for \(\mathbf{Q}\) and
\(V = M - 3\diag(Q_{i}^{2})\) for the derivatives.
On a compact neighborhood of the parameter set,
\(\|\mathbf{Q}^{3}\|_{2} \leq C\) gives a uniform \(H^{2}\) bound,
so \(\|V\|_{\infty} \leq C\). The radial estimate
\(|\mathbf{Q}(X)| \leq C\|\mathbf{Q}\|_{H^{1}}/|X|\)
gives \(V \geq \mu I/2\) outside a fixed ball \(B_{R}\).

Fix \(0 < \sigma \leq \sqrt{\mu}/2\). For \(T > 0\),
\(\omega = e^{\sigma \min(\rho, T)}\) is bounded and Lipschitz with
\(|\nabla \omega| \leq \sigma \omega\). Testing by \(\omega^{2}u\) gives
\[
 \int \bigl(|\nabla(\omega u)|^{2} + \omega^{2} u^{T} Vu
             - |\nabla\omega|^{2}|u|^{2}\bigr) = \int \omega^{2} f \cdot u .
\]
Outside \(B_{R}\) we have \(V - \sigma^{2}I \geq (\mu/4)I\),
and on \(B_{R}\) the weight is uniformly bounded. Absorbing
\((\mu/8)\|\omega u\|_{2}^{2}\) from Young's inequality yields
\[
 \|\omega u\|_{H^{1}} \leq C(\|u\|_{2} + \|\omega f\|_{2})
\]
uniformly in \(T\). Taking first \(f = 0\), then
\(f = -M_{j}\mathbf{Q}\), we obtain
\(\|\omega\mathbf{Q}\|_{H^{1}} + \|\omega R_{j}\|_{H^{1}} \leq C\).
For the second equation in \eqref{eq:parameter-equation}
this controls the linear terms, while
\[
 \|\omega \mathbf{Q} R_{j}R_{k}\|_{2}
 \leq \|\omega \mathbf{Q}\|_{6}\|R_{j}\|_{6}\|R_{k}\|_{6} \leq C .
\]
Thus \(\|\omega R_{jk}\|_{H^{1}} \leq C\) as well. Taking
\(T \to \infty\) on each ball and then exhausting \(\mathbb{R}^{3}\)
gives the same bound for \(w = e^{\sigma\rho}u\), which solves
\[
 -\Delta w = e^{\sigma \rho} f - Vw - 2 \sigma \nabla \rho \cdot \nabla w
              + (\sigma^{2}| \nabla \rho|^{2} - \sigma \Delta \rho)w .
\]
The right side is bounded in \(L^{2}\), so \(\|w\|_{H^{2}} \leq C\).
Suppose \(e^{\sigma\rho}\mathbf{Q}, e^{\sigma\rho}R_{j}, e^{\sigma\rho}R_{jk}\)
are bounded in \(H^{m}\), \(m \geq 2\).
Writing \(u = e^{-\sigma\rho}w\) and using the algebra property of
\(H^{m}\), we obtain the same bound for \(e^{\sigma\rho}f\) and \(Vw\).
Since \(\nabla\rho\) has bounded derivatives of all orders, the right
side is bounded in \(H^{m - 1}\), giving the \(H^{m + 1}\) bounds.

Continuity in \(H^{1}\) and the \(H^{m + 1}\) bounds imply continuity
in \(H^{m}_{\loc}\) by compactness for \(m \geq 1\). Outside \(B_{R}\),
\[
 \|e^{\sigma \rho/2}u\|_{H^{m}(\{|X| > R\})} \leq C_{m} e^{-\sigma R/2}.
\]
Thus \(\mathbf{Q}, R_{j}, R_{jk}\) are continuous in \(H^{m}_{\sigma/2}\). Integrating
\(R_{j}\) and \(R_{jk}\) along parameter segments gives the asserted
\(C^{2}\) dependence in these spaces. Sobolev embedding gives the
pointwise bounds, with \(\sigma\) replaced by \(\sigma/2\).
\end{proof}

For nonnegativity it suffices to control the negative part in \(L^{3}\).
\begin{Lem}\label{lem:small-negative-part}
Let \(M(x)\) be bounded, symmetric, with nonpositive off-diagonal
entries and \(M(x) \geq \mu I\). An \(H^{1}\) solution of
\(-\varepsilon^{2} \Delta u + M(x)u = u^{3}\) is nonnegative if
\(\varepsilon^{-1} \norm{u^-}_{3} < c_{0}\) for some sufficiently small absolute
constant \(c_{0} > 0\). This holds in particular if \(u = U + \phi\), \(U \geq 0\) and
\(\varepsilon^{-1} \norm \phi_{3} < c_{0}\). Each nonzero component is then positive.
\end{Lem}
\begin{proof}
Set \(w_{i} = \max\{-u_{i}, 0\}\). Since \(u_{i}^{+}w_{i} = 0\) and
\(M_{ij} \leq 0\) for \(i \neq j\), we have \((u^{+})^{T}Mw \leq 0\).
Testing the system by \(-w\) and applying the Sobolev inequality to \(|w|\), we obtain
\begin{equation}\label{eq:negative-absorption}
 \begin{aligned}
 \int(\varepsilon^{2}|\nabla w|^{2} + w^{T} Mw)
 &= \sum_{i}\int w_{i}^{4} + \int (u^{+})^{T}Mw \\
 &\leq \|w\|_{3}^{2}\|w\|_{6}^{2}
 \leq C\|w\|_{3}^{2}\int|\nabla w|^{2}.
 \end{aligned}
\end{equation}

Choose \(Cc_{0}^{2} < 1\). Then \(C\|w\|_{3}^{2} < \varepsilon^{2}\)
forces \(w = 0\), and \(|w| \leq |\phi|\) if \(U \geq 0\).
Since \(-\varepsilon^{2}\Delta u_{i} + M_{ii}u_{i} \geq 0\),
the strong maximum principle gives \(u_{i} > 0\) or \(u_{i} \equiv 0\).
In the latter case the equation forces \(u_{j} \equiv 0\) whenever
\(-M_{ij}\) is a positive constant.
\end{proof}

\subsection{Continuation of radial solutions}
We apply the inverse estimate first to an arbitrary reference
solution in Theorem~\ref{thm:finite}, then to the particular solutions
in \eqref{eq:base}.
\begin{Cor}\label{cor:finite-branch}
Let \(\mathbf{Q}^{*} \neq 0\) be a nonnegative radial solution of
\eqref{eq:autonomous} for a positive definite matrix
\(M_{*} = M(\mathbf{a}^{*}, \Lambda_{*})\). Assume \eqref{eq:finite-full-kernel}
at \(\mathbf{Q}^{*}\). For \((\mathbf{a}, \Lambda)\) near
\((\mathbf{a}^{*}, \Lambda_{*})\) there is a unique radial solution
\(\mathbf{Q}(\cdot\,; \mathbf{a}, \Lambda)\) in a fixed \(H^{1}\) neighborhood of
\(\mathbf{Q}^{*}\), analytic in the parameters. Its linearization satisfies
\eqref{eq:finite-full-kernel}. The bounds \eqref{eq:autonomous-inverse}
and \eqref{eq:localization} hold uniformly on a smaller closed neighborhood.
For nonnegative couplings all components are nonnegative, and they
are positive under \eqref{eq:connected}.

At \(\mathbf{a} = \mathbf{P}(y)\), write \(\mathbf{Q} = \mathbf{Q}(\cdot\,; \mathbf{P}(y), \Lambda)\).
The function \(C(y, \Lambda) = \mathcal{J}_{\mathbf{P}(y), \Lambda}(\mathbf{Q})\) satisfies
\begin{equation}\label{eq:general-gradient}
 \nabla_{y} C(y, \Lambda) = \frac{1}{2} \sum_{i}\|Q_{i}\|_{2}^{2} \nabla P_{i}(y).
\end{equation}
\end{Cor}
\begin{proof}
The derivatives \(\partial_{X_{l}}\mathbf{Q}^{*}\) are odd in \(X\), so
\eqref{eq:finite-full-kernel} excludes a radial kernel.
By Lemma~\ref{lem:fredholm}, the derivative in \(v\) of
\[
 (v,\mathbf{a},\Lambda) \longmapsto
 -\Delta v + M(\mathbf{a},\Lambda)v - v^{3}
\]
at \((\mathbf{Q}^{*},\mathbf{a}^{*},\Lambda_{*})\) is invertible from
\(H^{1}_{\rm rad}\) to \(H^{-1}_{\rm rad}\). As \(H^{1}\hookrightarrow L^{6}\),
this map is polynomial. The analytic implicit function theorem gives
the locally unique radial solution. Lemmas~\ref{lem:fredholm} and~\ref{lem:localization}
give the kernel condition and uniform decay. For nonnegative couplings,
\(\|\mathbf{Q}^-\|_{3} \leq C\|\mathbf{Q} - \mathbf{Q}^*\|_{H^{1}} = o(1)\), so
Lemma~\ref{lem:small-negative-part} applies with \(\varepsilon = 1\).
Under \eqref{eq:connected}, a zero component would force \(\mathbf{Q} = 0\).
Since \(\mathcal{J}'_{\mathbf{P}(y),\Lambda}(\mathbf{Q}) = 0\),
each parameter derivative satisfies
\(\partial C = \tfrac{1}{2}\int\mathbf{Q}^{T}(\partial M)\mathbf{Q}\).
Taking \(\partial M = \diag(\partial_{y_{l}}P_{i}(y))\) gives
\eqref{eq:general-gradient}.
\end{proof}

If all three couplings vanish, a scalar solution in one component
gives a reference solution for \eqref{eq:autonomous}.
Fix \(\mathbf{a}^{0} \in (0, \infty)^{3}\) and let \(e_{k}\) be the \(k\)-th
coordinate vector.
\begin{Prop}\label{prop:scalar-branch}
For \(|\mathbf{a} - \mathbf{a}^{0}| + | \Lambda|\) small, the conclusions of
Corollary~\ref{cor:finite-branch} hold for the branch from \(U_{a_{k}^{0}} e_{k}\).
\end{Prop}
\begin{proof}
At \(\mathbf{a} = \mathbf{a}^{0}\) and \(\Lambda = 0\), the linearization
at \(U_{a_{k}^{0}} e_{k}\) acts as \(L_{a_{k}^{0}}\) on the \(k\)-th
component and as \(-\Delta + a_{i}^{0} > 0\) on each of the others.
By \eqref{eq:scalar-spectrum} its kernel consists only of translations,
as required in Corollary~\ref{cor:finite-branch}.
\end{proof}

For Theorem~\ref{thm:small} we keep \(\lambda_{1} > 0\) fixed as in
Assumption~\ref{ass:small} and vary \(\lambda = (\lambda_{2}, \lambda_{3})\).
The linearization at \(\mathbf{Q}_{2}^{0}\) acts on the first two components by
\begin{equation}\label{eq:A2}
 \mathcal{A}_{2} = \begin{pmatrix}-\Delta + P_{1}(x_{2})&-\lambda_{1}\\
     -\lambda_{1}&-\Delta + P_{2}(x_{2})\end{pmatrix}.
\end{equation}
\begin{Prop}\label{prop:branches}
Under Assumption~\ref{ass:small}, the two solutions \(\mathbf{Q}_{s}^{0}\) in
\eqref{eq:base} continue to radial solutions
\(\mathbf{W}_{s}(\cdot\,; \mathbf{a}, \lambda)\) near
\((\mathbf{P}(x_{s}), 0)\) with the properties of
Corollary~\ref{cor:finite-branch}. When \(\lambda = 0\),
\begin{equation}\label{eq:zero-branches}
 \mathbf{W}_{1}(\cdot\,; \mathbf{a}, 0) = (f_{1}, f_{2}, 0), \qquad
 \mathbf{W}_{2}(\cdot\,; \mathbf{a}, 0) = (0, 0, U_{a_{3}}),
\end{equation}
where \(f_{1}, f_{2}\) are positive radial functions depending only
on \(a_{1}, a_{2}\) for fixed \(\lambda_{1}\).
\end{Prop}
\begin{proof}
Denote the linearizations at \(\mathbf{Q}_{s}^{0}\) by \(L^{(s)}\).
Using the sum and difference of the first two components at \(\mathbf{Q}_{1}^{0}\),
we have the orthogonal decompositions
\[
 L^{(1)} = L_{m_{1}} \oplus (L_{m_{1}} + 2 \lambda_{1}) \oplus (-\Delta + P_{3}(x_{1})),
 \qquad L^{(2)} = \mathcal{A}_{2} \oplus L_{m_{2}}.
\]
By \eqref{eq:block}, \(\mathcal{A}_{2} > 0\). Since the only negative
eigenvalue of \(L_{m_{1}}\) is \(-\nu_{*}m_{1}\) and
\(2\lambda_{1} \neq \nu_{*}m_{1}\) by \eqref{eq:lambda1},
\(\ker(L_{m_{1}} + 2\lambda_{1}) = \{0\}\).
Thus \eqref{eq:scalar-spectrum} gives \eqref{eq:finite-full-kernel}
for both profiles.
Corollary~\ref{cor:finite-branch} now yields the two continuations.

At \(\lambda = 0\) the third equation decouples. The linearization
on the zero components is positive, so these components remain zero
as \(\mathbf{a}\) varies. Radial uniqueness in the remaining equations
gives \eqref{eq:zero-branches}. For nonnegative \(\lambda\) with
\(\gamma > 0\), \(\lambda_{1} > 0\) ensures \eqref{eq:connected},
so both profiles are positive.
\end{proof}

\subsection{Critical points of the energies}
At \(y = x_{s}\), the terms in \eqref{eq:general-gradient} with
\(i \in A_{s}\) vanish by \eqref{eq:small-data}. To find the first
displacement of the critical point, we therefore need the linear
terms in \(\lambda\) of the components outside \(A_{s}\).
Define the radial functions \(T_{1}, T_{2, 1}, T_{2, 2}\) by
\begin{equation}\label{eq:responses}
 T_{1} = (-\Delta + P_{3}(x_{1}))^{-1} U_{m_{1}}, \qquad
 \binom{T_{2, 1}}{T_{2, 2}} =
 \mathcal{A}_{2}^{-1}\binom{\lambda_{2} U_{m_{2}}}{\lambda_{3} U_{m_{2}}}.
\end{equation}
For nonnegative \(\lambda\), testing by the negative parts and using
\eqref{eq:block} gives nonnegativity. By the strong maximum principle,
\(T_{1} > 0\) and, since \(\lambda_{1} > 0\), both \(T_{2,i} > 0\)
when \(\gamma > 0\).

\begin{Prop}\label{prop:expansions}
For small nonnegative \(\lambda\) and some \(\sigma > 0\),
\begin{equation}\label{eq:profile-expansions}
 \begin{aligned}
 \mathbf{W}_{1}(\cdot\,; \mathbf{P}(x_{1}), \lambda)
 &= (U_{m_{1}}, U_{m_{1}}, \gamma T_{1}) + O_{H^{1}_{\sigma}}(\gamma^{2}), \\
 \mathbf{W}_{2}(\cdot\,; \mathbf{P}(x_{2}), \lambda)
 &= (T_{2, 1}, T_{2, 2}, U_{m_{2}}) + O_{H^{1}_{\sigma}}(\gamma^{2}).
 \end{aligned}
\end{equation}
For each \(i \notin A_{s}\), the error in the \(i\)-th component of
\(\mathbf{W}_{s}\) is \(O_{H^{1}}(\gamma^{3})\).
The energies \(C_{s}\) are jointly \(C^{3}\) in \(y\) and the couplings,
allowing \(\lambda_{1}\) to vary near its prescribed value. With
\(\mathbf{Q}_{s} = \mathbf{Q}_{s}(\cdot\,; y, \Lambda)\), we have
\begin{equation}\label{eq:energy-gradient}
 \nabla_{y} C_{s}(y, \lambda)
 = \frac{1}{2} \sum_{i = 1}^{3}\|Q_{s, i}\|_{2}^{2}\nabla P_{i}(y),
\end{equation}
\begin{equation}\label{eq:energy-coupling-gradient}
 \partial_{\lambda_{ij}} C_{s} = -\int Q_{s, i}Q_{s, j}, \qquad 1 \leq i < j \leq 3.
\end{equation}
\end{Prop}
\begin{proof}
Differentiate \eqref{eq:autonomous} at \(t = 0\) along
\(v_{s}(t) = \mathbf{W}_{s}(\cdot\,;\mathbf{P}(x_{s}),t\lambda)\).
By \eqref{eq:responses} and radial invertibility,
\[
 \begin{aligned}
 L^{(1)}v_{1}'(0) &= (0,0,\gamma U_{m_{1}}),
 &v_{1}'(0) &= (0,0,\gamma T_{1}),\\
 L^{(2)}v_{2}'(0) &= (\lambda_{2}U_{m_{2}},\lambda_{3}U_{m_{2}},0),
 &v_{2}'(0) &= (T_{2,1},T_{2,2},0).
 \end{aligned}
\]
Since \(v_{s}''(t) = D_{\lambda}^{2}\mathbf{W}_{s}
(\cdot\,;\mathbf{P}(x_{s}),t\lambda)[\lambda,\lambda]\),
Lemma~\ref{lem:localization} gives
\(\sup_{|t| \leq 1}\|v_{s}''(t)\|_{H^{1}_{\sigma}} \leq C\gamma^{2}\).
Taylor's formula gives \eqref{eq:profile-expansions}.

For the sharper estimate, let \(S = \diag(1, 1,-1)\). Conjugation
of \(M\) by \(S\) changes \(\lambda\) to \(-\lambda\). Since
\(S\mathbf{Q}_{1}^{0} = \mathbf{Q}_{1}^{0}\) and \(-S\mathbf{Q}_{2}^{0} = \mathbf{Q}_{2}^{0}\), local radial uniqueness gives
\begin{equation}\label{eq:profile-parity}
 \begin{aligned}
 \mathbf{W}_{1}(\cdot\,; \mathbf{a},-\lambda) &= S \mathbf{W}_{1}(\cdot\,; \mathbf{a}, \lambda), \\
 \mathbf{W}_{2}(\cdot\,; \mathbf{a},-\lambda) &= -S \mathbf{W}_{2}(\cdot\,; \mathbf{a}, \lambda).
 \end{aligned}
\end{equation}
Thus the components \(v_{1,3}, v_{2,1}, v_{2,2}\) are odd in \(t\)
and the others are even. The sign changes preserve the energy,
so \(C_{s}(y, t\lambda)\) is even. For \(i \notin A_{s}\)
we have \(v_{s,i}''(0) = 0\). Each differentiation in \(t\) supplies
a factor of \(\lambda\), so analyticity in \(\lambda\) gives
\[
 \|v_{s,i}(t) - t v_{s,i}'(0)\|_{H^{1}}
 \leq \frac{|t|^{3}}{6}\sup_{|r|\leq 1}\|v_{s}^{(3)}(r)\|_{H^{1}}
 \leq C |t|^{3}\gamma^{3}\qquad (|t|\leq 1).
\]

Corollary~\ref{cor:finite-branch} gives analytic dependence on
\((\mathbf{a},\Lambda)\), hence \(C^{3}\) dependence after substituting
\(\mathbf{a} = \mathbf{P}(y)\). Formula~\eqref{eq:general-gradient}
gives \eqref{eq:energy-gradient}. For \eqref{eq:energy-coupling-gradient},
stationarity at \(\mathbf{Q}_{s}\) leaves only the explicit derivative
of \(-\lambda_{ij}\int Q_{s,i}Q_{s,j}\).
\end{proof}

By \eqref{eq:small-data} and \eqref{eq:energy-gradient},
\(\nabla C_{s}(x_{s}, 0) = 0\) and \(D^{2} C_{s}(x_{s}, 0) = H_{s}\), where
\begin{equation}\label{eq:hessians}
 H_{1} = \tfrac{1}{2}\|U_{m_{1}}\|_{2}^{2}(D^{2} P_{1}(x_{1}) + D^{2} P_{2}(x_{1})), \qquad
 H_{2} = \tfrac{1}{2}\|U_{m_{2}}\|_{2}^{2} D^{2} P_{3}(x_{2}).
\end{equation}
Indeed, at \((x_{s}, 0)\) either \(\nabla P_{i}(x_{s}) = 0\) or
\(Q_{s, i}^{0} = 0\), in which case \(\nabla_{y}\|Q_{s, i}\|_{2}^{2} = 0\).

\begin{Prop}\label{prop:critical}
For small nonnegative \(\lambda\) each \(C_{s}\) has a unique critical
point \(\xi_{s}(\lambda)\) near \(x_{s}\). These points are distinct and
nondegenerate. They are twice continuously differentiable in \(\lambda\) and satisfy
\begin{equation}\label{eq:shift-one}
 \xi_{1}(\lambda) - x_{1}
 = -\tfrac{1}{2} \gamma^{2} H_{1}^{-1} \norm{T_{1}}_{2}^{2} \nabla P_{3}(x_{1}) + O(\gamma^{4}),
\end{equation}
\begin{equation}\label{eq:shift-two}
 \xi_{2}(\lambda) - x_{2} = -\tfrac{1}{2} H_{2}^{-1}
 \sum_{i = 1}^{2} \norm{T_{2, i}}_{2}^{2} \nabla P_{i}(x_{2}) + O(\gamma^{4}).
\end{equation}
\end{Prop}
\begin{proof}
By \eqref{eq:small-data} and \eqref{eq:hessians}, both \(H_{s}\) are invertible.
We apply the implicit function theorem to \(\nabla_{y} C_{s}\) in disjoint
neighborhoods of the \(x_{s}\). For fixed \(y\), \eqref{eq:energy-gradient}
and \eqref{eq:profile-parity} give even analytic dependence of
\(D^{2}_{y} C_{s}(y, \lambda)\) on \(\lambda\). Thus
\(D^{2}_{y} C_{s}(x_{s}, \lambda) = H_{s} + O(\gamma^{2})\).
Taylor's formula with \(d_{s} = \xi_{s}(\lambda) - x_{s} = o(1)\) gives
\[
 0 = \nabla C_{s}(x_{s}, \lambda) + H_{s} d_{s} + O(\gamma^{2}|d_{s}| + |d_{s}|^{2}).
\]
By \eqref{eq:small-data}, \eqref{eq:energy-gradient} and
\eqref{eq:profile-expansions}, \(\nabla C_{s}(x_{s}, \lambda) = O(\gamma^{2})\).
Since \(H_{s}\) is invertible, we can absorb
\(O(\gamma^{2}|d_{s}| + |d_{s}|^{2})\) to get \(|d_{s}| \leq C\gamma^{2}\).
Substituting this bound back gives
\[
 d_{s} = -H_{s}^{-1}\nabla C_{s}(x_{s}, \lambda) + O(\gamma^{4}).
\]
For \(i \notin A_{s}\), the linear term in \eqref{eq:profile-expansions}
is \(O(\gamma)\) in \(L^{2}\) and the remainder \(O(\gamma^{3})\).
Thus the error in the squared \(L^{2}\) norm is \(O(\gamma^{4})\).
Only these components contribute to \eqref{eq:energy-gradient} at
\(x_{s}\), which gives \eqref{eq:shift-one} and \eqref{eq:shift-two}.
\end{proof}

The order \(\gamma^{2}\) in \eqref{eq:shift-one} is attained. For example, take
\begin{equation}\label{eq:rho}
 P_{1}(x) = P_{2}(x) = A + \frac{\alpha |x - x_{1}|^{2}}{1 + |x - x_{1}|^{2}},
 \qquad
 P_{3}(x) = B + \frac{\beta |x - x_{2}|^{2}}{1 + |x - x_{2}|^{2}}
\end{equation}
with \(x_{1} \ne x_{2}\), \(A,B,\alpha,\beta > 0\) and \(\lambda_{1}\)
as in \eqref{eq:lambda1}. Then \eqref{eq:block} holds with
\(\mu_{12} = A - \lambda_{1}\), and the Hessians in \eqref{eq:small-data}
are \(4\alpha I\) and \(2\beta I\). Since
\(\nabla P_{3}(x_{1}) = 2\beta(x_{1} - x_{2})/(1 + |x_{1} - x_{2}|^{2})^{2} \ne 0\),
\[
 \lim_{\gamma \downarrow0}
 \frac{\xi_{1}(\lambda) - x_{1}}{\gamma^{2}}
 = -\frac{\|T_{1}\|_{2}^{2}}{2} H_{1}^{-1} \nabla P_{3}(x_{1}) \neq 0 .
\]

We next compute the energy change at the fixed points \(x_{s}\).
\begin{Prop}\label{prop:energy-coupling}
For small nonnegative \(\lambda\),
\begin{equation}\label{eq:energy-coupling}
 \begin{aligned}
 C_{1}(x_{1}, \lambda)&= C_{1}(x_{1}, 0) - \tfrac{1}{2} \gamma^{2} \int U_{m_{1}} T_{1} + O(\gamma^{4}), \\
 C_{2}(x_{2}, \lambda)&= C_{2}(x_{2}, 0) - \tfrac{1}{2}
 \int U_{m_{2}}(\lambda_{2} T_{2, 1} + \lambda_{3} T_{2, 2}) + O(\gamma^{4}).
 \end{aligned}
\end{equation}
\end{Prop}
\begin{proof}
Along \(v_{s}(t) = \mathbf{W}_{s}(\cdot\,; \mathbf{P}(x_{s}), t\lambda)\),
\eqref{eq:energy-coupling-gradient} gives
\[
 \frac{d}{dt} C_{s}(x_{s}, t \lambda)
 = -\int(\lambda_{2} v_{s, 1}(t) + \lambda_{3} v_{s, 2}(t))v_{s, 3}(t).
\]
In each product one factor is odd and the other even. By
\eqref{eq:profile-expansions} and its proof their remainders in
\(H^{1}\) are \(O(t^{3}\gamma^{3})\) and \(O(t^{2}\gamma^{2})\),
respectively, for \(0 \leq t \leq 1\). Thus the errors in the energy
derivatives are \(O(t^{3}\gamma^{4})\). Integrating the linear terms
from \(0\) to \(1\) gives the factor \(1/2\) in \eqref{eq:energy-coupling}.
\end{proof}

\subsection{Least-energy solutions}\label{sec:ground}
We now consider the choice of profiles in Theorem~\ref{thm:finite}.
For \(M = M(\mathbf{a}, \Lambda) \geq \mu I\) with \(\lambda_{ij} \geq 0\), define
\[
 A(w) = \int (|\nabla w|^{2} + w^{T}Mw), \qquad
 D(w) = \int\sum_{i = 1}^{3}w_{i}^{4}, \qquad
 S = \inf_{0 \neq w \in H^{1}}\frac{A(w)}{\sqrt{D(w)}}.
\]
Coercivity and the Sobolev inequality give \(S > 0\).
The Morse index of \(\mathcal{J}_{\mathbf{a}, \Lambda}\) at \(\mathbf{Q}\) on
\(H^{1}(\mathbb{R}^{3})^{3}\) counts the negative eigenvalues of
\(L_{\mathbf{Q}}\) with multiplicity.

\begin{Prop}\label{prop:ground-existence}
System \eqref{eq:autonomous} has a nonnegative radial least-energy
solution of energy \(S^{2}/4\). It is positive under \eqref{eq:connected}.
Every least-energy solution has Morse index one.
\end{Prop}
\begin{proof}
For the Schwarz rearrangements \(w_{i}^*\) of \(|w_{i}|\), the
P\'olya--Szeg\H{o} and Hardy--Littlewood inequalities give
\[
 \| \nabla w_{i}^*\|_{2} \leq \| \nabla w_{i}\|_{2}, \qquad
 \int w_{i}^*w_{j}^* \geq \int |w_{i} w_{j}| \geq \int w_{i} w_{j}.
\]
Since the mixed terms are \(-2\lambda_{ij}\int w_{i}w_{j}\)
for \(i < j\), \(A(w^*) \leq A(w)\) and \(D(w^*) = D(w)\).
By homogeneity we can therefore choose a nonnegative radial minimizing
sequence with \(D(w^{(n)}) = 1\). Coercivity bounds it in \(H^{1}\).
The radial bound
\(\int_{|X|>R}|w^{(n)}|^{4}\leq CR^{-2}\|w^{(n)}\|_{2}^{2}\)
and compactness on balls give, along a subsequence,
\[
 w^{(n)}\rightharpoonup w\quad\text{in }H^{1},\qquad
 w^{(n)} \to w\quad\text{in }L^{4}(\mathbb{R}^{3})^{3}.
\]
Consequently
\[
 D(w) = 1,\qquad S \leq A(w) \leq \liminf_{n \to \infty} A(w^{(n)}) = S.
\]
Thus \(w\) minimizes the quotient on the full space. For any
\(\phi \in H^{1}(\mathbb{R}^{3})^{3}\), differentiation gives
\[
 0 = \tfrac{1}{2} A'(w)[\phi] - \tfrac{S}{4}D'(w)[\phi]
   = \int\left(\sum_{i}\nabla w_{i}\cdot\nabla\phi_{i}
       +(Mw - Sw^{3})\cdot\phi\right).
\]
Hence \(-\Delta w + Mw = Sw^{3}\), so \(\mathbf{Q} = \sqrt{S}\,w\) is a
nonnegative radial solution of \eqref{eq:autonomous}.
Under \eqref{eq:connected} a zero component would force all three
to vanish, and Lemma~\ref{lem:small-negative-part} gives \(\mathbf{Q} > 0\).

Testing by the solution itself shows that all nonzero solutions
belong to \(\mathcal{N} = \{v \neq 0 : A(v) = D(v)\}\).
On this constraint the energy is a quarter of the squared quotient,
\[
 \mathcal{J}_{\mathbf{a}, \Lambda}(v)
 = \frac{D(v)}{4}
 = \frac{1}{4}\left(\frac{A(v)}{\sqrt{D(v)}}\right)^{2}
 \geq \frac{S^{2}}{4} = \mathcal{J}_{\mathbf{a}, \Lambda}(\mathbf{Q}).
\]
Thus \(\mathbf{Q}\) has least energy, and every least-energy solution \(v\)
minimizes \(\mathcal{J}_{\mathbf{a}, \Lambda}\) on \(\mathcal{N}\).
Since \((A - D)'(v)[v] = -2D(v) < 0\), the tangent space
\(T_{v}\mathcal{N}\) has codimension one. Constrained minimality
and \(\mathcal{J}'_{\mathbf{a}, \Lambda}(v) = 0\) give
\[
 \langle L_{v}\phi, \phi\rangle \geq 0\quad(\phi \in T_{v}\mathcal{N}),
 \qquad \langle L_{v}v, v\rangle = -2D(v) < 0 .
\]
Multiplication by \(\diag(v_{i}^{2})\) is compact from \(H^{2}\)
to \(L^{2}\), so the essential spectrum starts at
\(\lambda_{\min}(M) > 0\). By the min--max principle the Morse index
is one.
\end{proof}

\subsection{A common center of symmetry}
For symmetry of cooperative systems in the whole space see
J.~Busca and B.~Sirakov \cite{BuscaSirakov2000}. We give the
moving plane argument here since we also need the signs of the
radial derivatives to determine the nonradial kernel.
\begin{Lem}\label{lem:positive-autonomous-common-center}
Let \(M\) be a constant symmetric \(n \times n\) matrix, \(n \geq 1\),
\(M \geq \mu I\), \(M_{ii} = a_{i}\), \(M_{ij} = -\lambda_{ij} \leq 0\) for \(i \neq j\).
Suppose that for every nonempty proper subset \(I \subset \{1, \ldots, n\}\)
there are \(i \in I\) and \(j \notin I\) with \(\lambda_{ij} > 0\).
Then the components of every positive \(H^{1}(\mathbb{R}^{3})^{n}\)
solution of \(-\Delta \mathbf{Q} + M\mathbf{Q} = \mathbf{Q}^{3}\) have a common center \(X_{0}\).
Writing \(r = |X - X_{0}|\) and \(Q_{i}(X) = f_{i}(r)\), we have
\[
 f_{i}'(r) < 0\quad(r > 0), \qquad f_{i}''(0) < 0\quad(1 \leq i \leq n).
\]
\end{Lem}
\begin{proof}
Fix a unit vector \(e\). For \(X \in \Sigma_{t} = \{X \cdot e < t\}\) set
\(X^{t} = X + 2(t - X \cdot e)e\) and \(w^{t}(X) = \mathbf{Q}(X^{t}) - \mathbf{Q}(X)\). Then
\(w^{t} \in H_{0}^{1}(\Sigma_{t})^{n}\) and
\begin{equation}\label{eq:moving-plane-system}
 -\Delta w_{i}^{t} + a_{i} w_{i}^{t} = c_{i}^{t} w_{i}^{t} + \sum_{j \neq i} \lambda_{ij} w_{j}^{t},
\end{equation}
where \(c_{i}^{t} = Q_{i}(X^{t})^{2} + Q_{i}(X^{t})Q_{i}(X) + Q_{i}(X)^{2}\). For
\(v_{i} = (w_{i}^{t})^-\) we have
\begin{equation}\label{eq:negative-support}
 v_{i} > 0 \quad \Longrightarrow \quad \big(Q_{i}(X^{t}) < Q_{i}(X), \ c_{i}^{t} \leq 3 Q_{i}(X)^{2} \big).
\end{equation}
Test \eqref{eq:moving-plane-system} by \(-v\) as in
\eqref{eq:negative-absorption}. We get
\begin{equation}\label{eq:plane-energy}
 \int_{\Sigma_{t}}(| \nabla v|^{2} + \mu|v|^{2})
 \leq 3 \sum_{i} \int_{\Sigma_{t}} Q_{i}^{2} v_{i}^{2}.
\end{equation}
Take \(R\) large so that \(3|\mathbf{Q}|^{2} < \mu/2\) outside \(B_{R}\). With
\(E_{t} = B_{R} \cap \Sigma_{t} \cap \{|v| > 0\}\), the Sobolev inequality for the
zero extension gives
\begin{equation}\label{eq:small-set-estimate}
 \int_{\Sigma_{t}}(| \nabla v|^{2} + \tfrac{\mu}{2}|v|^{2})
 \leq C \int_{E_{t}}|v|^{2} \leq C|E_{t}|^{2/3} \int_{\Sigma_{t}}| \nabla v|^{2}.
\end{equation}
For \(t \leq -R\) the set \(E_{t}\) is empty, hence \(w^{t} \geq 0\).
Define
\[
 t_{0} = \sup\{t:w^{s} \geq 0\text{ in }\Sigma_{s}\text{ for every }s \leq t\}.
\]
If \(t_{0} = +\infty\), then \(Q_{i}(0) \leq Q_{i}(2te) \to 0\) as \(t \to \infty\),
contrary to positivity. By continuity \(w^{t_{0}} \geq 0\).

Whenever \(w^{t} \geq 0\), the strong maximum principle in
\eqref{eq:moving-plane-system} gives \(w_{i}^{t} > 0\) or
\(w_{i}^{t} \equiv 0\). An identically zero component has no coupling
to a positive one, so the hypothesis on \(\lambda_{ij}\) gives the
same alternative for all components.
If \(w^{t_{0}} > 0\), dominated convergence on \(B_{R}\) gives
\(|E_{t}| \to 0\) as \(t\downarrow t_{0}\).
Then \eqref{eq:small-set-estimate} implies \(w^{t} \geq 0\) for all
\(t\) just above \(t_{0}\), a contradiction.
Thus \(w^{t_{0}} \equiv 0\). For \(t < t_{0}\) we must have
\(w^{t} > 0\), since symmetry about two parallel planes would imply
periodicity, contrary to decay.
By the Hopf lemma,
\[
 -2 \partial_{e} Q_{i} = \partial_{e} w_{i}^{t} < 0 \quad (X \cdot e = t < t_{0}).
\]
Reflection gives \(\partial_{e} Q_{i} < 0\) for \(X \cdot e > t_{0}\).
A maximum point \(X_{0}\) of \(Q_{1}\) therefore satisfies
\(X_{0} \cdot e = t_{0}(e)\) for every \(e\). This proves radial symmetry
and strict decrease. In the half-space \(X \cdot e > t_{0}(e)\),
\(h_{i} = -\partial_{e} Q_{i} > 0\) vanishes on the plane and satisfies
\[
 -\Delta h_{i} + a_{i} h_{i} = 3 Q_{i}^{2} h_{i} + \sum_{j \neq i} \lambda_{ij} h_{j} \geq 0 .
\]
The Hopf lemma gives \(-f_{i}''(0) = \partial_{e} h_{i}(X_{0}) > 0\).
\end{proof}

\subsection{The nonradial kernel}
To see whether the radial kernel condition suffices in
Theorem~\ref{thm:finite}, let \(\mathbf{Q}\) be as in
Lemma~\ref{lem:positive-autonomous-common-center}, centered at zero.
Write \(Q_{i}(r)\) for its radial components, where \(r = |X|\).
Since \(\partial_{X_{l}}Q_{i} = Q_{i}'(r)X_{l}/r\), the translation
derivatives have angular degree one. By strict radial decrease
\(h_{i}(r) = -Q_{i}'(r) > 0\) for \(r > 0\). Differentiating the radial
system gives
\begin{equation}\label{eq:positive-angular-ground-function}
 -h_{i}'' - \frac{2}{r} h_{i}' + \frac{2}{r^{2}} h_{i} + (a_{i} - 3 Q_{i}^{2})h_{i} - \sum_{j \neq i} \lambda_{ij} h_{j} = 0.
\end{equation}
Let \(Y_{\ell}\) be a spherical harmonic of degree \(\ell\) and
unit \(L^{2}(\mathbb{S}^{2})\) norm. On functions
\(v(r)Y_{\ell}(X/r)\), where \(v = (v_{1}, \ldots, v_{n})\), the
quadratic form of \(L_{\mathbf{Q}}\) is
\begin{equation}\label{eq:angular-form}
 B_{\ell}(v, v) = \int_{0}^{\infty} \left(
 |v'|^{2} + v^{T}(M - 3 \diag(Q_{i}^{2}))v + \frac{\ell(\ell + 1)}{r^{2}}|v|^{2} \right)r^{2} \dd r.
\end{equation}
For \(\ell \geq 1\) the form domain is given by
\(\int_{0}^{\infty}((|v'|^{2} + |v|^{2})r^{2} + |v|^{2}) \dd r < \infty\).

\begin{Prop}\label{prop:angular}
For every such solution,
\begin{equation}\label{eq:full-kernel}
 \ker L_{\mathbf{Q}} = (\ker L_{\mathbf{Q}} \cap H^{1}_{\rm rad})
  \oplus \spn\{\partial_{X_{l}} \mathbf{Q} : 1 \leq l \leq 3\}.
\end{equation}
We have \(B_{1} \geq 0\) with kernel \(\spn\{h\}\), and
\(B_{\ell}(v, v) > 0\) for \(v \neq 0\) and \(\ell \geq 2\).
Every eigenfunction corresponding to a negative eigenvalue is radial.
For a least-energy solution there is just one negative eigenvalue,
counted with multiplicity.
\end{Prop}
\begin{proof}
Take each \(v_{i} \in C_{c}^{\infty}(0,\infty)\), so it vanishes
near zero and infinity. As \(h_{i} > 0\) for \(r > 0\), we can test
\eqref{eq:positive-angular-ground-function} by \(h_{i}\eta_{i}^{2}\)
with \(\eta_{i} = v_{i}/h_{i}\). Integrating against \(r^{2}\dd r\)
and pairing the terms for \(i,j\) and \(j,i\) gives
\begin{equation}\label{eq:vector-ground-state-identity}
 B_{1}(v, v) = \sum_{i} \int_{0}^{\infty} h_{i}^{2}| \eta_{i}'|^{2} r^{2} \dd r+
 \sum_{i < j} \lambda_{ij} \int_{0}^{\infty} h_{i} h_{j}(\eta_{i} - \eta_{j})^{2} r^{2} \dd r .
\end{equation}
Vectors \(v\) with smooth compactly supported components in
\((0,\infty)\) are dense in the form domain for \(\ell=1\).
Indeed, for cutoffs \(\chi\) equal to one on \([2a, b]\), supported in \([a, 2b]\)
with \(| \chi'| \leq C/r\),
\[
 \int| \chi'v|^{2} r^{2} \dd r \leq C \int_{(0, 2 a) \cup (b, \infty)}|v|^{2} \dd r
 \longrightarrow 0 \qquad (a \downarrow0, \ b \rightarrow \infty).
\]
One can then smooth on compact intervals. Thus \(B_{1} \geq 0\).
If \(B_{1}(v, v) = 0\), take smooth approximants in the form domain.
Both sums on the right of \eqref{eq:vector-ground-state-identity}
tend to zero. On each compact subinterval of \((0, \infty)\),
the \(h_{i}\) are bounded away from zero, so the quotients converge
in \(H^{1}\) there. Thus \(v_{i}/h_{i}\) is constant and the
constants agree whenever \(\lambda_{ij} > 0\). By the coupling
condition of Lemma~\ref{lem:positive-autonomous-common-center},
all agree, so \(v = ch\).
Conversely, \(h\) belongs to the form domain because
\(\partial_{X_{l}}\mathbf{Q} = -h X_{l}/r\) belongs to \(H^{1}\).
These derivatives lie in the kernel, and the three functions
\(X_{l}/r\) span the spherical harmonics of degree one.
For \(\ell \geq 2\) and \(v \neq 0\),
\[
 B_{\ell}(v, v) = B_{1}(v, v) + (\ell(\ell + 1) - 2) \int_{0}^{\infty} |v|^{2} \dd r > 0 .
\]
The degree-one kernel therefore consists of the three translations,
and all higher degrees have positive quadratic form. The spherical
harmonic decomposition gives \eqref{eq:full-kernel} and shows that
negative eigenvalues can only occur in degree zero. For a least-energy
solution the index is one by Proposition~\ref{prop:ground-existence},
whose proof applies to any finite number of components.
\end{proof}

\begin{proof}[Proof of Corollary~\ref{cor:finite-radial-criterion}]
For three components, \eqref{eq:connected} gives the coupling
condition in Lemma~\ref{lem:positive-autonomous-common-center}.
By \eqref{eq:full-kernel}, \eqref{eq:radial-condition} then implies
\eqref{eq:finite-full-kernel} for both profiles in
Theorem~\ref{thm:finite}. Proposition~\ref{prop:ground-existence}
gives the least-energy solution and its positivity under \eqref{eq:connected}.
\end{proof}

\subsection{Uniqueness of least-energy solutions for small couplings}
To identify the least-energy profile when the three couplings are
small, we compare the three scalar energy levels. Fix
\(\mathbf{a}^{0} \in (0, \infty)^{3}\) and suppose that for some \(k\),
\begin{equation}\label{eq:mass-gap}
 a_{k}^{0} < \min_{j \neq k} a_{j}^{0} .
\end{equation}
\begin{Prop}\label{prop:scalar-dominant}
For \(|\mathbf{a} - \mathbf{a}^{0}| + | \Lambda|\) sufficiently small with nonnegative
couplings, there is a unique nonnegative radial least-energy solution
centered at zero. It lies on the branch from \(U_{a_{k}^{0}} e_{k}\) of
Proposition~\ref{prop:scalar-branch} and satisfies the same kernel
condition and uniform inverse and decay estimates.
\end{Prop}
\begin{proof}
Let \(S(c)\) denote the minimum of the scalar quotient
\(\int(|\nabla v|^{2} + cv^{2})/\|v\|_{4}^{2}\). Substituting
\(v(X) = w(\sqrt{c}\,X)\) gives \(S(c) = c^{1/4}S(1)\).
For \(M_{0} = \diag(a_{1}^{0}, a_{2}^{0}, a_{3}^{0})\) denote the
quadratic form by \(A_{0}\). Then
\[
 A_{0}(w) \geq \sum_{i} S(a_{i}^{0})\|w_{i}\|_{4}^{2}
 \geq S(a_{k}^{0}) \sum_{i}\|w_{i}\|_{4}^{2}
 \geq S(a_{k}^{0}) \sqrt{D(w)}.
\]
By \eqref{eq:mass-gap}, equality for \(w \neq 0\) requires \(w_{i} = 0\) for \(i \neq k\)
and a scalar minimizer in the \(k\)-th component. Hence the only
nonnegative centered radial least-energy solution at \(M_{0}\) is
\(\mathbf{Q}_{0} = U_{a_{k}^{0}} e_{k}\).

Suppose there are \(M_{n} \to M_{0}\) with nonnegative couplings and
nonnegative radial least-energy solutions \(\mathbf{Q}_{n}\) outside the uniqueness
neighborhood of \(\mathbf{Q}_{0}\) in Proposition~\ref{prop:scalar-branch}.
Write \(A_{n}, S_{n}\) for the forms and quotient levels, \(S_{0} = S(a_{k}^{0})\). By
Proposition~\ref{prop:ground-existence}, \(v_{n} = \mathbf{Q}_{n}/\sqrt{S_{n}}\)
satisfies \(D(v_{n}) = 1\) and \(A_{n}(v_{n}) = S_{n}\). Testing with \(\mathbf{Q}_{0}\) gives
\(S_{n} \leq S_{0} + o(1)\). By uniform coercivity \(\|v_{n}\|_{H^{1}} \leq C\), so
\[
 S_{0} \leq A_{0}(v_{n}) \leq S_{n} + \|M_{n} - M_{0}\|\|v_{n}\|_{2}^{2} = S_{n} + o(1).
\]
Thus \(S_{n} \to S_{0}\). Radial compactness gives, along a subsequence,
\[
 v_{n}\rightharpoonup v\quad\text{in }H^{1}, \qquad
 v_{n} \to v\quad\text{in }L^{4}, \qquad D(v) = 1.
\]
Now \(S_{0} \leq A_{0}(v) \leq \lim A_{0}(v_{n}) = S_{0}\), so the equality
case gives \(v = \mathbf{Q}_{0}/\sqrt{S_{0}}\). Since \(\sqrt{A_{0}}\) is an equivalent
Hilbert norm on \(H^{1}\), weak convergence and
\(A_{0}(v_{n}) \to A_{0}(v)\) give \(v_{n} \to v\) in \(H^{1}\).
Hence \(\mathbf{Q}_{n} = \sqrt{S_{n}}\,v_{n} \to \mathbf{Q}_{0}\), a contradiction.
Existence follows from Proposition~\ref{prop:ground-existence}.
\end{proof}

\begin{Cor}\label{cor:scalar-dominant-full-uniqueness}
Under \eqref{eq:mass-gap}, for small \(|\mathbf{a} - \mathbf{a}^{0}| + | \Lambda|\) with
nonnegative couplings satisfying \eqref{eq:connected}, the positive
least-energy solution is unique up to a common translation.
\end{Cor}
\begin{proof}
By Lemma~\ref{lem:positive-autonomous-common-center}, translating
all components by the same vector centers any positive least-energy
solution at zero. This preserves the equation and the energy.
Proposition~\ref{prop:scalar-dominant} identifies the translated
solution with the unique radial least-energy solution from
\(U_{a_{k}^{0}}e_{k}\).
\end{proof}

\section{Reduction for two distinct concentration points}\label{sec:reduction}
For Theorems~\ref{thm:small} and~\ref{thm:finite} the two centers
stay a positive distance apart. The interaction between the profiles
is therefore \(O(e^{-c/\varepsilon})\) in both cases. We solve the projected equation at fixed centers, choose
the centers by criticality of the reduced energy and prove local
uniqueness for \eqref{eq:system}. We then compare the solutions
for small \((\lambda_{2},\lambda_{3})\) with those at \((0,0)\).

\begin{Ass}\label{ass:uniform}
Let \(K \subset [0, \infty)^{3}\) be compact. Assume \(P_{i} \in C_{b}^{3}(\mathbb{R}^{3})\)
and \(M_{\Lambda}(x) \geq \mu I\) uniformly for \(x \in \mathbb{R}^{3}\), \(\Lambda \in K\).
Let \(\Omega_{1}, \Omega_{2}\) be bounded open sets with
\(\dist(\overline \Omega_{1}, \overline \Omega_{2}) > 0\).
For \(s = 1, 2\) suppose that \((y, \Lambda) \mapsto \mathbf{Q}_{s}(\cdot\,; y, \Lambda)\)
is \(C^{2}\) from an open neighborhood of \(\overline \Omega_{s} \times K\)
into \(H^{1}_{\rm rad}(\mathbb{R}^{3})^{3}\) and that each profile solves
\begin{equation}\label{eq:general-autonomous}
 -\Delta \mathbf{Q}_{s} + M_{\Lambda}(y)\mathbf{Q}_{s} = \mathbf{Q}_{s}^{3}.
\end{equation}
On \(\overline \Omega_{s} \times K\) the profiles are nonnegative and nontrivial,
and the full linearization at each \(\mathbf{Q}_{s}\) satisfies \eqref{eq:finite-full-kernel}.
For each branch the energy
\begin{equation}\label{eq:C-general}
 C_{s}(y, \Lambda) =
 \mathcal{J}_{\mathbf{P}(y), \Lambda}\bigl(\mathbf{Q}_{s}(\cdot\,; y, \Lambda)\bigr)
\end{equation}
has a critical point \(\xi_{s}(\Lambda) \in \Omega_{s}\) which depends continuously
on \(\Lambda\), with
\[
 \inf_{\Lambda \in K} \dist(\xi_{s}(\Lambda), \partial \Omega_{s}) > 0, \qquad
 \sup_{\Lambda \in K} \|[D^{2}_{y} C_{s}(\xi_{s}(\Lambda), \Lambda)]^{-1}\| < \infty .
\]
\end{Ass}
For the branches from \eqref{eq:base}, fixing \(\lambda_{1}\)
in \(C_{s}(y,\Lambda)\) recovers \(C_{s}(y,\lambda)\) in
\eqref{eq:branch-energy}. By compactness and
Lemmas~\ref{lem:fredholm} and~\ref{lem:localization}, the inverse
and decay estimates hold uniformly near \(\overline\Omega_{s}\times K\),
where we take \(M_{\Lambda} \geq \mu I/2\). Formula~\eqref{eq:general-gradient}
gives \(C_{s}\in C^{3}\) in \(y\). At \(\partial K\) we differentiate
the given extensions of \(\mathbf{Q}_{s}\) and the local extensions
of \(\xi_{s}\) given by the implicit function theorem.

\begin{Thm}\label{thm:uniform}
Under Assumption~\ref{ass:uniform}, there are constants
\(\varepsilon_{0}, C, \tau > 0\) such that for each \(\Lambda \in K\) and
\(0 < \varepsilon < \varepsilon_{0}\) the following assertions hold.

\smallskip\noindent
\textup{(i)} System \eqref{eq:system} has a nonnegative solution
\begin{equation}\label{eq:uniform-solution}
 u_{\varepsilon, \Lambda}(x) =
 \mathbf{Q}_{1}\left(\frac{x - y_{\varepsilon}}{\varepsilon}\,; y_{\varepsilon}, \Lambda\right)
 + \mathbf{Q}_{2}\left(\frac{x - z_{\varepsilon}}{\varepsilon}\,; z_{\varepsilon}, \Lambda\right)
 + \phi_{\varepsilon, \Lambda}(x),
\end{equation}
where
\begin{equation}\label{eq:uniform-estimates}
 |y_{\varepsilon} - \xi_{1}(\Lambda)| + |z_{\varepsilon} - \xi_{2}(\Lambda)| \leq C \varepsilon^{2},
 \qquad \norm{\phi_{\varepsilon, \Lambda}}_{\varepsilon, \Lambda} \leq C \varepsilon^{5/2}.
\end{equation}
All components in an irreducible block \(G\) are positive if
\(\mathbf{Q}_{s}(\cdot\,;\xi_{s}(\Lambda),\Lambda)\) has a nonzero
component in \(G\) for some \(s\). In particular,
\(u_{\varepsilon,\Lambda} > 0\) under \eqref{eq:connected}.
The linearization of \eqref{eq:system} at \(u_{\varepsilon, \Lambda}\)
has trivial kernel.

\smallskip\noindent
\textup{(ii)} Write \(y_{1, \varepsilon} = y_{\varepsilon}\) and
\(y_{2, \varepsilon} = z_{\varepsilon}\).
For each fixed \(R > 0\) and \(s = 1, 2\), as \(\varepsilon \to 0\),
\begin{equation}\label{eq:uniform-local-limit}
 \sup_{\Lambda \in K}
 \norm{u_{\varepsilon, \Lambda}(y_{s, \varepsilon} + \varepsilon \, \cdot ) - \mathbf{Q}_{s}(\cdot\,; \xi_{s}(\Lambda), \Lambda)}_{C^{2}(B_{R})^{3}}
 \longrightarrow 0.
\end{equation}
The solution also satisfies
\begin{equation}\label{eq:global-decay}
 |u_{\varepsilon, \Lambda}(x)| + \varepsilon| \nabla u_{\varepsilon, \Lambda}(x)|
 \leq C \sum_{s = 1}^{2}
  \exp \!\left(-\tau \frac{|x - y_{s, \varepsilon}|}{\varepsilon} \right)
 \qquad (x \in \mathbb{R}^{3}).
\end{equation}
In particular, along any admissible parameter sequence,
\(u_{\varepsilon,\Lambda}(x_{\varepsilon}) \to 0\) if
\(\min_{s}|x_{\varepsilon} - y_{s,\varepsilon}|/\varepsilon \to \infty\).

\smallskip\noindent
\textup{(iii)} For \((y,z)\) near \((\xi_{1}(\Lambda),\xi_{2}(\Lambda))\),
replace the centers in \eqref{eq:uniform-solution} by \(y,z\).
Let \(E_{(y,z)}\) be the subspace of \(H^{1}\) orthogonal in \(L^{2}\)
to the six translation derivatives of the rescaled profiles.
We add a small correction in \(E_{(y,z)}\) to the sum of the profiles
so that the energy derivative vanishes on \(E_{(y,z)}\).
The energy of the corrected sum satisfies
\begin{equation}\label{eq:physical-reduction}
 \mathcal{F}_{\varepsilon}(y, z\,; \Lambda)
 = \varepsilon^{3}\bigl(C_{1}(y, \Lambda) + C_{2}(z, \Lambda)\bigr)
 + O_{C^{1}}(\varepsilon^{5}),
\end{equation}
where \(C^{1}\) includes center and coupling derivatives.
For fixed \(\Lambda\), \((y_{\varepsilon},z_{\varepsilon})\) is the
only critical point of \(\mathcal{F}_{\varepsilon}\) in a fixed neighborhood of \((\xi_{1},\xi_{2})\).

\end{Thm}

\subsection{The approximate solution}
Choose open \(V_{s}\) containing the ranges of \(\xi_{s}\) with
\(\overline{V}_{s} \subset \Omega_{s}\). All estimates are uniform for
\(a = (y_{1},y_{2}) = (y,z) \in \overline V_{1} \times \overline V_{2}\)
and \(\Lambda \in K\). On \(H^{1} = H^{1}(\mathbb{R}^{3})^{3}\)
we normalize the integrals by the volume factor \(\varepsilon^{3}\), setting
\begin{equation}\label{eq:normalized-norms}
 \en v = \varepsilon^{-3/2} \norm v_{\varepsilon, \Lambda}, \qquad
 \lp vq = \varepsilon^{-3/q} \norm v_{L^{q}}, \qquad
 \ipz vf = \varepsilon^{-3} \int v \cdot f.
\end{equation}
For \(f \in (H^{1})^{*}\) let \(\dn f = \sup_{\en \psi = 1}|f[\psi]|\).
For functions \(f\) we identify \(f[\psi]\) with \(\ipz f\psi\).
Scaling \(x = \varepsilon X\) and using uniform coercivity gives
\begin{equation}\label{eq:scaled-embedding}
 \lp vq \leq C \en v \quad (2 \leq q \leq 6), \qquad
 \dn f \leq C \lp f2 \quad (f\in L^{2}).
\end{equation}
The normalized energy is
\begin{equation}\label{eq:normalized-energy}
 I_{\varepsilon, \Lambda}(v) = \frac{1}{2} \en v^{2} - \frac{1}{4 \varepsilon^{3}} \sum_{i} \int v_{i}^{4}.
\end{equation}
With \(X_{s} = (x - y_{s})/\varepsilon\), set
\begin{equation}\label{eq:approximation}
 \begin{aligned}
 \mathbf{Q}_{s, a}(x)&= \mathbf{Q}_{s}(X_{s}\,; y_{s}, \Lambda), \qquad W_{a} = \mathbf{Q}_{1, a} + \mathbf{Q}_{2, a}, \\
 Z_{s, l, a}(x)&= \partial_{X_{l}}\mathbf{Q}_{s}(X_{s}\,; y_{s}, \Lambda)
              = \varepsilon\partial_{x_{l}}\mathbf{Q}_{s, a}(x).
 \end{aligned}
\end{equation}
Thus \(W_{a}\) is the approximate solution. For fixed \(a\), write
\(Z_{\alpha} = Z_{s,l} = Z_{s,l,a}\) with \(\alpha = 3(s-1) + l\).
The orthogonal complement and Gram matrix are
\begin{equation}\label{eq:orthogonality}
 E_{a} = \{\phi \in H^{1} : \ipz \phi{Z_{\alpha}} = 0\ (1 \leq \alpha \leq 6)\}, \qquad
 G_{\alpha \beta} = \ipz{Z_{\alpha}}{Z_{\beta}}.
\end{equation}
By Lemma~\ref{lem:localization} and
\(|x-y| + |x-z| \geq \dist(\overline V_{1},\overline V_{2}) > 0\),
normalized integrals of mixed products of profiles are \(O(e^{-c/\varepsilon})\)
even after two derivatives. Half the exponential decay absorbs
fixed powers of \(\varepsilon^{-1}\), leaving an integrable function
in the rescaled variables. In particular,
\begin{equation}\label{eq:gram}
 G = \diag(g_{1}(y, \Lambda), g_{2}(z, \Lambda)) + O(e^{-c/\varepsilon}), \qquad
 (g_{s})_{kl} = \int \partial_{X_{k}}\mathbf{Q}_{s}\cdot\partial_{X_{l}}\mathbf{Q}_{s}.
\end{equation}
By radial symmetry and compactness, \(g_{s} = \frac{1}{3}\| \nabla \mathbf{Q}_{s}\|_{2}^{2} I_{3}
\geq cI_{3}\). Since \(\en{Z_{\alpha}} \leq C\), the projection
\begin{equation}\label{eq:projection}
 \Pi_{a} v = \sum_{\alpha, \beta} Z_{\alpha}(G^{-1})_{\alpha \beta}
         \ipz v{Z_{\beta}}
\end{equation}
is the \(L^{2}\) projection onto the span of the \(Z_{\alpha}\)
and is uniformly bounded in \(\en \cdot\).
At fixed \(x\), \(y_{s}\) enters both \(X_{s}\) and the profile parameter, so
\begin{equation}\label{eq:mode-derivatives}
 \begin{aligned}
 \partial_{(y_{s})_{j}}Z_{s, l, a}(x)
   &= \partial_{y_{j}}\partial_{X_{l}}\mathbf{Q}_{s}(X_{s}\,; y_{s}, \Lambda)
     -\varepsilon^{-1}\partial_{X_{j}X_{l}}\mathbf{Q}_{s}(X_{s}\,; y_{s}, \Lambda), \\
 \en{\partial_{a}Z_{\alpha}}&\leq C\varepsilon^{-1}, \qquad
 \en{\partial_{\Lambda}Z_{\alpha}} \leq C .
 \end{aligned}
\end{equation}
At fixed centers \(X_{s}\) is independent of \(\Lambda\).

By \eqref{eq:general-autonomous}, the residual
\(r_{a} = I'_{\varepsilon,\Lambda}(W_{a})\) comprises the variation
of the potentials and the interaction of the two profiles,
\begin{equation}\label{eq:residual}
 \begin{aligned}
 r_{a}[\psi]&= \ipz{R_{a}}\psi, \\
 R_{a}&= \sum_{s = 1}^{2}\bigl(M_{\Lambda}(x) - M_{\Lambda}(y_{s})\bigr)\mathbf{Q}_{s, a}
       -\bigl(W_{a}^{3} - \mathbf{Q}_{1, a}^{3} - \mathbf{Q}_{2, a}^{3}\bigr).
 \end{aligned}
\end{equation}
The bilinear form \(B_{a} = I''_{\varepsilon, \Lambda}(W_{a})\) is given by
\begin{equation}\label{eq:bilinear}
 B_{a}(\phi, \psi) = \varepsilon^{-3} \int
 (\varepsilon^{2} \nabla \phi \cdot \nabla \psi + \phi^{T} M_{\Lambda}(x) \psi - 3 \sum_{i} W_{a, i}^{2} \phi_{i} \psi_{i}).
\end{equation}
For \(\alpha = 3(s - 1) + l\), differentiating \eqref{eq:general-autonomous}
in \(X_{l}\) gives
\[
 B_{a}(Z_{\alpha}, \psi) =
 \ipz{(M_{\Lambda}(x) - M_{\Lambda}(y_{s}))Z_{\alpha}
 - 3(W_{a}^{2} - \mathbf{Q}_{s, a}^{2})Z_{\alpha}}{\psi}.
\]
In both this identity and \eqref{eq:residual} the mixed products
are exponentially small. Since
\(|P_{i}(y_{s} + \varepsilon X) - P_{i}(y_{s})| \leq C\varepsilon |X|\),
\eqref{eq:localization} and \eqref{eq:scaled-embedding} give
\begin{equation}\label{eq:residual-size}
 \lp{R_{a}} 2 + \dn{r_{a}} \leq C \varepsilon,
 \qquad \dn{B_{a}(Z_{\alpha}, \cdot )} \leq C \varepsilon.
\end{equation}
Taylor's formula with remainder \(C \varepsilon^{2}|X|^{2}\) gives more precisely
\begin{equation}\label{eq:refined-residual}
 \dn{r_{a}} \leq C \left[
 \varepsilon \sum_{s, i}| \nabla P_{i}(y_{s})| \norm{|X|Q_{s, i}}_{L^{2}} + \varepsilon^{2} + e^{-c/\varepsilon} \right].
\end{equation}

\subsection{The projected equation}
By \eqref{eq:gram} and \eqref{eq:residual-size},
\(\en{Z_{\alpha}} \geq c\) whereas
\(\dn{B_{a}(Z_{\alpha}, \cdot)} = O(\varepsilon)\).
This rules out a uniform inverse estimate on all of \(H^{1}\).
\begin{Prop}\label{prop:projected-inverse}
For all sufficiently small \(\varepsilon\), uniformly in the parameters,
\begin{equation}\label{eq:projected-inverse}
 \sup_{\psi \in E_{a}, \ \en \psi = 1}|B_{a}(\phi, \psi)| \geq c \en \phi
 \qquad (\phi \in E_{a}).
\end{equation}
The induced map \(E_{a} \rightarrow E_{a}^*\) is an isomorphism.
For any \(f \in (H^{1})^*\) and \(d \in \mathbb{R}^{6}\), the augmented system
\begin{equation}\label{eq:augmented}
 B_{a}(\phi, \psi) - \sum_{\alpha} c_{\alpha} \ipz{Z_{\alpha}} \psi = f[\psi]
 \quad (\psi \in H^{1}), \qquad
 \ipz \phi{Z_{\alpha}} = d_{\alpha}
\end{equation}
has a unique solution \((\phi, c) \in H^{1} \times \mathbb{R}^{6}\) satisfying
\begin{equation}\label{eq:augmented-estimate}
 \en \phi + |c| \leq C(\dn f + |d|).
\end{equation}
\end{Prop}
\begin{proof}
Suppose \eqref{eq:projected-inverse} fails. By compactness we may take
\(\varepsilon_{n} \to 0\), a convergent sequence \((a_{n}, \Lambda_{n})\)
and functions \(\phi_{n} \in E_{a_{n}}\) with
\[
 \en{\phi_{n}} = 1, \qquad
 \|B_{a_{n}}(\phi_{n}, \cdot)|_{E_{a_{n}}}\| = o(1),
\]
where the last norm is dual to \(\en\cdot\) at \(\varepsilon = \varepsilon_{n}\).
Splitting \(\psi\) into \(\psi - \Pi_{a_{n}}\psi\) and \(\Pi_{a_{n}}\psi\),
we use symmetry, \eqref{eq:projection} and \eqref{eq:residual-size}
to recover the full dual estimate
\begin{equation}\label{eq:full-small}
 \dn{B_{a_{n}}(\phi_{n}, \cdot )}
 \leq C \left(\|B_{a_{n}}(\phi_{n}, \cdot )|_{E_{a_{n}}}\| + \sum_{\alpha} \dn{B_{a_{n}}(Z_{\alpha}, \cdot )} \right) = o(1).
\end{equation}
Let \(y_{s, n}\) be the \(s\)-th center of \(a_{n}\).
By coercivity, \(v_{s, n}(X) = \phi_{n}(y_{s, n} + \varepsilon_{n}X)\)
is bounded in \(H^{1}\). Passing to a subsequence, we have
\[
 v_{s, n}\rightharpoonup v_{s}\quad\text{in }H^{1}, \qquad
 v_{s, n} \to v_{s}\quad\text{in }L^{2}_{\loc}, \qquad s = 1, 2.
\]
Let \(\mathbf{Q}_{s}^{*},M_{s}^{*}\) be the limiting profile and
matrix. Test \eqref{eq:full-small} by \(\eta((\cdot-y_{s,n})/\varepsilon_{n})\)
with \(\eta \in C_{c}^{\infty}(\mathbb{R}^{3})^{3}\), whose rescaling
has bounded normalized norm. In the \(X\)-variables, the other
profile tends to zero locally by exponential decay, so
\(W_{a_{n}}\to\mathbf{Q}_{s}^{*}\) and \(M_{\Lambda_{n}}\to M_{s}^{*}\)
locally uniformly. The derivatives \(\partial_{X_{l}}\mathbf{Q}_{s}\)
converge in \(L^{2}\) by continuity. Hence the limit equation and
\eqref{eq:orthogonality} give
\[
 (-\Delta + M_{s}^*-3 \diag((Q_{s, i}^*)^{2}))v_{s} = 0, \qquad
 \int v_{s} \cdot \partial_{X_{l}} \mathbf{Q}_{s}^* = 0 .
\]
By Assumption~\ref{ass:uniform} these translations span the
limiting kernel, so \(v_{1}=v_{2}=0\).
To rule out mass away from the centers, test \eqref{eq:full-small}
by \(\phi_{n}\) and use \(|W_{a_{n}}| \leq Ce^{-\sigma R}\) off
the balls \(B_{R\varepsilon_{n}}(y_{s,n})\). Then
\[
 1 = B_{a_{n}}(\phi_{n}, \phi_{n}) + 3 \varepsilon_{n}^{-3} \sum_{i} \int W_{a_{n}, i}^{2} \phi_{n, i}^{2}
 \leq o(1) + C \sum_{s} \int_{B_{R}}|v_{s, n}|^{2} + Ce^{-2 \sigma R}.
\]
Letting \(n \rightarrow \infty\) and then \(R \rightarrow \infty\) gives a contradiction.

By Riesz representation the restricted form defines a self-adjoint
operator on \(E_{a}\). Its range is closed by \eqref{eq:projected-inverse}
and dense since its kernel is zero.

In \eqref{eq:augmented} write \(\phi = v + Zb\), with \(v \in E_{a}\)
and \(Zb = \sum_{\alpha} b_{\alpha}Z_{\alpha}\). The constraints,
tests in \(E_{a}\) and tests against \(Z_{\beta}\) successively give
\[
 \begin{aligned}
 Gb &= d, \\
 B_{a}(v, \psi)&= f[\psi] - B_{a}(Zb, \psi)\quad(\psi \in E_{a}), \\
 (Gc)_{\beta}&= B_{a}(\phi, Z_{\beta}) - f[Z_{\beta}].
 \end{aligned}
\]
The uniform bounds on \(G^{-1}\) and \(B_{a}\), together with
\eqref{eq:projected-inverse}, give \eqref{eq:augmented-estimate}.
\end{proof}

For the cubic remainder \(N_{a}(\phi) = 3W_{a}\phi^{2} + \phi^{3}\),
H\"older's inequality with four \(L^{4}\) factors and
\eqref{eq:scaled-embedding} give
\begin{equation}\label{eq:nonlinear-bounds}
\begin{aligned}
 \dn{N_{a}(\phi)}&\leq C(\en \phi^{2} + \en \phi^{3}), \\
 \dn{N_{a}(\phi) - N_{a}(\psi)}&\leq C(t + t^{2}) \en{\phi - \psi}
 \quad\text{if }\en \phi, \en \psi \leq t.
\end{aligned}
\end{equation}

\begin{Prop}\label{prop:correction}
For some \(C_{0} > 0\) and all sufficiently small \(\varepsilon\), there is a
unique solution \((\phi_{a}, c_{a})\) in the ball \(\en \phi + |c| \leq C_{0} \varepsilon\) of
\begin{equation}\label{eq:projected-nonlinear}
 I'_{\varepsilon, \Lambda}(W_{a} + \phi)[\psi]
 = \sum_{\alpha} c_{\alpha} \ipz{Z_{\alpha}} \psi \quad (\psi \in H^{1}),
 \qquad \ipz \phi{Z_{\alpha}} = 0.
\end{equation}
It satisfies
\begin{equation}\label{eq:correction-estimate}
 \en{\phi_{a}} + |c_{a}| \leq C \dn{r_{a}} \leq C \varepsilon.
\end{equation}
For fixed \(\varepsilon\), the map \((a, \Lambda) \mapsto (\phi_{a}, c_{a})\)
is \(C^{1}\) with values in \(H^{1} \times \mathbb{R}^{6}\), using local
extensions at the boundary of \(K\).
\end{Prop}
\begin{proof}
Let \(\mathcal{A}_{a}\) denote the operator on the left of \eqref{eq:augmented}.
By \eqref{eq:augmented-estimate} and \eqref{eq:nonlinear-bounds},
\[
 (\phi, c) \longmapsto \mathcal{A}_{a}^{-1}(-r_{a} + N_{a}(\phi), 0)
\]
has Lipschitz constant \(C(C_{0} \varepsilon + C_{0}^{2} \varepsilon^{2})\) in the stated ball
and norm at most \(C \dn{r_{a}}\) at zero. By \eqref{eq:residual-size},
choosing \(C_{0}\) large and then \(\varepsilon\) small makes the ball invariant
and the Lipschitz constant less than \(1/2\). This gives a unique fixed
point, which solves \eqref{eq:projected-nonlinear} and satisfies
\(\en{\phi_{a}} + |c_{a}| \leq 2 C \dn{r_{a}}\).
The derivative of the system in \((\phi, c)\) is
\(\mathcal{A}_{a} - \diag(D_{\phi}N_{a}(\phi_{a}), 0)\).
It is invertible by \eqref{eq:augmented-estimate}, since
\(\|D_{\phi}N_{a}(\phi_{a})\| \leq C\varepsilon\) by \eqref{eq:nonlinear-bounds}.
The implicit function theorem gives the asserted dependence.
\end{proof}

To control the correction away from the centers we also need a uniform bound in \(L^{\infty}\).
\begin{Lem}\label{lem:global-correction}
For the correction in Proposition~\ref{prop:correction},
\begin{equation}\label{eq:global-correction}
 \varepsilon^{-3/2} \bigl(\norm{\phi_{a}}_{2} + \varepsilon \norm{\nabla \phi_{a}}_{2} + \varepsilon^{2} \norm{D^{2} \phi_{a}}_{2} \bigr) + \norm{\phi_{a}}_{\infty} \leq C \varepsilon.
\end{equation}
The estimate holds on \(\overline{V}_{1} \times \overline{V}_{2} \times K\).
\end{Lem}
\begin{proof}
Set \(v = \phi_{a}(\varepsilon \, \cdot )\). By the projected equation,
\[
 -\varepsilon^{2} \Delta \phi_{a} + M_{\Lambda} \phi_{a}
 = (W_{a} + \phi_{a})^{3} - W_{a}^{3} - R_{a} + \sum_{\alpha} c_{\alpha} Z_{\alpha} .
\]
Since \(\|W_{a}\|_{\infty} \leq C\) and \(\|v\|_{H^{1}} \leq C \varepsilon\),
the global elliptic estimate gives
\[
 \|v\|_{H^{2}} \leq C(\|v\|_{2} + \|v\|_{4}^{2} + \|v\|_{6}^{3} + \lp{R_{a}} 2 + |c_{a}|)
 \leq C \varepsilon .
\]
Rescaling the derivatives and using
\(H^{2}(\mathbb{R}^{3}) \hookrightarrow L^{\infty}(\mathbb{R}^{3})\)
gives \eqref{eq:global-correction}.
\end{proof}

\subsection{Differentiation in translated coordinates}\label{sec:energy}
The linear term in the energy change is bounded by
\(\dn{r_{a}}\en{\phi_{a}} = O(\varepsilon^{2})\). Differentiation
at fixed \(x\) can cost a factor of \(\varepsilon^{-1}\)
by \eqref{eq:mode-derivatives}, so we translate the coordinates
with each center.

Fix a reference configuration \(a^{0} = (y_{1}^{0}, y_{2}^{0})\) and a coupling
\(\overline{\Lambda} \in K\). Choose \(r > 0\), independent of this reference, with
\(4 r < \dist(\overline{V}_{1}, \overline{V}_{2})\). Let \(\chi_{s} \in C_{c}^{\infty}\)
be one on \(B_{r}(y_{s}^{0})\) and zero outside \(B_{2 r}(y_{s}^{0})\), with disjoint
supports and uniform derivative bounds. For small
\(h = (h_{1}, h_{2}) \in \mathbb{R}^{6}\) put
\begin{equation}\label{eq:coordinate-map}
 T_{h}(x) = x + \chi_{1}(x)h_{1} + \chi_{2}(x)h_{2}, \qquad J_{h} = | \det DT_{h}|.
\end{equation}
For small \(h\), \(\|DT_{h} - I\|_{\infty} < 1/2\), so the equation
\(T_{h}(x) = z\) has a unique solution by contraction for each
\(z \in \mathbb{R}^{3}\). Then \(J_{h} = \det DT_{h} > 0\), and
composition with \(T_{h}\) preserves \(\en \cdot\) up to uniform
constants. For a simultaneous change of centers and couplings, write
\[
 a_{h} = a^{0} + h, \qquad \Lambda_{\kappa} = \overline{\Lambda} + \kappa, \qquad
 \widehat{W} = W_{a_{h}, \Lambda_{\kappa}}\circ T_{h}.
\]
A hat will likewise denote composition with \(T_{h}\) for \(Z_{\alpha}\)
and \(\phi\) at the new parameters. Changing variables in
\(\widehat{I}_{h, \kappa}(v) = I_{\varepsilon, \Lambda_{\kappa}}(v\circ T_{h}^{-1})\)
gives
\begin{equation}\label{eq:transformed-energy}
\begin{aligned}
 \widehat{I}_{h, \kappa}(v) = \varepsilon^{-3} \int \bigg[&
 \frac{\varepsilon^{2}}{2} \sum_{i} \nabla v_{i}^{T} A_{h} \nabla v_{i} + \frac{J_{h}}{2} v^{T} M_{\Lambda_{\kappa}}(T_{h} x)v - \frac{J_{h}}{4} \sum_{i} v_{i}^{4} \bigg], \\
 & A_{h} = J_{h}(DT_{h})^{-1}(DT_{h})^{-T}.
\end{aligned}
\end{equation}
For \(V = \chi_{s} e_{j}\), let a dot denote \(\partial_{h_{s, j}}\) at \(h = 0\). Then
\begin{equation}\label{eq:coordinate-coefficient-derivatives}
 \dot{J} =\operatorname{div}V, \quad
 \dot{A} = \dot{J} I - DV - DV^{T}, \quad
 \left.\partial_{h_{s, j}}[J_{h} M_{\Lambda}(T_{h} x)] \right|_{h = 0}
 = \dot{J} M_{\Lambda} + V \cdot \nabla M_{\Lambda} .
\end{equation}
All coefficients and their first two parameter derivatives are
uniformly bounded in \(L^{\infty}\).

\begin{Lem}\label{lem:translated-derivatives}
For \((\phi, c)\) in Proposition~\ref{prop:correction} and
\(\theta = (h, \kappa)\) in a fixed small neighborhood of zero, one has
\begin{equation}\label{eq:translated-estimate}
 \sum_{| \beta| \leq 2} \big(\en{\partial_{\theta}^{\beta} \widehat \phi} + | \partial_{\theta}^{\beta} c| \big) \leq C \varepsilon ,
 \qquad \widehat \phi = \phi_{a_{h}, \Lambda_{\kappa}} \circ T_{h} .
\end{equation}
The bound is uniform in the reference parameters.
\end{Lem}
\begin{proof}
By compactness the separation, coercivity and kernel estimates
persist, so Propositions~\ref{prop:projected-inverse}
and~\ref{prop:correction} apply near the reference parameters.
The rescaled coordinate now satisfies
\[
 X_{s} = \frac{T_{h}(x) - y_{s}^{0} - h_{s}}{\varepsilon},\qquad
 \partial_{h_{t,j}}X_{s} = \varepsilon^{-1}(\chi_{t} - \delta_{st})e_{j}.
\]
In \(B_{r}(y_{s}^{0})\), \(X_{s} = (x - y_{s}^{0})/\varepsilon\)
is independent of \(h\). Outside it, \(|X_{s}| \geq |x - y_{s}^{0}|/(2\varepsilon)\),
so exponential decay absorbs the inverse powers of \(\varepsilon\).
By Lemma~\ref{lem:localization}, for \(|\beta| \leq 2\),
\begin{equation}\label{eq:known-transformed-bounds}
 \en{\partial_{\theta}^{\beta} \widehat{W}}+
 \| \partial_{\theta}^{\beta} \widehat{W}\|_{\infty}+
 \sum_{\alpha} \en{\partial_{\theta}^{\beta} \widehat{Z}_{\alpha}} \leq C.
\end{equation}

The transformed residual is
\begin{equation}\label{eq:transformed-residual}
 \widehat{r}_{h, \kappa}[\psi]
 = \varepsilon^{-3} \int J_{h}(x)
 R_{a_{h}, \Lambda_{\kappa}}(T_{h} x) \cdot \psi(x) \dd x.
\end{equation}
In \(B_{r}(y_{s}^{0})\) we have \(J_{h}=1\). Writing \(y = y_{s}^{0}+h_{s}\),
the potential term of \eqref{eq:residual} for this peak reduces to
\[
 \big((P_{i}(y + \varepsilon X_{s}) - P_{i}(y))
 Q_{s,i}(X_{s}\,;y,\Lambda_{\kappa})\big)_{i=1}^{3}.
\]
Since \(X_{s}\) is fixed and \(P_{i} \in C_{b}^{3}\),
\[
 \big|\nabla^{j}P_{i}(y + \varepsilon X_{s}) - \nabla^{j}P_{i}(y)\big|
 \leq C\varepsilon|X_{s}|, \qquad 0 \leq j \leq 2 .
\]
The weighted estimates in \eqref{eq:localization} absorb the factor
\(|X_{s}|\). All mixed products and the terms outside the two balls
remain exponentially small after up to two derivatives. Thus
\begin{equation}\label{eq:residual-C1}
 \sum_{| \beta| \leq 2}
 \left(\lp{\partial_{\theta}^{\beta} \big[J_{h}(R_{a_{h}, \Lambda_{\kappa}} \circ T_{h}) \big]} 2 + \dn{\partial_{\theta}^{\beta} \widehat{r}} \right) \leq C \varepsilon .
\end{equation}

Write \(\widehat{B} = \widehat{I}''_{h, \kappa}(\widehat{W})\),
\(\mathcal{Z} v = (\ipz{J_{h} \widehat{Z}_{\alpha}} v)_{\alpha}\) and
\(\widehat{N}(w)[v] = \ipz{J_{h}(3 \widehat{W} w^{2} + w^{3})} v\).
With \(w = \widehat \phi\) and \(z = (w, c)\), the equations become
\begin{equation}\label{eq:transformed-equations}
 \mathcal{A} z = \binom{-\widehat{r} + \widehat{N}(w)} 0, \qquad
 \mathcal{A} =\begin{pmatrix}\widehat{B}&-\mathcal{Z}^*\\ \mathcal{Z}&0\end{pmatrix}.
\end{equation}
The change of variables preserves the bounds in
\eqref{eq:augmented-estimate} up to a uniform factor, so
\(\|\mathcal{A}^{-1}\| \leq C\). By \eqref{eq:known-transformed-bounds}
and \eqref{eq:scaled-embedding},
\[
 \| \partial_{\theta}^{\beta} \mathcal{A}\| \leq C, \qquad
 \|D_{w}^{j} \partial_{\theta}^{\beta} \widehat{N}(w)\|
 \leq C \en w^{2 - j} \quad (j = 0, 1, 2, \ | \beta| \leq 2, \ \en w \leq 1),
\]
where the partial derivatives in \(\theta\) hold \(w\) fixed and
the operator norms use \(\en \cdot\) and its dual.
As \(\en w + |c| \leq C\varepsilon\), the linearization
\(\mathcal{L} = \mathcal{A} - \diag(D_{w}\widehat{N}(w),0)\)
has a uniformly bounded inverse. The implicit function theorem
on \(H^{1} \times \mathbb{R}^{6}\) gives a \(C^{2}\) solution.
By continuity and local uniqueness it coincides with
\((\phi_{a_{h},\Lambda_{\kappa}}\circ T_{h},c)\).

Use subscripts \(j,k\) for derivatives with respect to
\(\theta_{j},\theta_{k}\) and \(\partial_{j}^{0}\) for differentiation
in \(\theta_{j}\) at fixed \(w\). Differentiating
\eqref{eq:transformed-equations} once and twice, respectively, gives
\begin{equation}\label{eq:transformed-differentiated}
 \begin{aligned}
 \mathcal{L} z_{j} &= -\mathcal{A}_{j} z+
 \binom{-\widehat{r}_{j} + \partial_{j}^{0} \widehat{N}(w)} 0, \\
 \mathcal{L} z_{jk}&= -\mathcal{A}_{jk} z - \mathcal{A}_{j} z_{k} - \mathcal{A}_{k} z_{j}+
 \binom{-\widehat{r}_{jk} + \mathcal{R}_{jk}} 0 ,
 \end{aligned}
\end{equation}
where
\[
 \mathcal{R}_{jk} = \partial_{j}^{0} \partial_{k}^{0} \widehat{N} + D_{w} \partial_{j}^{0} \widehat{N}[w_{k}] + D_{w} \partial_{k}^{0} \widehat{N}[w_{j}] + D_{w}^{2} \widehat{N}[w_{j}, w_{k}].
\]
The first equation has right side \(O(\varepsilon)\) by
\eqref{eq:residual-C1} and the bounds on \(\mathcal{A}\) and \(\widehat N\).
Thus \(\en{w_{j}}+|\partial_{\theta_{j}}c|\leq C\varepsilon\),
so every term in \(\mathcal{R}_{jk}\) is \(O(\varepsilon^{2})\).
Applying \(\mathcal{L}^{-1}\) to the second equation proves
\eqref{eq:translated-estimate}.
\end{proof}

\subsection{The reduced energy}
Define the reduced energies in normalized and original variables by
\begin{equation}\label{eq:reduced-definition}
 F_{\varepsilon}(a, \Lambda) = I_{\varepsilon, \Lambda}(W_{a} + \phi_{a}), \qquad
 \mathcal{F}_{\varepsilon} = \varepsilon^{3} F_{\varepsilon}.
\end{equation}
The \(C^{1}\) norm includes derivatives in \(a\) and \(\Lambda\).
To solve \(\nabla_{a}F_{\varepsilon}=0\) and track the centers as
\(\Lambda\) varies, we need the center Hessian and the mixed derivatives.
\begin{Prop}\label{prop:energy-expansion}
Uniformly in the parameters,
\begin{equation}\label{eq:normalized-expansion}
 F_{\varepsilon}(y, z; \Lambda) = C_{1}(y, \Lambda) + C_{2}(z, \Lambda) + O_{C^{1}}(\varepsilon^{2}).
\end{equation}
Moreover, with \(\partial_{\Lambda}\) denoting any coupling derivative,
\begin{equation}\label{eq:center-coupling-mixed}
 \partial_{\Lambda} \nabla_{a} \left(F_{\varepsilon} - \sum_{s} C_{s}(y_{s}, \Lambda) \right)
  = O(\varepsilon^{2}),
\end{equation}
\begin{equation}\label{eq:separated-hessian}
 D_{a}^{2} F_{\varepsilon} = \diag(D_{y}^{2} C_{1}(y_{1}, \Lambda), D_{y}^{2} C_{2}(y_{2}, \Lambda)) + O(\varepsilon).
\end{equation}
\end{Prop}
\begin{proof}
Changing variables \(x = y_{s} + \varepsilon X\) gives
\begin{equation}\label{eq:single-energy}
 \begin{aligned}
 &I_{\varepsilon, \Lambda}(\mathbf{Q}_{s, a}) - C_{s}(y_{s}, \Lambda)\\
 &\qquad = \frac{1}{2}\sum_{i}\int
 \big(P_{i}(y_{s} + \varepsilon X) - P_{i}(y_{s})\big)
 Q_{s, i}(X\,; y_{s}, \Lambda)^{2}\dd X .
 \end{aligned}
\end{equation}
Radial symmetry gives \(\int XQ_{s,i}^{2} = 0\) for all parameters.
We can thus subtract \(\varepsilon\nabla P_{i}(y_{s})\cdot X\)
from the potential difference. Taylor's formula for \(P_{i}\)
and \(\nabla P_{i}\) bounds the result and its first center derivatives
by \(C\varepsilon^{2}|X|^{2}\). For two center derivatives we use
\[
 \|D^{2}P_{i}(y_{s}+\varepsilon X)-D^{2}P_{i}(y_{s})\|
 + \varepsilon\|D^{3}P_{i}(y_{s})[X]\| \leq C\varepsilon |X|.
\]
The moment bounds in \eqref{eq:localization} and exponential smallness
of the mixed products now yield
\begin{equation}\label{eq:uncorrected-energy}
 I_{\varepsilon, \Lambda}(W_{a}) = C_{1}(y, \Lambda) + C_{2}(z, \Lambda) + O_{C^{1}}(\varepsilon^{2}).
\end{equation}
Coupling derivatives act only on the profiles in
\eqref{eq:single-energy}. Thus the mixed center and coupling derivatives
of the error in \eqref{eq:uncorrected-energy} are \(O(\varepsilon^{2})\),
and its second center derivatives are \(O(\varepsilon)\).

For the correction, use \eqref{eq:coordinate-map} to write
\begin{equation}\label{eq:correction-energy}
\begin{aligned}
 &\widehat I_{h,\kappa}(\widehat W + \widehat\phi) - \widehat I_{h,\kappa}(\widehat W)\\
 &\quad = \widehat{r}[\widehat \phi] + \tfrac{1}{2} \widehat{B}(\widehat \phi, \widehat \phi)
 - \varepsilon^{-3} \int J_{h} \sum_{i}
  \left(\widehat{W}_{i} \widehat \phi_{i}^{3} + \tfrac{1}{4} \widehat \phi_{i}^{4} \right).
\end{aligned}
\end{equation}
By \eqref{eq:residual-C1} and \eqref{eq:translated-estimate},
the first two terms are \(O(\varepsilon^{2})\) together with their parameter
derivatives through order two. The integral with its prefactor
is \(O(\varepsilon^{3})\) to the same order since
\(\lp{\partial_{\theta}^{\beta} \widehat \phi} q \leq C \varepsilon\) for \(q = 3, 4\) and
\(|\beta| \leq 2\). Hence the entire correction is
\(O_{C^{2}}(\varepsilon^{2})\), preserving all three estimates.
\end{proof}

\subsection{Choice of centers and nondegeneracy}
By \eqref{eq:normalized-expansion} we look for a critical point near
\(\Xi(\Lambda)=(\xi_{1}(\Lambda),\xi_{2}(\Lambda))\).
\begin{Prop}\label{prop:centers}
For each \(\Lambda \in K\) and all sufficiently small \(\varepsilon\),
\(F_{\varepsilon}(\cdot, \Lambda)\) has a critical point satisfying the center
estimate in \eqref{eq:uniform-estimates}. At such a point all multipliers
\(c_{\alpha}\) in \eqref{eq:projected-nonlinear} vanish.
\end{Prop}
\begin{proof}
Let \(H = H(\Lambda) = \diag(D^{2} C_{s}(\xi_{s}(\Lambda), \Lambda))_{s = 1, 2}\)
and \(T(a) = a - H^{-1} \nabla_{a} F_{\varepsilon}(a, \Lambda)\).
By \eqref{eq:normalized-expansion}, \eqref{eq:separated-hessian}
and uniform continuity of \(D_{y}^{2}C_{s}\), we may fix \(\delta > 0\)
independently of \(\Lambda\) so that \(\overline{B}_{\delta}(\Xi) \subset V_{1} \times V_{2}\)
and, for small \(\varepsilon\),
\[
 |T(\Xi) - \Xi| \leq C \varepsilon^{2} \leq \delta/2, \qquad
 \sup_{\overline{B}_{\delta}(\Xi)}\|I - H^{-1} D_{a}^{2} F_{\varepsilon}\| \leq \tfrac{1}{2}.
\]
Thus \(T\) maps the ball into itself and is a contraction there.
Its unique fixed point satisfies
\[
 |a - \Xi| \leq 2|T(\Xi) - \Xi| \leq 2C\varepsilon^{2}.
\]
Moreover \(D_{a}^{2}F_{\varepsilon}(a,\Lambda) = H(I - DT(a))\)
is invertible.

Set \(u_{a} = W_{a} + \phi_{a}\). Number the six coordinates \(a_{j}\)
in the same order as the translations \(Z_{j}\) in \eqref{eq:orthogonality}.
By \eqref{eq:projected-nonlinear} and the chain rule,
\[
 \nabla_{a}F_{\varepsilon} = \mathcal{B}^{T}c, \qquad
 \mathcal{B}_{\alpha j} = \ipz{Z_{\alpha}}{\partial_{a_{j}}u_{a}}.
\]
Differentiating \(\ipz{Z_{\alpha}}{\phi_{a}} = 0\) gives
\[
 \mathcal{B}_{\alpha j} = \ipz{Z_{\alpha}}{\partial_{a_{j}} W_{a}}
 - \ipz{\partial_{a_{j}} Z_{\alpha}}{\phi_{a}}
 = -\varepsilon^{-1} G_{\alpha j} + O(1).
\]
Indeed, \(\en{\partial_{a_{j}} W_{a} + \varepsilon^{-1} Z_{j}} \leq C\)
by \eqref{eq:approximation}, and the second pairing is \(O(1)\)
by \eqref{eq:mode-derivatives} and \eqref{eq:correction-estimate}.
Thus \(\mathcal{B}\) is invertible by \eqref{eq:gram} and \(c = 0\) at every
reduced critical point.
\end{proof}

For a scalar Schr\"odinger equation, D.~Cao, S.~Li and P.~Luo
\cite{CaoLiLuo2015} proved uniqueness of positive solutions
concentrating at prescribed distinct critical points under local
assumptions on the potential. For \eqref{eq:system} we prove
local uniqueness near the constructed solution at fixed
\((\varepsilon,\Lambda)\) by excluding a kernel on the full space.
\begin{Prop}\label{prop:isolated-semiclassical}
Under Assumption~\ref{ass:uniform}, there is a \(\delta > 0\), independent
of \(\Lambda\), such that \(F_{\varepsilon}(\, \cdot \,, \Lambda)\) has exactly one
critical point in \(B_{\delta}(\Xi(\Lambda))\) for all sufficiently small
\(\varepsilon\). This critical point is nondegenerate. The corresponding solution
\(u\) of \eqref{eq:system} has trivial kernel for the full linearization
\[
 L_{u} = -\varepsilon^{2} \Delta + M_{\Lambda}(x) - 3 \diag(u_{i}^{2}).
\]
In particular, \(u\) is locally unique in \(H^{1}\) at each fixed
\((\varepsilon, \Lambda)\).
\end{Prop}
\begin{proof}
The contraction estimate in Proposition~\ref{prop:centers} gives
uniqueness and nondegeneracy of the reduced critical point.
At this point \(c = 0\). Differentiating
\(\nabla_{a}F_{\varepsilon} = \mathcal{B}^{T}c\) and
\eqref{eq:projected-nonlinear}, respectively, gives
\[
 D_{a}^{2}F_{\varepsilon} = \mathcal{B}^{T}D_{a}c, \qquad
 L_{u}\partial_{a_{j}}u_{a}
   = \sum_{\alpha}(\partial_{a_{j}}c_{\alpha})Z_{\alpha}.
\]
The first identity only needs continuity of \(\mathcal{B}\) since
\(c = 0\). Both \(\mathcal{B}\) and \(D_{a}^{2}F_{\varepsilon}\) are
invertible, hence so is \(D_{a}c\).
If \(L_{u}\psi = 0\), testing the second identity against \(\psi\)
and using symmetry gives
\[
 (D_{a}c)^{T}\big(\ipz{\psi}{Z_{\alpha}}\big)_{\alpha} = 0 .
\]
Thus \(\psi\in E_{a}\). Since \(L_{u}\psi=0\), the difference
between the linearizations at \(W_{a}\) and \(u\) gives, by
\eqref{eq:projected-inverse} and \eqref{eq:scaled-embedding},
\[
 \en \psi \leq C \dn{\diag(2 W_{a, i} \phi_{a, i} + \phi_{a, i}^{2}) \psi}
 \leq C(\en{W_{a}} \en{\phi_{a}} + \en{\phi_{a}}^{2}) \en \psi \leq C \varepsilon \en \psi.
\]
Hence \(\psi = 0\). Approximating \(u_{i}^{2}\in L^{3}\) by bounded
compactly supported functions gives compactness of multiplication
by \(u_{i}^{2}\) from \(H^{1}\) to \(H^{-1}\). For fixed
\((\varepsilon,\Lambda)\), coercivity of \(-\varepsilon^{2}\Delta + M_{\Lambda}\)
thus gives Fredholm index zero for \(L_{u}\). Its trivial kernel
implies invertibility, so the implicit function theorem gives local
uniqueness in \(H^{1}\).
\end{proof}

Once the multipliers vanish, \eqref{eq:system} improves the
uniform bound on the correction to exponential decay of the solution.
\begin{Prop}\label{prop:global-localization}
Suppose that \(a\) is a critical point of the reduced energy and that
\(u = W_{a} + \phi_{a}\) is nonnegative. Then \eqref{eq:global-decay}
holds, with \(y_{1, \varepsilon} = y_{1}\), \(y_{2, \varepsilon} = y_{2}\), uniformly in the
parameters.
\end{Prop}
\begin{proof}
By Lemma~\ref{lem:global-correction} and \eqref{eq:localization},
\(\|u\|_{\infty} \leq C\) and
\(|u(x)| \leq C(\varepsilon + \sum_{s} e^{-\sigma |x-y_{s}|/\varepsilon})\).
For \(R\) large and then \(\varepsilon\) small,
\begin{equation}\label{eq:small-outside-cores}
 |u(x)|^{2} \leq \mu/2
 \quad\hbox{on }\Omega_{\varepsilon}
 := \mathbb{R}^{3} \setminus
 \bigl(\overline{B_{R \varepsilon}(y_{1})} \cup \overline{B_{R \varepsilon}(y_{2})} \bigr).
\end{equation}
Since the multipliers vanish, \eqref{eq:system} and
\eqref{eq:small-outside-cores} give on \(\Omega_{\varepsilon}\)
\[
 \varepsilon^{2}\Delta\frac{|u|^{2}}{2}
 = \varepsilon^{2}|\nabla u|^{2} + u^{T} M_{\Lambda}u - \sum_{i}u_{i}^{4}
 \geq \varepsilon^{2}|\nabla u|^{2} + \tfrac{\mu}{2}|u|^{2}.
\]
For \(v_{\delta} = (|u|^{2} + \delta^{2})^{1/2}\), we have
\(|\nabla v_{\delta}| \leq |\nabla u|\). Thus
\[
 \varepsilon^{2} v_{\delta}\Delta v_{\delta}
 = \varepsilon^{2}\bigl(\Delta(|u|^{2}/2) - |\nabla v_{\delta}|^{2}\bigr)
 \geq \tfrac{\mu}{2}(v_{\delta}^{2} - \delta^{2}).
\]
Dividing by \(v_{\delta} \geq \delta > 0\) and letting \(\delta \rightarrow 0\)
in distributions, we obtain for \(v = |u|\)
\begin{equation}\label{eq:scalar-exterior-inequality}
 (-\varepsilon^{2} \Delta + \mu/2)v \leq 0 \qquad\text{in }\Omega_{\varepsilon}.
\end{equation}
Choose \(0 < \tau < \sqrt{\mu/2}\) and
\(b = C_{0} \sum_{s} e^{-\tau(|x - y_{s}|/\varepsilon - R)}\), \(C_{0} \geq \|v\|_{\infty}\).
For \(r = |x - y_{s}| > R \varepsilon\),
\[
 (-\varepsilon^{2} \Delta + \mu/2)e^{-\tau r/\varepsilon}
 = (\mu/2 - \tau^{2} + 2 \varepsilon \tau/r)e^{-\tau r/\varepsilon} \geq 0 .
\]
Since \(b \geq v\) on both balls, \((v - b)^{+} \in H_{0}^{1}(\Omega_{\varepsilon})\).
Subtracting the inequality for \(b\) from \eqref{eq:scalar-exterior-inequality}
and testing by \((v - b)^{+}\) gives \(v \leq b\) everywhere.
Interior \(W^{2, p}\) estimates with \(p > 3\) on rescaled balls give
\(\varepsilon| \nabla u(x)| \leq C \sup_{B_{2 \varepsilon}(x)}|u| \leq C e^{2 \tau} b(x)\).
\end{proof}

\begin{proof}[Proof of Theorem~\ref{thm:uniform}]
By Propositions~\ref{prop:centers} and~\ref{prop:isolated-semiclassical},
the unique nearby critical point gives a nondegenerate solution
\(u = W_{a} + \phi_{a}\) of \eqref{eq:system}. Multiplying
\eqref{eq:correction-estimate} by \(\varepsilon^{3/2}\) and
\eqref{eq:normalized-expansion} by \(\varepsilon^{3}\) gives the
remaining bounds in \eqref{eq:uniform-estimates} and \eqref{eq:physical-reduction}.
Since \(W_{a} \geq 0\), \(\varepsilon^{-1}\|u^{-}\|_{3}
\leq \lp{\phi_{a}}3 \leq C\varepsilon\). Hence \(u\geq 0\) by
Lemma~\ref{lem:small-negative-part}.

Let \(G\) be an irreducible block and choose \(s\) for which the
components in \(G\) of \(\mathbf{Q}_{s}(\cdot\,; \xi_{s}(\Lambda), \Lambda)\)
are not all zero. Denote this subvector by
\(w = (w_{i})_{i \in G}\). The equations in \(G\) are independent of
all the others. Testing this subsystem by \(w\) gives
\[
 c\|w\|_{H^{1}}^{2} \leq \sum_{i \in G}\|w_{i}\|_{4}^{4}
 \leq C\|w\|_{H^{1}}^{4}.
\]
Since \(w \neq 0\), this bounds its \(L^{4}\) norm away from zero
uniformly. By \eqref{eq:uniform-estimates} and Lemma~\ref{lem:localization},
replacing \(\xi_{s}(\Lambda)\) by \(y_{s}\) changes this profile
by \(O(\varepsilon^{2})\) in \(L^{4}\). Both profiles are nonnegative,
so \eqref{eq:scaled-embedding} and \eqref{eq:correction-estimate} yield
\[
 \Big(\sum_{i \in G}\lp{u_{i}}4^{4}\Big)^{1/4}
 \geq \Big(\sum_{i \in G}\|w_{i}\|_{4}^{4}\Big)^{1/4} - C\varepsilon > 0.
\]
By Lemma~\ref{lem:small-negative-part} each component is positive or
identically zero. Any zero component in \(G\) would have no coupling
to the positive ones, contradicting irreducibility.

For \(v(X) = \phi_{a}(y_{s} + \varepsilon X)\), Lemma~\ref{lem:global-correction}
gives \(\|v\|_{H^{2}} \leq C \varepsilon\). With \(U(X) = W_{a}(y_{s} + \varepsilon X)\),
\[
 -\Delta v = -M_{\Lambda}(y_{s} + \varepsilon X)v + (U + v)^{3} - U^{3} - R_{a}(y_{s} + \varepsilon X).
\]
By \eqref{eq:residual}, \(\|R_{a}(y_{s} + \varepsilon \, \cdot )\|_{C^{1}(B_{R + 1})}
\leq C_{R} \varepsilon\). The embedding \(H^{2} \hookrightarrow C^{0, \alpha}\),
\(0 < \alpha < 1/2\), and interior Schauder estimates give
\(\|v\|_{C^{2, \alpha}(B_{R})} \leq C_{R} \varepsilon\).
Since \(|y_{s} - \xi_{s}| \leq C \varepsilon^{2}\), local \(C^{2}\) continuity
of \(\mathbf{Q}_{s}\) and exponential decay of the other profile give
\eqref{eq:uniform-local-limit}. Proposition~\ref{prop:global-localization}
gives \eqref{eq:global-decay}.
\end{proof}

\begin{proof}[Proof of Theorem~\ref{thm:small} and Corollary~\ref{cor:paths}]
With \(\lambda_{1}\) fixed as in Assumption~\ref{ass:small}, take
\[
 K = \{(\lambda_{1}, \lambda_{2}, \lambda_{3}) : \lambda_{2}, \lambda_{3} \geq 0,
 \ \lambda_{2} + \lambda_{3} \leq \gamma_{0}\}.
\]
For \(\zeta = (r, s, t)\), \eqref{eq:block} and Young's inequality give
\[
 \zeta^{T} M_{\Lambda}(x) \zeta
 \geq \frac{\mu_{12}} 2(r^{2} + s^{2}) + \left(p_*-\frac{2 \gamma_{0}^{2}}{\mu_{12}} \right)t^{2}.
\]
Choose \(\gamma_{0}^{2} \leq \mu_{12} p_*/4\).
Then \(M_{\Lambda} \geq \frac{1}{2} \min(\mu_{12}, p_*)I\) uniformly.
By Propositions~\ref{prop:branches} and~\ref{prop:critical}, we may
choose disjoint neighborhoods of \(x_{s}\) and decrease \(\gamma_{0}\) so that
\[
 | \xi_{s}(\lambda) - x_{s}| \leq C \gamma^{2}, \qquad
 \norm{[D^{2} C_{s}(\xi_{s}(\lambda), \lambda)]^{-1}} \leq C .
\]
The branches extend to an open neighborhood of \(K\) in all three
couplings. Thus Assumption~\ref{ass:uniform} holds and
Theorem~\ref{thm:uniform} gives
\[
 |y_{s, \varepsilon} - x_{s}| \leq |y_{s, \varepsilon} - \xi_{s}(\lambda)| + | \xi_{s}(\lambda) - x_{s}| \leq C(\varepsilon^{2} + \gamma^{2}).
\]
Proposition~\ref{prop:isolated-semiclassical} gives local uniqueness
for each fixed \((\varepsilon, \lambda)\).
For \(\gamma > 0\) we have \eqref{eq:connected}. For \(\gamma = 0\)
the first profile is nonzero on \(\{1, 2\}\) and the second on
\(\{3\}\) by \eqref{eq:zero-branches}. Thus Theorem~\ref{thm:uniform}
gives positivity of all three components in either case.
At \(\lambda = 0\) the two nonzero parts of the limiting profiles
are \((U_{m_{1}}, U_{m_{1}})\) and \(U_{m_{2}}\), respectively.
The strict inequalities \eqref{eq:dominance} at the centers follow for
small \(\lambda, \varepsilon\) by continuity and \eqref{eq:uniform-local-limit}.

Let \(\lambda_{\varepsilon}\to\lambda_{*}\) and
\(\Lambda_{\varepsilon}=(\lambda_{1},\lambda_{\varepsilon})\).
Continuity of \(\xi_{s}\) and Lemma~\ref{lem:localization} give
\[
 \mathbf{Q}_{s}(\cdot\,;\xi_{s}(\lambda_{\varepsilon}),\Lambda_{\varepsilon})
 \to \mathbf{Q}_{s}(\cdot\,;\xi_{s}(\lambda_{*}),\Lambda_{*})
 \quad\text{in } C^{2}_{\loc}.
\]
Together with \eqref{eq:uniform-local-limit} and \eqref{eq:base}
at \(\lambda_{*}=0\), this proves Corollary~\ref{cor:paths}.
\end{proof}

\begin{proof}[Proof of Theorem~\ref{thm:finite}]
By Corollary~\ref{cor:finite-branch} and \eqref{eq:finite-critical},
Assumption~\ref{ass:uniform} holds with \(K = \{\Lambda_*\}\),
\(\xi_{s} = x_{s}\) and small disjoint neighborhoods of \(x_{s}\).
Theorem~\ref{thm:uniform} gives positivity by \eqref{eq:connected},
the bounds \eqref{eq:uniform-estimates} and \eqref{eq:global-decay},
and the local limits \(\mathbf{Q}_{s}^{*}\) by \eqref{eq:uniform-local-limit}.
At \(X=0\) this convergence preserves the strict inequalities in
\eqref{eq:dominance} whenever the profiles satisfy them.
\end{proof}

\subsection{The weak-coupling limit}\label{sec:weak}
Under Assumption~\ref{ass:small}, take \(\lambda_{2},\lambda_{3}\geq 0\)
with \(\gamma\leq\gamma_{0}\). To compute the first terms of the
components vanishing in Corollary~\ref{cor:paths} at \(\lambda_{*}=0\),
write
\[
 U_{\varepsilon, y} = U_{m_{1}}((\cdot - y)/\varepsilon), \qquad
 Z_{\varepsilon, z} = U_{m_{2}}((\cdot - z)/\varepsilon).
\]

Substituting \((U_{\varepsilon,y},U_{\varepsilon,y},0)\) in the
coupling terms of the third equation gives \(\gamma U_{\varepsilon,y}\).
Likewise \((0,0,Z_{\varepsilon,z})\) contributes
\(\lambda_{2}Z_{\varepsilon,z}\) and \(\lambda_{3}Z_{\varepsilon,z}\)
to the first two equations. We therefore define \(S_{3,y},S_{1,z},S_{2,z}\) by
\begin{equation}\label{eq:variable-responses}
\begin{gathered}
 (-\varepsilon^{2} \Delta + P_{3})S_{3, y} = \gamma U_{\varepsilon, y}, \\
 \begin{pmatrix}-\varepsilon^{2} \Delta + P_{1}&-\lambda_{1}\\
     -\lambda_{1}&-\varepsilon^{2} \Delta + P_{2}\end{pmatrix}
 \binom{S_{1, z}}{S_{2, z}}
 = \binom{\lambda_{2} Z_{\varepsilon, z}}{\lambda_{3} Z_{\varepsilon, z}}.
\end{gathered}
\end{equation}
Coercivity gives unique \(H^{1}\) solutions,
nonnegative by testing with the negative parts. Use the norms
\[
 \begin{aligned}
 \norm f_{\varepsilon, P_{i}}^{2}&= \int(\varepsilon^{2}| \nabla f|^{2} + P_{i} f^{2}), \\
 \norm{(f, g)}_{\varepsilon, 12}^{2}&=
 \int \big(\varepsilon^{2}(| \nabla f|^{2} + | \nabla g|^{2}) + P_{1} f^{2} + P_{2} g^{2} - 2 \lambda_{1} fg \big).
 \end{aligned}
\]
Testing each equation in \eqref{eq:variable-responses} by the corresponding
solution and using \(\|U_{\varepsilon, y}\|_{2} + \|Z_{\varepsilon, z}\|_{2}
= O(\varepsilon^{3/2})\), we obtain
\begin{equation}\label{eq:response-norm}
 \norm{S_{3, y}}_{\varepsilon, P_{3}} + \norm{(S_{1, z}, S_{2, z})}_{\varepsilon, 12}
 \leq C \gamma \varepsilon^{3/2}.
\end{equation}

We compare \eqref{eq:variable-responses} with the linear equations
\eqref{eq:responses} at the limiting centers.
\begin{Lem}\label{lem:response-comparison}
For \(y, z\) near \(x_{1}, x_{2}\), respectively,
\begin{equation}\label{eq:response-comparison}
\begin{aligned}
 &\norm{S_{3, y} - \gamma T_{1}((\cdot - y)/\varepsilon)}_{\varepsilon, P_{3}}\\
 &\quad +
 \norm{\binom{S_{1, z}}{S_{2, z}} -
 \binom{T_{2, 1}((\cdot - z)/\varepsilon)}{T_{2, 2}((\cdot - z)/\varepsilon)}}_{\varepsilon, 12}
 \leq C \gamma \varepsilon^{3/2}(\varepsilon + |y - x_{1}| + |z - x_{2}|).
\end{aligned}
\end{equation}
\end{Lem}
\begin{proof}
Rescale \eqref{eq:variable-responses} at \(y\) and \(z\), respectively,
and subtract the equations in \eqref{eq:responses}, multiplying the
one for \(T_{1}\) by \(\gamma\). The resulting right sides are
\[
 \begin{aligned}
 &\gamma\bigl(P_{3}(x_{1}) - P_{3}(y + \varepsilon X)\bigr)T_{1}(X), \\
 &\bigl(\big(P_{i}(x_{2}) - P_{i}(z + \varepsilon X)\big)T_{2, i}(X)\bigr)_{i = 1, 2}.
 \end{aligned}
\]
By Lemma~\ref{lem:localization} applied to the coupling derivatives,
\[
 \gamma\|(1 + |X|)T_{1}\|_{2} + \sum_{i = 1}^{2}\|(1 + |X|)T_{2, i}\|_{2}
 \leq C\gamma.
\]
The bounded gradients of the potentials give an \(L^{2}\) bound of \(C\gamma(\varepsilon + |y-x_{1}| + |z-x_{2}|)\).
Coercivity gives the same bound in \(H^{1}\) for the differences.
Rescaling back gives \eqref{eq:response-comparison}.
\end{proof}

\begin{Prop}\label{prop:weak-expansion}
Let \(\lambda = \lambda_{\varepsilon}\), \(\Lambda_{\varepsilon} = (\lambda_{1}, \lambda_{\varepsilon})\)
and \(\gamma_{\varepsilon} \to 0\). Write \(u_{i, \varepsilon}\) for the
components of the solution in Theorem~\ref{thm:small}, with
centers \(y_{\varepsilon}, z_{\varepsilon}\). Then
\begin{equation}\label{eq:weak-expansion}
\begin{aligned}
 u_{1, \varepsilon}&= U_{\varepsilon, y_{\varepsilon}} + S_{1, z_{\varepsilon}} + \rho_{1, \varepsilon}, \\
 u_{2, \varepsilon}&= U_{\varepsilon, y_{\varepsilon}} + S_{2, z_{\varepsilon}} + \rho_{2, \varepsilon}, \\
 u_{3, \varepsilon}&= Z_{\varepsilon, z_{\varepsilon}} + S_{3, y_{\varepsilon}} + \rho_{3, \varepsilon},
\end{aligned}
\end{equation}
where the remainder \(\rho_{\varepsilon} = (\rho_{i, \varepsilon})_{i = 1}^{3}\)
and the centers satisfy
\begin{equation}\label{eq:weak-error}
 \norm{\rho_{\varepsilon}}_{\varepsilon, \Lambda_{\varepsilon}}
 \leq C \varepsilon^{3/2}(\varepsilon^{2} + \gamma_{\varepsilon}^{2}), \qquad
 |y_{\varepsilon} - x_{1}| + |z_{\varepsilon} - x_{2}| \leq C(\varepsilon^{2} + \gamma_{\varepsilon}^{2}).
\end{equation}
\end{Prop}
\begin{proof}
Write \(a=(y_{1,\varepsilon},y_{2,\varepsilon})=(y_{\varepsilon},z_{\varepsilon})\).
By Corollary~\ref{cor:paths},
\(r_{s,\varepsilon}=|y_{s,\varepsilon}-x_{s}| \leq
 C(\varepsilon^{2}+\gamma_{\varepsilon}^{2})\).
By \eqref{eq:small-data}, \eqref{eq:zero-branches} and
Lemma~\ref{lem:localization},
\[
 |\nabla P_{i}(y_{s,\varepsilon})| \leq C r_{s,\varepsilon}\quad(i \in A_{s}),
 \qquad \||X|Q_{s,i}\|_{2}\leq C\gamma_{\varepsilon}\quad(i \notin A_{s}).
\]
Thus \eqref{eq:refined-residual} and \eqref{eq:correction-estimate} yield
\begin{equation}\label{eq:weak-correction}
 \en{\phi_{a}} \leq C\left[\varepsilon\left(\sum_{s}r_{s,\varepsilon}
 +\gamma_{\varepsilon}\right)+\varepsilon^{2}\right]
 \leq C(\varepsilon^{2}+\gamma_{\varepsilon}^{2}).
\end{equation}
Replacing \(\mathbf{P}(y_{s,\varepsilon})\) by \(\mathbf{P}(x_{s})\)
in the profiles costs
\begin{equation}\label{eq:weak-moving-masses-refined}
 \begin{aligned}
 &\big\|\mathbf{W}_{s}(\cdot\,; \mathbf{P}(y_{s, \varepsilon}), \lambda_{\varepsilon})
         -\mathbf{W}_{s}(\cdot\,; \mathbf{P}(x_{s}), \lambda_{\varepsilon})\big\|_{H^{1}_{\sigma}}\\
 &\qquad \leq C\bigl(r_{s, \varepsilon}^{2}
                  +\gamma_{\varepsilon}r_{s, \varepsilon}\bigr).
 \end{aligned}
\end{equation}
Indeed, for \(i\in A_{s}\), \(\nabla P_{i}(x_{s})=0\) gives a change
of \(O(r_{s,\varepsilon}^{2})\) in \(P_{i}\). For \(i\notin A_{s}\)
the change is \(O(r_{s,\varepsilon})\), but by \eqref{eq:zero-branches}
and the mixed derivative bound in Lemma~\ref{lem:localization},
\[
 \partial_{a_{i}}\mathbf{W}_{s}(\cdot\,;\mathbf{a},0) = 0,\qquad
 \|\partial_{a_{i}}\mathbf{W}_{s}(\cdot\,;\mathbf{a},\lambda_{\varepsilon})\|_{H^{1}_{\sigma}}
 \leq C\gamma_{\varepsilon}.
\]
Integration in \(\mathbf{a}\) gives \eqref{eq:weak-moving-masses-refined}.

In \eqref{eq:profile-expansions} we now replace the linear terms
by the solutions of \eqref{eq:variable-responses}.
Lemma~\ref{lem:response-comparison}, \eqref{eq:weak-correction} and
\eqref{eq:weak-moving-masses-refined} give
\[
 \varepsilon^{-3/2}\|\rho_{\varepsilon}\|_{\varepsilon,\Lambda_{\varepsilon}}
 \leq C\left(\en{\phi_{a}}+\gamma_{\varepsilon}^{2}
 +\varepsilon\gamma_{\varepsilon}
 +\sum_{s}(r_{s,\varepsilon}^{2}+\gamma_{\varepsilon}r_{s,\varepsilon})\right)
 \leq C(\varepsilon^{2}+\gamma_{\varepsilon}^{2}).
\]
\end{proof}

\begin{Rem}\label{rem:weak-relative-error}
For \(\gamma_{\varepsilon} > 0\), \eqref{eq:weak-error} gives
\[
 \frac{\|\rho_{\varepsilon}\|_{\varepsilon, \Lambda_{\varepsilon}}}
 {\gamma_{\varepsilon} \varepsilon^{3/2}}
 \leq C(\varepsilon^{2}/\gamma_{\varepsilon} + \gamma_{\varepsilon}).
\]
For \(\gamma_{\varepsilon}=O(\varepsilon^{2})\) this bound fails to
tend to zero. The scalar profiles already incur an error at
\(\lambda=0\) because the potentials vary. We remove it by subtracting
the exact solution at \(\lambda=0\) after aligning the centers.
\end{Rem}

\subsection{Comparison after aligning the two centers}
With \(\varepsilon,\lambda_{1}\) fixed we use \(\lambda=(\lambda_{2},\lambda_{3})\)
as the coupling parameter in \(F_{\varepsilon},W_{a},\phi_{a}\)
and the multipliers.
\begin{Prop}\label{prop:relative-weak-response}
Under Assumption~\ref{ass:small}, let \(\lambda_{2}, \lambda_{3} \geq 0\),
\(0 \leq \gamma \leq \gamma_{0}\) and \(0 < \varepsilon < \varepsilon_{0}\).
For the solutions of Theorem~\ref{thm:small} on the same branches
through \(\mathbf{Q}_{1}^{0}\) and \(\mathbf{Q}_{2}^{0}\), denote the centers at \(\lambda = 0\)
and at \(\lambda = (\lambda_{2}, \lambda_{3})\) by \(a^{0} = (y^{0}, z^{0})\) and
\(a^{\lambda} = (y^{\lambda}, z^{\lambda})\), respectively. Then
\begin{equation}\label{eq:center-coupling-sensitivity}
 |a^{\lambda} - a^{0}| \leq C \gamma(\gamma + e^{-c/\varepsilon}).
\end{equation}
Let \(h = a^{\lambda} - a^{0}\), let \(T_{h}\) be the map in
\eqref{eq:coordinate-map} based at \(a^{0}\), and put
\(\Lambda^{0} = (\lambda_{1}, 0, 0)\). Then
\begin{equation}\label{eq:relative-weak-response}
 \left\|u_{\varepsilon, \lambda} \circ T_{h} - u_{\varepsilon, 0} - \bigl(S_{1, z^{0}}, S_{2, z^{0}}, S_{3, y^{0}} \bigr)
 \right\|_{\varepsilon, \Lambda^{0}}
 \leq C \varepsilon^{3/2} \gamma(\varepsilon + \gamma).
\end{equation}
In particular the error divided by \(\varepsilon^{3/2} \gamma\) tends to zero
along every path \(\varepsilon, \gamma \rightarrow 0\) with \(\gamma > 0\).
\end{Prop}
\begin{proof}
By \eqref{eq:profile-parity} and \eqref{eq:energy-gradient},
\(\nabla_{y}C_{s}(y,\lambda)\) is even in \(\lambda\).
Thus \eqref{eq:center-coupling-mixed} gives only
\[
 |\partial_{\lambda_{k}}\nabla_{a}F_{\varepsilon}|
 \leq C(\gamma+\varepsilon^{2}),\qquad k=2,3.
\]
Integration would leave a term of order \(\gamma\varepsilon^{2}\),
larger than \(\gamma^{2}\) when \(\gamma\ll\varepsilon^{2}\).
We instead estimate the first derivatives of the multipliers at
\((a^{0},0)\) using the separation of the two centers.

Write \(u = u_{\varepsilon, 0}\), \(W = W_{a^{0}, 0}\),
\(\phi = \phi_{a^{0}, 0}\), and let a dot denote
\(\partial_{\lambda_{k}}\) at fixed \(a^{0}\) and \(\lambda = 0\). By
\eqref{eq:zero-branches} each block \(A_{s}\) then contains just one
profile. Applying the proof of Proposition~\ref{prop:global-localization}
to each block separately gives
\[
 |u_{A_{s}}(x)| \leq C e^{-\tau d_{s}(x)}, \qquad
 d_{s}(x) = |x - y_{s}^{0}|/\varepsilon, \quad (y_{1}^{0}, y_{2}^{0}) = a^{0} .
\]
For \(s=1,2\), \eqref{eq:profile-parity} gives
\((\dot{\mathbf Q}_{s})_{A_{s}}=0\) and \((\dot Z_{s,l})_{A_{s}}=0\).
Write
\[
 w=(\dot W+\dot\phi)_{A_{s}},\qquad
 b_{l}=\dot c_{3(s-1)+l},\qquad Z_{l}=(Z_{s,l})_{A_{s}} .
\]
Let \(L_{s}^{u}\) be the linearized operator for the subsystem
indexed by \(A_{s}\). Since \(c(a^{0}, 0) = 0\), differentiation of
\eqref{eq:projected-nonlinear} at fixed centers yields
\[
 \begin{aligned}
 L_{s}^{u} w - \sum_{l} b_{l} Z_{l}&= f_{s} = (\dot{B}_{\Lambda} u)_{A_{s}},
 \qquad |f_{s}| \leq C e^{-\tau d_{3 - s}}, \\
 \ipz w{Z_{l}}&= \ipz{\dot{W}}{Z_{s, l}} - \ipz{\phi}{\dot{Z}_{s, l}}
  = O(e^{-c/\varepsilon}).
 \end{aligned}
\]
Indeed, \(\dot B_{\Lambda}\) maps each block into the other.
Only the profile at \(y_{3-s}^{0}\) contributes to \((\dot W)_{A_{s}}\),
and \(\dot Z_{s,l}\) pairs only with \(\phi_{A_{3-s}}\). Since
\(|\phi_{A_{s}}|\leq Ce^{-\tau d_{s}}\) after reducing \(\tau\),
both integrands are \(O(e^{-\tau(d_{s}+d_{3-s})})\).

At \(\lambda=0\) the profiles and their translation derivatives
belong to separate blocks, so \eqref{eq:augmented-estimate} holds
on each block. It still holds with \(L_{s}^{u}\) in place of the
linearization at \(W\) since \(\|u^{2}-W^{2}\|_{\infty}\leq C\varepsilon\)
by Lemma~\ref{lem:global-correction}.

The source \(f_{s}\) decays away from \(y_{3-s}^{0}\), whereas
\(Z_{l}\) decays away from \(y_{s}^{0}\). To exploit this separation,
set \(v=\omega w\) with \(\omega=e^{-\eta d_{s}}\), \(0<\eta<\tau/2\).
Since \(\varepsilon|\nabla\omega|\leq\eta\omega\) and
\(\varepsilon\omega|\nabla w|\leq\varepsilon|\nabla v|+\eta|v|\),
the difference between the gradient terms for \(v,\psi\)
and for \(w,\omega\psi\) satisfies
\[
 \begin{aligned}
 \left| \varepsilon^{-3} \int \varepsilon^{2} \sum_{i}
  \nabla \omega \cdot (w_{i} \nabla \psi_{i} - \psi_{i} \nabla w_{i}) \right|
 &\leq C \eta \en v \en \psi .
 \end{aligned}
\]
Thus in the equation
\[
 L_{s}^{u}v - \sum_{l}b_{l}Z_{l}
 = \omega f_{s} + \sum_{l}b_{l}(\omega-1)Z_{l}
   + L_{s}^{u}(\omega w)-\omega L_{s}^{u}w
\]
the last difference is \(O(\eta\en v)\) in the dual norm.
Since \(d_{s}+d_{3-s}\geq c'/\varepsilon\),
\[
 | \omega f_{s}| \leq C e^{-\eta c'/\varepsilon} e^{-(\tau - \eta)d_{3 - s}},
 \qquad \lp{(1 - \omega^{\pm 1})Z_{l}} 2 \leq C \eta .
\]
For the second bound take \(\eta\) below half the decay rate
of \(Z_{l}\) and use \(|1-e^{\pm\eta d_{s}}|\leq \eta d_{s}e^{\eta d_{s}}\).
Rescaling at \(y_{3-s}^{0}\) gives
\(\dn{\omega f_{s}}+|\ipz w{Z_{l}}|\leq Ce^{-\eta c'/\varepsilon}\).
As \(\ipz v{Z_{l}}=\ipz w{Z_{l}}+\ipz v{(1-\omega^{-1})Z_{l}}\),
\eqref{eq:augmented-estimate} gives
\[
 \en v + |b| \leq C e^{-\eta c'/\varepsilon} + C \eta(\en v + |b|).
\]
Fixing \(\eta > 0\) so that \(C\eta \leq 1/2\) and using both blocks gives
\(| \dot{c}| \leq C e^{-c/\varepsilon}\).

By \eqref{eq:translated-estimate} at \(h=0\),
\(\sup_{0 \leq t \leq 1}|\partial_{\lambda}^{2}c(a^{0},t\lambda)|\leq C\varepsilon\).
Since \(c(a^{0},0)=0\), Taylor's formula now gives
\[
 |c(a^{0}, \lambda)| \leq C(\gamma e^{-c/\varepsilon} + \varepsilon\gamma^{2}).
\]
By Proposition~\ref{prop:centers},
\(\nabla_{a}F_{\varepsilon} = \mathcal{B}^{T}c\) and
\(\|\mathcal{B}\| \leq C/\varepsilon\). Thus
\begin{equation}\label{eq:weak-multiplier-bound}
 | \nabla_{a} F_{\varepsilon}(a^{0}, \lambda)|
 \leq C \varepsilon^{-1}|c(a^{0}, \lambda)|
 \leq C \gamma(e^{-c/\varepsilon} + \gamma),
\end{equation}
after decreasing the exponential constant. By \eqref{eq:xi-small}
and \eqref{eq:uniform-estimates}, both \(a^{0}\) and \(a^{\lambda}\)
lie in the contraction ball of Proposition~\ref{prop:centers}.
Since \(T(a^{\lambda})=a^{\lambda}\),
\[
 |a^{\lambda}-a^{0}| \leq 2|T(a^{0})-a^{0}|
 \leq 2\|H(\Lambda)^{-1}\|\,|\nabla_{a}F_{\varepsilon}(a^{0},\lambda)|.
\]
This proves \eqref{eq:center-coupling-sensitivity}.

For the aligned solutions use the normalized norm at \(\Lambda^{0}\).
By \eqref{eq:translated-estimate} for the correction and
\eqref{eq:known-transformed-bounds} for the profiles, varying first
the centers and expanding in \(\lambda\) at \(a^{0}\) gives
\[
 \begin{aligned}
 \en{\phi_{a^{\lambda}, \lambda} \circ T_{h} - \phi_{a^{0}, 0}}
  &\leq C \varepsilon(|h| + \gamma), \\
 \en{W_{a^{\lambda},\lambda}\circ T_{h}-W_{a^{0},0}-D_{\lambda}W_{a^{0},0}[\lambda]}
  &\leq C(|h| + \gamma^{2}).
 \end{aligned}
\]
In \(D_{\lambda}W_{a^{0},0}[\lambda]\) we can replace the potential values at \(a^{0}\)
by those at \((x_{1},x_{2})\) with an \(O(\gamma\varepsilon^{2})\)
error by Lemma~\ref{lem:localization} and \eqref{eq:uniform-estimates}.
Thus \eqref{eq:profile-expansions} and Lemma~\ref{lem:response-comparison} give
\[
 \en{D_{\lambda}W_{a^{0},0}[\lambda]-(S_{1,z^{0}},S_{2,z^{0}},S_{3,y^{0}})}
 \leq C\gamma\varepsilon .
\]
Adding these bounds with \(|h|\leq C\gamma(\gamma+\varepsilon)\)
from \eqref{eq:center-coupling-sensitivity} and restoring
\(\varepsilon^{3/2}\) proves \eqref{eq:relative-weak-response}.
\end{proof}

\subsection{Vanishing components in the local limit}
Conversely, if a component vanishes in the local limit, its
couplings to all components with nonzero limits must tend to zero.
We prove this for any finite number of equations.
\begin{Prop}\label{prop:necessary}\label{prop:necessary-decoupling}
Let \(N \geq 2\), let \(\varepsilon_{n} \rightarrow 0\), and let \(u_{i, n} \in H^{1}(\mathbb{R}^{3})\),
\(1 \leq i \leq N\), be nonnegative weak solutions of
\[
 -\varepsilon_{n}^{2} \Delta u_{i, n} + P_{i}(x)u_{i, n}
 = u_{i, n}^{3} + \sum_{j \neq i} b_{ij, n} u_{j, n}
 \quad\text{in }\mathbb{R}^{3}, \qquad b_{ij, n} = b_{ji, n} \geq 0 .
\]
Suppose that, at centers \(y_{n}\),
\[
 v_{i, n}(X) := u_{i, n}(y_{n} + \varepsilon_{n} X) \longrightarrow v_{i}^{0}
 \quad\text{in }\mathcal{D}'(\mathbb{R}^{3}), \qquad i = 1, \ldots, N.
\]
Write \(A = \{j : v_{j}^{0} \neq 0\}\). If the functions \(P_{i}(y_{n} + \varepsilon_{n} \, \cdot )\)
are uniformly bounded above on compact sets for \(i \notin A\), then
\[
 b_{ij, n} \longrightarrow 0
 \qquad\text{for every }i \notin A, \ j \in A .
\]
In particular, suppose the index sets of nonzero limiting components
at several sequences of centers partition \(\{1,\ldots,N\}\).
Under the same local upper bounds at each such sequence,
all couplings between different sets tend to zero.
\end{Prop}
\begin{proof}
Fix \(i \notin A\) and \(j \in A\). The nonzero distribution \(v_{j}^{0}\) is
nonnegative, so we can choose \(0 \leq \chi \in C_{c}^{\infty}(\mathbb{R}^{3})\) with
\(\langle v_{j}^{0}, \chi \rangle > 0\). Let \(K =\operatorname{supp}\chi\).
Testing the rescaled \(i\)-th equation against \(\chi\) gives
\[
 \begin{aligned}
 0 \leq b_{ij, n} \int v_{j, n} \chi
 &\leq \sum_{k \neq i} b_{ik, n} \int v_{k, n} \chi\\
 &= \int v_{i, n} \bigl(-\Delta \chi + P_{i}(y_{n} + \varepsilon_{n} X) \chi \bigr) - \int v_{i, n}^{3} \chi
 \leq C_\chi \int_{K} v_{i, n}.
 \end{aligned}
\]
Choose \(0 \leq \zeta \in C_{c}^{\infty}(\mathbb{R}^{3})\) equal to one on \(K\).
Then
\[
 0 \leq \int_{K} v_{i, n} \leq \int v_{i, n}\zeta \rightarrow 0, \qquad
 \int v_{j, n} \chi \rightarrow \langle v_{j}^{0}, \chi \rangle > 0 .
\]
Hence \(b_{ij, n} \rightarrow 0\) without an a priori bound on the couplings.
For the partition, apply the argument at the centers corresponding
to the set containing \(j\), taking \(i\) in any other set.
\end{proof}
For the solutions of Theorem~\ref{thm:small}, Corollary~\ref{cor:paths}
and Proposition~\ref{prop:necessary} show that the limits
\((U_{m_{1}}, U_{m_{1}}, 0)\) and \((0, 0, U_{m_{2}})\) at the two centers
occur if and only if \(\lambda_{2}, \lambda_{3} \rightarrow 0\).
Neither direction requires a relative rate for \(\varepsilon, \lambda_{2}, \lambda_{3}\).

\section{The location and separation of peaks}\label{sec:general-groups}
We first extend the reduction in Section~\ref{sec:reduction} to
\(N\) equations with one center in each of \(m\) disjoint regions.
The interactions are then exponentially small. With several peaks
in one region, however, the interaction can exceed the
\(O(\varepsilon^{5})\) error in \eqref{eq:physical-reduction}.
We compare it with the decrease of the energies \(C_{s}\) away
from their maxima to locate the peaks on the scale
\(\varepsilon|\log\varepsilon|\). For \eqref{eq:system} we then
compute how the decay rates and their coefficients determine
the peak distances as the couplings vary.

\subsection{One center in each concentration region}
Fix integers \(N \geq 2\), \(m \geq 1\) and let \(B = (b_{ij})\) be a symmetric
\(N \times N\) matrix with zero diagonal. We consider
\begin{equation}\label{eq:N-system}
 -\varepsilon^{2} \Delta u_{i} + P_{i}(x)u_{i}
 = u_{i}^{3} + \sum_{j \neq i} b_{ij} u_{j},
 \qquad u_{i} \in H^{1}(\mathbb{R}^{3}), \quad i = 1, \ldots, N.
\end{equation}
Write \(M_{B}(x) = \diag(P_{1}(x), \ldots, P_{N}(x)) - B\),
taking \(b_{ij}\) with \(i < j\) as independent parameters.
For \(b_{ij} \geq 0\), an \emph{irreducible block} is a nonempty
set \(G\) of component indices such that
\[
 b_{ij} = 0 \quad (i \in G, \ j \notin G), \qquad
 \sum_{i \in I, \, j \in G \setminus I} b_{ij} > 0
 \quad (\varnothing \ne I \subsetneq G).
\]
Thus the equations on \(G\) are independent of those outside \(G\)
and cannot be split into two uncoupled systems.
We call \(B\) irreducible if \(G = \{1, \ldots, N\}\) is such a block.

For uniformly positive definite \(M_{B}\) and \(v \in H^{1}(\mathbb{R}^{3})^{N}\), set
\[
 \|v\|_{\varepsilon, B}^{2} = \int(\varepsilon^{2}|\nabla v|^{2} + v^{T}M_{B}(x)v),
 \qquad
 \mathcal{E}_{\varepsilon, B}(v) =
 \tfrac{1}{2}\|v\|_{\varepsilon, B}^{2} - \tfrac{1}{4}\int\sum_{i = 1}^{N} v_{i}^{4},
\]
where integrals are over \(\mathbb{R}^{3}\) unless otherwise indicated.
We denote by \(J_{y, B}\) the same energy with \(\varepsilon = 1\)
and \(M_{B}(x)\) replaced by the constant matrix \(M_{B}(y)\).

\begin{Thm}\label{thm:N-separated}
Let \(K\) be a compact set of symmetric matrices with \(b_{ii} = 0\)
and \(b_{ij} \geq 0\) for \(i \neq j\). Suppose \(P_{i} \in C_{b}^{3}(\mathbb{R}^{3})\) and,
for some \(\mu > 0\), \(M_{B}(x) \geq \mu I_{N}\) for \(x \in \mathbb{R}^{3}\) and \(B \in K\).
Let \(\Omega_{1}, \ldots, \Omega_{m}\) be bounded open sets whose closures are pairwise
disjoint. Suppose there are \(C^{2}\) maps
\[
 (y, B) \longmapsto \mathbf{Q}_{s}(\cdot\,; y, B) \in H^{1}_{\rm rad}(\mathbb{R}^{3})^{N}
 \quad (s = 1, \ldots, m)
\]
on open neighborhoods of \(\overline \Omega_{s} \times K\), satisfying
\begin{equation}\label{eq:N-autonomous}
 -\Delta \mathbf{Q}_{s} + M_{B}(y)\mathbf{Q}_{s} = \mathbf{Q}_{s}^{3}.
\end{equation}
On \(\overline \Omega_{s} \times K\), assume \(\mathbf{Q}_{s}\) is nonnegative and nonzero, and
\begin{equation}\label{eq:N-kernel}
 \ker \bigl[-\Delta + M_{B}(y) - 3 \diag(Q_{s, i}^{2}) \bigr]
 = \spn\{\partial_{X_{l}} \mathbf{Q}_{s} : l = 1, 2, 3\}.
\end{equation}
The kernel is taken in \(H^{1}(\mathbb{R}^{3})^{N}\). Suppose
\(C_{s}(y, B) = J_{y, B}(\mathbf{Q}_{s}(\cdot\,; y, B))\) has critical points \(\xi_{s}(B)\),
continuous in \(B\), ranging in compact subsets of \(\Omega_{s}\), and with
uniformly invertible Hessians.

Then, uniformly for \(B \in K\) and sufficiently small \(\varepsilon > 0\),
\eqref{eq:N-system} has a nonnegative solution
\begin{equation}\label{eq:N-solution}
 u_{\varepsilon, B}(x) = \sum_{s = 1}^{m}
 \mathbf{Q}_{s}\left(\frac{x - y_{s, \varepsilon}}{\varepsilon}\,; y_{s, \varepsilon}, B\right)
 + \phi_{\varepsilon, B}(x),
\end{equation}
where
\begin{equation}\label{eq:N-estimates}
 \sum_{s = 1}^{m}|y_{s, \varepsilon} - \xi_{s}(B)| \leq C \varepsilon^{2},
 \qquad \| \phi_{\varepsilon, B}\|_{\varepsilon, B} \leq C \varepsilon^{5/2}.
\end{equation}
For every fixed \(R > 0\) and \(s\),
\[
 \sup_{B \in K}\|u_{\varepsilon, B}(y_{s, \varepsilon} + \varepsilon \, \cdot ) - \mathbf{Q}_{s}(\cdot\,; \xi_{s}(B), B)\|_{C^{2}(B_{R})^{N}} \longrightarrow 0.
\]
Moreover, for some \(\tau > 0\),
\begin{equation}\label{eq:N-decay}
 |u_{\varepsilon, B}(x)| + \varepsilon| \nabla u_{\varepsilon, B}(x)|
 \leq C \sum_{s = 1}^{m} e^{-\tau|x - y_{s, \varepsilon}|/\varepsilon}.
\end{equation}
Let \(G\) be an irreducible block of \(B\).
If \(Q_{s, i}(\cdot\,; \xi_{s}(B), B) \not \equiv 0\) for some \(s\) and \(i \in G\),
then \((u_{\varepsilon, B})_{j} > 0\) for every \(j \in G\).
In particular, \(u_{\varepsilon, B} > 0\) if \(B\) is irreducible.

Let \(\mathcal{F}_{\varepsilon}\) be the reduced energy defined as in
\eqref{eq:reduced-definition}, with the correction \(L^{2}\)-orthogonal
to all \(3m\) translation modes. On a fixed neighborhood of the
critical configuration,
\begin{equation}\label{eq:N-reduced-energy}
 \mathcal{F}_{\varepsilon}(y_{1}, \ldots, y_{m}; B)
 = \varepsilon^{3} \sum_{s = 1}^{m} C_{s}(y_{s}, B) + O_{C^{1}}(\varepsilon^{5}),
\end{equation}
where the \(C^{1}\) bound includes derivatives in all \(y_{s}\) and \(b_{ij}\)
on the open extensions. Constants may depend on \(N, m\) and the
separation of the regions.
\end{Thm}

\begin{proof}
Write \(\mathbf{Q}_{s} = \mathbf{Q}_{s}(\cdot\,; y, B)\). The estimates of Lemmas~\ref{lem:fredholm}
and~\ref{lem:localization} hold for \(N\) components, since
\(M_{B} \geq \mu I_{N}\) and all sums over the components are finite.
As \(J_{y, B}'(\mathbf{Q}_{s}) = 0\), differentiation gives
\begin{equation}\label{eq:N-energy-gradient}
 \nabla C_{s}(y, B) = \frac{1}{2} \sum_{i = 1}^{N}
    \|Q_{s, i}\|_{2}^{2} \nabla P_{i}(y).
\end{equation}
By symmetry of \(B\), \(\partial_{b_{ij}} C_{s} = -\int Q_{s, i}Q_{s, j}\)
for \(i < j\). These first derivatives are \(C^{2}\), hence \(C_{s}\) is \(C^{3}\).
By compactness, coercivity and the bounds on the projected inverses
persist near the parameter set.

As in Theorem~\ref{thm:uniform}, for \(a = (y_{1}, \ldots, y_{m})\) put
\[
 \mathbf{Q}_{s, a}(x) = \mathbf{Q}_{s}\left(\frac{x - y_{s}}{\varepsilon}\,; y_{s}, B\right),
 \qquad W_{a} = \sum_{s = 1}^{m} \mathbf{Q}_{s, a},
 \qquad Z_{s, l, a} = \varepsilon\partial_{x_{l}}\mathbf{Q}_{s, a}.
\]
With the normalization of \eqref{eq:normalized-norms},
the Gram matrix of the \(Z_{s, l, a}\) and the residual of \(W_{a}\) are
\[
 \begin{aligned}
 G&= \diag(g_{1}, \ldots, g_{m}) + O(e^{-c/\varepsilon}), \qquad
 g_{s} = \tfrac{1}{3}\| \nabla \mathbf{Q}_{s}\|_{2}^{2} I_{3} \geq c I_{3}, \\
 R_{a}&= \sum_{s}(M_{B}(x) - M_{B}(y_{s}))\mathbf{Q}_{s, a} - W_{a}^{3} + \sum_{s} \mathbf{Q}_{s, a}^{3} .
 \end{aligned}
\]
Mixed products are exponentially small since the regions are separated.
If the projected inverse bound in Proposition~\ref{prop:projected-inverse}
failed, we could take \(v\) with \(\en v = 1\) and projected image tending to zero.
As in that proof, each weak limit of \(v(y_{s} + \varepsilon\, \cdot)\) belongs
to the kernel in \eqref{eq:N-kernel} and is orthogonal to it, hence vanishes.
Testing against \(v\) would give
\[
 1 \leq C \sum_{s} \int_{B_{R}}|v(y_{s} + \varepsilon X)|^{2} \dd X + Ce^{-cR} + o(1),
\]
a contradiction by local \(L^{2}\) compactness on letting
\(\varepsilon \rightarrow 0\) and then \(R \rightarrow \infty\).
This gives the augmented inverse with \(3m\) multipliers. Since
\(\lp{R_{a}}{2} \leq C \varepsilon\) by the Lipschitz bound on the potentials,
the contraction in Proposition~\ref{prop:correction} gives
\(\en{\phi_{a}} + |c_{a}| \leq C \varepsilon\).

To differentiate in \(a\), take \(T_{h}(x) = x + \sum_{s}\chi_{s}(x)h_{s}\)
with disjointly supported cutoffs \(\chi_{s} = 1\) on \(B_{r}(y_{s})\),
where \(r > 0\) is fixed. For \(x = y_{s} + \varepsilon X\) in this ball,
\(T_{h}(x) - (y_{s} + h_{s}) = \varepsilon X\). Thus the coupling
terms cancel in the translated matrix difference and
\[
 \sum_{|\alpha| \leq 1}
 \big\|\partial_{h_{s}}^{\alpha}
   [M_{B}(T_{h}(x)) - M_{B}(y_{s} + h_{s})]\big\|
 \leq C\varepsilon |X|
\]
by boundedness of \(\nabla P_{i}\) and \(D^{2}P_{i}\).
Outside this ball the translated \(s\)-th profile and its first
parameter derivatives are exponentially small. The argument of
Lemma~\ref{lem:translated-derivatives} now gives
\[
 \sum_{|\alpha| \leq 1}
 \left(\lp{\partial^{\alpha}\widehat R_{a}}{2}
  + \en{\partial^{\alpha}\widehat\phi_{a}} + |\partial^{\alpha}c_{a}|\right)
  \leq C\varepsilon,
\]
where hats denote the translated functions and \(\partial^{\alpha}\)
acts on the translation and coupling parameters.
To obtain the energy estimate, use the identity
\[
 \varepsilon^{-3}\mathcal{E}_{\varepsilon, B}(\mathbf{Q}_{s, a}) - C_{s}(y_{s}, B)
 = \frac{1}{2}\sum_{i = 1}^{N}\int
 \big(P_{i}(y_{s} + \varepsilon X) - P_{i}(y_{s})\big)Q_{s, i}(X\,; y_{s}, B)^{2}\dd X.
\]
Radial symmetry gives \(\int XQ_{s, i}^{2} = 0\) for all parameters.
Taylor expansion of \(P_{i}\) and \(\nabla P_{i}\) therefore bounds this
difference by \(C\varepsilon^{2}\) in \(C^{1}\). The same bound holds
for the normalized energy change due to \(\phi_{a}\) by
\eqref{eq:correction-energy}. Since mixed terms are exponentially small,
this proves \eqref{eq:N-reduced-energy}.

Set \(\xi = (\xi_{s}(B))_{s}\) and \(H = \diag(D_{y}^{2} C_{s}(\xi_{s}(B), B))_{s}\).
On \(|a - \xi| = R \varepsilon^{2}\),
\[
 | \varepsilon^{-3} \nabla_{a} \mathcal{F}_{\varepsilon} - H(a - \xi)|
 \leq C \varepsilon^{2} + CR^{2} \varepsilon^{4} < \|H^{-1}\|^{-1} R \varepsilon^{2}
\]
for large fixed \(R\) and small \(\varepsilon\). The straight-line homotopy
to \(H(a - \xi)\) gives degree \(\operatorname{sgn}\det H \neq 0\).
At the resulting critical point, differentiating the orthogonality
conditions on \(\phi_{a}\) gives
\[
 0 = \nabla_{a}\mathcal{F}_{\varepsilon}
 = \varepsilon^{3}\big(-\varepsilon^{-1}G + O(1)\big)c_{a}.
\]
The uniform lower bound for \(G\) implies \(c_{a} = 0\), so
\(u = W_{a} + \phi_{a}\) solves \eqref{eq:N-system}. The estimates
\eqref{eq:N-estimates} follow from the choice of the ball and
\(\|\phi_{a}\|_{\varepsilon, B} = \varepsilon^{3/2}\en{\phi_{a}}\).

The solution is nonnegative by Lemma~\ref{lem:small-negative-part}, since
\(\varepsilon^{-1}\|u^-\|_{3} \leq C \en{\phi_{a}} = O(\varepsilon)\).
By Lemma~\ref{lem:global-correction} and the local estimates in the
proof of Theorem~\ref{thm:uniform}, \(\phi_{a}(y_{s} + \varepsilon \, \cdot ) = O(\varepsilon)\)
in \(C^{2}(B_{R})^{N}\) for fixed \(R\). This gives the local limits.
The exterior comparison in Proposition~\ref{prop:global-localization}
with the sum over all \(m\) centers gives \eqref{eq:N-decay}.

To prove strict positivity on an irreducible block \(G\), suppose
\(w = (\mathbf{Q}_{s}(\cdot\,; \xi_{s}(B), B))_{G} \ne 0\) for some \(s\).
Since \(b_{ij} = 0\) for \(i \in G\), \(j \notin G\), testing the equations
on \(G\) by \(w\) gives
\[
 c\|w\|_{H^{1}}^{2} \leq \sum_{i \in G} \int w_{i}^{4} \leq C\|w\|_{H^{1}}^{4}.
\]
Thus \(\|w\|_{H^{1}}\) and \(\|w\|_{4}\) are uniformly bounded below.
By \eqref{eq:N-estimates} moving the center to \(y_{s, \varepsilon}\)
changes the profile by \(O(\varepsilon^{2})\) in \(L^{4}\).
Since all profiles are nonnegative,
\[
 \lp{u_{G}}{4} \geq \|w\|_{4} - C\varepsilon^{2} - \lp{\phi_{a}}{4}
 \geq c' - C\varepsilon > 0 .
\]
Positivity on \(G\) follows from Lemma~\ref{lem:small-negative-part}.
\end{proof}

\subsection{Weak coupling between groups of components}
Partition \(\{1, \ldots, N\}\) into nonempty sets \(A_{1}, \ldots, A_{h}\),
one for each region. Unlike the irreducible blocks of \(B\),
these groups of indices are fixed as the couplings vary.
At zero coupling between groups the profile at \(x_{s}\) will have
equal positive components in \(A_{s}\) and zero components elsewhere.

Write \(n_{s} = |A_{s}|\) and \(A_{s}^{c} = \{1, \ldots, N\} \setminus A_{s}\).
Take \(\kappa_{s} > 0\) if \(n_{s} \geq 2\) and \(\kappa_{s} = 0\) otherwise. Define
\[
 (B_{0})_{ij} = \begin{cases}
 \kappa_{s},&i \neq j, \ i, j \in A_{s}, \\
 0,&\text{otherwise}.
 \end{cases}
\]
Let \(B = B_{0} + \beta\), where \(\beta\) is symmetric with nonnegative
entries and \(\beta_{ij} = 0\) whenever \(i, j\) belong to the same group.
We call such \(\beta\) admissible and put \(\delta = \sum_{i < j}\beta_{ij}\).
With \(B_{0}\) fixed we write \(\beta\) in place of \(B_{0} + \beta\)
in the arguments of \(\mathbf{Q}_{s}, C_{s}\) and the subscripts of \(u, \phi\).

Suppose \(P_{i} \in C_{b}^{3}(\mathbb{R}^{3})\) and
\begin{equation}\label{eq:grouped-coercivity}
 \diag(P_{1}(x), \ldots, P_{N}(x)) - B_{0} \geq \mu_{0} I_{N}
 \qquad (x \in \mathbb{R}^{3})
\end{equation}
for some \(\mu_{0} > 0\). Assume there are pairwise distinct points
\(x_{1}, \ldots, x_{h}\) and numbers \(a_{s} > 0\) such that
\begin{equation}\label{eq:grouped-data}
 P_{i}(x_{s}) = a_{s}, \quad \nabla P_{i}(x_{s}) = 0 \quad (i \in A_{s}),
 \qquad
 \det \left(\sum_{i \in A_{s}} D^{2} P_{i}(x_{s}) \right) \neq 0.
\end{equation}
Set \(c_{s} = a_{s} - (n_{s} - 1) \kappa_{s} > 0\). For every group of size at least
two, assume
\begin{equation}\label{eq:grouped-resonance}
 n_{s} \kappa_{s} \neq \nu_*c_{s},
 \quad\text{equivalently}\quad
 \kappa_{s} \neq \frac{\nu_*a_{s}}{n_{s} + \nu_*(n_{s} - 1)},
\end{equation}
where \(-\nu_*c_{s}\) is the negative eigenvalue of \(L_{c_{s}}\)
in \eqref{eq:scalar-spectrum}.

At \(y = x_{s}\), \(\beta = 0\), equal components on \(A_{s}\)
solve \eqref{eq:scalar} with \(c = c_{s}\), so \eqref{eq:N-autonomous} admits
\begin{equation}\label{eq:grouped-seeds}
 (\mathbf{Q}_{s}^{0})_{i} = \begin{cases}
 U_{c_{s}},&i \in A_{s}, \\
 0,&i \notin A_{s}.
 \end{cases}
\end{equation}
To describe the displacement of the critical point, put
\[
 H_{s} = \frac{\|U_{c_{s}}\|_{2}^{2}}{2}\sum_{i \in A_{s}} D^{2}P_{i}(x_{s}).
\]
For \(h > 1\) denote the linearization on \(A_{s}^{c}\) and
the first variation there in direction \(\beta\) by
\begin{equation}\label{eq:grouped-response}
 \begin{aligned}
 \mathcal{A}_{s}&= -\Delta + M_{B_{0}}(x_{s})[A_{s}^{c}, A_{s}^{c}], \\
 R_{s}(\beta)&= \mathcal{A}_{s}^{-1}
 \left(\left(\sum_{j \in A_{s}}\beta_{ij}\right)U_{c_{s}}\right)_{i \notin A_{s}}.
 \end{aligned}
\end{equation}
The inverse exists by \eqref{eq:grouped-coercivity}.
\begin{Thm}\label{thm:grouped-fixed}
Under the above assumptions \eqref{eq:grouped-coercivity}--\eqref{eq:grouped-resonance},
there exist \(\delta_{0}, \varepsilon_{0} > 0\) such that the following hold uniformly
for admissible \(\beta\) with \(\delta \leq \delta_{0}\) and \(0 < \varepsilon < \varepsilon_{0}\).
\begin{enumerate}
\item For \(y\) near \(x_{s}\), the solution \(\mathbf{Q}_{s}^{0}\) continues to a
radial solution \(\mathbf{Q}_{s}(\cdot\,; y, \beta)\) of \eqref{eq:N-autonomous}.
Its energy \(C_{s}(\cdot, \beta)\) has a nondegenerate critical point
\(\xi_{s}(\beta)\) near \(x_{s}\). For \(h > 1\),
\begin{equation}\label{eq:grouped-shift}
 \xi_{s}(\beta) - x_{s} = -\frac{1}{2} H_{s}^{-1}\sum_{i \notin A_{s}}
 \|R_{s, i}(\beta)\|_{2}^{2}\nabla P_{i}(x_{s}) + O(\delta^{3}).
\end{equation}
For \(h = 1\), \(\xi_{1} = x_{1}\).
\item Theorem~\ref{thm:N-separated} applies with \(m = h\), and
\(u_{\varepsilon, \beta}\) is positive in every component, with
\(y_{s, \varepsilon} = x_{s} + O(\delta^{2} + \varepsilon^{2})\).
For \(h > 1\),
\begin{equation}\label{eq:grouped-dominance}
 \min_{i \in A_{s}}Q_{s, i}(0\,; \xi_{s}(\beta), \beta)
 > \max_{j \notin A_{s}}Q_{s, j}(0\,; \xi_{s}(\beta), \beta).
\end{equation}
The same ordering holds for the components of
\(u_{\varepsilon, \beta}(y_{s, \varepsilon})\).
\end{enumerate}
\end{Thm}

\begin{proof}
For \(e = (1, \ldots, 1)^{T} \in \mathbb{R}^{n_{s}}\),
\[
 M_{B_{0}}(x_{s})[A_{s}, A_{s}] = a_{s} I - \kappa_{s}(ee^{T} - I)
 = c_{s} I + \kappa_{s}(n_{s} I - ee^{T}).
\]
On \(\spn\{e\}\) and \(e^{\perp}\) the linearized operators are respectively
\begin{equation}\label{eq:grouped-spectral-split}
 L_{c_{s}} = -\Delta + c_{s} - 3 U_{c_{s}}^{2}
 \quad\text{and}\quad
 L_{c_{s}} + n_{s} \kappa_{s},
\end{equation}
with multiplicities \(1\) and \(n_{s} - 1\). When \(n_{s} > 1\), the
second operator is invertible by \eqref{eq:grouped-resonance} since
\(-\nu_*c_{s}\) is the only negative eigenvalue of \(L_{c_{s}}\).
If \(A_{s}^{c} \neq \varnothing\) we have \(\mathcal{A}_{s} \geq \mu_{0} I\).
Thus \eqref{eq:scalar-spectrum} gives \eqref{eq:N-kernel} at
\(\mathbf{Q}_{s}^{0}\) and invertibility in the radial space.

Apply the implicit function theorem in the radial space, varying
the potential values and all entries above the diagonal of \(B\).
Lemmas~\ref{lem:fredholm} and~\ref{lem:localization} give
\eqref{eq:N-kernel} and uniform weighted estimates on smaller
neighborhoods. For the prescribed \(\beta\),
\[
 M_{B_{0} + \beta}(x) \geq (\mu_{0} - \| \beta\|_{\rm op})I
 \geq (\mu_{0} - 2 \delta)I \geq \tfrac{1}{2} \mu_{0} I
\]
if \(\delta_{0}\) is small. Thus Lemma~\ref{lem:small-negative-part}
applies to \(\mathbf{Q}_{s}\), since
\(\|\mathbf{Q}_{s}^-\|_{3} \leq \|\mathbf{Q}_{s} - \mathbf{Q}_{s}^{0}\|_{3} = o(1)\) as \((y, \beta) \rightarrow (x_{s}, 0)\).

At \(\beta = 0\) the equations on \(A_{s}\) decouple from the others.
By local radial uniqueness the other components vanish for all nearby \(y\).
Since \(\nabla P_{i}(x_{s}) = 0\) on \(A_{s}\), differentiating
\eqref{eq:N-energy-gradient} gives
\(\nabla_{y} C_{s}(x_{s}, 0) = 0\) and \(D_{y}^{2} C_{s}(x_{s}, 0) = H_{s}\).
The implicit function theorem yields \(\xi_{s}(\beta)\) in pairwise
disjoint neighborhoods of \(x_{s}\), with uniformly invertible Hessians.

For \(h = 1\) we have \(\xi_{1} = x_{1}\). Suppose \(h \geq 2\) and put
\(V = \partial_{t} \mathbf{Q}_{s}(\cdot\,; x_{s}, t\beta)|_{t = 0}\).
Differentiating \eqref{eq:N-autonomous} at fixed \(x_{s}\) gives
\[
 [-\Delta + M_{B_{0}}(x_{s}) - 3 \diag((\mathbf{Q}_{s}^{0})_{i}^{2})]V = \beta \mathbf{Q}_{s}^{0},
 \qquad (\beta \mathbf{Q}_{s}^{0})_{A_{s}} = 0.
\]
Radial invertibility and \eqref{eq:grouped-response} give
\(V_{A_{s}} = 0\) and \(V_{A_{s}^{c}} = R_{s}(\beta)\). Taylor's formula gives
\[
 \begin{aligned}
 Q_{s, i}(\cdot\,; x_{s}, \beta)
 &= U_{c_{s}} + O_{H^{1}_{\sigma}}(\delta^{2}) \quad (i \in A_{s}), \\
 (\mathbf{Q}_{s}(\cdot\,; x_{s}, \beta))_{A_{s}^{c}}
 &= R_{s}(\beta) + O_{H^{1}_{\sigma}}(\delta^{2}),
 \end{aligned}
\]
where \(H^{1}_{\sigma}\) is the weighted space in Proposition~\ref{prop:expansions}.
As \(\nabla P_{i}(x_{s}) = 0\) for \(i \in A_{s}\) and \(R_{s}(\beta) = O_{L^{2}}(\delta)\),
substitution in \eqref{eq:N-energy-gradient} yields
\[
 \nabla C_{s}(x_{s}, \beta)
 = \frac{1}{2} \sum_{i \notin A_{s}}\|R_{s, i}(\beta)\|_{2}^{2} \nabla P_{i}(x_{s}) + O(\delta^{3}).
\]
Writing \(\Delta_{s} = \xi_{s}(\beta) - x_{s}\), the critical equation becomes
\[
 0 = \nabla C_{s}(x_{s}, \beta) + H_{s} \Delta_{s} + O(\delta|\Delta_{s}| + |\Delta_{s}|^{2}).
\]
Since \(H_{s}\) is invertible and \(\Delta_{s} = o(1)\), we can absorb the
remainder to obtain \(|\Delta_{s}| \leq C\delta^{2}\). Substitution gives
\eqref{eq:grouped-shift}.

Apply Theorem~\ref{thm:N-separated} on the compact set of admissible
\(\beta\) with \(\delta \leq \delta_{0}\). By continuity in \(C^{0}\), for
\(\delta_{0}\) small the components indexed by \(A_{s}\) at \(X = 0\)
exceed \(U_{c_{s}}(0)/2\) and all others lie below this value.
This proves \eqref{eq:grouped-dominance} for \(h > 1\).
Uniform local convergence preserves the inequalities at \(y_{s, \varepsilon}\).
Thus each component is positive at some center and hence everywhere
by the strong maximum principle.
\end{proof}

The Hessian condition in \eqref{eq:grouped-data} locates the centers
by the implicit function theorem. To locate them by maximization
instead, retain the other hypotheses of Theorem~\ref{thm:grouped-fixed}
and replace the determinant condition by
\begin{equation}\label{eq:grouped-strict-maxima}
 P_{i}(y) < P_{i}(x_{s}) = a_{s}
 \quad (0 < |y - x_{s}| \leq r_{s}, \ i \in A_{s}), \qquad s = 1, \ldots, h.
\end{equation}
Choose the balls \(D_{s} = B_{r_{s}}(x_{s})\) small enough that their closures are
disjoint and the profiles are defined there. For \(a = (y_{1}, \ldots, y_{h})\)
and \(a_{0} = (x_{1}, \ldots, x_{h})\), set
\[
 E_{0}(a) = \sum_{s} C_{s}(y_{s}, 0), \qquad
 \mathcal{M}_{s}(\beta) = \operatorname*{arg\,max}_{y \in \overline{D}_{s}} C_{s}(y, \beta).
\]
\begin{Cor}\label{cor:grouped-strict-maxima}
Under these hypotheses with \eqref{eq:grouped-strict-maxima}, there are \(\delta_{0}, \varepsilon_{0} > 0\) such that
for admissible \(\beta\) with \(\delta \leq \delta_{0}\) and \(0 < \varepsilon < \varepsilon_{0}\)
the following hold uniformly.
\begin{enumerate}
\item System \eqref{eq:N-system} has a positive solution \eqref{eq:N-solution}
with \(m = h\), \(\|\phi_{\varepsilon, \beta}\|_{\varepsilon, B_{0} + \beta}
\leq C\varepsilon^{5/2}\) and decay \eqref{eq:N-decay}.
Its centers \(a_{\varepsilon, \beta}\) form an interior maximizer of the
reduced energy on \(\prod_{s}\overline{D}_{s}\), with
\begin{equation}\label{eq:grouped-max-deficit}
 0 \leq E_{0}(a_{0}) - E_{0}(a_{\varepsilon, \beta})
 \leq C(\delta^{2} + \varepsilon^{2}).
\end{equation}
For \(h > 1\), \eqref{eq:grouped-dominance} holds at \(y_{s, \varepsilon}\)
for both the profile and the solution.
\item For fixed \(\beta\), the sets \(\mathcal{M}_{s}(\beta)\) are nonempty,
compact and contained in \(D_{s}\), and
\begin{equation}\label{eq:grouped-max-distance}
 \dist\left(a_{\varepsilon, \beta}, \prod_{s}\mathcal{M}_{s}(\beta)\right)
 \longrightarrow 0\qquad(\varepsilon \to 0).
\end{equation}
Along any subsequence with \(y_{s, \varepsilon} \to z_{s}\),
\[
 u_{\varepsilon, \beta}(y_{s, \varepsilon} + \varepsilon\,\cdot)
 \longrightarrow \mathbf{Q}_{s}(\cdot\,; z_{s}, \beta)
 \quad\text{in } C^{2}_{\loc}(\mathbb{R}^{3})^{N}.
\]
\item If \(\delta_{\varepsilon} \to 0\) at any rate, then
\(y_{s, \varepsilon} \to x_{s}\) and the rescaled solutions converge
to \(\mathbf{Q}_{s}^{0}\) in \(C^{2}_{\loc}\).
\end{enumerate}
\end{Cor}

\begin{proof}
The splitting \eqref{eq:grouped-spectral-split} depends only on
\(P_{i}(x_{s})\), so the profiles still exist. Since the centers remain
separated throughout \(\overline{D} = \prod_{s}\overline{D}_{s}\), the proof
of \eqref{eq:N-reduced-energy} gives
\begin{equation}\label{eq:grouped-max-reduction}
 F_{\varepsilon}(a; \beta) = \varepsilon^{-3} \mathcal{F}_{\varepsilon}(a; B_{0} + \beta)
 = \sum_{s} C_{s}(y_{s}, \beta) + O_{C^{1}}(\varepsilon^{2}), \qquad \en{\phi_{a}} \leq C \varepsilon.
\end{equation}
At \(\beta = 0\), \(C_{s}(y, 0)\) depends only on \(P_{i}(y)\) for \(i \in A_{s}\).
As \(J_{y, B_{0}}'(\mathbf{Q}_{s}) = 0\), the derivative of \(C_{s}\)
with respect to each such value is \(\tfrac{1}{2}\int Q_{s, i}^{2}\).
This equals \(\tfrac{1}{2}\|U_{c_{s}}\|_{2}^{2}\) at \(x_{s}\) and stays above
some \(\theta_{s} > 0\) near \((a_{s}, \ldots, a_{s})\). Integration
along the segment from \((P_{i}(y))_{i \in A_{s}}\) to \((a_{s})_{i \in A_{s}}\) gives
\begin{equation}\label{eq:grouped-max-gap}
 C_{s}(x_{s}, 0) - C_{s}(y, 0) \geq \theta_{s} \sum_{i \in A_{s}}(a_{s} - P_{i}(y)) > 0
 \quad (y \in \overline{D}_{s} \setminus \{x_{s}\}).
\end{equation}
Also \(\partial_{\beta_{ij}} C_{s} = -\int Q_{s, i} Q_{s, j} = 0\) at \(\beta = 0\) for
every cross entry. Thus \(\|F_{\varepsilon} - E_{0}\|_{\infty} \leq C(\varepsilon^{2} + \delta^{2})\).
For a maximizer \(a_{\varepsilon, \beta}\), we obtain
\[
 0 \leq E_{0}(a_{0}) - E_{0}(a_{\varepsilon, \beta})
 \leq 2\|F_{\varepsilon} - E_{0}\|_{\infty} < E_{0}(a_{0}) - \max_{\partial D} E_{0}
\]
for small \(\delta, \varepsilon\). This gives \eqref{eq:grouped-max-deficit}
and an interior critical point. The same strict boundary inequality
holds for each \(C_{s}(\cdot, \beta)\). Comparing with any point of
\(\prod_{s} \mathcal{M}_{s}(\beta)\) in \eqref{eq:grouped-max-reduction} gives
\[
 \sum_{s}\bigl(\max_{\overline{D}_{s}} C_{s}(\cdot, \beta) - C_{s}(y_{s, \varepsilon}, \beta)\bigr)
 \leq C \varepsilon^{2}.
\]
For fixed \(\beta\), compactness gives \eqref{eq:grouped-max-distance}
since each limit point belongs to \(\prod_{s}\mathcal{M}_{s}(\beta)\).
For \(\delta_{\varepsilon} \to 0\), \eqref{eq:grouped-max-deficit}
and \eqref{eq:grouped-max-gap} give \(a_{\varepsilon, \beta} \to a_{0}\).

At an interior maximum the argument in the proof of
Theorem~\ref{thm:N-separated} gives vanishing of the multipliers,
nonnegativity, \eqref{eq:N-decay} and the local limits. For small radii and small \(\delta\),
the profiles at \(X = 0\) remain close to \(\mathbf{Q}_{s}^{0}(0)\).
Thus the argument at the end of the proof of
Theorem~\ref{thm:grouped-fixed} gives positivity and the stated ordering.
\end{proof}

\begin{Rem}\label{rem:grouped-scope}
For uniformity over a compact family of internal couplings with the
same groups, keep \(\kappa_{s}\) for \(n_{s} > 1\) away from the resonance
in \eqref{eq:grouped-resonance} and from zero, where the components
translate independently. If \(0 < n_{s}\kappa_{s} < \nu_*c_{s}\),
the second operator in \eqref{eq:grouped-spectral-split} still has a
negative eigenvalue. Thus the Morse index of \(J_{x_{s}, B_{0}}\) at
\(\mathbf{Q}_{s}^{0}\) on \(H^{1}(\mathbb{R}^{3})^{N}\) may exceed one.
W.~Long and Q.~Wang \cite[Proposition~2.1]{LongWang2015} use a sufficient
interval of internal couplings to establish nondegeneracy of their
synchronized states. Formula \eqref{eq:grouped-spectral-split} gives
the exact exceptional coupling when all couplings within each group are equal.

\end{Rem}

\subsection{Several peaks in each region}\label{sec:clusters}
For several peaks in \(D_{s}\) we must exclude collisions as well
as boundary maxima in the argument of
Corollary~\ref{cor:grouped-strict-maxima}. We allow several
maximizers of \(C_{s}\) in the interior.

Consider \eqref{eq:N-system} with \(B\) in a compact set \(K\) of
symmetric matrices with nonnegative entries and zero diagonal.
Suppose \(M_{B}(x) \geq \mu I_{N}\) uniformly for some \(\mu > 0\), and
\(P_{i} \in C_{b}^{1, 1}(\mathbb{R}^{3})\), i.e., \(P_{i}\) and \(\nabla P_{i}\) are bounded
and \(\nabla P_{i}\) is Lipschitz.
Let \(D_{s} = B_{r_{s}}(x_{s}^{0})\), \(1 \leq s \leq h\), have pairwise disjoint closures.
On a neighborhood of each \(\overline{D}_{s} \times K\) assume that
\eqref{eq:N-autonomous} has a \(C^{1}\) family of radial \(H^{1}\) solutions
\(\mathbf{Q}_{s}(\cdot\,; y, B)\), nonnegative, nonzero and satisfying \eqref{eq:N-kernel}
on \(\overline{D}_{s}\times K\). As before, \(C_{s}(y, B) = J_{y, B}(\mathbf{Q}_{s}(\cdot\,; y, B))\).
Denote its maximum on \(\overline{D}_{s}\) by \(C_{s}^{\max}(B)\)
and the set of maximizers by \(\mathcal{M}_{s}(B)\).
By \eqref{eq:N-energy-gradient}, \(\nabla_{y} C_{s}\) is uniformly Lipschitz.
Assume that for some \(g > 0\),
\begin{equation}\label{eq:cluster-boundary-gap}
 C_{s}^{\max}(B) - \max_{\partial D_{s}} C_{s}(\cdot, B) \geq g
     \qquad (1 \leq s \leq h, \ B \in K).
\end{equation}
Fix integers \(k_{s} \geq 1\), put \(k = \sum_{s} k_{s}\) and recall \(L = |\log\varepsilon|\).

\begin{Thm}\label{thm:cluster-boundary-gap}
Under these assumptions, uniformly for \(B \in K\) and all sufficiently
small \(\varepsilon\), \eqref{eq:N-system} has a nonnegative solution
\begin{equation}\label{eq:cluster-solution}
 u_{\varepsilon, B}(x) = \sum_{s = 1}^{h} \sum_{j = 1}^{k_{s}}
 \mathbf{Q}_{s}\left(\frac{x - y_{s, j, \varepsilon}}{\varepsilon}\,; y_{s, j, \varepsilon}, B\right)
 +\phi_{\varepsilon, B}(x),
 \qquad y_{s, j, \varepsilon} \in D_{s},
\end{equation}
such that
\begin{equation}\label{eq:cluster-main-bounds}
 \begin{gathered}
 \| \phi_{\varepsilon, B}\|_{\varepsilon, B} \leq C \varepsilon^{5/2}, \qquad
 |y_{s, j, \varepsilon} - y_{s, l, \varepsilon}| \geq c \varepsilon L \quad (j \neq l), \\
 \sum_{s, j} \bigl(C_{s}^{\max}(B) - C_{s}(y_{s, j, \varepsilon}, B) \bigr)
 \leq C \varepsilon^{2} L^{2}, \\
 \mathcal{E}_{\varepsilon, B}(u_{\varepsilon, B})
 = \varepsilon^{3} \sum_{s} k_{s} C_{s}^{\max}(B) + O(\varepsilon^{5} L^{2}).
 \end{gathered}
\end{equation}
Every component in an irreducible block on which some profile is
nonzero is positive. The Euclidean norm \(|u_{\varepsilon, B}|\) has exactly
\(k\) local maxima, all strict, one at each \(y_{s, j, \varepsilon} + o(\varepsilon)\).
For some \(\tau > 0\),
\begin{equation}\label{eq:cluster-decay}
 |u_{\varepsilon, B}(x)| + \varepsilon| \nabla u_{\varepsilon, B}(x)|
 \leq C \sum_{s, j} e^{-\tau|x - y_{s, j, \varepsilon}|/\varepsilon},
\end{equation}
and, for every fixed \(R > 0\),
\begin{equation}\label{eq:cluster-local-limit}
 \sup_{B \in K} \left\|
 u_{\varepsilon, B}(y_{s, j, \varepsilon} + \varepsilon \, \cdot ) - \mathbf{Q}_{s}(\cdot\,; y_{s, j, \varepsilon}, B) \right\|_{C^{2}(B_{R})^{N}}
 \longrightarrow 0.
\end{equation}
If \(B_{\varepsilon} \rightarrow B_{0} \in K\), then
\(\dist(y_{s, j, \varepsilon}, \mathcal{M}_{s}(B_{0})) \rightarrow 0\).
In particular, if \(\mathcal{M}_{s}(B_{0}) = \{\xi_{s}^{0}\}\), all \(k_{s}\) centers
converge to \(\xi_{s}^{0}\), with local limit \(\mathbf{Q}_{s}(\cdot\,; \xi_{s}^{0}, B_{0})\).

If \(\xi_{s}(B) \in D_{s}\) and \(\kappa > 0\) satisfy
\begin{equation}\label{eq:cluster-quadratic-max}
 C_{s}^{\max}(B) - C_{s}(y, B) \geq \kappa|y - \xi_{s}(B)|^{2}
 \quad (y \in \overline{D}_{s}, \ B \in K),
\end{equation}
then the centers in \(D_{s}\) satisfy
\begin{equation}\label{eq:cluster-log-scale}
 |y_{s, j, \varepsilon} - \xi_{s}(B)| \leq C \varepsilon L, \qquad
 c \varepsilon L \leq |y_{s, j, \varepsilon} - y_{s, l, \varepsilon}|
     \leq C \varepsilon L \quad (j \neq l).
\end{equation}
\end{Thm}

\subsection{Interaction estimates}
To rule out collisions by comparing energies, we first solve the
projected equation with a smaller separation than in
\eqref{eq:cluster-main-bounds}. Put \(R_{\varepsilon} = \sqrt{L}\) and
\begin{equation}\label{eq:cluster-configurations}
 \overline{\mathcal{D}}_{\varepsilon}
 = \left\{a = (y_{s, j}): y_{s, j} \in \overline{D}_{s}, \quad
 |y_{s, j} - y_{s, l}| \geq \varepsilon R_{\varepsilon}\ \text{if } j \ne l\right\}.
\end{equation}
Order the indices \(\alpha = (s, j)\), and write \(s(\alpha) = s\).
In pairs \(\alpha, \beta\) both indices refer to centers.
For \(a \in \overline{\mathcal{D}}_{\varepsilon}\), set
\[
 \mathbf{Q}_{\alpha}(X) = \mathbf{Q}_{s}(X\,; y_{\alpha}, B), \qquad
 w_{\alpha}(x) = \mathbf{Q}_{\alpha}\left(\frac{x - y_{\alpha}}{\varepsilon}\right).
\]
We use the norms and pairing in \eqref{eq:normalized-norms} with
\(B\) in place of \(\Lambda\), and write \(I_{\varepsilon, B} = \varepsilon^{-3}\mathcal{E}_{\varepsilon, B}\).
Define
\[
 W_{a} = \sum_{\alpha}w_{\alpha}, \qquad
 Z_{\alpha, l} = \varepsilon\partial_{x_{l}}w_{\alpha}, \qquad
 d_{\alpha\beta} = \frac{|y_{\alpha} - y_{\beta}|}{\varepsilon}.
\]
All distinct centers satisfy \(d_{\alpha \beta} \geq R_{\varepsilon}\) for small \(\varepsilon\).
The proof of Lemma~\ref{lem:localization} up to first derivatives
uses only \(C^{1}\) dependence, since
\[
 (-\Delta + M_{B}(y) - 3 \diag(Q_{s, i}^{2})) \partial_{y_{l}} \mathbf{Q}_{s}
 = -(\partial_{y_{l}} M_{B})\mathbf{Q}_{s} .
\]
Thus \(\mathbf{Q}_{s}, \partial_{y} \mathbf{Q}_{s}\) and their first spatial derivatives decay
exponentially, uniformly in the parameters. In particular,
\begin{equation}\label{eq:cluster-overlap-sup}
 \sup_{x}|w_{\alpha, i}(x)w_{\beta, i}(x)|
 \leq Ce^{-\sigma d_{\alpha \beta}} \qquad (\alpha \neq \beta).
\end{equation}
The same exponential bound, with a smaller \(\sigma\), holds for
normalized integrals of products from distinct centers, including
first derivatives in the scaled variables. Put
\begin{equation}\label{eq:cluster-interactions}
 I_{\alpha \beta} = \varepsilon^{-3} \int \sum_{i} w_{\alpha, i}^{3} w_{\beta, i},
 \qquad
 S(a, B) = \sum_{\alpha < \beta}(I_{\alpha \beta} + I_{\beta \alpha}).
\end{equation}
The bound \(S \leq Ce^{-\sigma R_{\varepsilon}}\) does not imply \(S = O(\varepsilon^{2})\), so
we estimate the effect of the correction relative to \(S\).

\begin{Lem}\label{lem:cluster-correction}
For \(a\) in \eqref{eq:cluster-configurations}, there is a unique small
correction \(\phi_{a}\) with \(3k\) multipliers \(c_{a} = (c_{\alpha, l})\) satisfying
\begin{equation}\label{eq:cluster-projected}
 I'_{\varepsilon, B}(W_{a} + \phi_{a})[\psi]
 = \sum_{\alpha, l} c_{\alpha, l} \ipz{Z_{\alpha, l}} \psi,
 \qquad \ipz{\phi_{a}}{Z_{\alpha, l}} = 0.
\end{equation}
For fixed \(\varepsilon\) the pair \((\phi_{a}, c_{a})\) is \(C^{1}\) in the centers on a
neighborhood of \(\overline{\mathcal{D}}_{\varepsilon}\).
With \(r_{a} = I'_{\varepsilon, B}(W_{a})\) and some \(\sigma > 0\),
\begin{equation}\label{eq:cluster-refined-residual}
 \dn{r_{a}}^{2} \leq C\varepsilon^{2} + Ce^{-\sigma R_{\varepsilon}} S(a, B), \qquad
 \en{\phi_{a}} + |c_{a}| \leq C \dn{r_{a}} = o(1).
\end{equation}
The first upper bound in \eqref{eq:cluster-refined-residual} also holds for \(\lp{R_{a}}{2}^{2}\), where \(R_{a}\)
is the density of \(r_{a}\).
\end{Lem}

\begin{proof}
Let \(G\) be the Gram matrix of \(Z_{\alpha, l}\) for \(\ipz \cdot \cdot\)
and \(B_{a} = I''_{\varepsilon, B}(W_{a})\). As in Theorem~\ref{thm:N-separated},
\[
 G_{\alpha l, \beta t} = \tfrac{1}{3} \delta_{\alpha \beta} \delta_{lt}
 \| \nabla \mathbf{Q}_{\alpha}\|_{2}^{2} + O(e^{-cR_{\varepsilon}}), \qquad
 \dn{B_{a}[Z_{\alpha, l}, \cdot]} \leq C(\varepsilon + e^{-cR_{\varepsilon}}).
\]
Indeed, differentiating the equation for \(w_{\alpha}\) gives
\(B_{a}[Z_{\alpha, l}, \cdot]\) with density
\[
 (M_{B}(x) - M_{B}(y_{\alpha}))Z_{\alpha, l}
 -3\diag(W_{a, i}^{2} - w_{\alpha, i}^{2})Z_{\alpha, l}.
\]
Compactness gives \(\|G^{-1}\| \leq C\).
To prove the projected inverse bound, suppose \(v\) is orthogonal to
the \(Z_{\alpha, l}\), \(\en v = 1\) and the projected image tends to zero.
Decompose any \(\psi\) with \(\en\psi = 1\) as
\[
 \psi = \psi_{0} + \sum_{\alpha, l} b_{\alpha, l} Z_{\alpha, l}, \qquad
 \ipz{\psi_{0}}{Z_{\alpha, l}} = 0, \qquad
 b = G^{-1}(\ipz{\psi}{Z_{\alpha, l}})_{\alpha, l}.
\]
Then \(\en{\psi_{0}} + |b| \leq C\). By symmetry and the estimate for
\(B_{a}[Z_{\alpha, l}, \cdot]\), we get \(\dn{B_{a}[v, \cdot]} = o(1)\).
As \(d_{\alpha\beta} \to \infty\) for \(\alpha \ne \beta\), each weak
limit of \(v(y_{\alpha} + \varepsilon\, \cdot)\) lies in the limiting
kernel in \eqref{eq:N-kernel} and is orthogonal to it.
Hence the rescaled functions tend to zero in \(L^{2}(B_{R})\) for fixed \(R\).
Outside the balls \(B_{\varepsilon R}(y_{\alpha})\) we have
\(|W_{a}|^{2} \leq Ce^{-cR}\), while \(\lp v2 \leq C\).
Testing against \(v\) and letting \(\varepsilon \to 0\) and then \(R \to \infty\),
we get the contradiction
\[
 1 = 3 \varepsilon^{-3} \int \sum_{i} W_{a, i}^{2} v_{i}^{2} + o(1) = o(1).
\]
By compactness of multiplication by \(W_{a}^{2}\) from \(H^{1}\) to its dual
for fixed \(\varepsilon\), the Fredholm alternative and the Gram bound give
a uniformly bounded inverse for
\[
 \mathcal{A}_{a}(v, c) = \left(B_{a}[v, \cdot]-
 \sum_{\alpha, l} c_{\alpha, l} \ipz{Z_{\alpha, l}}{\cdot},
      (\ipz v{Z_{\alpha, l}})_{\alpha, l} \right).
\]

The residual density is
\[
 R_{a} = \sum_{\alpha}(M_{B}(x) - M_{B}(y_{\alpha}))w_{\alpha} - \left(W_{a}^{3} - \sum_{\alpha} w_{\alpha}^{3} \right).
\]
The first sum has normalized \(L^{2}\) norm \(O(\varepsilon)\) since
\(|P_{i}(x) - P_{i}(y_{\alpha})| \leq C|x - y_{\alpha}|\) and \(\mathbf{Q}_{\alpha}\)
decays exponentially. Each mixed cubic monomial is bounded by
\(w_{\alpha, i}^{2}w_{\beta, i}\), with \(w_{\alpha, i}\) a largest factor
and \(w_{\beta, i}\) a factor from a different center.
Since \(w_{\alpha, i}^{4} w_{\beta, i}^{2}
= (w_{\alpha, i} w_{\beta, i}) w_{\alpha, i}^{3} w_{\beta, i}\), \eqref{eq:cluster-overlap-sup} gives
\begin{equation}\label{eq:cluster-cubic-overlap}
 \varepsilon^{-3} \int \left|W_{a}^{3} - \sum_{\alpha} w_{\alpha}^{3} \right|^{2}
 \leq C \varepsilon^{-3} \sum_{\alpha \neq \beta, i} \int w_{\alpha, i}^{4} w_{\beta, i}^{2}
 \leq Ce^{-\sigma R_{\varepsilon}} S .
\end{equation}
Since \(\dn{r_{a}} \leq C\lp{R_{a}}{2}\), this gives the first bound
in \eqref{eq:cluster-refined-residual}. The map
\[
 (\phi, c) \longmapsto \mathcal{A}_{a}^{-1}
 \big(-r_{a} + \ipz{3 W_{a} \phi^{2} + \phi^{3}}{\cdot}, 0 \big)
\]
is a contraction on a fixed small ball by \eqref{eq:nonlinear-bounds},
with Lipschitz constant at most \(1/2\) and value \(O(\dn{r_{a}}) = o(1)\)
at zero. This gives the second bound. For fixed \(\varepsilon\), the
implicit function theorem and uniqueness give the \(C^{1}\) extension.
\end{proof}

The following upper bound excludes centers that are too close
in a maximizing configuration.
\begin{Lem}\label{lem:cluster-energy-upper}
The normalized reduced energy
\(F_{\varepsilon}(a; B) = I_{\varepsilon, B}(W_{a} + \phi_{a})\) satisfies
\begin{equation}\label{eq:cluster-energy-upper}
 F_{\varepsilon}(a; B) \leq \sum_{\alpha} C_{s(\alpha)}(y_{\alpha}, B) - \frac{1}{4} S(a, B) + C \varepsilon^{2}.
\end{equation}
\end{Lem}

\begin{proof}
Radial symmetry and the Lipschitz bound on \(\nabla P_{i}\) give
\[
 I_{\varepsilon, B}(w_{\alpha}) - C_{s(\alpha)}(y_{\alpha}, B)
 = \tfrac{\varepsilon}{2} \sum_{i} \nabla P_{i}(y_{\alpha}) \cdot \int XQ_{\alpha, i}^{2} \dd X + O(\varepsilon^{2}) = O(\varepsilon^{2}).
\]
Testing the equation for each profile against the other and averaging
gives the quadratic cross term
\(\frac{1}{2}(I_{\alpha \beta} + I_{\beta \alpha}) + D_{\alpha \beta}\), where
\begin{equation}\label{eq:cluster-potential-cross}
 D_{\alpha \beta} = \varepsilon^{-3} \int \sum_{i}
 \left(P_{i}(x) - \frac{P_{i}(y_{\alpha}) + P_{i}(y_{\beta})}{2} \right)
 w_{\alpha, i}(x)w_{\beta, i}(x).
\end{equation}
Expansion of the quartic term consequently gives the exact identity
\begin{equation}\label{eq:cluster-uncorrected-energy}
 I_{\varepsilon, B}(W_{a})
 = \sum_{\alpha} I_{\varepsilon, B}(w_{\alpha}) - \frac{1}{2} S(a, B) + \sum_{\alpha < \beta} D_{\alpha \beta} - \mathcal{T}(a, B),
\end{equation}
where
\[
 \mathcal{T}(a, B) = \frac{1}{4 \varepsilon^{3}} \int \sum_{i}
 \left[W_{a, i}^{4} - \sum_{\alpha} w_{\alpha, i}^{4} - 4 \sum_{\alpha \neq \beta} w_{\alpha, i}^{3} w_{\beta, i} \right]
 \geq 0.
\]
In particular \(0 \leq \mathcal{T} \leq C_{k} S\), by bounding each remaining monomial
by the cube of its largest factor times a factor from another center.

For different regions \(D_{\alpha \beta} = O(e^{-c/\varepsilon})\).
For two centers in the same ball write
\[
 z = \frac{y_{\alpha} + y_{\beta}}{2}, \qquad
 H = \frac{y_{\beta} - y_{\alpha}}{2\varepsilon}, \qquad X = \frac{x - z}{\varepsilon}.
\]
Taylor expansion at the midpoint gives
\begin{equation}\label{eq:cluster-midpoint-taylor}
 P_{i}(z + \varepsilon X) - \frac{P_{i}(z - \varepsilon H) + P_{i}(z + \varepsilon H)}{2}
 = \varepsilon\nabla P_{i}(z)\cdot X + O\big(\varepsilon^{2}(|X|^{2} + |H|^{2})\big).
\end{equation}
In the linear term of \eqref{eq:cluster-midpoint-taylor}, subtract the even function
\(Q_{\alpha, i}(X + H)Q_{\alpha, i}(X - H)\) from the product of profiles.
Along the segment joining the centers the bound on
\(\partial_{y}\mathbf{Q}_{s}\) gives
\(|\mathbf{Q}_{\beta}(Z) - \mathbf{Q}_{\alpha}(Z)| \leq C\varepsilon|H|e^{-\sigma|Z|}\).
Together with the Taylor remainder this gives
\[
 |D_{\alpha \beta}| \leq C \varepsilon^{2} \int (|X| + |H|)^{2}
 e^{-\sigma(|X + H| + |X - H|)} \dd X \leq C \varepsilon^{2}
\]
since \(|X + H| + |X - H| \geq |X| + |H|\).
By Taylor's formula and \eqref{eq:cluster-refined-residual},
\[
 |F_{\varepsilon} - I_{\varepsilon, B}(W_{a})|
 \leq \dn{r_{a}} \en{\phi_{a}} + C \en{\phi_{a}}^{2}
 \leq C(\varepsilon^{2} + e^{-\sigma R_{\varepsilon}} S).
\]
Substituting in \eqref{eq:cluster-uncorrected-energy}, we obtain
\begin{equation}\label{eq:cluster-relative-energy}
 F_{\varepsilon}(a; B) = \sum_{\alpha} C_{s(\alpha)}(y_{\alpha}, B) - \tfrac{1}{2} S - \mathcal{T} + O(\varepsilon^{2} + e^{-\sigma R_{\varepsilon}} S),
\end{equation}
which gives \eqref{eq:cluster-energy-upper} since \(\mathcal{T} \geq 0\)
and the coefficient of \(S\) in the error tends to zero.
\end{proof}

A lower bound on the interaction requires a common positive
component of the two profiles.
\begin{Lem}\label{lem:cluster-interaction-lower}
If \(\alpha = (s, j)\) and \(\beta = (s, l)\) with \(j \ne l\), then
\begin{equation}\label{eq:cluster-interaction-lower}
 I_{\alpha \beta} \geq
 c \frac{e^{-A d_{\alpha \beta}}}{1 + d_{\alpha \beta}},
\end{equation}
with uniform \(A, c > 0\).
\end{Lem}
\begin{proof}
For fixed \(s, B\), the block estimate at the end of the proof of
Theorem~\ref{thm:N-separated} shows that
\(\|(\mathbf{Q}_{s}(\cdot\,; y, B))_{G}\|_{H^{1}}\) is either zero or bounded
away from zero on each irreducible block \(G\).
By continuity a block that is nonzero for one \(y\) is nonzero for every \(y \in \overline{D}_{s}\).
Two nonzero blocks would yield six independent translation derivatives in
the kernel, contrary to \eqref{eq:N-kernel}. On the unique nonzero
block \(G_{s}\), all components are positive by the strong maximum principle.
The equation and \(H^{1} \hookrightarrow L^{6}\) give continuity of \(\mathbf{Q}_{s}\)
in \(H^{2}\) and hence in \(C^{0}\). By compactness,
\begin{equation}\label{eq:cluster-active-core}
 \min_{1 \leq s \leq h}\min_{B \in K}\max_{i}\min_{y \in \overline{D}_{s}}
 Q_{s, i}(0\,; y, B) > 0.
\end{equation}
Consequently for each \(s, B\) some index \(i\) satisfies
\(Q_{s, i}(X\,; y, B) \geq a_{0}\) for all \(X \in B_{r_{0}}(0)\) and \(y \in \overline{D}_{s}\),
with uniform \(a_{0}, r_{0} > 0\). Choose \(A^{2} \geq \sup_{i, x} P_{i}(x)\).
As \((-\Delta + A^{2})Q_{s, i} \geq 0\), exterior comparison with
\(a_{0} r_{0} e^{-A(r - r_{0})}/r\) yields
\[
 Q_{s, i}(X\,; y, B) \geq c\frac{e^{-A|X|}}{1 + |X|}, \qquad
 I_{\alpha \beta} \geq a_{0}^{3} \int_{B_{r_{0}}(0)}
 Q_{\beta, i} \big(X + (y_{\alpha} - y_{\beta})/\varepsilon \big) \dd X .
\]
This proves \eqref{eq:cluster-interaction-lower}.
\end{proof}

\subsection{From maximizing configurations to peaks}
We show that the maximizing centers satisfy all the constraints in
\eqref{eq:cluster-configurations} strictly, then locate the maxima of \(|u|\).
\begin{proof}[Proof of Theorem~\ref{thm:cluster-boundary-gap}]
Choose \(p_{s} \in \mathcal{M}_{s}(B)\). By \eqref{eq:cluster-boundary-gap},
\(g \leq C \dist(p_{s}, \partial D_{s})\) and \(\nabla C_{s}(p_{s}, B) = 0\).
For each \(s\) fix vectors \(v_{s, j}\) with mutual distances
at least \(A_{0}\). Put \(\widetilde{y}_{s, j} = p_{s} + \varepsilon Lv_{s, j}\),
\(\widetilde{a} = (\widetilde{y}_{s, j})_{s, j}\).
For \(A_{0}\) large and \(\varepsilon\) small these centers are admissible and
\[
 S(\widetilde{a}, B) \leq Ce^{-cA_{0} L} \leq C \varepsilon^{2}, \qquad
 C_{s}^{\max}(B) - C_{s}(\widetilde{y}_{s, j}, B) \leq C \varepsilon^{2} L^{2}
\]
by exponential decay and the Lipschitz bound on \(\nabla C_{s}\).
Since \(\mathcal{T} \leq C_{k} S\), \eqref{eq:cluster-relative-energy} gives
\begin{equation}\label{eq:cluster-trial-energy}
 F_{\varepsilon}(\widetilde{a}; B) \geq \sum_{s} k_{s} C_{s}^{\max}(B) - C \varepsilon^{2} L^{2} .
\end{equation}
Let \(a = a_{\varepsilon, B}\) maximize \(F_{\varepsilon}\) on the compact set
\eqref{eq:cluster-configurations}. By \eqref{eq:cluster-energy-upper} we have
\begin{equation}\label{eq:cluster-energy-deficits}
 \sum_{\alpha} \bigl(C_{s(\alpha)}^{\max}(B) - C_{s(\alpha)}(y_{\alpha}, B) \bigr) + \frac{1}{4} S(a_{\varepsilon, B}, B) \leq C \varepsilon^{2} L^{2}.
\end{equation}
By \eqref{eq:cluster-boundary-gap} no center can lie on \(\partial D_{s}\).
For two centers in the same ball, \(I_{\alpha\beta} \leq S \leq C\varepsilon^{2} L^{2}\).
Taking logarithms in \eqref{eq:cluster-interaction-lower} gives
\[
 A d_{\alpha \beta} + \log(1 + d_{\alpha \beta})
  \geq 2 L - 2 \log L - C, \qquad
 A d_{\alpha \beta} \geq 2 L - 3 \log L - C ,
\]
where the last bound follows by considering \(d_{\alpha \beta} \leq 2 L/A\)
and its complement. In particular \(d_{\alpha\beta} > \sqrt{L}\)
for small \(\varepsilon\), so \(a\) is an interior maximum.
Since \(e^{-\sigma R_{\varepsilon}}L^{2} = o(1)\), \eqref{eq:cluster-refined-residual}
at this \(a\) gives
\begin{equation}\label{eq:cluster-final-correction}
 \dn{r_{a}} + \lp{R_{a}}{2} + \en{\phi_{a}} + |c_{a}| \leq C\varepsilon.
\end{equation}

For \(\partial = \partial_{y_{\beta, t}}\), \eqref{eq:cluster-projected}
and \eqref{eq:cluster-final-correction} give
\[
 \ipz{Z_{\alpha, l}}{\partial\phi_{a}}
 =-\ipz{\partial Z_{\alpha, l}}{\phi_{a}} = O(1)
 \quad\text{since}\quad \lp{\partial Z_{\alpha, l}}{2} = O(\varepsilon^{-1}).
\]
As \(\partial W_{a} = -\varepsilon^{-1}Z_{\beta, t} + O(1)\)
in the normalized norm, stationarity gives
\[
 0 = \partial F_{\varepsilon} = \sum_{\alpha, l}c_{\alpha, l}
 \big(-\varepsilon^{-1}G_{\alpha l, \beta t} + O(1)\big).
\]
Since \(\|G^{-1}\| \leq C\), all multipliers vanish. Thus
\(u = W_{a} + \phi_{a}\) solves \eqref{eq:N-system}. The energy comparison
\eqref{eq:cluster-energy-deficits}, the separation estimate above
and \eqref{eq:cluster-final-correction} give \eqref{eq:cluster-main-bounds}.

As \(W_{a} \geq 0\), \(\varepsilon^{-1}\|u^-\|_{3} \leq C \en{\phi_{a}} = O(\varepsilon)\).
Lemma~\ref{lem:small-negative-part} gives \(u \geq 0\).
From \(-\varepsilon^{2} \Delta \phi_{a} + M_{B}(x) \phi_{a} = -R_{a} + u^{3} - W_{a}^{3}\) we get
\[
 \|\phi_{a}\|_{\infty} \leq C\|\phi_{a}(\varepsilon\,\cdot)\|_{H^{2}}
 \leq C\big(\lp{R_{a}}{2} + \en{\phi_{a}} + \en{\phi_{a}}^{3}\big) \leq C\varepsilon.
\]
For fixed \(R > 0\),
\[
 \|R_{a}(y_{\alpha} + \varepsilon \, \cdot )\|_{C^{1}(B_{R + 1})}
 \leq C_{R}(\varepsilon + e^{-cR_{\varepsilon}}) = o(1)
\]
by the formula for \(R_{a}\) and exponential decay of the other profiles.
Thus the \(H^{2}\) bound above and interior Schauder estimates give
\eqref{eq:cluster-local-limit} as in the proof of Theorem~\ref{thm:uniform}.

By \eqref{eq:cluster-active-core} and \eqref{eq:cluster-local-limit},
\(u\) is nonzero on each \(G_{s}\), hence positive there by the strong
maximum principle. In particular \(|u| > 0\).
Outside the balls \(B_{R\varepsilon}(y_{\alpha})\),
\(|u| \leq Ce^{-\sigma R} + C\varepsilon\). For large \(R\) and small
\(\varepsilon\), the inequality \(|u|\Delta |u| \geq u \cdot \Delta u\) gives
\[
 -\varepsilon^{2} \Delta|u| + \tfrac{\mu}{2}|u| \leq (|u|^{2} - \tfrac{\mu}{2})|u| \leq 0 .
\]
For \(0 < \tau < \sqrt{\mu/2}\) and \(r = |x - y_{\alpha}| > 0\),
\[
 (-\varepsilon^{2}\Delta + \tfrac{\mu}{2})e^{-\tau r/\varepsilon}
 = \left(\tfrac{\mu}{2} - \tau^{2} + \frac{2\tau\varepsilon}{r}\right)e^{-\tau r/\varepsilon}.
\]
Comparison with \(C\sum_{\alpha} e^{-\tau|x - y_{\alpha}|/\varepsilon}\)
and the interior gradient estimate on balls of radius \(\varepsilon\) give
\eqref{eq:cluster-decay}.

For each profile \(\mathbf{Q} = \mathbf{Q}_{\alpha}\), Lemma~\ref{lem:positive-autonomous-common-center}
on its nonzero block gives \(Q_{i}'(r) < 0\) for \(r > 0\) and \(Q_{i}''(0) < 0\)
on that block. Thus \(|\mathbf{Q}|^{2}\) decreases strictly in \(r\), with
\(D^{2}|\mathbf{Q}|^{2}(0) = 2(\mathbf{Q}(0) \cdot \mathbf{Q}''(0))I_{3} < 0\).
Compactness in \(C^{2}_{\loc}\) and \eqref{eq:cluster-local-limit} give,
for \(v(X) = |u(y_{\alpha} + \varepsilon X)|^{2}\), some \(r > 0\) and fixed large \(R\),
\[
 D^{2}v \leq -cI_{3}\quad (|X| \leq r), \qquad
 X \cdot \nabla v \leq -c_{R} \quad (r \leq |X| \leq R).
\]
The first inequality and the inward gradient on \(\partial B_{r}\) give
a unique maximum in \(B_{r}\), at \(X = o(1)\) since \(\nabla v(0) = o(1)\).
The second excludes critical points on the annulus. Outside the balls
\(B_{R\varepsilon}(y_{\alpha})\), \(\varepsilon^{2}\Delta(|u|^{2}/2) \geq (\mu-|u|^{2})|u|^{2} > 0\)
excludes any further maxima.

For \(B_{\varepsilon} \rightarrow B_{0}\), continuity and \eqref{eq:cluster-energy-deficits}
put each limit point of \(y_{s, j, \varepsilon}\) in \(\mathcal{M}_{s}(B_{0})\).
Finally \eqref{eq:cluster-quadratic-max} gives
\(\kappa|y_{s, j, \varepsilon} - \xi_{s}(B)|^{2} \leq C \varepsilon^{2} L^{2}\),
which proves \eqref{eq:cluster-log-scale}.
\end{proof}

\subsection{The limiting positions at nondegenerate maxima}
\label{sec:cluster-sharp}
To refine \eqref{eq:cluster-log-scale}, we compare the decrease of
\(C_{s}\) away from \(\xi_{s}\) with the interaction of the closest
centers, allowing \(B = B_{\varepsilon} \in K\).
Assume \eqref{eq:cluster-quadratic-max}, write \(\xi_{s} = \xi_{s}(B)\) and suppose
\begin{equation}\label{eq:cluster-quad-remainder}
 C_{s}(\xi_{s}, B) - C_{s}(\xi_{s} + v, B) = \tfrac{1}{2} v^{T} K_{s} v + o(|v|^{2}),
 \qquad cI_{3} \leq K_{s} = K_{s}(B) \leq CI_{3}
\end{equation}
uniformly as \(v \to 0\). For \(k_{s} \geq 2\) define the scaled
minimum distance \(d_{s}\) and the least quadratic cost \(\ell_{s}\)
for points at least one unit apart by
\[
 d_{s} = \min_{j \neq l}|y_{s, j, \varepsilon} - y_{s, l, \varepsilon}|/\varepsilon, \qquad
 \ell_{s} = \min_{\substack{z_{j} \in \mathbb{R}^{3}\\|z_{j} - z_{l}| \geq 1\ (j \neq l)}}
    \tfrac{1}{2} \sum_{j = 1}^{k_{s}} z_{j}^{T} K_{s} z_{j} .
\]
For \(k_{s} = 1\) set \(\ell_{s} = 0\).

If \(f_{s}(d)\) measures the interaction at scaled distance \(d\), we
choose \(b_{s}\) so that \(f_{s}(b_{s})\) balances the increase in
\(\varepsilon^{2}\ell_{s} b_{s}^{2}\) when \(b_{s}\) increases by one.
\begin{Lem}\label{lem:cluster-distance-comparison}
For each \(s\) with \(k_{s} \geq 2\), suppose there are a function \(f_{s} > 0\)
and a number \(b_{s}\), possibly depending on \(\varepsilon\), with
\begin{equation}\label{eq:cluster-distance-hyp}
 \begin{gathered}
 cL \leq b_{s} \leq CL, \qquad
 c \varepsilon^{2} L \leq f_{s}(b_{s}) \leq C \varepsilon^{2} L, \\
 c f_{s}(d_{\alpha \beta}) \leq I_{\alpha \beta} \leq C f_{s}(d_{\alpha \beta}),
 \qquad f_{s}(d + t) \leq Ce^{-ct} f_{s}(d) \quad (t \geq 0).
 \end{gathered}
\end{equation}
The second line is required for distinct centers
\(y_{\alpha}, y_{\beta}\) in \(D_{s}\) with
\(|y_{\alpha} - \xi_{s}|,|y_{\beta} - \xi_{s}| \leq C_{0} \varepsilon L\)
and for distances \(d_{\alpha \beta}, d, d + t \in [c_{0} L, C_{0} L]\),
for any fixed \(0 < c_{0} < C_{0}\), with constants allowed to depend on them.
When \(k_{s} = 1\), use the convention \(d_{s} = b_{s} = L\).

If \(a = a_{\varepsilon, B}\) maximizes \(F_{\varepsilon}\)
on \eqref{eq:cluster-configurations}, then \(d_{s} = b_{s} + o(L)\)
for \(k_{s} \geq 2\). Every joint limit of the positions
\((y_{s, j, \varepsilon} - \xi_{s})/(\varepsilon b_{s})\) and \(K_{s}\) gives a minimizing
configuration for \(\ell_{s}\) with the limiting matrix. If the remainder
in \eqref{eq:cluster-quad-remainder} is uniformly \(O(|v|^{3})\), then
\begin{equation}\label{eq:cluster-distance-result}
 \begin{aligned}
 d_{s}&= b_{s} + O(1) \qquad (k_{s} \geq 2), \\
 \sum_{s} k_{s} C_{s}^{\max}(B) - F_{\varepsilon}(a; B)
  &= \varepsilon^{2} \sum_{s} \ell_{s} b_{s}^{2} + O(\varepsilon^{2} L).
 \end{aligned}
\end{equation}
\end{Lem}

\begin{proof}
Coercivity gives minimizers for \(\ell_{s}\). For \(k_{s} \geq 2\)
the separation constraint and comparison with equally spaced
points on a line give \(c \leq \ell_{s} \leq C\).
Place test centers at \(\xi_{s} + \varepsilon b_{s} z_{j}\) for such
a bounded minimizer, taking \(z_{1} = 0\) if \(k_{s} = 1\).
They are admissible since \(\xi_{s}\) stays uniformly away from
\(\partial D_{s}\) and \(d_{\alpha\beta} \geq b_{s}\) within \(D_{s}\). Thus
\[
 I_{\alpha\beta} \leq C e^{-c(d_{\alpha\beta} - b_{s})}f_{s}(b_{s})
 \leq C\varepsilon^{2}L
\]
by \eqref{eq:cluster-distance-hyp}. Interactions between different
balls are \(O(e^{-c/\varepsilon})\), so \(S \leq C\varepsilon^{2}L\)
at the test centers. For the maximizing centers in \(D_{s}\)
put \(v_{j} = (y_{s, j, \varepsilon} - \xi_{s})/\varepsilon\) and
\[
 \mathcal{B}_{\varepsilon} = \varepsilon^{-2} \left(\sum_{s} k_{s} C_{s}^{\max}(B) - F_{\varepsilon}(a; B) \right),
 \qquad E_{s} = \tfrac{1}{2} \sum_{j} v_{j}^{T} K_{s} v_{j} .
\]
Use \eqref{eq:cluster-energy-upper} at the maximum and
\eqref{eq:cluster-relative-energy} with \(\mathcal{T} \leq C_{k} S\)
at the test centers. By maximality,
\begin{equation}\label{eq:cluster-comparison}
 \sum_{s} E_{s} + \frac{S(a, B)}{4 \varepsilon^{2}} - E_{\varepsilon}
 \leq \mathcal{B}_{\varepsilon} \leq \sum_{s} \ell_{s} b_{s}^{2} + E_{\varepsilon},
\end{equation}
where \(E_{\varepsilon} \geq 0\) bounds the errors at both configurations.
By \eqref{eq:cluster-log-scale} and \eqref{eq:cluster-quad-remainder}
we may take \(E_{\varepsilon} = O(L) + o(L^{2})\), or
\(E_{\varepsilon} = O(L + \varepsilon L^{3}) = O(L)\) for cubic remainders.

By \eqref{eq:cluster-log-scale}, \(cL \leq d_{s} \leq CL\) for
\(k_{s} \geq 2\). Since the points \(v_{j}/d_{s}\) have pairwise
distances at least one, \(E_{s} \geq \ell_{s}d_{s}^{2}\).
Put \(t_{s} = d_{s} - b_{s}\). For \(t_{s} < 0\), a closest pair contributes to \(S\) at least
\(cf_{s}(d_{s}) \geq ce^{-ct_{s}}f_{s}(b_{s}) \geq c\varepsilon^{2} L e^{-ct_{s}}\)
by \eqref{eq:cluster-distance-hyp}. Thus \eqref{eq:cluster-comparison} gives
\begin{equation}\label{eq:cluster-distance-balance}
 \sum_{s : k_{s} \geq 2}
 \ell_{s}\frac{d_{s} + b_{s}}{L}t_{s}
 + c \sum_{s : t_{s} < 0} e^{-ct_{s}}
 \leq \frac{2 E_{\varepsilon}}{L} .
\end{equation}
Each coefficient of \(t_{s}\) lies between two positive constants.
For \(t_{s} < 0\), the exponential term dominates the linear loss since
\(ce^{-ct_{s}} - C|t_{s}| \geq |t_{s}| - C'\). Hence
\[
 \sum_{s}|t_{s}| \leq C\left(1 + \frac{E_{\varepsilon}}{L}\right)
 = o(L),
\]
with an \(O(1)\) bound in the cubic case. By \eqref{eq:cluster-comparison},
\[
 0 \leq \sum_{s}(E_{s} - \ell_{s} d_{s}^{2}) + \frac{S(a, B)}{4 \varepsilon^{2}}
 \leq 2 E_{\varepsilon} + \sum_{s} \ell_{s}(b_{s}^{2} - d_{s}^{2}) = o(L^{2}).
\]
Hence \(E_{s}/b_{s}^{2} = \ell_{s} + o(1)\), \(S = o(\varepsilon^{2} L^{2})\)
and \(\mathcal{B}_{\varepsilon} = \sum_{s}\ell_{s} b_{s}^{2} + o(L^{2})\),
with error \(O(L)\) in the last identity for cubic remainders.
Evaluating each quadratic form at a bounded minimizer of the
other gives continuity of \(\ell_{s}\) in \(K_{s}\).
Since \(d_{s}/b_{s} \to 1\), every limiting configuration is admissible
and attains the minimum.
\end{proof}

We verify \eqref{eq:cluster-distance-hyp} first for a fixed matrix
\(B\). Assume that \(C_{s}(\cdot, B)\) has a unique maximum
\(\xi_{s}\) on \(\overline{D}_{s}\), is twice differentiable there, and
\(K_{s} = -D_{y}^{2} C_{s}(\xi_{s}, B) > 0\). Then \eqref{eq:cluster-quadratic-max}
holds by Taylor's formula near \(\xi_{s}\) and compactness elsewhere.
For the unique nonzero block \(G_{s}\) in the proof of
Lemma~\ref{lem:cluster-interaction-lower}, set
\[
 \nu_{s} = \sqrt{\lambda_{\min}(M_{B}(\xi_{s})[G_{s}, G_{s}])}, \qquad
 z_{s, j, \varepsilon} = \frac{y_{s, j, \varepsilon} - \xi_{s}}{\varepsilon L}.
\]
Let
\begin{equation}\label{eq:cluster-packing-min}
 D_* = \min_{\substack{z_{s, j} \in \mathbb{R}^{3}\\
  |z_{s, j} - z_{s, l}| \geq 2/\nu_{s}\ (j \neq l)}}
  \frac{1}{2} \sum_{s = 1}^{h} \sum_{j = 1}^{k_{s}} z_{s, j}^{T} K_{s} z_{s, j}.
\end{equation}
The distance constraints only compare centers in the same ball \(D_{s}\).

\begin{Thm}\label{thm:cluster-packing}
For fixed \(B\) under the preceding hypotheses, the configurations
\((z_{s, j, \varepsilon})\) of all maximizers in Theorem~\ref{thm:cluster-boundary-gap}
are bounded and every limit point minimizes \eqref{eq:cluster-packing-min}.
Moreover,
\begin{equation}\label{eq:cluster-sharp-deficit}
 \frac{\sum_{s} k_{s} C_{s}(\xi_{s}, B) - \varepsilon^{-3} \mathcal{E}_{\varepsilon, B}
     (u_{\varepsilon, B})}{\varepsilon^{2} L^{2}} \longrightarrow D_* .
\end{equation}
For each \(s\) with \(k_{s} \geq 2\),
\begin{equation}\label{eq:cluster-sharp-distance}
 \frac{\min_{j \neq l}|y_{s, j, \varepsilon} - y_{s, l, \varepsilon}|}
  {\varepsilon| \log \varepsilon|} \longrightarrow \frac{2}{\nu_{s}}.
\end{equation}
If \(k_{s} = 2\), each limiting pair is \(\{\pm e/\nu_{s}\}\) with \(e\) a unit
eigenvector for the smallest eigenvalue of \(K_{s}\).

If the Taylor remainders in \eqref{eq:cluster-quad-remainder} are
\(O(|v|^{3})\), as for \(P_{i} \in C_{b}^{3}\), then
\begin{equation}\label{eq:cluster-second-distance}
 \begin{aligned}
 \frac{\nu_{s}}{2 \varepsilon} \min_{j \neq l}|y_{s, j, \varepsilon} - y_{s, l, \varepsilon}|
 &= L - \log L + O(1) \qquad (k_{s} \geq 2), \\
 \sum_{s} k_{s} C_{s}^{\max}(B) - \varepsilon^{-3} \mathcal{E}_{\varepsilon, B}(u_{\varepsilon, B})
 &= \varepsilon^{2} \big[D_*(L - \log L)^{2} + O(L) \big].
 \end{aligned}
\end{equation}
All position and distance conclusions hold also for the local maxima
of \(|u_{\varepsilon, B}|\) corresponding to these centers.
\end{Thm}

\begin{proof}
For \(y\) near \(\xi_{s}\) put \(\mathbf{Q} = \mathbf{Q}_{s}(\cdot\,; y, B)\) and
\(\nu(y)^{2} = \lambda_{\min}(M_{B}(y)[G_{s}, G_{s}])\).
By the Perron--Frobenius theorem applied to \(tI - M_{B}(y)[G_{s}, G_{s}]\)
for large \(t\), there is a unique positive unit eigenvector \(e(y)\) for \(\nu(y)^{2}\)
of the restricted matrix. It depends continuously on \(y\).
Thus \(v = e(y) \cdot \mathbf{Q}_{G_{s}}\) satisfies
\[
 c|\mathbf{Q}| \leq v \leq |\mathbf{Q}|, \qquad
 (-\Delta + \nu(y)^{2})v = F, \qquad F = \sum_{i \in G_{s}} e_{i}(y)Q_{i}^{3} .
\]
Choose \(\sigma_{0}\) so that \(\nu(y)/3 < \sigma_{0} < \nu(y)\) on a small
closed neighborhood of \(\xi_{s}\). Since \(0 \leq F \leq |\mathbf{Q}|^{2} v\) and \(\mathbf{Q}\)
decays uniformly, exterior comparison gives \(v \leq Ce^{-\sigma_{0}|X|}\).
For \(r = |X|\), solving the equation for \(rv\) gives
\[
 \nu(y)rv(r) = e^{-\nu(y)r} \int_{0}^{r} t \sinh(\nu(y)t)F(t) \dd t + \sinh(\nu(y)r) \int_{r}^{\infty} te^{-\nu(y)t} F(t) \dd t .
\]
For \(r \geq 1\), positivity and compactness bound the first integral
from below by its contribution on \([0, 1]\), uniformly positive.
Since \(F(t) \leq Ce^{-3\sigma_{0}t}\) and \(3\sigma_{0} - \nu(y) \geq c > 0\),
this integral is at most \(C\int_{0}^{\infty} te^{-ct}\dd t\), while
the second term is \(O((1 + r)e^{-3\sigma_{0}r})\).
Using positivity also on \(B_{1}\), we obtain
\begin{equation}\label{eq:cluster-precise-tail}
 c \frac{e^{-\nu(y)r}}{1 + r} \leq |\mathbf{Q}(X)| \leq C \frac{e^{-\nu(y)r}}{1 + r}.
\end{equation}
In particular the exponential decay rate at \(\xi_{s}\) is \(\nu_{s}\).

For two centers in \(D_{s}\) as in Lemma~\ref{lem:cluster-distance-comparison},
write \(Z = (y_{\beta} - y_{\alpha})/\varepsilon\) and \(d = |Z|\).
The components of \(\mathbf{Q}_{\alpha}\) indexed by \(G_{s}\)
have a common positive lower bound on \(B_{1}\).
By \eqref{eq:cluster-precise-tail},
\[
 I_{\alpha\beta} \geq c\int_{B_{1}} |\mathbf{Q}_{\beta}(X - Z)|\,\dd X
 \geq c\frac{e^{-\nu(y_{\beta})d}}{1 + d}.
\]
Conversely, since \((1 + d) \leq (1 + |X|)(1 + |X - Z|)\), we have
\[
 (1 + d)e^{\nu(y_{\beta})d} I_{\alpha \beta}
 \leq C \int_{\mathbb{R}^{3}}(1 + |X|)e^{-(3 \sigma_{0} - \nu(y_{\beta}))|X|} \dd X \leq C .
\]
By the Rayleigh principle,
\(| \nu(y_{\beta}) - \nu_{s}|d \leq C \varepsilon L^{2} = o(1)\), so
\begin{equation}\label{eq:cluster-tail-matching}
 c \frac{e^{-\nu_{s} d}}{1 + d} \leq I_{\alpha \beta}
     \leq C \frac{e^{-\nu_{s} d}}{1 + d}.
\end{equation}
Hence \eqref{eq:cluster-distance-hyp} holds with
\[
 f_{s}(d) = e^{-\nu_{s} d}/(1 + d), \qquad
 b_{s} = 2(L - \log L)/\nu_{s} \quad (k_{s} \geq 2).
\]
Indeed \((1 + b_{s})f_{s}(b_{s}) = \varepsilon^{2} L^{2}\).
For \(k_{s} \geq 2\), \(b_{s}/L \to 2/\nu_{s}\), and scaling the unit separation
problem by \(2/\nu_{s}\) gives \(D_* = \sum_{s}4\ell_{s}/\nu_{s}^{2}\).
A single center contributes zero to the minimum and its scaled
position tends to zero. Lemma~\ref{lem:cluster-distance-comparison}
therefore gives \eqref{eq:cluster-packing-min}--\eqref{eq:cluster-sharp-distance},
and \eqref{eq:cluster-second-distance} for cubic remainders. If
\(P_{i} \in C_{b}^{3}\), \eqref{eq:N-kernel} gives an invertible radial
linearization. The implicit function theorem then gives \(C^{3}\)
dependence on \(y\), as required for the cubic bound.

For a minimizer in \eqref{eq:cluster-packing-min}, fix \(s\) and
write \(z_{j} = z_{s, j}\) and
\(\bar{z} = k_{s}^{-1} \sum_{j} z_{j}\). Since
\[
 \sum_{j} z_{j}^{T} K_{s} z_{j}
 = \sum_{j} (z_{j} - \bar{z})^{T} K_{s}(z_{j} - \bar{z}) + k_{s} \bar{z}^{T} K_{s} \bar{z} ,
\]
translation invariance of the distances implies \(\bar{z} = 0\).
For \(k_{s} = 2\) the distance must equal \(2/\nu_{s}\), since otherwise
a dilation towards zero lowers the cost. Thus
\(z_{1} = -z_{2} = e/\nu_{s}\) with \(|e| = 1\), and the contribution
of the pair is \(e^{T} K_{s} e/\nu_{s}^{2}\). The Rayleigh principle gives
the asserted direction. Replacing centers by the corresponding
maxima changes the scaled positions by \(o(1/L)\).
\end{proof}

For an isotropic maximum, the minimization also determines the shape
of a cluster of three or four peaks. More generally, let
\(\rho_{s} = \lambda_{\min}(K_{s})\) and suppose its eigenspace has dimension at
least \(k_{s} - 1\), with \(2 \leq k_{s} \leq 4\). Since the barycenter vanishes,
\[
 \sum_{j} |z_{j}|^{2} = k_{s}^{-1} \sum_{j < l}|z_{j} - z_{l}|^{2}
     \geq 2(k_{s} - 1)/\nu_{s}^{2} .
\]
A regular simplex of side \(2/\nu_{s}\) in the least eigenspace attains
equality and gives quadratic cost \(\rho_{s}(k_{s} - 1)/\nu_{s}^{2}\). Equality
forces all the pairwise distances to be \(2/\nu_{s}\) and all the points
to belong to that eigenspace. Thus the limiting configurations for three and four
peaks are an equilateral triangle and a regular tetrahedron,
respectively.

\subsection{Several peaks for weakly coupled groups of components}
As couplings tend to zero, entries of \(e(y)\) may vanish, so
the lower bound \(e(y) \cdot \mathbf{Q}_{G_{s}} \geq c|\mathbf{Q}|\)
in the proof of \eqref{eq:cluster-precise-tail} may fail to be uniform.
For existence it suffices to verify \eqref{eq:cluster-boundary-gap}
for the profiles continued from \eqref{eq:grouped-seeds}.
\begin{Cor}\label{cor:grouped-clusters}
Under the hypotheses of Corollary~\ref{cor:grouped-strict-maxima},
fix integers \(k_{s} \geq 1\). Theorem~\ref{thm:cluster-boundary-gap}
applies to \(B = B_{0} + \beta\) uniformly for small admissible \(\beta\) and
small \(\varepsilon > 0\). The solution is positive in all components.
For \(h > 1\), \eqref{eq:grouped-dominance} holds for both the profile
and the solution at every center \(y_{s, j, \varepsilon}\) in \(D_{s}\).
If \(\delta_{\varepsilon} \to 0\) at any rate, all these centers converge
to \(x_{s}\) with local limit \(\mathbf{Q}_{s}^{0}\). More precisely,
\begin{equation}\label{eq:grouped-cluster-flat}
 \sum_{i \in A_{s}} \big(P_{i}(x_{s}) - P_{i}(y_{s, j, \varepsilon}) \big)
  \leq C \big(\delta^{2} + \varepsilon^{2}| \log \varepsilon|^{2} \big).
\end{equation}

Alternatively, under Theorem~\ref{thm:grouped-fixed}, suppose
\begin{equation}\label{eq:grouped-cluster-hessians}
 \sum_{i \in A_{s}} D^{2} P_{i}(x_{s}) \quad\text{is negative definite}
 \qquad (s = 1, \ldots, h).
\end{equation}
The same existence, positivity and dominance conclusions hold.
In sufficiently small balls each \(C_{s}(\cdot, \beta)\) has a unique
maximum \(\xi_{s}(\beta)\) satisfying \eqref{eq:grouped-shift} for \(h > 1\).
Estimates \eqref{eq:cluster-quadratic-max} and \eqref{eq:cluster-log-scale}
are uniform in small \(\beta\).
\end{Cor}
\begin{proof}
In the first case, \eqref{eq:grouped-max-gap} and
\(\|C_{s}(\cdot, \beta) - C_{s}(\cdot, 0)\|_{\infty} \leq C \delta^{2}\)
from Corollary~\ref{cor:grouped-strict-maxima} give the boundary gap
for small \(\delta_{0}\). By Theorem~\ref{thm:cluster-boundary-gap},
at each \(y = y_{s, j, \varepsilon}\),
\[
 \begin{aligned}
 \theta_{s} \sum_{i \in A_{s}}(P_{i}(x_{s}) - P_{i}(y))
 &\leq C_{s}(x_{s}, 0) - C_{s}(y, 0)\\
 &\leq C_{s}^{\max}(\beta) - C_{s}(y, \beta) + C \delta^{2}
 \leq C(\varepsilon^{2} L^{2} + \delta^{2}).
 \end{aligned}
\]
This gives \eqref{eq:grouped-cluster-flat} and the assertion for
\(\delta_{\varepsilon} \rightarrow 0\). In the second case \(D_{y}^{2} C_{s}(x_{s}, 0) = H_{s} < 0\),
so that \(D_{y}^{2} C_{s} \leq - 2 c I_{3}\) after reducing the balls and \(\delta_{0}\).
Thus at the critical point in Theorem~\ref{thm:grouped-fixed},
\[
 C_{s}(\xi_{s}(\beta), \beta) - C_{s}(y, \beta) \geq c|y - \xi_{s}(\beta)|^{2} ,
\]
and Theorem~\ref{thm:cluster-boundary-gap} applies again.
In either case \(Q_{s, i}(0\,; y, \beta)\) stays close to \(U_{c_{s}}(0)\)
for \(i \in A_{s}\) and to zero otherwise. Hence \eqref{eq:cluster-local-limit}
gives the ordering and positivity at each group's own centers.
The strong maximum principle yields positivity everywhere.
\end{proof}

\begin{Rem}\label{rem:cluster-scope}
In the three-component case, Long and Wang
\cite[Theorem~1.3]{LongWang2015} use \(k\) and \(m\) peaks in the two groups.
In Corollary~\ref{cor:grouped-clusters} we prescribe the number of peaks in each \(D_{s}\) and choose
\(\delta\) and \(\varepsilon\) independently. For fixed \(\beta\),
if \(i \notin A_{s}\) belongs to an irreducible block meeting \(A_{s}\),
the \(i\)-th component of every local limit in \(D_{s}\) is positive.
When \(C_{s}\) has several maximizers we only conclude that the
centers approach the set of maximizers.
\end{Rem}

\begin{proof}[Proof of Theorem~\ref{thm:cluster-main}]
Take \(A_{1} = \{1, 2\}\), \(A_{2} = \{3\}\), \(\kappa_{1} = \lambda_{1}\),
so \(c_{s} = m_{s}\) and \(\delta = \gamma\).
Conditions \eqref{eq:grouped-coercivity} and \eqref{eq:grouped-resonance}
follow from \eqref{eq:block}, \(P_{3} \geq p_*\) and \eqref{eq:lambda1}.
By hypothesis and \eqref{eq:hessians}, \(H_{s} < 0\). The second part of
Corollary~\ref{cor:grouped-clusters} and Theorem~\ref{thm:cluster-boundary-gap}
give \eqref{eq:cluster-main-solution}--\eqref{eq:cluster-main-decay}
and the peak count. By \eqref{eq:cluster-log-scale} and uniform continuity in
\(C^{2}_{\loc}\), we may replace \(y_{s, j}\) by \(\xi_{s}(\lambda)\)
in the profile in \eqref{eq:cluster-local-limit}. The strict inequalities in
\eqref{eq:dominance} therefore hold at the corresponding maxima.
The fixed-coupling assertions follow from Theorem~\ref{thm:cluster-packing}.
Proposition~\ref{prop:critical} gives
\(|y_{s, j} - x_{s}| \leq C(\varepsilon L + \gamma^{2})\).
As \(\gamma \to 0\) the local limits are therefore the profiles in \eqref{eq:base}.
\end{proof}

\subsection{The peak distance when the couplings vary}\label{sec:transition}
For \eqref{eq:system}, the lower bound in \eqref{eq:cluster-tail-matching}
may deteriorate as \(\gamma \to 0\). We now estimate the coefficients
of the exponentials as well as their decay rates.
Fix \(s\) with \(k_{s} \geq 2\), and write
\[
 A = A_{s}, \quad a = \sqrt{m_{s}}, \quad b = \omega_{s}, \quad
 \xi = \xi_{s}(\lambda), \quad \tau = \tau_{s}(\lambda).
\]
Order the components by \(A, A^{c}\), so that
\[
 M_{y} = M_{\Lambda}(y) =
 \begin{pmatrix}M_{A}(y)&-E\\-E^{T}&M_{A^{c}}(y)\end{pmatrix},
 \qquad E_{ij} \geq 0, \quad \sum_{i, j} E_{ij} = \gamma .
\]
The diagonal blocks are \(M_{A}(y) = M_{y}[A, A]\) and
\(M_{A^{c}}(y) = M_{y}[A^{c}, A^{c}]\). At \(x_{s}\) they have simple lowest eigenvalues \(a^{2}, b^{2}\)
with positive unit eigenvectors \(v_{A}, v_{A^{c}}\), respectively.
At zero coupling between the two groups, the profile vanishes on \(A^{c}\).
If \(b < a\), the lowest eigenvector of \(M_{y}\) for \(y\) near \(x_{s}\)
is then supported in \(A^{c}\). Its projection on \(A\) has size
of order \(\gamma\) for small \(\gamma > 0\), giving the factor \(\gamma^{2}\)
in the following interaction estimate. Put
\begin{equation}\label{eq:two-tail-function}
 f_{s}(d) = \frac{1}{1 + d}
 \begin{cases}
 e^{-\tau d},&a \leq b, \\
 e^{-ad} + \gamma^{2} e^{-\tau d},&b < a,
 \end{cases}
\end{equation}
where \(\tau\) is computed from the full matrix even at \(\gamma = 0\).

\begin{Lem}\label{lem:two-tail}
Fix \(0 < c_{0} < C_{0}\). For two centers \(y_{\alpha}, y_{\beta}\) in \(D_{s}\)
assume
\[
 \max\{|y_{\alpha} - \xi|,|y_{\beta} - \xi|\} \leq C_{0} \varepsilon L, \qquad
 c_{0} L \leq d = d_{\alpha \beta} \leq C_{0} L .
\]
For the profiles of Theorem~\ref{thm:cluster-main} we have
\begin{equation}\label{eq:two-tail-estimate}
 c f_{s}(d) \leq I_{\alpha \beta} \leq C f_{s}(d).
\end{equation}
The constants are uniform for small \(\varepsilon\) and
\(\lambda_{2}, \lambda_{3} \geq 0\) with \(0 \leq \gamma \leq \gamma_{0}\).
\end{Lem}

\begin{proof}
For \(y = y_{\alpha}, y_{\beta}\) put \(\tau_{y} = \sqrt{\lambda_{\min}(M_{y})}\).
By \eqref{eq:xi-small}, uniform positivity and the Rayleigh principle,
\begin{equation}\label{eq:two-rate-errors}
 \begin{gathered}
 |y - x_{s}| \leq C(\gamma^{2} + \varepsilon L), \qquad
 | \tau_{y} - \tau| \leq C \varepsilon L, \qquad
 | \tau_{y} - \min(a, b)| \leq C(\gamma + \varepsilon L), \\
 | \tau_{y} - \tau|d \leq C \varepsilon L^{2} = o(1).
 \end{gathered}
\end{equation}
At each center compare the componentwise cubes
\[
 F_{y}(X) = \big([Q_{s, i}(X\,; y, \Lambda)]^{3}\big)_{i = 1}^{3}, \qquad
 F_{y}^{0}(X) = \big([Q_{s, i}(X\,; y, \Lambda^{0})]^{3}\big)_{i = 1}^{3}.
\]
Choose
\[
 \frac{\min(a, b)}{3} < \sigma < \min(a, b), \qquad
 \max\{\sigma, a/3\} < \sigma_{A} < a .
\]
Reducing \(\gamma_{0}\) and then \(\varepsilon_{0}\), we have \(3 \sigma - \tau_{y} \geq c > 0\).
We claim that
\begin{equation}\label{eq:two-source}
 |F_{y}^{0}(X)| \leq Ce^{-3 \sigma_{A}|X|}, \qquad
 |F_{y}(X) - F_{y}^{0}(X)| \leq C \gamma^{2} e^{-3 \sigma|X|}.
\end{equation}
For \(0 \leq t \leq 1\), let
\(\mathbf{Q}(X\,; t) = \mathbf{Q}_{s}(X\,; y, (\lambda_{1}, t\lambda))\).
Write \(\mathcal{L}_{t}\) for the linearization at \(\mathbf{Q}(\cdot\,; t)\).
With
\(B' = \partial_{t} B_{(\lambda_{1}, t\lambda)}\) and dots denoting
\(t\)-derivatives at fixed \(X\), we obtain
\[
 \mathcal{L}_{t} \dot{\mathbf{Q}} = B'\mathbf{Q}, \qquad
 \mathcal{L}_{t} \ddot{\mathbf{Q}} = 2 B'\dot{\mathbf{Q}} + 6 \mathbf{Q}(\dot{\mathbf{Q}})^{2}, \qquad
 \|B'\| \leq C \gamma .
\]
Radial continuation gives \(\|\partial_{t}^{j}\mathbf{Q}\|_{H^{1}} \leq C\gamma^{j}\)
for \(j = 1, 2\) and \(\|\mathbf{Q}\|_{H^{1}} \leq C\). In the equations for
\(\mathbf{Q}\) and its derivatives, the matrix potential \(V\)
satisfies \(V - \sigma^{2} I \geq cI\) outside a fixed ball by uniform
decay and \(\sigma < \min(a, b)\). At \(t = 0\) we may use \(\sigma_{A}\) on \(A\).
For \(-\Delta u + Vu = f\) the weighted test in Lemma~\ref{lem:localization}
and the equation for \(e^{\sigma\rho}u\) give
\[
 \|e^{\sigma \rho} u\|_{H^{2}}
 \leq C \big(\|u\|_{H^{1}} + \|e^{\sigma \rho} f\|_{2} \big).
\]
Applying this successively to \(\mathbf{Q}, \dot{\mathbf{Q}}, \ddot{\mathbf{Q}}\) and using
\(\|e^{\sigma \rho} \mathbf{Q}(\dot{\mathbf{Q}})^{2}\|_{2} \leq
\|e^{\sigma \rho} \mathbf{Q}\|_{6}\| \dot{\mathbf{Q}}\|_{6}^{2}\), we obtain
\[
 |\mathbf{Q}_{s}(X\,; y, \Lambda^{0})| \leq Ce^{-\sigma_{A}|X|}, \qquad
 |\partial_{t}^{j} \mathbf{Q}(X\,; t)| \leq C\gamma^{j} e^{-\sigma|X|}\quad(j=0,1,2,\ \gamma^{0} = 1).
\]
At \(t = 0\), \(\mathbf{Q}_{A^{c}}(\cdot\,; 0) = 0\) and
\(\dot{\mathbf{Q}}_{A}(\cdot\,; 0) = 0\) by
\eqref{eq:profile-parity}. Hence
\[
 \partial_{t}(\mathbf{Q}^{3})|_{t = 0} = 0, \qquad
 | \partial_{t}^{2}(\mathbf{Q}^{3})| = |6 \mathbf{Q}(\dot{\mathbf{Q}})^{2} + 3 \mathbf{Q}^{2} \ddot{\mathbf{Q}}|
 \leq C \gamma^{2} e^{-3 \sigma|X|}.
\]
Taylor's formula gives \eqref{eq:two-source}.

For \(z \neq 0\) the Green matrix of \(-\Delta + M_{y}\) is
\[
 \mathcal{G}_{y}(z) = \frac{e^{-|z| \sqrt{M_{y}}}}{4 \pi|z|}
 = \int_{0}^{\infty} \frac{e^{-|z|^{2}/(4 t)}}{(4 \pi t)^{3/2}} e^{-tM_{y}} \, \dd t .
\]
The first identity follows by diagonalization and the second from
the scalar heat kernel. For large \(c\), \(cI - M_{y}\) has nonnegative
entries. Hence so do \(e^{-tM_{y}} = e^{-ct}e^{t(cI - M_{y})}\) and \(\mathcal{G}_{y}\).
With \(Z = (y_{\beta} - y_{\alpha})/\varepsilon\), substitute
\(\mathbf{Q}_{\beta} = \mathcal{G}_{y_{\beta}}*F_{y_{\beta}}\) from
\eqref{eq:autonomous} in \eqref{eq:cluster-interactions} and set
\(x = y_{\alpha} + \varepsilon X\). This gives
\begin{equation}\label{eq:two-source-integral}
 I_{\alpha \beta} = \iint F_{y_{\alpha}}(X)^{T}
 \mathcal{G}_{y_{\beta}}(X - Z - Y)F_{y_{\beta}}(Y) \, \dd X \dd Y .
\end{equation}
For \(v > 0\) and \(h - v \geq c > 0\), we use
\begin{equation}\label{eq:double-convolution}
 \iint e^{-h(|X| + |Y|)}
 \frac{e^{-v|X - Z - Y|}}{|X - Z - Y|} \, \dd X \dd Y
 \leq C \frac{e^{-vd}}{1 + d}.
\end{equation}
Indeed, with \(r = |X - Z - Y|\) and \(l = |X| + |Y|\), we have
\(1 + d \leq (1 + r)(1 + l)\). Thus
\[
 (1 + d)e^{vd} e^{-hl} \frac{e^{-vr}}{r}
 \leq (1 + l)e^{-cl}(1 + r^{-1}).
\]
On \(r < 1\) we use \((1 + l)e^{-cl} \leq Ce^{-c|Y|/2}\) and
\(\int_{r < 1}r^{-1}\dd X = 2\pi\) for every \(Y, Z\). On \(r \geq 1\) the
right hand side is at most \(2(1 + l)e^{-cl}\).

\emph{Lower bounds from the components in \(A\).}
Write \(M = M_{y_{\beta}}\), let \(\Pi\) project orthogonally onto the
coordinates in \(A\), and choose a unit eigenvector \(w\) of \(M\) for
\(\tau_{y_{\beta}}^{2}\). By continuity from \(\mathbf{Q}_{s}^{0}\), the entries
of both sources in \(A\) are uniformly positive on \(B_{1}\).
Since \(r \leq d + 2\) on \(B_{1}\times B_{1}\), retaining the diagonal terms
on \(A\) in \eqref{eq:two-source-integral} yields
\begin{equation}\label{eq:trace-lower}
 I_{\alpha \beta} \geq \frac{c}{1 + d}
 \operatorname{tr}(\Pi e^{-(d + 2) \sqrt{M}} \Pi)
 \geq \frac{c| \Pi w|^{2}}{1 + d} e^{-\tau d}.
\end{equation}
Indeed, in an orthonormal eigenbasis containing \(w\), with
\(Mw_{j} = \rho_{j}^{2}w_{j}\) and \(\rho_{j} > 0\),
\[
 \sum_{i \in A}(e^{-r\sqrt{M}})_{ii} = \sum_{j} e^{-r\rho_{j}}|\Pi w_{j}|^{2}
 \geq \sum_{j} e^{-(d + 2)\rho_{j}}|\Pi w_{j}|^{2} .
\]
The term for \(w\) gives the last bound
by \eqref{eq:two-rate-errors}.

For \(\gamma L \leq 1\) we also need a lower bound independent
of \(|\Pi w|\). Extending \(v_{A}\) by zero, we have
\(v_{A}^{T} Mv_{A} = a^{2} + O(\gamma^{2} + \varepsilon L)\).
Jensen's inequality for \(x \mapsto e^{-(d + 2) \sqrt{x}}\) gives
\begin{equation}\label{eq:active-trace}
 \operatorname{tr}(\Pi e^{-(d + 2) \sqrt{M}} \Pi)
 \geq v_{A}^{T} e^{-(d + 2) \sqrt{M}} v_{A}
 \geq e^{-(d + 2) \sqrt{v_{A}^{T} Mv_{A}}} \geq c e^{-ad},
\end{equation}
since \((\gamma^{2} + \varepsilon L)d \leq C(L^{-1} + \varepsilon L^{2})\).

\emph{Case \(a \leq b\).} If \(a < b\), the spectral gap at zero coupling
gives \(|\Pi w| \geq c\), so \eqref{eq:trace-lower} applies.
If \(a = b\) and \(\gamma L \leq 1\), use \eqref{eq:active-trace} since
\(|\tau - a|d \leq C\) by \eqref{eq:two-rate-errors}.

Suppose \(a = b\) and \(\gamma L > 1\). Positivity of \(v_{A}, v_{A^{c}}\)
on their blocks gives \(v_{A}^{T}Ev_{A^{c}} \geq c_{1}\gamma\).
Bounding the quadratic form at \(w\) from below and testing
on \((v_{A}, v_{A^{c}})/\sqrt{2}\) gives, with \(\eta = \gamma^{2} + \varepsilon L\),
\[
 a^{2} - C \eta - 2 \gamma| \Pi w| \leq w^{T} Mw
 = \tau_{y_{\beta}}^{2} \leq a^{2} - c_{1} \gamma + C \eta .
\]
Since \(\eta/\gamma \leq \gamma_{0} + \varepsilon L^{2}\), we have
\(| \Pi w| \geq c_{1}/4\) for small \(\gamma_{0}, \varepsilon\). This proves the
lower bound by \eqref{eq:trace-lower}. For all \(a \leq b\) the upper
bound follows from \eqref{eq:two-source}--\eqref{eq:double-convolution}
with \(h = 3 \sigma\), \(v = \tau_{y_{\beta}}\), since
\(\| \mathcal{G}_{y_{\beta}}(z)\| \leq e^{-\tau_{y_{\beta}}|z|}/(4 \pi|z|)\).

\emph{Case \(b < a\).} The lowest eigenvalue stays simple.
Choose \(w \geq 0\). Its entries on \(A^{c}\) are bounded below by a positive
constant, by continuity from \(v_{A^{c}}\). The block equation reads
\begin{equation}\label{eq:slow-projection}
 (M_{A}(y_{\beta}) - \tau_{y_{\beta}}^{2} I)w_{A} = Ew_{A^{c}},
 \qquad c \gamma \leq |w_{A}| \leq C \gamma .
\end{equation}
Indeed, the matrix on the left and its inverse are uniformly bounded,
and \(c \gamma \leq |Ew_{A^{c}}| \leq C \gamma\) since \(E \geq 0\) and
\(\sum E_{ij} = \gamma\). Since \(|\Pi w|^{2} = |w_{A}|^{2}\),
\eqref{eq:trace-lower} now gives
\(I_{\alpha\beta} \geq c\gamma^{2} e^{-\tau d}/(1 + d)\).
For \(\gamma L \leq 1\) we also have the lower bound
\(ce^{-ad}/(1 + d)\) by \eqref{eq:active-trace}. For
\(\gamma L > 1\), \(a - \tau \geq c > 0\) and
\[
 e^{-ad} \leq e^{-cc_{0} L} e^{-\tau d} \leq C \gamma^{2} e^{-\tau d}.
\]

For the upper bound set \(D_{y} = F_{y} - F_{y}^{0}\). By \eqref{eq:two-source} and
\eqref{eq:double-convolution}, terms in \eqref{eq:two-source-integral}
containing either difference are \(O(\gamma^{2}e^{-\tau d}/(1 + d))\).
Both remaining sources are supported in \(A\), so we estimate
\[
 \Pi \mathcal{G}_{y_{\beta}}(z) \Pi
 = \frac{1}{4 \pi|z|} \sum_{j} e^{-\rho_{j}|z|}
       (\Pi w_{j})(\Pi w_{j})^{T} .
\]
Order the eigenvalues of \(M\) and of \(M_{\Lambda^{0}}(x_{s})\) increasingly,
with multiplicities. If the \(j\)-th unperturbed eigenvalue is below \(a^{2}\),
then \(M_{A}(y_{\beta}) - \rho_{j}^{2} I \geq cI\). The block equation in
\eqref{eq:slow-projection} with \(w_{j}, \rho_{j}^{2}\) in place of
\(w, \tau_{y_{\beta}}^{2}\) gives \(| \Pi w_{j}| \leq C \gamma\).
For every other index the Rayleigh principle gives
\(\rho_{j} \geq v := a - C(\gamma + \varepsilon L) > 0\). Consequently
\begin{equation}\label{eq:projected-green}
 \| \Pi \mathcal{G}_{y_{\beta}}(z) \Pi\|
 \leq \frac{C}{|z|} \big(\gamma^{2} e^{-\tau_{y_{\beta}}|z|} + e^{-v|z|} \big).
\end{equation}
Applying \eqref{eq:double-convolution} with \(h = 3 \sigma_{A}\) gives
\[
 I_{\alpha \beta} \leq \frac{C}{1 + d}
             \big(\gamma^{2} e^{-\tau d} + e^{-vd} \big).
\]
For \(\gamma L \leq 1\), \((a - v)d \leq C\) and \(e^{-vd} \leq C e^{-ad}\).
For \(\gamma L > 1\), we choose \(\gamma_{0}\) so that \(v - \tau \geq c > 0\).
Then \(e^{-vd} \leq Ce^{-\tau d} L^{-2} \leq C \gamma^{2} e^{-\tau d}\).
This proves \eqref{eq:two-tail-estimate}.
\end{proof}

\begin{proof}[Proof of Theorem~\ref{thm:transition}]
To meet \eqref{eq:cluster-distance-hyp}, choose \(b_{s}\) so that the
largest term in the numerator of \eqref{eq:two-tail-function} is
\(e^{-2T} = \varepsilon^{2} L^{2}\). Thus
\begin{equation}\label{eq:comparison-length}
 b_{s} =
 \begin{cases}
 2 T/\tau,&a \leq b, \\
 2 \max\{T/a, (T + \log \gamma)/\tau\},&b < a ,
 \end{cases}
\end{equation}
where \(\log 0 = -\infty\). In either case \(cL \leq b_{s} \leq CL\).
For \(b < a\) we have \(\max\{e^{-ab_{s}}, \gamma^{2}e^{-\tau b_{s}}\} = e^{-2T}\),
and for \(a \leq b\) we have \(e^{-\tau b_{s}} = e^{-2T}\). Hence
\[
 c \varepsilon^{2} L \leq f_{s}(b_{s}) \leq C \varepsilon^{2} L, \qquad
 f_{s}(d + t) \leq e^{-ct} f_{s}(d) \quad (t \geq 0).
\]
Strict concavity and the uniform \(C^{3}\) bounds on the energies give
\eqref{eq:cluster-quad-remainder} with a uniform cubic remainder.
By Lemma~\ref{lem:two-tail}, \eqref{eq:cluster-distance-hyp} holds in
every ball containing at least two centers. Applying
Lemma~\ref{lem:cluster-distance-comparison} to all the balls together gives
\(d_{s} = b_{s} + O(1)\) for each minimum scaled center distance.
Each maximum differs from its center by \(o(\varepsilon)\) uniformly by
Theorem~\ref{thm:cluster-boundary-gap}, so that
\(|d_{s, \varepsilon}/\varepsilon - d_{s}| = o(1)\). This proves \eqref{eq:uniform-distance}.

If \(\gamma = \varepsilon^{\alpha}\) with \(\alpha > 0\), then
\(\log \gamma = -\alpha L\) and \(\tau = \min(a, b) + O(\varepsilon^{\alpha})\).
Dividing \eqref{eq:comparison-length} by \(2 L\) gives
\eqref{eq:power-distance}.
\end{proof}

For \(b < a\), evaluate the two exponentials in \eqref{eq:two-tail-function}
at \(D_{0} = 2T/a\), the comparison distance at zero coupling.
With \(\alpha_* = 1 - b/a\), if \(\gamma L \to 0\) then \((\tau - b)T = o(1)\) and
\begin{equation}\label{eq:tail-ratio}
 \frac{\gamma^{2} e^{-\tau D_{0}}}{e^{-a D_{0}}}
 = \left(\frac{\gamma}{(\varepsilon L)^{\alpha_*}} \right)^{2}
    e^{-2(\tau - b)T/a}.
\end{equation}
In particular, for \(\gamma = \varepsilon^{\alpha_*}\) the ratio is
\(L^{-2 \alpha_*}(1 + o(1))\). The two terms have the same order
for \(\gamma\) between positive constant multiples of \((\varepsilon L)^{\alpha_*}\).
In this range \eqref{eq:uniform-distance} determines the distance
up to an error of order \(\varepsilon\).

For \(\gamma = \varepsilon^{\alpha}\) with \(\alpha > 0\) and \(k_{s} \geq 2\), put
\(r_{s}(\alpha) = \max\{1/\sqrt{m_{s}}, (1 - \alpha)/\omega_{s}\}\).
Since \(b_{s}/L \rightarrow 2r_{s}(\alpha)\) and
\(-D_{y}^{2} C_{s}(\xi_{s}(\lambda), \lambda) \rightarrow - H_{s}\) by \eqref{eq:hessians},
Lemma~\ref{lem:cluster-distance-comparison} shows that every
limit of the configuration \(((y_{s, j} - \xi_{s}(\lambda))/(\varepsilon L))_{j = 1}^{k_{s}}\)
minimizes
\[
 \frac{1}{2} \sum_{j = 1}^{k_{s}} z_{j}^{T}(-H_{s})z_{j}
 \quad\text{subject to}\quad |z_{j} - z_{l}| \geq 2 r_{s}(\alpha) \quad (j \neq l).
\]
For \(k_{s} = 2\) the limiting pair is \(\{\pm r_{s}(\alpha)e\}\), where \(e\) is a
unit eigenvector for the least eigenvalue of \(-H_{s}\).
We center the configuration at \(\xi_{s}(\lambda)\) since the displacements
in \eqref{eq:shift-one} and \eqref{eq:shift-two} can be larger than \(\varepsilon L\).

\subsection{The distance between two peaks}\label{sec:distance-term}
To determine the term of order \(\varepsilon\) in the distance, we
compute the leading coefficients in Lemma~\ref{lem:two-tail}.
Fix \(s\) with \(k_{s} \geq 2\), set \(D = b_{s}\) from \eqref{eq:comparison-length},
and keep the notation of Section~\ref{sec:transition}, including
the cubic source \(F_{y}\). With the potentials and \(\lambda_{1}\) fixed,
all estimates are uniform for small nonnegative \(\lambda_{2}, \lambda_{3}\).
Put
\[
 \begin{aligned}
 M_{\xi}&= M_{\Lambda}(\xi),&\qquad
 m&= \int_{\mathbb{R}^{3}}e^{\tau X_{1}}F_{\xi}(X)\dd X, \\
 K_{\lambda}&= -D_{y}^{2} C_{s}(\xi, \lambda),&
 \kappa_{\lambda}&= \lambda_{\min}(K_{\lambda}).
 \end{aligned}
\]
The moment \(m\) is finite by \eqref{eq:two-source}. For \(b < a\)
let \(w_{\xi}\) be the nonnegative unit eigenvector for the simple
eigenvalue \(\tau^{2}\). For \(a \leq b\) we retain the matrix
exponential since the lowest two eigenvalues coincide when
\(a = b\) and \(\gamma = 0\). Put
\begin{equation}\label{eq:weights}
 4 \pi H =
 \begin{cases}
 (w_{\xi}^{T} m)^{2},& b < a, \\
 m^{T} e^{-D(\sqrt{M_{\xi}} - \tau I)} m,&a \leq b .
 \end{cases}
\end{equation}
Put \(K = -D_{y}^{2} C_{s}(x_{s}, 0)\) and \(\kappa = \lambda_{\min}(K)\).
We use \(J(a)\) and \(\zeta_{s}\) from Section~\ref{sec:introduction}
also when \(a = b\), since their definitions do not require \(b < a\).
For \(b < a\) use \(\mathcal{C}_{a}, \mathcal{C}_{b}\) from \eqref{eq:moment-constants}.
Define
\begin{equation}\label{eq:distance-potential}
 W_{\varepsilon}(t) = \frac{1}{\varepsilon^{2} D^{2}}
 \begin{cases}
 \mathcal{C}_{a} e^{-a(D + t)} + H e^{-\tau(D + t)},&b < a, \\
 H e^{-\tau(D + t)},&a \leq b .
 \end{cases}
\end{equation}

\begin{Lem}\label{lem:precise-interaction}
Under the hypotheses of Lemma~\ref{lem:two-tail}, for \(d = D + t\) with
\(t\) bounded, we have uniformly
\begin{equation}\label{eq:exact-interaction}
 \frac{I_{\alpha \beta}}{\varepsilon^{2} D} = W_{\varepsilon}(t) + o(1).
\end{equation}
For \(b < a\), as \(\gamma \rightarrow 0\),
\begin{equation}\label{eq:slow-weight}
 H = \mathcal{C}_{b} \zeta_{s}^{2} + o(\gamma^{2}).
\end{equation}
In both cases \(c \leq W_{\varepsilon}(0) \leq C\).
\end{Lem}

\begin{proof}
\emph{The scalar integral.}
We expand \eqref{eq:two-source-integral} in an orthonormal eigenbasis
of \(M_{y_{\beta}}\). Each term involves the following scalar convolution.
For radial scalar functions \(f_{1}, f_{2}\) satisfying
\(|f_{i}(X)| \leq C e^{-h|X|}\), write
\(J_{v}(f) = \int e^{vX_{1}}f(X)\dd X\). If \(v\) ranges in a compact
subinterval of \((0, h)\) and \(|Z| = d \rightarrow \infty\), then
\begin{equation}\label{eq:moment-limit}
 d e^{vd} \iint f_{1}(X) \frac{e^{-v|X - Z - Y|}}{|X - Z - Y|} f_{2}(Y) \, \dd X \dd Y
 = J_{v}(f_{1})J_{v}(f_{2}) + o(1).
\end{equation}
Indeed, put \(g = f_{1}*f_{2}\). For \(\sup v < h' < h\) the triangle inequality
gives \(|g(X)| \leq C_{h'} e^{-h'|X|}\). Since \(f_{2}\) is even, the double
integral is the convolution of \(g\) with \(e^{-v|X|}/|X|\) at \(Z\).
By radial symmetry and integration over the unit sphere,
\[
 \int_{\mathbb{S}^{2}} \frac{e^{-v|de_{1} - r \theta|}}{|de_{1} - r \theta|} \, \dd \theta
 = \frac{4 \pi}{vdr} e^{-v \max(d, r)} \sinh(v \min(d, r)).
\]
Using
\[
 J_{v}(f_{1})J_{v}(f_{2}) = J_{v}(g) = \frac{4 \pi}{v} \int_{0}^{\infty}
                      r \sinh(vr)g(r) \, \dd r
\]
and splitting the convolution integral at \(d\), we obtain
\[
 \begin{aligned}
 &d e^{vd} \int g(X) \frac{e^{-v|Z - X|}}{|Z - X|} \, \dd X - J_{v}(g)\\
 &\qquad = -\frac{4 \pi}{v} e^{vd} \int_{d}^{\infty}
               r \sinh(v(r - d))g(r) \, \dd r
 = O \big((1 + d)e^{-(h' - v)d} \big).
 \end{aligned}
\]
This proves \eqref{eq:moment-limit} uniformly, including for
sign-changing projections.

Let \(M = M_{y_{\beta}}\) have ordered eigenvalues \(\rho_{j}^{2}\)
and orthonormal eigenvectors \(w_{j}\).
Since both sources in \eqref{eq:two-source-integral} pair through
the same Green matrix, we project both onto \(w_{j}\).
For \(\rho_{j} \leq 3\sigma - c\), \(c > 0\) fixed, \eqref{eq:moment-limit}
with \(h = 3\sigma\) gives the \(j\)-th term of \(dI_{\alpha\beta}\) as
\begin{equation}\label{eq:spectral-product}
 \frac{e^{-\rho_{j} d}}{4 \pi}
 \left[J_{\rho_{j}}(w_{j}^{T} F_{y_{\alpha}})J_{\rho_{j}}(w_{j}^{T} F_{y_{\beta}}) + o(1) \right].
\end{equation}
We may assume \(3\sigma > \tau + c\) in \eqref{eq:two-source}
by reducing \(\gamma_{0}\).

\emph{Case \(a \leq b\).} Since two rates may coincide at \(\gamma = 0\),
we sum the contributions with \(\rho_{j} - \tau_{y_{\beta}} \leq d^{-1/2}\).
For these indices,
\(|\rho_{j} - \tau| \leq d^{-1/2} + C \varepsilon L\) by \eqref{eq:two-rate-errors}.
Thus for \(y = y_{\alpha}, y_{\beta}\),
\(J_{\rho_{j}}(w_{j}^{T} F_{y}) = w_{j}^{T} m + o(1)\) by local continuity
and the uniform integrable bound \(C e^{-c|X|}\) for the weighted sources.
For the other modes, \eqref{eq:double-convolution} with exponent
\(\tau_{y_{\beta}} + d^{-1/2}\) bounds their total contribution to
\(d e^{\tau d}I_{\alpha\beta}\) by \(Ce^{-\sqrt{d} + C\varepsilon Ld} = o(1)\).
Their terms in \(m^{T} e^{-d(\sqrt{M} - \tau I)} m\) have the same bound.
Consequently
\[
 4 \pi d e^{\tau d} I_{\alpha \beta}
 = m^{T} e^{-d(\sqrt{M} - \tau I)}m + o(1).
\]
To replace \(M\) by \(M_{\xi}\), note that \(U = \sqrt{M} - \sqrt{M_{\xi}}\)
solves \(\sqrt{M} U + U\sqrt{M_{\xi}} = M - M_{\xi}\). In the respective
eigenbases each entry is divided by a sum of two eigenvalues
bounded below by a positive constant. Thus
\(\|U\| \leq C\|M - M_{\xi}\| \leq C\varepsilon L\).
Writing \(S = \sqrt{M} - \tau I\), \(R = \sqrt{M_{\xi}} - \tau I\), we have
\(R \geq 0\) and \(S \geq - C\varepsilon L I\), whence
\[
 \|e^{-dS} - e^{-dR}\|
 \leq \int_{0}^{d}\|e^{-(d - u)S}(S - R)e^{-uR}\| \, \dd u
 \leq C d \varepsilon L e^{Cd \varepsilon L} = o(1).
\]
Since \(R \geq 0\) and \(|d - D| \leq C\),
\[
 \|e^{-dR} - e^{-DR}\| \leq |d - D| \sup_{u \geq 0} u e^{-\min(d, D)u}
 \leq C/D .
\]
It follows from \eqref{eq:weights} that
\(4\pi d e^{\tau d}I_{\alpha\beta} = 4\pi H + o(1)\).

\emph{Case \(b < a\).} First compute the coefficient \(H\) of the
more slowly decaying term. In \eqref{eq:slow-projection} take \(y_{\beta} = \xi\).
Since \(v_{A}^{T} Ev_{A^{c}} = \zeta_{s}\), the block equation gives
\[
 v_{A}^{T}(w_{\xi})_{A}
 = v_{A}^{T}(M_{A}(x_{s}) - b^{2} I)^{-1} Ev_{A^{c}} + o(\gamma)
 = \frac{\zeta_{s}}{a^{2} - b^{2}} + o(\gamma).
\]
On \(A\) the zero-coupling source at \(x_{s}\) is
\(\sqrt{|A|} \,U_{m_{s}}^{3} v_{A}\). Applying \(J_{\tau}\) componentwise, we get
\[
 \big|J_{\tau}(F_{\xi} - F_{\xi}^{0}) \big| \leq C \gamma^{2}, \qquad
 J_{\tau} \big((F_{\xi}^{0})_{A} \big) = \sqrt{|A|} \,J(b)v_{A} + o(1).
\]
The first bound follows from \eqref{eq:two-source} and \(3 \sigma - \tau \geq c\).
The second follows by dominated convergence as \(\xi \rightarrow x_{s}\) and
\(\tau \rightarrow b\). Since \((F_{\xi}^{0})_{A^{c}} = 0\) and \(|(w_{\xi})_{A}| \leq C \gamma\),
we obtain
\[
 w_{\xi}^{T} m = \sqrt{|A|} \,J(b) \frac{\zeta_{s}}{a^{2} - b^{2}} + o(\gamma).
\]
This proves \eqref{eq:slow-weight}. Also \(c \gamma \leq \zeta_{s} \leq C \gamma\).

To control the error uniformly, consider any sequence \(\varepsilon \to 0\)
and pass to a subsequence on which \(\gamma\) converges.
If its limit is positive, simplicity and the uniform spectral gap give
\(|w_{1} - w_{\xi}| = o(1)\) for \(w_{1} \geq 0\). As \(|\rho_{1} - \tau|d = o(1)\),
\eqref{eq:spectral-product} gives \(de^{\tau d}I_{\alpha\beta} = H + o(1)\).
The remaining modes are exponentially smaller by \eqref{eq:double-convolution}
with exponent \(\tau + c\), and \(a - \tau \geq c > 0\).

If \(\gamma \to 0\), an \(o(1)\) error in \(H\) need not be small relative
to \(H\). In each mode \(j\) let \(E_{j}\) be the contribution to
\(I_{\alpha\beta}\) containing at least one difference \(D_{y} = F_{y} - F_{y}^{0}\).
By \eqref{eq:slow-projection},
\(|w_{1}^{T}F_{y}^{0}| \leq C\gamma e^{-3\sigma_{A}|X|}\).
The components on \(A^{c}\) vanish at \(t = 0\) in the proof of
\eqref{eq:two-source}. Integrating the bound on \(\dot{\mathbf{Q}}\)
shows that these components are bounded by \(C\gamma e^{-\sigma|X|}\)
at \(t = 1\). Cubing these bounds and using \eqref{eq:two-source} on \(A\) gives
\[
 |(D_{y})_{A^{c}}| \leq C \gamma^{3} e^{-3 \sigma|X|}, \qquad
 |w_{1}^{T} D_{y}| \leq C \gamma^{3} e^{-3 \sigma|X|},
\]
since \(|(w_{1})_{A}| \leq C \gamma\). Using the bound on \(w_{1}^{T} F_{y}^{0}\)
and \eqref{eq:double-convolution}, we obtain
\[
 d|E_{1}| \leq C \gamma^{4} e^{-\tau d}, \qquad
 d \sum_{j \geq 2}|E_{j}| \leq C \gamma^{2} e^{-(\tau + c)d},
\]
where \(c > 0\) is smaller than both \(3\sigma - \tau\)
and a uniform lower bound for \(\rho_{2} - \tau\). In particular,
\[
 \frac{d\sum_{j}|E_{j}|}{e^{-ad} + \gamma^{2}e^{-\tau d}}
 \leq C(\gamma^{2} + e^{-cd}) = o(1).
\]
For \(\gamma > 0\), apply \eqref{eq:moment-limit} to \(w_{1}^{T} F_{y}^{0}/\gamma\)
at both centers. By \eqref{eq:slow-projection},
\[
 \begin{aligned}
 \frac{(w_{1})_{A}}{\gamma}
 &= (M_{A}(y_{\beta}) - \rho_{1}^{2} I)^{-1} \frac{E}{\gamma}(w_{1})_{A^{c}}\\
 &= (M_{A}(x_{s}) - b^{2} I)^{-1} \frac{E}{\gamma} v_{A^{c}} + o(1),
 \end{aligned}
\]
where we used \(\rho_{1} \to b\), \((w_{1})_{A^{c}} \to v_{A^{c}}\)
and \(\|E/\gamma\| \leq 1\).
No limit of the ratios \(\lambda_{i}/\gamma\) is needed. For
\(y = y_{\alpha}, y_{\beta}\), \eqref{eq:two-source} and \(y \rightarrow x_{s}\) give
\begin{equation}\label{eq:normalized-moment}
 J_{\rho_{1}}(w_{1}^{T} F_{y}^{0}/\gamma)
 = \sqrt{|A|} \,J(b) \,v_{A}^{T} \frac{(w_{1})_{A}}{\gamma} + o(1)
 = \frac{\sqrt{|A|} \,J(b)}{a^{2} - b^{2}} \frac{\zeta_{s}}{\gamma} + o(1).
\end{equation}
By \eqref{eq:normalized-moment}, \eqref{eq:two-rate-errors} and
\eqref{eq:slow-weight}, the contribution of the two \(F_{y}^{0}\)
to the first mode of \(dI_{\alpha\beta}\) is
\[
 \big(\mathcal{C}_{b}\zeta_{s}^{2} + o(\gamma^{2})\big)e^{-\rho_{1} d}
 =(H + o(\gamma^{2}))e^{-\tau d}.
\]
At \(\gamma = 0\) this contribution vanishes exactly.

It remains to pair the two sources \(F_{y}^{0}\) in the other modes.
If \(b < \lim \rho_{j} < a\), both projections are \(O(\gamma)\) times
\(e^{-3 \sigma_{A}|X|}\) by the proof of \eqref{eq:projected-green}.
Their contribution to \(dI_{\alpha \beta}\) is \(o(\gamma^{2} e^{-\tau d})\),
with zero contribution if \(\gamma = 0\). For \(\lim \rho_{j} > a\), use
\eqref{eq:double-convolution} with a rate strictly between \(a\)
and \(\min(3 \sigma_{A}, \lim \rho_{j})\) to get \(o(e^{-ad})\).

For the indices with \(\rho_{j} \rightarrow a\), the Rayleigh principle gives
\(| \rho_{j} - a| \leq C(\gamma + \varepsilon L)\).
If \(\gamma L \rightarrow 0\), then \(|\rho_{j} - a|d = o(1)\). Since
\(J_{\rho_{j}}((F_{y}^{0})_{A}) \rightarrow \sqrt{|A|} J(a)v_{A}\) for both centers by
\eqref{eq:two-source}, \eqref{eq:moment-limit} yields for their sum in
\(dI_{\alpha \beta}\)
\[
 \frac{|A| J(a)^{2}}{4 \pi} e^{-ad}
    \left(\sum_{j : \, \rho_{j} \rightarrow a}|v_{A}^{T}(w_{j})_{A}|^{2} + o(1) \right)
 = (\mathcal{C}_{a} + o(1))e^{-ad}.
\]
Indeed, the limiting eigenspace at \(a^{2}\) contains \((v_{A}, 0)\).
By compactness of orthonormal bases the squared projections
therefore sum to \(1 + o(1)\), even at a multiple eigenvalue.
If instead \(\gamma L \geq c > 0\), then \(\rho_{j} - \tau\) and \(a - \tau\) are
bounded below by a positive constant. Hence
\[
 \frac{e^{-\rho_{j} d} + e^{-ad}}{\gamma^{2} e^{-\tau d}}
 \leq C L^{2} e^{-cd} = o(1).
\]
These alternatives exhaust all sequences after passage to subsequences.
Thus for \(b < a\),
\begin{equation}\label{eq:both-interactions}
 dI_{\alpha \beta}
 = \mathcal{C}_{a} e^{-ad} + H e^{-\tau d} + o \big(e^{-ad} + \gamma^{2} e^{-\tau d} \big).
\end{equation}
For bounded \(t = d - D\) we have \(D/d \to 1\). By the choice of \(D\)
in \eqref{eq:comparison-length}, the error in \(dI_{\alpha\beta}\)
is \(o(\varepsilon^{2}L^{2})\) in both cases. Dividing by \(\varepsilon^{2} d D\)
gives
\[
 \frac{I_{\alpha\beta}}{\varepsilon^{2} D} = \frac{D}{d}W_{\varepsilon}(t) + o(1).
\]
The left side stays between positive constants by \eqref{eq:two-tail-estimate}.
This proves \eqref{eq:exact-interaction}, and taking the centers
at \(\xi\pm\varepsilon D e_{1}/2\) gives the bounds on \(W_{\varepsilon}(0)\).
\end{proof}

The separation of \(F_{\xi}^{0}\) from \(F_{\xi}\) in this proof is
essential when estimating moments with weight \(e^{aX_{1}}\).
Indeed, let \(a > 3b\) and take \(\gamma > 0\) so small that \(a > 3\tau\).
Put \(\mathbf{Q} = \mathbf{Q}_{s}(\cdot\,; \xi, \Lambda)\). Since
\((-\Delta + \tau^{2})w_{\xi}^{T} \mathbf{Q} = w_{\xi}^{T} F_{\xi} > 0\), integration of the Green
kernel over the unit ball gives
\[
 w_{\xi}^{T} \mathbf{Q}(X) \geq c_{\gamma} e^{-\tau|X|}/|X| \qquad (|X| \geq 2).
\]
Choose \(3 \tau/a < \theta < 1\). Since \(\sum_{i} Q_{i}^{3} \geq c(w_{\xi}^{T} \mathbf{Q})^{3}\),
integration over the cone \(X_{1} > \theta|X|\) yields
\[
 \int_{\mathbb{R}^{3}} e^{aX_{1}} \sum_{i} Q_{i}^{3} \dd X
 \geq c_{\gamma}'\int_{2}^{\infty} e^{(a \theta - 3 \tau)r} \frac{\dd r}{r}
 = \infty .
\]
By \eqref{eq:two-source} the same weight is integrable against \(F_{\xi}^{0}\).

For a change \(t\) in the scaled distance, the leading energy loss
will contain a linear term \(ht\) and the interaction \(W_{\varepsilon}(t)\).
For \(h > 0\) their sum has a unique minimizer \(r_{\varepsilon}(h)\),
characterized by
\begin{equation}\label{eq:exact-force}
 -W_{\varepsilon}'(r_{\varepsilon}(h)) = h .
\end{equation}
Indeed, \(W_{\varepsilon}(0)\) is bounded above and away from zero by
Lemma~\ref{lem:precise-interaction}. The coefficients in
\eqref{eq:distance-potential} are nonnegative and the rates lie in
a compact subinterval of \((0, \infty)\), so
\[
 cW_{\varepsilon}(t) \leq -W_{\varepsilon}'(t) \leq CW_{\varepsilon}(t), \qquad
 W_{\varepsilon}''(t) \geq cW_{\varepsilon}(t).
\]
Thus \(-W_{\varepsilon}'\) decreases strictly from infinity to zero,
and \(r_{\varepsilon}(h)\) is uniformly bounded on compact subintervals
of \((0, \infty)\).

\begin{Prop}\label{prop:exact-pair}
For \(k_{s} = 2\) and the maximizers of Theorem~\ref{thm:transition},
uniformly over the couplings in that theorem,
\begin{equation}\label{eq:exact-pair}
 d_{s, \varepsilon} = \varepsilon \left(D + r_{\varepsilon}(\kappa_{\lambda}/2) \right) + o(\varepsilon).
\end{equation}
\end{Prop}
\begin{proof}
We first compare energies for \(k_{s} \geq 2\), keeping the centers
in the other ball fixed at their maximizing positions.
In \(D_{s}\) write
\[
 z_{j} = \frac{y_{s, j} - \xi}{\varepsilon}, \qquad
 t_{ij} = |z_{i} - z_{j}| - D.
\]
By \eqref{eq:cluster-log-scale} and \eqref{eq:cluster-distance-result},
the maximizing centers satisfy \(|z_{j}| \leq CL\) and \(t_{ij} \geq - C\).
Any competitor satisfying these bounds is admissible since
\(\varepsilon L \to 0\) and \(D - C > \sqrt{L}\).
In either ball, \(d_{\alpha\beta} \geq b_{s(\alpha)} - C\), so
\(I_{\alpha\beta} \leq C\varepsilon^{2} L\) by \eqref{eq:two-tail-estimate}
and \eqref{eq:comparison-length}. Products from distinct balls are
exponentially small. Hence \(S = O(\varepsilon^{2} L)\).

In \(D_{s}\) write \(I_{ij} = I_{(s, i)(s, j)}\).
In the quartic remainder
\(\mathcal{T}\) in \eqref{eq:cluster-relative-energy} no power exceeds two.
Each monomial involving only centers in \(D_{s}\) is therefore
bounded by \(|w_{(s, i)}|^{2}|w_{(s, j)}|^{2}\), taking the two largest factors from
distinct centers \(i, j\) in the monomial. For \(b < a\) choose
\(a/2 < \sigma_{A} < a\) and \(b/2 < \sigma < b\), with \(\sigma_{A} > \sigma\).
Integrating the bound for \(\dot{\mathbf{Q}}\) in the proof of
\eqref{eq:two-source} gives
\[
 |\mathbf{Q}_{s}(X\,; y, \Lambda)| \leq C(e^{-\sigma_{A}|X|} + \gamma e^{-\sigma|X|}).
\]
With slightly smaller rates \(\sigma_{A}', \sigma'\) still satisfying
\(2 \sigma_{A}' > a\), \(2 \sigma' > \tau + c\), for \(d = |z_{i} - z_{j}| \geq D - C\) we get
\begin{equation}\label{eq:fourth-small}
 \varepsilon^{-3} \int |w_{(s, i)}|^{2}|w_{(s, j)}|^{2}
 \leq C \big(e^{-2 \sigma_{A}'d} + \gamma^{2} e^{-2 \sigma'd} \big)
 = o(\varepsilon^{2} D).
\end{equation}
Indeed, put \(r_{i} = |x - y_{s, i}|/\varepsilon\). Since \(\sigma_{A} > \sigma\),
\[
 |w_{(s, i)}|^{2}|w_{(s, j)}|^{2} \leq C\left(e^{-2\sigma_{A}(r_{i} + r_{j})}
 +\gamma^{2}e^{-2\sigma(r_{i} + r_{j})}\right).
\]
For \(0 < v' < v\), \(r_{i} + r_{j} \geq d\) gives
\[
 \varepsilon^{-3}\int e^{-2v(r_{i} + r_{j})}
 \leq e^{-2v'd}\int_{\mathbb{R}^{3}}e^{-2(v - v')|X|}\dd X.
\]
By \eqref{eq:comparison-length},
\[
 e^{-2 \sigma_{A}'d} + \gamma^{2} e^{-2 \sigma'd}
 \leq Ce^{-cD}(e^{-aD} + \gamma^{2} e^{-\tau D})
 \leq C e^{-cD} \varepsilon^{2} L^{2} .
\]
For \(a \leq b\) use
\(|\mathbf{Q}_{s}| \leq C e^{-\sigma|X|}\) with \(2 \sigma > \tau + c\) to obtain
the same \(o(\varepsilon^{2} D)\) bound.

For bounded \(t_{ij}\), \eqref{eq:exact-interaction} in both orders gives
\[
 \frac{I_{ij} + I_{ji}}{2 \varepsilon^{2} D} = W_{\varepsilon}(t_{ij}) + o(1).
\]
For \(t_{ij} \geq 0\), \eqref{eq:two-tail-estimate}, \eqref{eq:comparison-length}
and \eqref{eq:distance-potential} give
\[
 0 \leq \frac{I_{ij} + I_{ji}}{2\varepsilon^{2}D} + W_{\varepsilon}(t_{ij})
 \leq C e^{-ct_{ij}}.
\]
Splitting at a large fixed \(T_{0}\) and then letting \(T_{0} \to \infty\)
gives the expansion uniformly for \(t_{ij} \geq - C\).

The cubic Taylor remainder for \(C_{s}(\xi + \varepsilon z_{j}, \lambda)\)
is \(O(\varepsilon^{3} L^{3})\). With \(S = O(\varepsilon^{2} L)\)
and \(\sigma_{0}\) the decay rate in \eqref{eq:cluster-relative-energy},
the errors after normalization satisfy
\[
 \frac{\varepsilon^{3} L^{3} + \varepsilon^{2} + e^{-\sigma_{0} R_{\varepsilon}} S}{\varepsilon^{2} D}
 \leq C \big(\varepsilon L^{2} + L^{-1} + e^{-\sigma_{0} \sqrt{L}} \big) = o(1).
\]
After division of \eqref{eq:cluster-relative-energy} by
\(\varepsilon^{2}D\), collect \(k_{s}C_{s}(\xi, \lambda)/(\varepsilon^{2}D)\)
and the terms from the other ball in a constant \(C_{\varepsilon, \lambda}\)
independent of \(z\). Then
\begin{equation}\label{eq:cost-shift}
 C_{\varepsilon, \lambda} - \frac{F_{\varepsilon}}{\varepsilon^{2} D} =
 \frac{1}{2 D} \sum_{j} z_{j}^{T} K_{\lambda} z_{j} + \sum_{i < j} W_{\varepsilon}(t_{ij}) + o(1).
\end{equation}

Now let \(k_{s} = 2\) and write
\(\bar{z} = (z_{1} + z_{2})/2\), \(z_{1} - z_{2} = de\), \(|e| = 1\),
\(d = D + t\). Then
\begin{equation}\label{eq:centroid-loss}
 \frac{1}{2 D} \sum_{j = 1}^{2} z_{j}^{T} K_{\lambda} z_{j}
 = \frac{\bar{z}^{T} K_{\lambda} \bar{z}}{D} + \frac{d^{2}}{4 D} e^{T} K_{\lambda} e
 \geq \frac{\kappa_{\lambda} D}{4} + \frac{\kappa_{\lambda} t}{2} + \frac{\kappa_{\lambda} t^{2}}{4 D}.
\end{equation}
Equality holds for \(\bar{z} = 0\) and \(K_{\lambda} e = \kappa_{\lambda} e\).
Set
\[
 \Phi_{\varepsilon}(t) = \tfrac{1}{2} \kappa_{\lambda} t + W_{\varepsilon}(t), \qquad
 r = r_{\varepsilon}(\kappa_{\lambda}/2).
\]
Both \(r\) and the value of \(t\) at the maximum are bounded, the
latter by \eqref{eq:cluster-distance-result}. Use the competitor
\(z_{1} = -z_{2} = (D + r)e/2\) with \(e\) as in the equality case. Since
\(\Phi_{\varepsilon}'(r) = 0\) and \(\Phi_{\varepsilon}'' = W_{\varepsilon}'' \geq c > 0\) on a fixed
bounded interval containing both values, \eqref{eq:cost-shift}
and \eqref{eq:centroid-loss} give
\[
 \frac{c}{2}|t - r|^{2} \leq \Phi_{\varepsilon}(t) - \Phi_{\varepsilon}(r)
 \leq \frac{\kappa_{\lambda} r^{2}}{4 D} + o(1) = o(1).
\]
Thus the centers are \(\varepsilon(D + r) + o(\varepsilon)\) apart.
Since each peak lies within \(o(\varepsilon)\) of its center by
Theorem~\ref{thm:cluster-boundary-gap}, \eqref{eq:exact-pair} follows.
\end{proof}

\begin{proof}[Proof of Theorem~\ref{thm:critical-shift}]
Put \(D_{0} = 2 T/a\) and suppose \(0 \leq \eta_{s} \leq M\). Since
\(c \gamma \leq \zeta_{s} \leq C \gamma\) and \(b < a\),
\[
 \gamma \leq C_{M}(\varepsilon L)^{1 - b/a}, \quad
 \gamma L = o(1), \quad | \tau - b|L = o(1), \quad
 \gamma^{2} e^{-\tau D_{0}} \leq C_{M}(\varepsilon L)^{2}.
\]
By \eqref{eq:comparison-length},
\[
 0 \leq D - D_{0} = \frac{1}{\tau}\log\max\left\{1,
 \frac{\gamma^{2}e^{-\tau D_{0}}}{(\varepsilon L)^{2}}\right\} \leq C_{M}.
\]
In particular \(L/D \rightarrow a/2\). By
\eqref{eq:slow-weight} and \(\zeta_{s}^{2} e^{-bD_{0}} = \eta_{s}^{2}(\varepsilon L)^{2}\),
\begin{equation}\label{eq:both-terms}
 \begin{aligned}
 e^{-a D_{0}}&= (\varepsilon L)^{2}, \qquad
 H e^{-\tau D_{0}} = (\varepsilon L)^{2}(\mathcal{C}_{b} \eta_{s}^{2} + o(1)), \\
 W_{\varepsilon}(D_{0} - D + t)&= \frac{a^{2}}{4}
       \left(\mathcal{C}_{a} e^{-at} + \mathcal{C}_{b} \eta_{s}^{2} e^{-bt} \right) + o(1)
 \end{aligned}
\end{equation}
uniformly for bounded \(t\), including \(\gamma = 0\), by the bound on
\(\gamma^{2} e^{-\tau D_{0}}\).

At equality in \eqref{eq:centroid-loss} with \(d = D_{0} + t\), multiply
\eqref{eq:cost-shift} by \(D/L\). Up to an additive constant
the energy loss in units of \(\varepsilon^{2} L\) is
\begin{equation}\label{eq:critical-loss}
 \frac{\kappa}{a} t+
 \frac{a}{2} \left(\mathcal{C}_{a} e^{-at} + \mathcal{C}_{b} \eta_{s}^{2} e^{-bt} \right) + o(1),
\end{equation}
since \(\kappa_{\lambda} D_{0}/(2L) \to \kappa/a\) and \(L/D \to a/2\).
To locate the minimum using \eqref{eq:exact-force}, put
\[
 t_{\varepsilon} = D - D_{0} + r_{\varepsilon}(\kappa_{\lambda}/2), \qquad
 \frac{d_{s, \varepsilon}}{\varepsilon} = D_{0} + t_{\varepsilon} + o(1),
\]
where the second equality follows from Proposition~\ref{prop:exact-pair}.
The bounds above give \(t_{\varepsilon} = O(1)\).
Differentiating the explicit exponentials in \eqref{eq:distance-potential}
and using \eqref{eq:exact-force} and the first line of \eqref{eq:both-terms}, we get
\[
 \frac{\kappa_{\lambda}}{2} = -W_{\varepsilon}'(D_{0} - D + t_{\varepsilon})
 = \frac{a^{2}}{4} \left(a \mathcal{C}_{a} e^{-a t_{\varepsilon}} + b \mathcal{C}_{b} \eta_{s}^{2} e^{-b t_{\varepsilon}} \right) + o(1).
\]
The roots \(t_{s}(\eta_{s})\) stay bounded for \(0 \leq \eta_{s} \leq M\).
On a bounded interval containing \(t_{\varepsilon}\) and these roots, the absolute
value of the derivative in \(t\) of the left side of
\eqref{eq:critical-root} is at least \(a^{2} \mathcal{C}_{a} e^{-at} \geq c_{M}\).
Hence \(t_{\varepsilon} = t_{s}(\eta_{s}) + o(1)\) uniformly, proving
\eqref{eq:critical-distance}. Strict increase of \(t_{s}\) follows
since the left side of \eqref{eq:critical-root} increases strictly
in \(q \geq 0\) and decreases strictly in \(t\).
\end{proof}

For instance, if \(b = a/2\), substituting \(x = e^{-at/2}\) in
\eqref{eq:critical-root} gives a quadratic equation. Its positive root yields
\begin{equation}\label{eq:explicit-shift}
 t_{s}(0) = \frac{1}{a} \log \frac{a^{3} \mathcal{C}_{a}}{2 \kappa}, \qquad
 t_{s}(q) - t_{s}(0) = \frac{2}{a}\operatorname{arsinh}
   \left(\frac{\mathcal{C}_{b} q^{2}}{4 \mathcal{C}_{a}} e^{a t_{s}(0)/2} \right).
\end{equation}

Let \(\eta_{s} \to q > 0\), \(t = t_{s}(q)\) and \(h = t - t_{s}(0)\).
In \eqref{eq:critical-loss} the ratio of the second exponential term
to the first tends to
\(R = \mathcal{C}_{b} q^{2} e^{-bt}/(\mathcal{C}_{a} e^{-at})\).
In \eqref{eq:critical-root} the ratio is \(bR/a\).
Dividing by the equation at \(q = 0\) gives
\begin{equation}\label{eq:relative-shift}
 e^{ah} = 1 + \frac{b}{a} R .
\end{equation}
Equal contributions of the two exponentials in \eqref{eq:critical-loss}
therefore give \(h = a^{-1}\log(1 + b/a)\),
whereas equal contributions to \eqref{eq:critical-root} give
\(h = a^{-1}\log 2\).

When \(a = b\), the two lowest eigenvalues coincide at \(\gamma = 0\).
For \(k_{s} = 2\) and \(\gamma L\) bounded we obtain instead
\begin{equation}\label{eq:coalescing-shift}
 \frac{d_{s, \varepsilon}} \varepsilon
 = \frac{2 T}{a} + \frac{1}{a} \log \left(
    \frac{a^{3} |A| J(a)^{2}}{8 \pi \kappa}
    \cosh \frac{\zeta_{s} L}{a^{2}} \right) + o(1).
\end{equation}
Indeed, decompose the space into the eigenspace of \(a^{2}\) at zero
coupling and its orthogonal complement. In the basis \(v_{A}, v_{A^{c}}\)
of the former, the first diagonal block of \(M_{\xi}\) is
\[
 a^{2} I_{2} - \begin{pmatrix}0&\zeta_{s}\\\zeta_{s}&0\end{pmatrix} + O(\gamma^{2})
\]
by \eqref{eq:xi-small}. For either nearby eigenvalue, the complementary
component of a unit eigenvector is \(O(\gamma)\) by the fixed spectral
gap. Since the off-diagonal block is \(O(\gamma)\), eliminating the
complementary component changes the displayed matrix by \(O(\gamma^{2})\).
The gap \(2\zeta_{s} \geq c\gamma\) in its leading part gives
\[
 \rho_{\pm} = a\mp\frac{\zeta_{s}}{2a} + O(\gamma^{2}), \qquad
 w_{\pm} = \frac{(v_{A}, \pm v_{A^{c}})}{\sqrt{2}} + O(\gamma)
\]
for the two rates and their unit eigenvectors, up to sign.
At \(\gamma = 0\) we may choose this basis. Since
\(m \rightarrow \sqrt{|A|} J(a)(v_{A}, 0)\), both squared projections tend to
\(|A| J(a)^{2}/2\). Since \(\gamma L\) is bounded, \(D_{0} = 2 T/a\) satisfies
\(D - D_{0} = O(1)\). For bounded \(t\),
\[
 (\rho_{\pm} - \tau)D + \tau(D_{0} + t)
 = a(D_{0} + t) \mp \zeta_{s} L/a^{2} + o(1),
\]
as \(\gamma^{2} L + \gamma \log L = o(1)\). The third rate is separated
from \(a\), so \eqref{eq:weights} and \eqref{eq:distance-potential} give
\[
 W_{\varepsilon}(D_{0} - D + t)
 = \frac{a^{2} |A| J(a)^{2}}{16 \pi} e^{-at}
       \cosh(\zeta_{s} L/a^{2}) + o(1).
\]
Take \(t = D - D_{0} + r_{\varepsilon}(\kappa_{\lambda}/2) = O(1)\).
Then \eqref{eq:exact-force} gives
\(\kappa_{\lambda}/2 = \tau W_{\varepsilon}(D_{0} - D + t)\).
Solving for \(t\) in the preceding expansion and using
\(d_{s, \varepsilon}/\varepsilon = D_{0} + t + o(1)\) from
\eqref{eq:exact-pair} yields \eqref{eq:coalescing-shift}.

\subsection{Distances among three or more peaks}\label{sec:many-offsets}
For \(k = k_{s} \geq 3\), moving one center changes several distances.
We apply \eqref{eq:cost-shift} when the minimizing configuration
is a regular simplex and when the peaks align along one direction.

Assume \(b < a\) and \(\eta_{s} \to q \geq 0\) in
\eqref{eq:moment-constants}. Put \(D_{0} = 2T/a\) and define
\[
 W(t) = \frac{a^{2}}{4}(\mathcal{C}_{a} e^{-at} + \mathcal{C}_{b} q^{2} e^{-bt}), \qquad - W'(r(h)) = h \quad (h > 0).
\]
The root \(r(h)\) is unique, since \(-W'\) decreases strictly
from infinity to zero. Write \(\kappa\) and \(\kappa_{2}\) for the
smallest and second smallest eigenvalues of \(K\), counted with multiplicity.
\begin{Prop}\label{prop:many-offsets}
For the maximizers of Theorem~\ref{thm:transition} the following
assertions hold.

\textup{(i)} If the eigenspace for \(\kappa\) has dimension at least
\(k - 1\), every pair of peaks in this cluster has distance
\(\varepsilon(D_{0} + r(\kappa/k)) + o(\varepsilon)\).

\textup{(ii)} Suppose \(\kappa_{2} > 4 \lfloor k^{2}/4 \rfloor \kappa\).
Order the peaks by their projections on a unit eigenvector for
\(\kappa\). The distance \(l_{i}\) between peaks \(i\) and \(i + 1\) satisfies
\begin{equation}\label{eq:neighbour-shift}
 l_{i} = \varepsilon \left(D_{0} + r \left(\frac{\kappa i(k - i)}{2} \right) \right) + o(\varepsilon),
 \qquad 1 \leq i < k .
\end{equation}
In particular the minimum distance is \(l_{\lfloor k/2 \rfloor} + o(\varepsilon)\).
\end{Prop}

\begin{proof}
Use the \(z_{i}\) of \eqref{eq:cost-shift}. By \eqref{eq:xi-small} and
the \(C^{3}\) regularity of \(C_{s}\), \(\|K_{\lambda} - K\| \leq C \gamma\).
Thus for \(|z_{i}| \leq CL\),
\[
 \frac{1}{D_{0}} \sum_{i} |z_{i}^{T}(K_{\lambda} - K)z_{i}|
 \leq C \gamma L = o(1).
\]
Multiply \eqref{eq:cost-shift} by \(D/D_{0}\).
For \(|z_{i}| \leq CL\) and \(d_{ij} = |z_{i} - z_{j}| \geq D_{0} - C\), we have
\[
 \frac{D}{D_{0}}W_{\varepsilon}(d_{ij} - D) = W(d_{ij} - D_{0}) + o(1).
\]
Indeed, \(D - D_{0} = O(1)\), so \eqref{eq:both-terms} applies for bounded
\(d_{ij} - D_{0}\), and both terms decay exponentially as \(d_{ij} - D_{0}\)
tends to infinity. By \eqref{eq:cluster-log-scale} and \eqref{eq:cluster-distance-result}
the maximizing centers belong to this class. Within it they minimize, up to \(o(1)\),
\begin{equation}\label{eq:geometry-cost}
 \frac{\mathcal{Q}(z)}{D_{0}} + \sum_{i < j} W(d_{ij} - D_{0}),
 \qquad \mathcal{Q}(z) = \tfrac{1}{2} \sum_{i} z_{i}^{T} Kz_{i}.
\end{equation}

For \textup{(i)} use \(K \geq \kappa I\) and
\(k\sum_{i}|z_{i}|^{2} = \sum_{i < j}d_{ij}^{2} + |\sum_{i}z_{i}|^{2}\).
Expanding each \(d_{ij}^{2}\) about \(D_{0}\), we obtain
\[
 \frac{\mathcal{Q}(z)}{D_{0}} \geq \frac{\kappa}{2 kD_{0}} \sum_{i < j} d_{ij}^{2}
 \geq \sum_{i < j} \left(\frac{\kappa D_{0}}{2 k} + \frac{\kappa}{k}(d_{ij} - D_{0}) \right).
\]
A centered regular simplex in the least eigenspace with side
\(D_{0} + r(\kappa/k)\) attains both bounds up to \(o(1)\).
The function \(ht + W(t)\) tends to infinity at both ends of the line
and has the unique minimum at \(r(h)\). Thus each \(d_{ij} - D_{0}\)
tends to \(r(\kappa/k)\). By Theorem~\ref{thm:cluster-boundary-gap},
replacing the centers by the maxima changes each scaled distance by \(o(1)\).

For \textup{(ii)}, let \(e\) be a unit eigenvector for \(\kappa\).
Decompose and order the scaled centers by
\[
 z_{i} = p_{i} e + v_{i}, \qquad v_{i} \perp e, \qquad p_{1} \leq \cdots \leq p_{k}.
\]
Write \(u_{i} = p_{i + 1} - p_{i}\) and \(d_{i} = d_{i, i + 1}\) for \(1 \leq i < k\).
Since \(k\sum_{i} p_{i}^{2} \geq \sum_{j < l}(p_{l} - p_{j})^{2}\),
\[
 \mathcal{Q}(z) \geq \mathcal{P}(u) + \tfrac{\kappa_{2}}{2}\sum_{i}|v_{i}|^{2}, \qquad
 \mathcal{P}(u) = \frac{\kappa}{2 k} \sum_{j < l} \left(\sum_{i = j}^{l - 1} u_{i} \right)^{2} .
\]
The quadratic form in the projected gaps has gradient at
\(u^{0} = (D_{0}, \ldots, D_{0})\) given by
\[
 \partial_{i}\mathcal{P}(u^{0}) = \frac{\kappa D_{0}}{k}
 \sum_{j \leq i < l}(l - j) = D_{0} h_{i}, \qquad
 h_{i} = \frac{\kappa i(k - i)}{2} .
\]
Convexity gives \(\mathcal{P}(u) - \mathcal{P}(u^{0}) \geq D_{0}\sum_{i} h_{i}(u_{i} - D_{0})\).
Using
\[
 d_{i} - u_{i} = \frac{|v_{i + 1} - v_{i}|^{2}}{d_{i} + u_{i}}
          \leq \frac{|v_{i + 1} - v_{i}|^{2}}{D_{0} - C}, \qquad
 \sum_{i}|v_{i + 1} - v_{i}|^{2} \leq 4 \sum_{i}|v_{i}|^{2} ,
\]
we find
\[
 \begin{aligned}
 \mathcal{Q}(z) - \mathcal{P}(u^{0})
 &\geq D_{0} \sum_{i} h_{i}(d_{i} - D_{0}) \\
 &\quad + \left(\frac{\kappa_{2}}{2} -
 \frac{4 D_{0} \max_{i} h_{i}}{D_{0} - C} \right) \sum_{i}|v_{i}|^{2}.
 \end{aligned}
\]
The coefficient of \(\sum_{i}|v_{i}|^{2}\) tends to
\(\kappa_{2}/2 - 2 \kappa \lfloor k^{2}/4 \rfloor > 0\).
Take comparison points on the line with mean zero and successive
gaps \(D_{0} + r(h_{i})\). For these points the quadratic part exceeds its
tangent by \(O(1)\) before division by \(D_{0}\), and nonadjacent
interactions are \(o(1)\). Keeping only adjacent interactions in
the lower bound for \eqref{eq:geometry-cost} and writing
\(G_{i}(t) = h_{i} t + W(t)\) gives
\[
 \frac{c}{D_{0}} \sum_{i}|v_{i}|^{2}+
 \sum_{i = 1}^{k - 1} \left[G_{i}(d_{i} - D_{0}) - G_{i}(r(h_{i})) \right] \leq o(1).
\]
Each summand is nonnegative. Thus \(d_{i} - D_{0} \rightarrow r(h_{i})\) and
\(\sum_{i}|v_{i}|^{2} = o(D_{0})\).
Hence \(u_{i} = d_{i} + o(1) = D_{0} + O(1)\), so all nonadjacent distances
are at least \(2D_{0} - O(1)\). Replacing centers by maxima preserves the
order of the projections and changes the scaled distances by \(o(1)\).
Since \(r\) is decreasing and \(i(k - i)\) is largest at \(i = \lfloor k/2\rfloor\),
this proves \textup{(ii)}.
\end{proof}

For \(k = 4\) in part \textup{(ii)}, \eqref{eq:neighbour-shift} gives
\[
 \lim_{\varepsilon \to 0}\frac{l_{1} - l_{2}}{\varepsilon}
 = r(3\kappa/2) - r(2\kappa).
\]
This difference increases strictly with \(q \geq 0\). To see this,
put \(z = q^{2}\) and \(t = r(h)\). Differentiating \(-W'(t) = h\) gives
\begin{equation}\label{eq:four-gaps}
 \frac{\partial t}{\partial z}
 = \left(\frac{a^{2} \mathcal{C}_{a}}{b \mathcal{C}_{b}} e^{-(a - b)t} + bz \right)^{-1}.
\end{equation}
This derivative is larger at \(r(3 \kappa/2)\) than at \(r(2 \kappa)\).
For a single exponential \(W(t) = C e^{-at}\) the difference would
equal \(a^{-1} \log(4/3)\) for every \(C > 0\).

\section{How the coefficients affect the peak locations}\label{sec:examples}
For the three equations in \eqref{eq:system}, we first show how
two peak distances distinguish couplings that give the same local
limits. We then compare two ways in which the energy \(C_{s}\) can be
critical at \(x_{s}\). The gradients of the potentials can cancel
in \eqref{eq:general-gradient}, or they can all vanish.

\subsection{Recovering the leading coefficients of the couplings}\label{sec:recover}
By \eqref{eq:critical-distance} and \eqref{eq:effective-link}, the
order-\(\varepsilon\) correction near \(x_{1}\) depends on the small
couplings only through \(\lambda_{2} + \lambda_{3}\). We choose
\(P_{1}(x_{2}) \ne P_{2}(x_{2})\) so that the correction near \(x_{2}\)
involves a different linear combination. Let
\(\lambda_{1} = 1/2\), \(k_{1} = k_{2} = 2\), and prescribe
\begin{equation}\label{eq:sample-potentials}
 \mathbf{P}(x) =
 \begin{cases}
 (3/2 - |x - x_{1}|^{2}, \, 3/2 - |x - x_{1}|^{2}, \, 1/4),&x\text{ near }x_{1}, \\
 (2, \, 5/4, \, 4 - |x - x_{2}|^{2}),&x\text{ near }x_{2} .
 \end{cases}
\end{equation}
In disjoint small balls use smooth cutoffs to interpolate with
\((2,2,2)\), keeping \(P_{1},P_{2} \geq 1\) and \(P_{3} \geq 1/4\).
Thus \eqref{eq:block} holds with \(\mu_{12} = 1/2\). Also
\(D^{2}(P_{1} + P_{2})(x_{1}) = -4I\), \(D^{2}P_{3}(x_{2}) = -2I\).
Since \(m_{1} = 1\), testing \(L_{1}\) on \(U_{1}\) gives
\[
 \nu_{*} \geq \frac{2\int U_{1}^{4}}{\int U_{1}^{2}}
 = 2 + \frac{2\int |\nabla U_{1}|^{2}}{\int U_{1}^{2}} > 2\lambda_{1},
\]
as required in \eqref{eq:lambda1}. At \(x_{2}\) the matrix in
\eqref{eq:block} has eigenvalues \(1,9/4\) and
\[
 \begin{pmatrix}2&-1/2\\-1/2&5/4\end{pmatrix}\binom{1}{2}
 = \binom{1}{2}.
\]
Thus \((\sqrt{m_{s}},\omega_{s})\) equals \((1,1/2)\) at \(x_{1}\)
and \((2,1)\) at \(x_{2}\). Since \(1 - b/a = 1/2\) at both
points, we take \(\lambda_{2},\lambda_{3}\) on the same scale.
By \eqref{eq:effective-link} and \eqref{eq:moment-constants}, for
\(\theta_{2}, \theta_{3} \geq 0\) we have
\begin{equation}\label{eq:coupling-scales}
 \lambda_{i} = \theta_{i} \sqrt{\varepsilon L} \quad (i = 2, 3), \qquad
 \eta_{1} = (\theta_{2} + \theta_{3})/\sqrt{2}, \qquad
 \eta_{2} = (\theta_{2} + 2 \theta_{3})/\sqrt{5} .
\end{equation}
For the maximizing configurations, Theorem~\ref{thm:critical-shift} gives
\begin{equation}\label{eq:two-observations}
 \frac{d_{1, \varepsilon}} \varepsilon - 2 T = t_{1}(\eta_{1}) + o(1), \qquad
 \frac{d_{2, \varepsilon}} \varepsilon - T = t_{2}(\eta_{2}) + o(1),
\end{equation}
uniformly for bounded \(\theta_{2},\theta_{3}\).
For fixed \(\theta_{2}, \theta_{3}\), the limits of the left-hand sides
of \eqref{eq:two-observations} determine \(\eta_{1}, \eta_{2}\) since
\(t_{1}, t_{2}\) are strictly increasing. Solving \eqref{eq:coupling-scales} gives
\begin{equation}\label{eq:coupling-inverse}
 \theta_{2} = 2 \sqrt{2} \, \eta_{1} - \sqrt{5} \, \eta_{2}, \qquad
 \theta_{3} = \sqrt{5} \, \eta_{2} - \sqrt{2} \, \eta_{1} .
\end{equation}

For instance, replacing \((\theta_{2},\theta_{3}) = (c,0)\) by
\((0,c)\), \(c > 0\), preserves the local limits \(\mathbf{Q}_{s}^{0}\).
It leaves \(\eta_{1}\) unchanged and doubles \(\eta_{2}\), multiplying
the coefficient of \(e^{-bt}\) in \eqref{eq:critical-root} for \(s=2\)
by four.
Thus the first distance changes by \(o(\varepsilon)\), while the
second increases by
\[
 \varepsilon\big[t_{2}(2c/\sqrt{5}) - t_{2}(c/\sqrt{5})\big]
 + o(\varepsilon).
\]

\subsection{Concentration with opposite potential gradients}
The first two components of \(\mathbf{Q}_{1}^{0}\) coincide and give equal weights in
\eqref{eq:general-gradient}. To allow their contributions to cancel,
keep Assumption~\ref{ass:small} except that we replace \eqref{eq:small-data}
at the distinct points \(x_{1},x_{2}\) by
\[
 P_{1}(x_{1}) = P_{2}(x_{1}), \qquad
 \nabla P_{1}(x_{1}) = -\nabla P_{2}(x_{1}) = g, \qquad
 \nabla P_{3}(x_{2}) = 0.
\]
Retain \(m_{1},m_{2}\) from \eqref{eq:base}. By \eqref{eq:scalar-spectrum}
and \eqref{eq:lambda1}, \(L_{m_{1}} + 2\lambda_{1}\) is invertible on
radial functions. With \(g\otimes g=(g_{j}g_{k})_{j,k=1}^{3}\), put
\begin{equation}\label{eq:balanced-hessian}
\begin{aligned}
 A_{\perp}&= (L_{m_{1}} + 2 \lambda_{1})^{-1} U_{m_{1}}, \\
 H_{1}&
 = \frac{\|U_{m_{1}}\|_{2}^{2}}{2} \, (D^{2} P_{1} + D^{2} P_{2})(x_{1}) - 2 \left(\int U_{m_{1}} A_{\perp} \right)g \otimes g, \\
 H_{2}&= \frac{\|U_{m_{2}}\|_{2}^{2}}{2} \,D^{2} P_{3}(x_{2}).
\end{aligned}
\end{equation}
\begin{Cor}\label{cor:balanced-gradients}
Suppose \(H_{1}\) and \(H_{2}\) are invertible.
For all sufficiently small \(\lambda_{2}, \lambda_{3} \geq 0\) and
\(\varepsilon > 0\), system \eqref{eq:system} has a positive solution
of the form \eqref{eq:uniform-solution}, with one center near each \(x_{s}\).
Its profiles satisfy \eqref{eq:dominance}, and its centers satisfy
the uniform estimates
\[
 y_{s, \varepsilon} = \xi_{s}(\lambda) + O(\varepsilon^{2}), \qquad
 \xi_{s}(\lambda) = x_{s} + O(\gamma^{2}) \quad (s = 1, 2).
\]
If both matrices are negative definite, then for any fixed integers
\(k_{1}, k_{2} \geq 1\) and sufficiently small \(\gamma, \varepsilon\), there is a positive
solution with \(k_{s}\) peaks near each \(x_{s}\) satisfying
\eqref{eq:cluster-main-solution}--\eqref{eq:cluster-main-centers}.
\end{Cor}
\begin{proof}
The kernel calculation at \(\mathbf{Q}_{s}^{0}\) only uses the
values of the potentials at \(x_{s}\). Thus Corollary~\ref{cor:finite-branch}
gives the radial solutions. By \eqref{eq:general-gradient},
\[
 \nabla C_{1}(x_{1}, 0) = \tfrac{1}{2}\|U_{m_{1}}\|_{2}^{2}(g - g) = 0, \qquad
 \nabla C_{2}(x_{2}, 0) = \tfrac{1}{2}\|U_{m_{2}}\|_{2}^{2} \nabla P_{3}(x_{2}) = 0 .
\]
To compute the Hessian at \(x_{1}\) we must differentiate the
weights as well. Differentiating \eqref{eq:autonomous} with
\(\mathbf{a} = \mathbf{P}(y)\) in \(y_{j}\) at \((x_{1}, \Lambda^{0})\)
gives the source \(-g_{j}(U_{m_{1}},-U_{m_{1}},0)\). The linearization on
\((v,-v,0)\) acts by \(L_{m_{1}}+2\lambda_{1}\), whence
\[
 \partial_{y_{j}}\mathbf{Q}_{1}(\cdot\,; x_{1}, \Lambda^{0})
 = -g_{j}(A_{\perp},-A_{\perp}, 0).
\]
The contribution of the weight derivatives to the \(jk\)-entry of the Hessian is therefore
\[
 \sum_{i}\left(\int Q_{1,i}\,\partial_{y_{j}}Q_{1,i}\right)
 \partial_{k}P_{i}(x_{1})
 = -2g_{j}g_{k}\int U_{m_{1}}A_{\perp}.
\]
At \(x_{2}\) the corresponding sum vanishes since
\(Q_{2,1}^{0} = Q_{2,2}^{0} = 0\) and \(\nabla P_{3}(x_{2}) = 0\).
This proves \(D_{y}^{2}C_{s}(x_{s},0) = H_{s}\) in \eqref{eq:balanced-hessian}.

At \(\lambda=0\) the radial solution on \(A_{s}\), extended by zero,
is the full profile by local uniqueness. Differentiating the energy as in
\eqref{eq:energy-coupling-gradient}, we obtain for all \(y\) near \(x_{s}\)
\[
 \partial_{\lambda_{j + 1}}C_{s}(y, 0)
 = -\int Q_{s, j}(\cdot\,; y, \Lambda^{0})Q_{s, 3}(\cdot\,; y, \Lambda^{0}) = 0
 \qquad (j=1,2).
\]
In particular \(\partial_{\lambda_{j+1}}\nabla_{y}C_{s}(x_{s},0) = 0\).
Since \(H_{s}\) is invertible, the implicit function theorem gives
a \(C^{2}\) critical point \(\xi_{s}(\lambda)\) with
\(D_{\lambda}\xi_{s}(0) = 0\), hence \(\xi_{s}(\lambda) = x_{s} + O(\gamma^{2})\).
Theorem~\ref{thm:uniform} yields the two-center solution with
the stated estimates. The inequalities \eqref{eq:dominance}
persist by continuity from \(\mathbf{Q}_{s}^{0}\).

If both Hessians are negative definite, choose disjoint balls
\(D_{s} = B_{r_{s}}(x_{s})\) so that \(D_{y}^{2} C_{s} \leq -2 \kappa I\) there and
\(|\xi_{s}(\lambda) - x_{s}| < r_{s}/2\) for all small \(\gamma\). Then
\[
 C_{s}(\xi_{s}(\lambda), \lambda) - C_{s}(y, \lambda)
 \geq \kappa|y - \xi_{s}(\lambda)|^{2} \qquad (y \in \overline{D}_{s}).
\]
On \(\partial D_{s}\) the right side is at least \(\kappa r_{s}^{2}/4\).
Theorem~\ref{thm:cluster-boundary-gap} now gives the prescribed
numbers of peaks and \eqref{eq:cluster-main-solution}--\eqref{eq:cluster-main-centers}.
In both constructions each component is nonzero near some center,
hence positive by the strong maximum principle.
\end{proof}

For example, choose \(A>\lambda_{1}\) with
\(2\lambda_{1}\ne\nu_{*}(A-\lambda_{1})\) and \(B>0\). Take
\[
 \begin{aligned}
 P_{i}(x)&= A - |x - x_{1}|^{2} + (-1)^{i+1}g\cdot(x - x_{1})
       &&\text{near }x_{1}\quad (i = 1,2),\\
 P_{3}(x)&= B - |x - x_{2}|^{2} &&\text{near }x_{2}.
 \end{aligned}
\]
Extend by smooth cutoffs
to the constants \(A,A,B\) outside small balls, keeping
\(P_{1},P_{2}>\lambda_{1}\) and \(P_{3}>0\).
By \eqref{eq:balanced-hessian},
\[
 H_{1}=-2\|U_{m_{1}}\|_{2}^{2}I+O(|g|^{2}),\qquad
 H_{2}=-\|U_{B}\|_{2}^{2}I .
\]
Fix \(g \ne 0\) small enough that both matrices are negative definite.
Neither \(\nabla P_{1}\) nor \(\nabla P_{2}\) vanishes in a neighborhood
of \(x_{1}\). For fixed \(\lambda\) with \(\gamma\) sufficiently small,
\(\xi_{1}(\lambda)\) belongs to this neighborhood and the first
\(k_{1}\) peaks converge to it.

\subsection{Common critical points for a prescribed coupling matrix}\label{sec:coupling-examples}
If \(\nabla P_{i}(x_{s}) = 0\) for every \(i\), the derivatives of the
weights in \eqref{eq:general-gradient} make no contribution. Along
any smooth branch of nonzero radial solutions,
\begin{equation}\label{eq:common-critical}
 \begin{aligned}
 \nabla_{y} C_{s}(x_{s}, \Lambda)&= 0, \\
 D^{2}_{y} C_{s}(x_{s}, \Lambda)&= \frac{1}{2}\sum_{i = 1}^{3}
 \|Q_{s, i}(\cdot\,; x_{s}, \Lambda)\|_{2}^{2}D^{2}P_{i}(x_{s}).
 \end{aligned}
\end{equation}
Thus a common nondegenerate minimum or maximum gives a positive
or negative definite Hessian, respectively. For a branch continued from a single nonzero component, invertibility
of the corresponding potential Hessian suffices at small couplings.
\begin{Cor}\label{cor:small-finite}
Let \(P_{i} \in C_{b}^{3}(\mathbb{R}^{3})\) satisfy
\(\min_{1 \leq i \leq 3} \inf_{x \in \mathbb{R}^{3}} P_{i}(x) > 0\), and let \(x_{1} \neq x_{2}\).
Suppose \(\nabla P_{i}(x_{s}) = 0\) for every \(i, s\) and choose an index \(i_{s}\)
at each point such that
\begin{equation}\label{eq:small-finite-data}
 \det D^{2} P_{i_{s}}(x_{s}) \neq 0.
\end{equation}
For every sufficiently small nonnegative coupling matrix satisfying
\eqref{eq:connected} and all sufficiently small \(\varepsilon > 0\),
system \eqref{eq:system} has a positive solution with centers
\(y_{s, \varepsilon} = x_{s} + O(\varepsilon^{2})\), \(s = 1, 2\).
The radial solutions of \eqref{eq:autonomous} giving the two local
profiles are continued from \(U_{P_{i_{s}}(x_{s})}e_{i_{s}}\) at zero
coupling. If \(i_{1} \in \{1, 2\}\) and
\(i_{2} = 3\), the profiles satisfy \eqref{eq:dominance}.
At any \(x_{s}\) with \(P_{i_{s}}(x_{s}) < \min_{j \neq i_{s}} P_{j}(x_{s})\), the profile
has least energy. This ordering is not required for existence.
\end{Cor}
\begin{proof}
The positive lower bound gives coercivity for small couplings.
Proposition~\ref{prop:scalar-branch} gives the profiles and the
full kernel condition. By \eqref{eq:common-critical},
\[
 D_{y}^{2}C_{s}(x_{s},0) =
 \tfrac{1}{2}\|U_{P_{i_{s}}(x_{s})}\|_{2}^{2}D^{2}P_{i_{s}}(x_{s}).
\]
Hence \eqref{eq:small-finite-data} gives uniform invertibility for
all couplings in a sufficiently small closed cube about zero in
\([0,\infty)^{3}\). Theorem~\ref{thm:uniform} yields the positive solution
under \eqref{eq:connected}. The strict inequalities in \eqref{eq:dominance}
for \(i_{1}\in\{1,2\}\), \(i_{2}=3\) persist by continuity. Under the stated
ordering, Proposition~\ref{prop:scalar-dominant} identifies the profile
at \(x_{s}\) with the centered radial least-energy solution.
\end{proof}

We can also fix the couplings first and choose the potentials.
\begin{Prop}\label{prop:any-finite}
Fix a symmetric \(3 \times 3\) matrix \(B_{*}\) with zero diagonal
and nonnegative entries satisfying \eqref{eq:connected}.
There are positive potentials in \(C_{b}^{3}(\mathbb{R}^{3})\)
for which Theorem~\ref{thm:finite} applies and the two profiles satisfy
\eqref{eq:dominance}.
\end{Prop}
\begin{proof}
Fix \(x_{1}\ne x_{2}\) and \(c,\delta>0\). Prescribe
\begin{equation}\label{eq:example-functions}
 \widehat{\mathbf{P}}(x_{1})=(c,c+2\delta,c+\delta),\qquad
 \widehat{\mathbf{P}}(x_{2})=(c+\delta,c+2\delta,c).
\end{equation}
Choose smooth cutoffs \(0 \leq \chi_{s} \leq 1\) with disjoint compact
supports and \(\chi_{s}=1\) near \(x_{s}\). Then
\begin{equation}\label{eq:hat-potentials}
 \widehat{P}_{i}(x)=c+\sum_{s=1}^{2}\chi_{s}(x)
 \big(\widehat{P}_{i}(x_{s})-c+|x-x_{s}|^{2}\big)
\end{equation}
realizes \eqref{eq:example-functions} with \(\widehat{P}_{i}\geq c\) and
\begin{equation}\label{eq:example-derivatives}
 \nabla\widehat{P}_{i}(x_{s})=0,\qquad D^{2}\widehat{P}_{i}(x_{s})=2I .
\end{equation}
For \(\ell>0\) set
\begin{equation}\label{eq:scaled-potentials}
 P_{i}^{(\ell)} = \ell^{2} \widehat{P}_{i}.
\end{equation}
Then \(\diag(P_{i}^{(\ell)}(x))-B_{*}\geq
(\ell^{2}c-\|B_{*}\|_{\mathrm{op}})I\), uniformly positive for large \(\ell\).
With \(\mathbf{Q}(X)=\ell\widetilde{\mathbf{Q}}(\ell X)\),
\eqref{eq:autonomous} becomes
\begin{equation}\label{eq:scaled-autonomous}
 -\Delta \widetilde{\mathbf{Q}}+
 \left(\diag(\widehat{P}_{i}(y)) - \ell^{-2} B_*\right) \widetilde{\mathbf{Q}}
 = \widetilde{\mathbf{Q}}^{3}.
\end{equation}
Choose \(\ell\) large enough for Corollary~\ref{cor:small-finite} to
apply to \(\widehat{P}_{i}\) and \(\ell^{-2}B_{*}\).
By \eqref{eq:example-functions} the two profiles continued from
\(U_{c}e_{1}\) and \(U_{c}e_{3}\) are positive least-energy solutions
satisfying \eqref{eq:dominance}.
Let \((S_{\ell}v)(X) = \ell v(\ell X)\) and denote the two
linearizations before and after rescaling by \(\mathcal{L}^{(\ell)}\) and
\(\widetilde{\mathcal{L}}\). Then
\[
 \mathcal{L}^{(\ell)} S_{\ell} v = \ell^{2} S_{\ell} \widetilde{\mathcal{L}} v, \qquad
 \ker \mathcal{L}^{(\ell)} = S_{\ell} \ker \widetilde{\mathcal{L}}
 = \spn\{\partial_{j} \mathbf{Q} : 1 \leq j \leq 3\}.
\]
The gradient, quadratic and quartic terms all acquire the factor
\(\ell^{4}\) in the integrand and \(\ell^{-3}\) from the change of
variables. Thus \(S_{\ell}\) maps solutions bijectively and multiplies
all their energies by \(\ell\), preserving least energy. It also
preserves \eqref{eq:dominance}.
By \eqref{eq:example-derivatives} and \eqref{eq:common-critical},
both critical points have positive definite energy Hessians.
Theorem~\ref{thm:finite} now applies with \(\ell\) fixed as
\(\varepsilon\to 0\).
\end{proof}

\appendix

\section{Nondegeneracy of synchronized solutions}\label{sec:resonance-examples}
For a group of equal components in \eqref{eq:grouped-seeds}, the
condition \eqref{eq:grouped-resonance} excludes an extra radial
kernel. We derive the corresponding condition for unequal couplings
and show how nonsymmetric solutions can bifurcate when it fails.

\subsection{Unequal couplings within a group}
Keep the partition \(A_{1},\ldots,A_{h}\) and admissible matrix
\(\beta\) from Theorem~\ref{thm:grouped-fixed}. On each \(A_{s}\)
let \(B_{s}\) be a symmetric matrix with nonnegative entries and zero
diagonal, such that no partition of \(A_{s}\) into two nonempty sets
makes all couplings between the sets zero.
This includes \(B_{s} = (0)\) if \(n_{s} = 1\).
Order the components by group and put
\[
 B_{0} = \diag(B_{1}, \ldots, B_{h}), \quad
 r_{i} = \sum_{j \in A_{s}}(B_{s})_{ij}\ (i \in A_{s}), \quad
 \mathcal{L}_{s} = \diag(r_{i} : i \in A_{s}) - B_{s}.
\]
Take distinct \(x_{1}, \ldots, x_{h}\), and assume
\(P_{i} \in C_{b}^{3}(\mathbb{R}^{3})\) and \eqref{eq:grouped-coercivity}
for the new matrix \(B_{0}\).
For each \(s\), let \(c_{s} > 0\) and assume
\begin{equation}\label{eq:weighted-graph-data}
 P_{i}(x_{s}) = c_{s} + r_{i}, \quad \nabla P_{i}(x_{s}) = 0 \quad (i \in A_{s}),
 \qquad \nu_*c_{s} \notin \sigma(\mathcal{L}_{s}) \setminus \{0\}.
\end{equation}
The choice of \(P_{i}(x_{s})\) compensates for unequal row sums
so that the components in \(A_{s}\) still coincide. As before put
\(H_{s}=\tfrac{1}{2}\|U_{c_{s}}\|_{2}^{2}\sum_{i\in A_{s}}D^{2}P_{i}(x_{s})\).

\begin{Cor}\label{cor:weighted-graphs}
Under \eqref{eq:weighted-graph-data} and the assumptions above on
\(B_{0}\) and the potentials, the following conclusions hold.
\begin{enumerate}
\item If every \(H_{s}\) is invertible, the conclusions of
Theorem~\ref{thm:grouped-fixed}, including the displacement
formula \eqref{eq:grouped-shift}, hold for \(B = B_{0} + \beta\).
If every \(H_{s}\) is negative definite, the solutions with several
peaks in each region given by Corollary~\ref{cor:grouped-clusters}
also exist.
\item Even if some \(H_{s}\) is singular, the conclusions for
strict maxima in Corollaries~\ref{cor:grouped-strict-maxima}
and~\ref{cor:grouped-clusters} hold if for each \(s\) there is a
closed ball about \(x_{s}\) on which
\begin{equation}\label{eq:weighted-joint-maximum}
 P_{i}(y) \leq P_{i}(x_{s})\ (i \in A_{s}), \qquad
 \sum_{i \in A_{s}} \big(P_{i}(x_{s}) - P_{i}(y) \big) > 0 \quad (y \neq x_{s}).
\end{equation}
\end{enumerate}
In \eqref{eq:weighted-graph-data}, the exclusion of \(\nu_{*} c_{s}\)
from the spectrum of \(\mathcal{L}_{s}\) is necessary and sufficient
for the linearization at \(\mathbf{Q}_{s}^{0}\) in \eqref{eq:grouped-seeds}
with \(\beta = 0\) to have only the three common translations in its kernel.
\end{Cor}
\begin{proof}
Let \(e = (1, \ldots, 1)^{T} \in \mathbb{R}^{n_{s}}\). For \(\zeta \in \mathbb{R}^{n_{s}}\),
\[
 \zeta^{T} \mathcal{L}_{s} \zeta = \frac{1}{2}
 \sum_{i, j \in A_{s}}(B_{s})_{ij}(\zeta_{i} - \zeta_{j})^{2}.
\]
If the sum vanishes, then \(\zeta_{i}=\zeta_{j}\) whenever
\((B_{s})_{ij}>0\). Thus \(\ker\mathcal{L}_{s}=\spn\{e\}\)
by the assumption on \(B_{s}\). By \eqref{eq:weighted-graph-data},
\[
 M_{B_{0}}(x_{s})[A_{s}, A_{s}] = c_{s} I + \mathcal{L}_{s},
 \qquad (c_{s} I + \mathcal{L}_{s})e = c_{s}e.
\]
Thus \(U_{c_{s}}e\) solves the system on \(A_{s}\).
If \(\mathcal{L}_{s}\zeta = d\zeta\), then
\[
 [-\Delta + c_{s} I + \mathcal{L}_{s} - 3 U_{c_{s}}^{2} I](v \zeta)
  = [(L_{c_{s}} + d)v] \zeta .
\]
By \eqref{eq:scalar-spectrum}, the block with \(d = 0\) has only the
three translations in its kernel. For \(d > 0\), \(L_{c_{s}} + d\) has
a nonzero kernel precisely when \(d = \nu_*c_{s}\), in which case it is
spanned by a radial eigenfunction. The block on \(A_{s}^{c}\) is coercive
by \eqref{eq:grouped-coercivity}. This proves the kernel assertion.
Under \eqref{eq:weighted-graph-data} the radial restriction is therefore
invertible by Lemma~\ref{lem:fredholm}.

The implicit function theorem gives the radial continuation
\(\mathbf{Q}_{s}(\cdot\,;y,\beta)\). Lemma~\ref{lem:fredholm}
preserves the kernel condition locally, and
Lemma~\ref{lem:small-negative-part} gives nonnegativity for admissible
\(\beta\) since the negative part tends to zero in \(L^{3}\).
Differentiating at \(x_{s}\) along \(t\beta\) at \(t=0\) gives the source
\(\beta\mathbf{Q}_{s}^{0}\), supported on \(A_{s}^{c}\). The linearization
has separate blocks on \(A_{s}\) and \(A_{s}^{c}\), so the derivative
vanishes on \(A_{s}\) and equals \(R_{s}(\beta)\) of
\eqref{eq:grouped-response} on \(A_{s}^{c}\) if nonempty. Thus
\[
 Q_{s, i}(\cdot\,; x_{s}, \beta) =
 \begin{cases}
 U_{c_{s}} + O_{H^{1}}(\delta^{2}), & i \in A_{s}, \\
 R_{s, i}(\beta) + O_{H^{1}}(\delta^{2}), & i \notin A_{s}.
 \end{cases}
\]
Since \(\nabla P_{i}(x_{s}) = 0\) for \(i \in A_{s}\), \eqref{eq:N-energy-gradient} gives
\[
 D_{y}^{2} C_{s}(x_{s}, 0) = H_{s}, \qquad
 \nabla C_{s}(x_{s}, \beta) = \frac{1}{2} \sum_{i \notin A_{s}}
 \|R_{s, i}(\beta)\|_{2}^{2} \nabla P_{i}(x_{s}) + O(\delta^{3}).
\]
For invertible \(H_{s}\) the implicit function theorem gives
\(\xi_{s}(\beta)\) near \(x_{s}\). Integrating the Hessian along the
segment joining them gives
\[
 [H_{s}+o(1)](\xi_{s}(\beta)-x_{s})=-\nabla C_{s}(x_{s},\beta).
\]
Hence \(\xi_{s}(\beta)-x_{s}=O(\delta^{2})\). The integrated Hessian is
then \(H_{s}+O(\delta)\) by \(C^{3}\) regularity. This proves
\eqref{eq:grouped-shift} if \(h>1\), while \(\beta=0\) if \(h=1\).
Thus Theorem~\ref{thm:N-separated} applies. The strict inequalities
\eqref{eq:grouped-dominance} persist by continuity. Each component
is nonzero in its own region and hence positive everywhere.
If all \(H_{s}<0\), then \(D_{y}^{2}C_{s}\leq -2\kappa I\) near \(x_{s}\)
uniformly for small \(\delta\). This gives the quadratic bound and
boundary gap as in Corollary~\ref{cor:balanced-gradients}, so
Theorem~\ref{thm:cluster-boundary-gap} gives the multiple peaks.

In the case of \eqref{eq:weighted-joint-maximum}, the profile at
\(\beta=0\) is supported on \(A_{s}\) by local radial uniqueness.
Its energy as a function of the constant potentials \(a_{i}\)
on \(A_{s}\) has derivative \(\tfrac{1}{2}\|Q_{s,i}\|_{2}^{2}\)
in \(a_{i}\) by stationarity. These derivatives equal
\(\tfrac{1}{2}\|U_{c_{s}}\|_{2}^{2}\) at \(a_{i}=c_{s}+r_{i}\)
and have a common positive lower bound \(\theta_{s}\) nearby.
Integrating along the segment from \((P_{i}(y))_{i\in A_{s}}\)
to \((P_{i}(x_{s}))_{i\in A_{s}}\) gives, on smaller balls,
\[
 C_{s}(x_{s}, 0) - C_{s}(y, 0)
 \geq \theta_{s} \sum_{i \in A_{s}}(P_{i}(x_{s}) - P_{i}(y)) > 0 \quad (y \neq x_{s}).
\]
For \(i, j\) in different groups at least one of \(Q_{s, i}\),
\(Q_{s, j}\) vanishes identically at \(\beta = 0\), so
\(\partial_{\beta_{ij}}C_{s}(y, 0) = -\int Q_{s, i}Q_{s, j} = 0\).
Hence \(C_{s}(y, \beta) = C_{s}(y, 0) + O(\delta^{2})\) uniformly on the balls.
The strict gap on each boundary persists for small \(\delta\), and the
proofs of Corollaries~\ref{cor:grouped-strict-maxima} and~\ref{cor:grouped-clusters}
apply with the above lower bound in place of \eqref{eq:grouped-max-gap}.
\end{proof}

For example, take \(A_{1} = \{1, 2, 3\}\), \(A_{2} = \{4\}\) and
\[
 B_{1} =\begin{pmatrix}
 0&b&0\\ b&0&2b\\0&2b&0
 \end{pmatrix}, \qquad B_{2} = (0), \qquad b > 0.
\]
Then \(P_{1}(x_{1}), P_{2}(x_{1}), P_{3}(x_{1})\) must equal
\(c_{1} + b, c_{1} + 3b, c_{1} + 2b\), respectively.
The two positive eigenvalues of \(\mathcal{L}_{1}\) are
\((3 - \sqrt{3})b\) and \((3 + \sqrt{3})b\), so the excluded values are
\(b = \nu_{*}c_{1}/(3 \pm \sqrt{3})\). The potentials
\[
 P_{i}(x) = c_{s} + r_{i} - \eta\frac{|x - x_{s}|^{2}}{1 + |x - x_{s}|^{2}}
 \quad (i \in A_{s}), \qquad 0 < \eta < \min_{s}c_{s},
\]
have these values. They give \(H_{s} < 0\) for both groups and
\(M_{B_{0}}(x) \geq (\min_{s}c_{s} - \eta)I\).

\subsection{The linearized spectrum for three equal components}
For one group of three components take \(B_{\Lambda}\) from
\eqref{eq:mass} with nonnegative couplings satisfying \eqref{eq:connected}.
Then the matrix \(\mathcal{L}_{s}\) above is
\[
 D_{B}=\diag(r_{1},r_{2},r_{3})-B_{\Lambda},\qquad
 r_{i}=\sum_{j\ne i}\lambda_{ij}.
\]
Its kernel is \(\mathbb{R}(1,1,1)\).
Denote its eigenvalues, counted with multiplicity, by
\(0 = \mu_{1} < \mu_{2} \leq \mu_{3}\).
For \(c > 0\) take \(a_{i} = c + r_{i}\). Then
\(M(\mathbf{a}, \Lambda) = cI + D_{B} \geq cI\).
Since \(D_{B}(1, 1, 1)^{T} = 0\), the synchronized solution
\(\mathbf{Q} = (U_{c}, U_{c}, U_{c})\) solves \eqref{eq:autonomous}.
Let \(\psi_{c}\) be a positive eigenfunction of \(L_{c}\)
for its negative eigenvalue \(-\nu_{*}c\).

\begin{Prop}\label{prop:synchronized-spectrum}
The linearization \(L_{\mathbf{Q}}\) is orthogonally equivalent to
\begin{equation}\label{eq:synchronized-blocks}
 L_{c} \oplus (L_{c} + \mu_{2}) \oplus (L_{c} + \mu_{3}).
\end{equation}
The Morse index of \(\mathcal{J}_{\mathbf{a}, \Lambda}\) at \(\mathbf{Q}\) on
\(H^{1}(\mathbb{R}^{3})^{3}\) is
\begin{equation}\label{eq:synchronized-index}
 \operatorname{ind}(\mathbf{Q})
 = 1 + \#\{j \in \{2, 3\} : \mu_{j} < \nu_*c\}.
\end{equation}
The kernel of \(L_{\mathbf{Q}}\) on the same space is
\begin{equation}\label{eq:synchronized-kernel}
 \ker L_{\mathbf{Q}}
 = \spn\{\partial_{X_{l}} \mathbf{Q} : 1 \leq l \leq 3\}
 \oplus \{\psi_{c}e:e \in \ker(D_{B} - \nu_{*}cI)\}.
\end{equation}
Thus \(\mathbf{Q}\) is nondegenerate modulo translations precisely when
\(\nu_{*}c \notin \{\mu_{2}, \mu_{3}\}\). In that case
\eqref{eq:autonomous-inverse} holds on the \(L^{2}\)-orthogonal
complement of the translations, uniformly on compact sets of
\((c, \Lambda)\) satisfying these assumptions.
\end{Prop}
\begin{proof}
The three components of \(\mathbf{Q}\) coincide, so \(L_{\mathbf{Q}} = L_{c}I_{3} + D_{B}\).
An orthonormal eigenbasis of \(D_{B}\) gives
\eqref{eq:synchronized-blocks}. By \eqref{eq:scalar-spectrum},
the only negative eigenvalue of \(L_{c}\) is simple, with
eigenfunction \(\psi_{c}\). The kernel of \(L_{c}\) is spanned by
the three derivatives of \(U_{c}\).
For \(j=2,3\),
\[
 (L_{c} + \mu_{j})\psi_{c} = (\mu_{j} - \nu_{*}c)\psi_{c}, \qquad
 \ip{(L_{c} + \mu_{j})v}{v} \geq \mu_{j}\|v\|_{2}^{2}
 \quad(v \perp \psi_{c}).
\]
Thus each \(\mu_{j} < \nu_{*}c\) contributes one negative direction to
\(\mathcal{J}_{\mathbf{a}, \Lambda}''(\mathbf{Q})\), and each
\(\mu_{j} = \nu_{*}c\) contributes one radial kernel direction.
This proves \eqref{eq:synchronized-index} and \eqref{eq:synchronized-kernel}.
Away from equality, Lemma~\ref{lem:fredholm} gives the inverse estimate
uniformly by compactness.
\end{proof}

\begin{Cor}\label{cor:multiple-radial-ground-states}
Suppose that all three couplings equal \(\lambda > 0\) and all three
potential values equal \(c + 2 \lambda\), where \(c > 0\). At
\(3 \lambda = \nu_*c\), the synchronized state has two additional radial
kernel directions, although the coefficient matrix is positive definite.
If \(0 < 3 \lambda < \nu_*c\), there are at least three distinct positive
radial least-energy solutions of the autonomous system centered at the origin.
\end{Cor}
\begin{proof}
When all three couplings are equal,
\(D_{B} = \lambda\big(3I - (1, 1, 1)^{T}(1, 1, 1)\big)\), so
\(\mu_{2} = \mu_{3} = 3\lambda\). At \(3\lambda = \nu_{*}c\),
\eqref{eq:synchronized-kernel} gives two independent radial directions.

If \(0 < 3\lambda < \nu_{*}c\), the synchronized solution has Morse
index three by \eqref{eq:synchronized-index}, whereas
Proposition~\ref{prop:ground-existence} gives a positive radial
least-energy solution of index one. Its cyclic permutations solve
the same system with the same energy. Equality of any two would
force all three components to coincide. By uniqueness for
\eqref{eq:scalar}, they would all equal \(U_{c}\), contradicting
the index computation. Hence the three permutations are distinct.
\end{proof}

\subsection{A simple radial resonance and symmetry breaking}
We vary the coupling between the first two components, keeping
the synchronized solution fixed by varying the corresponding
potentials. R.~Tian and Z.~Zhang \cite{TianZhang2015} studied radial
bifurcation for two coupled equations. For three equations we use
the argument of M.~G.~Crandall and P.~H.~Rabinowitz
\cite[Theorem~1.7]{CrandallRabinowitz1971}.

Fix \(m > 0\) and choose \(\kappa\) with
\[
 0 < \kappa < \nu_*m, \qquad 3 \kappa \neq \nu_*m.
\]
For \(t > 0\), let
\[
 B_{t} =\begin{pmatrix}0&t&\kappa\\t&0&\kappa\\
      \kappa&\kappa&0\end{pmatrix}, \qquad
 D_{t} = \diag(t + \kappa, t + \kappa, 2 \kappa) - B_{t}, \qquad
 M_{t} = mI + D_{t}.
\]
Then \(M_{t} \geq mI\) and \(\mathbf{Q}^{0} = (U_{m}, U_{m}, U_{m})\) solves
\begin{equation}\label{eq:bifurcation-system}
 -\Delta \mathbf{Q} + M_{t}\mathbf{Q} = \mathbf{Q}^{3}\quad\text{in }\mathbb{R}^{3}
\end{equation}
for every \(t > 0\). Set
\[
 t_* = (\nu_*m - \kappa)/2 > 0, \qquad
 e_- = (1,-1, 0)/\sqrt{2}, \qquad \Phi = \psi_{m} e_-,
\]
where \(L_{m} \psi_{m} = -\nu_*m \psi_{m}\), \(\psi_{m} > 0\), and
\(\norm{\psi_{m}}_{2} = 1\).
Write \(\mathcal{S}(v_{1}, v_{2}, v_{3}) = (v_{2}, v_{1}, v_{3})\).

\begin{Prop}\label{prop:explicit-radial-bifurcation}
At \(t = t_{*}\) the kernel of the linearization at \(\mathbf{Q}^{0}\) on
radial functions is \(\spn\{\Phi\}\). There are \(a_{0} > 0\) and
a smooth curve of positive radial solutions of
\eqref{eq:bifurcation-system},
\[
 a\longmapsto(\mathbf{Q}^{(a)}, t(a))
 \in H^{1}_{\rm rad}(\mathbb{R}^{3})^{3} \times (0, \infty),
 \qquad |a| < a_{0},
\]
such that
\begin{equation}\label{eq:bifurcation-expansion}
 \mathbf{Q}^{(a)} = \mathbf{Q}^{0} + a\Phi + O_{H^{1}}(a^{2}), \qquad
 t(a) = t_{*} + O(a^{2}), \qquad
 \int (\mathbf{Q}^{(a)} - \mathbf{Q}^{0})\cdot\Phi = a.
\end{equation}
Moreover \(t(-a) = t(a)\) and \(\mathbf{Q}^{(-a)} = \mathcal{S}\mathbf{Q}^{(a)}\).
The three solutions \(\mathbf{Q}^{0}, \mathbf{Q}^{(a)}, \mathbf{Q}^{(-a)}\) at \(t = t(a)\)
are distinct for every sufficiently small \(a \neq 0\).

Every radial solution sufficiently close to \((\mathbf{Q}^{0}, t_{*})\)
lies on the synchronized branch or on this curve. Along the
synchronized branch the constant in \eqref{eq:autonomous-inverse}
cannot remain bounded as \(t \to t_{*}\).
\end{Prop}
\begin{proof}
The orthonormal eigenvectors
\((1,1,1)/\sqrt{3}\), \(e_{-}\), \((1,1,-2)/\sqrt{6}\) of \(D_{t}\)
have eigenvalues \(0,2t+\kappa,3\kappa\). The first and third blocks
in \eqref{eq:synchronized-blocks}, ordered by these eigenvectors,
are invertible on radial functions since \(3\kappa\ne\nu_{*}m\).
The middle block is \(L_{m}+2t+\kappa\). Hence the radial kernel at
\(t_{*}\) is \(\spn\{\Phi\}\) and the linearization \(\mathcal{L}_{t}\) at \(\mathbf{Q}^{0}\) satisfies
\begin{equation}\label{eq:crossing-eigenvalue}
 \mathcal{L}_{t} \Phi = 2(t - t_*) \Phi.
\end{equation}

For a radial solution near \(\mathbf{Q}^{0}\) write \(\mathbf{Q} = \mathbf{Q}^{0} + v\) and split
\[
 v = a\Phi + w, \qquad a = \int v\cdot\Phi, \qquad \int w\cdot\Phi = 0.
\]
On \(\mathcal{X} = H^{1}_{\rm rad}(\mathbb{R}^{3})^{3}\) the equation
for \(v\) becomes
\[
 F(v, t) = \mathcal{L}_{t}v - 3\mathbf{Q}^{0}v^{2} - v^{3} = 0.
\]
For \(f \in \mathcal{X}^{*}\) set
\(\mathcal{R}f = f - \langle f, \Phi\rangle\Phi\).
As in Lemma~\ref{lem:fredholm}, the radial restriction of
\(\mathcal{L}_{t_{*}}\) is Fredholm of index zero. Its range has
codimension one and annihilates \(\Phi\) by self-adjointness.
Hence the map
\[
 \mathcal{L}_{t_{*}}:\mathcal{X} \cap \Phi^{\perp}
 \longrightarrow \{f \in \mathcal{X}^{*}:\langle f, \Phi\rangle = 0\}
\]
is an isomorphism, where orthogonality is in \(L^{2}\).
The implicit function theorem gives a unique small solution
\(w=w(\cdot\,;a,t)\perp\Phi\), smooth near \((0,t_{*})\), of
\(\mathcal{R} F(a\Phi+w,t)=0\). Since \(F(0,t)=0\), \(w(\cdot\,;0,t)=0\).
Differentiating at \(a=0\) gives
\[
 \mathcal{R}\mathcal{L}_{t}\partial_{a}w(\cdot\,; 0, t)
 = -\mathcal{R}\mathcal{L}_{t}\Phi = 0
\]
by \eqref{eq:crossing-eigenvalue}. Since \(\mathcal{R}\mathcal{L}_{t}\) remains
invertible on \(\mathcal{X}\cap\Phi^{\perp}\) for \(t\) near \(t_{*}\),
\(\partial_{a}w(\cdot\,;0,t)=0\).

The remaining equation is
\[
 0 = \langle F(a\Phi + w, t), \Phi\rangle = a h(a, t).
\]
The pairing vanishes at \(a = 0\), so integration of its \(a\)-derivative
gives a smooth \(h\) with
\[
 h(0, t) = \langle \mathcal{L}_{t} \Phi, \Phi \rangle = 2(t - t_*).
\]
Since \(\partial_{t} h(0, t_*) = 2\), the implicit function theorem gives a
unique local curve \(t = t(a)\) of zeros of \(h\).
Thus \(a=0\) gives \(\mathbf{Q}^{0}\), and for \(a\ne 0\) the only
nearby solution with this projection is
\[
 \mathbf{Q}^{(a)} = \mathbf{Q}^{0} + a\Phi + w(\cdot\,; a, t(a)).
\]

The interchange \(\mathcal{S}\) commutes with \(F\) and \(\mathcal{R}\)
and sends \(\Phi\) to \(-\Phi\). Uniqueness in the projected equation
gives \(w(\cdot\,;-a, t) = \mathcal{S}w(\cdot\,; a, t)\).
Thus the pairing with \(\Phi\) is odd in \(a\) and \(h\) is even.
Uniqueness of the root of \(h(a, \cdot)\) gives \(t(-a) = t(a)\).
In particular, \(t'(0) = 0\). Since \(w\) and \(\partial_{a}w\)
vanish at \(a = 0\), this proves \eqref{eq:bifurcation-expansion}.
The three values \(0, a,-a\) of \(\int(\mathbf{Q} - \mathbf{Q}^{0})\cdot\Phi\)
distinguish the solutions when \(a \neq 0\).

Finally,
\(\|(\mathbf{Q}^{(a)})^{-}\|_{3} \leq C\|\mathbf{Q}^{(a)} - \mathbf{Q}^{0}\|_{H^{1}} = O(|a|)\).
Lemma~\ref{lem:small-negative-part} with \(\varepsilon = 1\)
and \eqref{eq:connected} give positivity of all three components.
Since \(\Phi\) is orthogonal to the translations,
\eqref{eq:crossing-eigenvalue} gives the following lower bound on the
best constant in \eqref{eq:autonomous-inverse} at \(\mathbf{Q}^{0}\),
\[
 \frac{\|\Phi\|_{H^{1}}}{\|\mathcal{L}_{t}\Phi\|_{H^{-1}}}
 = \frac{\|\Phi\|_{H^{1}}}{2|t - t_{*}|\,\|\Phi\|_{H^{-1}}}
 \longrightarrow \infty\quad(t \to t_{*}, \ t \neq t_{*}).
\]
\end{proof}

\section{Peak displacements for the two-center solution}\label{sec:spatial-response}
For the solution of Theorem~\ref{thm:uniform}, let \(y_{s, \varepsilon}\)
be the center fixed by the orthogonality conditions
\eqref{eq:orthogonality} and \(x_{s, \varepsilon}\) the nearby maximum
point of \(|u_{\varepsilon, \Lambda}|\). We determine the two terms in
\[
 x_{s, \varepsilon} - \xi_{s}(\Lambda)
 = \big(y_{s, \varepsilon} - \xi_{s}(\Lambda)\big)
  +\big(x_{s, \varepsilon} - y_{s, \varepsilon}\big).
\]
The first displacement comes from the reduced energy, the second
from the local shape of the solution. Both depend on the first
correction to \(\mathbf{Q}_{s}\). We use Assumption~\ref{ass:uniform}
and the norms in \eqref{eq:normalized-norms} throughout.

\subsection{The first correction to each radial solution}
For \(y \in \overline{V}_{s}\) and \(\Lambda \in K\), write
\(\mathbf{Q}_{s} = \mathbf{Q}_{s}(\cdot\,; y, \Lambda)\) and set
\[
 L_{s} = -\Delta + M_{\Lambda}(y) - 3\diag(Q_{s, 1}^{2}, Q_{s, 2}^{2}, Q_{s, 3}^{2}),
 \qquad Z_{s, l} = \partial_{X_{l}}\mathbf{Q}_{s}.
\]
Let \(\mathcal{P}_{s}\) be the \(L^{2}\) projection onto
\(\spn\{Z_{s, 1}, Z_{s, 2}, Z_{s, 3}\}\), with Gram matrix \(g_{s}\)
as in \eqref{eq:gram}. The term of order \(\varepsilon\) in
\(\big(M_{\Lambda}(y + \varepsilon X) - M_{\Lambda}(y)\big)\mathbf{Q}_{s}\)
is \(\varepsilon h_{s}\), where
\begin{equation}\label{eq:spatial-source}
 (h_{s})_{i}(X\,; y, \Lambda)
 = (X\cdot\nabla P_{i}(y))Q_{s, i}(X\,; y, \Lambda).
\end{equation}
Since \(\int X_{j}\partial_{X_{l}}Q_{s,i}^{2}
= -\delta_{jl}\int Q_{s,i}^{2}\), \eqref{eq:general-gradient}
and \eqref{eq:gram} give
\begin{equation}\label{eq:spatial-source-projection}
 \int h_{s} \cdot Z_{s, l} = -\partial_{y_{l}} C_{s}(y, \Lambda), \qquad
 \mathcal{P}_{s}h_{s}
 = -\sum_{l = 1}^{3}(g_{s}^{-1}\nabla_{y}C_{s})_{l} Z_{s,l}.
\end{equation}
Although \(\mathcal{P}_{s} h_{s} = 0\) at \(y = \xi_{s}(\Lambda)\), we need the
projected equation for nearby \(y\) to differentiate the reduced energy.
\begin{Lem}\label{lem:spatial-response}
There is a unique \(\Phi_{s}(\cdot\,; y, \Lambda) \in H^{1}(\mathbb{R}^{3})^{3}\)
such that
\begin{equation}\label{eq:spatial-response-equation}
 L_{s} \Phi_{s} = -(I - \mathcal{P}_{s})h_{s}, \qquad
 \int \Phi_{s} \cdot Z_{s, l} = 0 \quad (l = 1, 2, 3).
\end{equation}
This family is \(C^{1}\) in \((y, \Lambda)\) and odd in \(X\). For some
\(\sigma > 0\), uniformly in the parameters,
\begin{equation}\label{eq:spatial-response-localization}
 \norm{e^{\sigma \rho} \Phi_{s}}_{H^{3}} + \sum_{j} \norm{e^{\sigma \rho} \partial_{\theta_{j}} \Phi_{s}}_{H^{3}} \leq C,
 \qquad \theta = (y, \Lambda).
\end{equation}
\end{Lem}
\begin{proof}
For \(f_{s}=-(I-\mathcal{P}_{s})h_{s}\) apply Lemma~\ref{lem:fredholm}
to \eqref{eq:autonomous-augmented} with data \((f_{s},0)\).
Testing against \(Z_{s,l}\) gives \((g_{s}b)_{l}=-\int f_{s}\cdot Z_{s,l}=0\).
Thus \(b=0\), proving existence and uniqueness. The augmented
operator and data are \(C^{1}\) in \(\theta\), so \(\Phi_{s}\) is \(C^{1}\)
in \(H^{1}\). Since \(f_{s}\) is odd and the coefficients are even,
\(-\Phi_{s}(-X)\) solves the same problem and equals \(\Phi_{s}(X)\)
by uniqueness.

By \eqref{eq:localization} and \eqref{eq:spatial-source-projection}, for some
\(\sigma > 0\) we have
\[
 \sum_{| \gamma| \leq 1} \|e^{2 \sigma \rho} \partial_{\theta}^{\gamma} f_{s}\|_{H^{1}} \leq C .
\]

For \(L_{s} v = f\), the matrix \(M_{\Lambda}(y) - 3 \diag(Q_{s, i}^{2})\)
is bounded below by \(\mu I/2\) outside a fixed ball. Testing by
\(e^{2 \sigma \min(\rho, N)} v\) as in Lemma~\ref{lem:localization}, with
\(\sigma^{2} < \mu/4\), and letting \(N \rightarrow \infty\) gives
\[
 \|e^{\sigma \rho} v\|_{H^{1}} \leq C(\|v\|_{H^{1}} + \|e^{\sigma \rho} f\|_{2}).
\]
The lower order coefficients in the equation for \(e^{\sigma \rho} v\)
are uniformly bounded in \(W^{1, \infty}\). Two applications of the
elliptic estimate give
\[
 \|e^{\sigma \rho} v\|_{H^{3}}
 \leq C(\|v\|_{H^{1}} + \|e^{\sigma \rho} f\|_{H^{1}}).
\]
Use this estimate first for \(\Phi_{s}\), then for
\[
 L_{s}\partial_{\theta_{j}}\Phi_{s}
 = \partial_{\theta_{j}}f_{s} - (\partial_{\theta_{j}}L_{s})\Phi_{s},
\]
where \(\partial_{\theta_{j}}L_{s}\) acts by multiplication by a
matrix uniformly bounded in \(W^{1, \infty}\) by \eqref{eq:localization}.
This gives \eqref{eq:spatial-response-localization}. Interior elliptic
estimates give local \(H^{3}\) continuity of \(\Phi_{s}\) and its
first parameter derivatives. For \(0<\sigma'<\sigma\), the weighted
\(H^{3}\) norms with exponent \(\sigma'\) outside \(B_{R}\) are at most
\(Ce^{-(\sigma-\sigma')R}\), giving continuity in this weaker weighted norm.
\end{proof}

\subsection{The error after the first correction}
To apply \eqref{eq:projected-inverse} we impose orthogonality
at both centers. For \(a=(y_{1},y_{2})\) set
\begin{equation}\label{eq:spatial-global-response}
 \begin{aligned}
 S_{a}^{0}(x)&= \varepsilon\sum_{s = 1}^{2}
 \Phi_{s}\left(\frac{x - y_{s}}{\varepsilon}\,; y_{s}, \Lambda\right), \\
 S_{a}&= (I - \Pi_{a})S_{a}^{0}, \qquad \eta_{a} = \phi_{a} - S_{a}.
 \end{aligned}
\end{equation}
Then \(S_{a},\eta_{a}\in E_{a}\). In \(\ipz{S_{a}^{0}}{Z_{s,l,a}}\)
the term at \(y_{s}\) is zero by \eqref{eq:spatial-response-equation}.
Since the centers remain a fixed distance apart, the other term is
\(O(\varepsilon e^{-c/\varepsilon})\) by \eqref{eq:localization}
and \eqref{eq:spatial-response-localization}. Thus
\eqref{eq:gram} and \eqref{eq:projection} give
\begin{equation}\label{eq:response-global-projection}
 \en{\Pi_{a} S_{a}^{0}} \leq C \varepsilon e^{-c/\varepsilon}, \qquad
 \en{S_{a}} \leq C \varepsilon.
\end{equation}
The same bounds hold for first center and coupling derivatives in
the coordinates of \eqref{eq:coordinate-map}. Near \(y_{s}\) the translated
argument \((x - y_{s})/\varepsilon\) stays fixed. Away from \(y_{s}\) the exponential
decay absorbs the factor \(\varepsilon^{-1}\) from differentiation after decreasing
\(c\). The pairings at the same center vanish for all parameters.

\begin{Lem}\label{lem:peak-energy-comparison}
Uniformly for \(a \in \overline{V}_{1} \times \overline{V}_{2}\)
and \(\Lambda \in K\),
\begin{align}
 \en{\phi_{a} - S_{a}^{0}}&\leq C \varepsilon^{2},\label{eq:peak-profile-error}\\
 F_{\varepsilon}(a, \Lambda)&= I_{\varepsilon, \Lambda}(W_{a} + S_{a}^{0}) + O_{C^{1}}(\varepsilon^{3}).
 \label{eq:peak-energy-comparison}
\end{align}
\end{Lem}
\begin{proof}
Let \(\psi \in E_{a}\). We first show that
\begin{equation}\label{eq:peak-projected-error}
 |r_{a}[\psi] + B_{a}(S_{a}, \psi)| \leq C \varepsilon^{2} \en \psi .
\end{equation}
By \eqref{eq:response-global-projection} we may replace \(S_{a}\)
by \(S_{a}^{0}\) up to an exponentially small error. At the \(s\)-th
center write
\[
 \mathbf{Q} = \mathbf{Q}_{s}(\cdot\,; y_{s}, \Lambda), \qquad
 \Phi = \Phi_{s}(\cdot\,; y_{s}, \Lambda), \qquad
 D = M_{\Lambda}(y_{s} + \varepsilon X) - M_{\Lambda}(y_{s}).
\]
By \eqref{eq:residual} and \eqref{eq:bilinear}, this center contributes
the integral against \(\psi(y_{s}+\varepsilon X)\) of
\[
 D\mathbf{Q} + \varepsilon L_{s} \Phi + \varepsilon D\Phi
 = \varepsilon \mathcal{P}_{s} h_{s} + \big(D\mathbf{Q} - \varepsilon h_{s}\big) + \varepsilon D\Phi,
\]
by \eqref{eq:spatial-response-equation}.
By orthogonality,
\[
 \varepsilon\int(\mathcal{P}_{s}h_{s})(X)\cdot\psi(y_{s} + \varepsilon X)\dd X
 = -\varepsilon\sum_{l = 1}^{3}(g_{s}^{-1}\nabla_{y}C_{s})_{l}
   \ipz{Z_{s,l,a}}{\psi} = 0.
\]
Taylor's formula, \eqref{eq:localization} and
\eqref{eq:spatial-response-localization} give
\[
 \|D\mathbf{Q} - \varepsilon h_{s}\|_{2} + \varepsilon\|D\Phi\|_{2}
 \leq C\varepsilon^{2} \big(\||X|^{2} \mathbf{Q}\|_{2} + \||X|\Phi\|_{2}\big)
 \leq C\varepsilon^{2}.
\]
Since \(\|\psi(y_{s} + \varepsilon\,\cdot)\|_{2} \leq C\en\psi\) and the mixed
terms are \(O(e^{-c/\varepsilon})\en\psi\) by separation, we obtain
\eqref{eq:peak-projected-error}.

By \eqref{eq:projected-nonlinear},
\[
 B_{a}(\eta_{a}, \psi) = -r_{a}[\psi] - B_{a}(S_{a}, \psi) + \ipz{N_{a}(\phi_{a})} \psi .
\]
By \eqref{eq:nonlinear-bounds} and \(\en{\phi_{a}} \leq C \varepsilon\), the last term
is bounded by \(C \varepsilon^{2} \en \psi\). Applying \eqref{eq:projected-inverse}
on \(E_{a}\) gives \(\en{\eta_{a}} \leq C \varepsilon^{2}\). Since
\(\phi_{a} - S_{a}^{0} = \eta_{a} - \Pi_{a} S_{a}^{0}\), \eqref{eq:response-global-projection}
gives \eqref{eq:peak-profile-error}.

For every choice of parameters \(\eta_{a}\in E_{a}\), so
\eqref{eq:projected-nonlinear} gives \(I'(u_{a})[\eta_{a}]=0\)
for \(u_{a}=W_{a}+\phi_{a}\) and \(I=I_{\varepsilon,\Lambda}\).
Since \(W_{a}+S_{a}=u_{a}-\eta_{a}\), Taylor's formula yields
\[
 F_{\varepsilon}(a, \Lambda) - I(W_{a} + S_{a})
 = -\int_{0}^{1}(1 - t)I''(u_{a} - t \eta_{a})[\eta_{a}, \eta_{a}] \dd t .
\]
Use the coordinates in \eqref{eq:coordinate-map} and let a dot denote
any first center or coupling derivative at the reference parameters.
By \eqref{eq:translated-estimate}, \eqref{eq:known-transformed-bounds}
and \eqref{eq:response-global-projection},
\[
 \en{\widehat{u}_{a}} + \en{\dot{\widehat{u}}_{a}} \leq C, \qquad
 \en{\widehat \eta_{a}} \leq C \varepsilon^{2}, \qquad
 \en{\dot{\widehat \eta}_{a}} \leq C \varepsilon .
\]
By \eqref{eq:transformed-energy} and \eqref{eq:scaled-embedding},
the bilinear form \(\widehat{I}''(\widehat{u}_{a} - t \widehat \eta_{a})\) and
its first derivatives are uniformly bounded for \(0 \leq t \leq 1\).
The integral is therefore \(O(\varepsilon^{4})\). Differentiating
either copy of \(\widehat{\eta}_{a}\) gives
\(O(\|\widehat{\eta}_{a}\|_{\varepsilon}
\|\dot{\widehat{\eta}}_{a}\|_{\varepsilon})=O(\varepsilon^{3})\).
All other terms are \(O(\varepsilon^{4})\). Replacing \(S_{a}\) by
\(S_{a}^{0}\) costs \(O_{C^{1}}(e^{-c/\varepsilon})\) by
\eqref{eq:response-global-projection}, proving \eqref{eq:peak-energy-comparison}.
\end{proof}

\subsection{Displacement of the centers fixed by orthogonality}
The terms of order \(\varepsilon\) in the energy vanish by radial
symmetry and the equation for \(\mathbf{Q}_{s}\). Define
\begin{equation}\label{eq:spatial-energy-coefficient}
 \mathcal{D}_{s}(y, \Lambda)
 = \frac{1}{12}\sum_{i = 1}^{3}\Delta P_{i}(y)
   \int_{\mathbb{R}^{3}}|X|^{2} Q_{s, i}^{2}\dd X
 +\frac{1}{2}\int_{\mathbb{R}^{3}}h_{s}\cdot\Phi_{s}\dd X.
\end{equation}
The functions in the integrals are evaluated at \((X\,; y,\Lambda)\).
\begin{Prop}\label{prop:spatial-displacement}
Under Assumption~\ref{ass:uniform}, the normalized reduced energy and the centers fixed by
\eqref{eq:orthogonality} satisfy
\begin{align}
 F_{\varepsilon}(a, \Lambda)
 &= \sum_{s = 1}^{2} \big[C_{s}(y_{s}, \Lambda) + \varepsilon^{2} \mathcal{D}_{s}(y_{s}, \Lambda) \big] + o_{C^{1}}(\varepsilon^{2}),\label{eq:explicit-spatial-energy}\\
 y_{s, \varepsilon}
 &= \xi_{s}(\Lambda) - \varepsilon^{2}
 [D_{y}^{2} C_{s}(\xi_{s}(\Lambda), \Lambda)]^{-1}
  \nabla_{y} \mathcal{D}_{s}(\xi_{s}(\Lambda), \Lambda) + o(\varepsilon^{2}).\label{eq:explicit-spatial-shift}
\end{align}
The remainders are uniform on the compact parameter sets, with
\(C^{1}\) referring to both centers and couplings.
\end{Prop}
\begin{proof}
By \eqref{eq:peak-energy-comparison} it suffices to expand
\(I_{\varepsilon, \Lambda}(W_{a} + S_{a}^{0})\). Separation and the decay estimates
\eqref{eq:localization} and \eqref{eq:spatial-response-localization} give
\(O_{C^{1}}(e^{-c/\varepsilon})\) for all integrals involving both centers.
For a single center let \(y=y_{s}\) and use \(\mathbf{Q},\Phi,D\)
as in the proof of Lemma~\ref{lem:peak-energy-comparison}.
Changing variables as in \eqref{eq:single-energy} gives the contribution
\[
 \mathcal{J}_{\mathbf{P}(y), \Lambda}(\mathbf{Q} + \varepsilon\Phi)
 +\frac{1}{2}\int D(\mathbf{Q} + \varepsilon\Phi)\cdot(\mathbf{Q} + \varepsilon\Phi).
\]
The first variation at \(\mathbf{Q}\) vanishes and
\(\int Q_{i}\Phi_{i}^{3}=0\) by oddness. Moreover
\(\ip{L_{s}\Phi}{\Phi}=-\int h_{s}\cdot\Phi\) by
\eqref{eq:spatial-response-equation}. Thus
\[
 \mathcal{J}_{\mathbf{P}(y), \Lambda}(\mathbf{Q} + \varepsilon\Phi)
 = C_{s}(y, \Lambda) - \frac{\varepsilon^{2}}{2}\int h_{s}\cdot\Phi
 -\frac{\varepsilon^{4}}{4}\sum_{i}\int\Phi_{i}^{4}.
\]

We next expand the potential term, including its first derivatives.
For \(A = P_{i}\) or \(A = \partial_{y_{j}} P_{i}\),
\[
 \begin{aligned}
 &\frac{A(y + \varepsilon X) - A(y) - \varepsilon \nabla A(y) \cdot X}{\varepsilon^{2}} - \frac{1}{2} X^{T} D^{2} A(y)X\\
 &\qquad = \int_{0}^{1}(1 - t)X^{T} \big[D^{2} A(y + t \varepsilon X) - D^{2} A(y) \big]X \,dt .
 \end{aligned}
\]
The right side tends to zero uniformly on compact sets of \((y,X)\)
and is bounded by \(C|X|^{2}\). Since \(D\) is independent of \(\Lambda\),
coupling derivatives act only on the profiles. By \eqref{eq:localization}
and \eqref{eq:spatial-response-localization}, the profiles and their
first derivatives in the parameters are bounded by \(Ce^{-\sigma|X|}\).
Consequently the contribution from \(|X|>R\) after division by
\(\varepsilon^{2}\) is bounded by
\(C\int_{|X|>R}|X|^{2}e^{-\sigma|X|}\dd X\) uniformly in the parameters.
The integrated remainder is therefore \(o_{C^{1}}(\varepsilon^{2})\).
Since \(h_{s}\) is odd, \(\int h_{s}\cdot\mathbf{Q} = 0\).
Using radial symmetry in the last equality, we obtain
\[
 \begin{aligned}
 &\frac{1}{2}\int D(\mathbf{Q} + \varepsilon\Phi)\cdot(\mathbf{Q} + \varepsilon\Phi)\\
 &\quad = \varepsilon^{2}\bigg(
 \frac{1}{4}\sum_{i,k,l}\partial_{kl}P_{i}(y)\int X_{k}X_{l}Q_{i}^{2}
 + \int h_{s}\cdot\Phi\bigg) + o_{C^{1}}(\varepsilon^{2})\\
 &\quad = \varepsilon^{2}\bigg(
 \frac{1}{12}\sum_{i}\Delta P_{i}(y)\int |X|^{2}Q_{i}^{2}
 + \int h_{s}\cdot\Phi\bigg) + o_{C^{1}}(\varepsilon^{2}).
 \end{aligned}
\]
Adding the two
expansions gives \eqref{eq:explicit-spatial-energy} with the coefficient
\eqref{eq:spatial-energy-coefficient}.

At the critical point of \(F_{\varepsilon}\),
\eqref{eq:uniform-estimates} gives
\(y_{s,\varepsilon}=\xi_{s}+O(\varepsilon^{2})\), where
\(\xi_{s}=\xi_{s}(\Lambda)\). Since \(\nabla_{y}\mathcal{D}_{s}\)
is uniformly continuous, \eqref{eq:explicit-spatial-energy} gives
\[
 0=D^{2}_{y}C_{s}(\xi_{s},\Lambda)(y_{s,\varepsilon}-\xi_{s})
  +\varepsilon^{2}\nabla_{y}\mathcal{D}_{s}(\xi_{s},\Lambda)
  +o(\varepsilon^{2}).
\]
The Hessian of \(C_{s}\) is uniformly invertible by
Assumption~\ref{ass:uniform}, which gives \eqref{eq:explicit-spatial-shift}.
\end{proof}

\subsection{Displacement of the actual peaks}
Fix \(y_{s}=y_{s,\varepsilon}\) from \eqref{eq:explicit-spatial-shift}.
To locate the maximum near \(y_{s}\) we need derivatives in \(X\)
at a fixed parameter \(y\). Put
\[
 \mathcal{H}_{s}(y, \Lambda) =
 D_{X}^{2}\big(\tfrac{1}{2}|\mathbf{Q}_{s}|^{2}\big)(0\,; y, \Lambda), \qquad
 b_{s}(y, \Lambda) = \nabla_{X}(\mathbf{Q}_{s}\cdot\Phi_{s})(0\,; y, \Lambda).
\]
\begin{Cor}\label{cor:actual-maximum}
Under Assumption~\ref{ass:uniform}, \(|u_{\varepsilon, \Lambda}|\) has exactly two local maxima
\(x_{s, \varepsilon}\), one near each \(y_{s}\). Uniformly on the compact parameter set,
\begin{equation}\label{eq:actual-maximum}
 x_{s, \varepsilon} = y_{s} - \varepsilon^{2} \mathcal{H}_{s}(y_{s}, \Lambda)^{-1} b_{s}(y_{s}, \Lambda) + O(\varepsilon^{3}).
\end{equation}
In particular, for \(\xi_{s} = \xi_{s}(\Lambda)\) and \(H_{s} = D_{y}^{2} C_{s}(\xi_{s}, \Lambda)\),
\begin{equation}\label{eq:peak-displacement}
 x_{s, \varepsilon} = \xi_{s} - \varepsilon^{2} \big[
 H_{s}^{-1} \nabla_{y} \mathcal{D}_{s}(\xi_{s}, \Lambda) + \mathcal{H}_{s}(\xi_{s}, \Lambda)^{-1} b_{s}(\xi_{s}, \Lambda) \big] + o(\varepsilon^{2}).
\end{equation}
\end{Cor}
\begin{proof}
Write \(u = u_{\varepsilon, \Lambda}\). By \eqref{eq:global-decay} we can fix \(R\) so
large that \(|u|^{2} \leq \mu/2\) outside \(\bigcup_{s} B_{R \varepsilon}(y_{s})\). There
\[
 \varepsilon^{2} \Delta(|u|^{2}/2)
 = \varepsilon^{2} |\nabla u|^{2} + u^{T} M_{\Lambda}(x)u - \sum_{i} u_{i}^{4}
 \geq (\mu - |u|^{2})|u|^{2} > 0,
\]
since at least one component is positive by Theorem~\ref{thm:uniform}.
Thus every local maximum of \(|u|\) lies in one of the two balls.

Fix \(s\). In \(B_{2R}\) put
\[
 v(X) = u(y_{s} + \varepsilon X), \qquad G(X) = \tfrac{1}{2}|v(X)|^{2},
 \qquad \mathbf{Q} = \mathbf{Q}_{s}(\cdot\,; y_{s}, \Lambda), \qquad
 \Phi = \Phi_{s}(\cdot\,; y_{s}, \Lambda).
\]
In each irreducible block on which \(\mathbf{Q}\) is nonzero,
its components are positive by the strong maximum principle.
By Lemma~\ref{lem:positive-autonomous-common-center},
\(Q_{i}'(r) < 0\) for \(r > 0\) and \(Q_{i}''(0) < 0\) for these components.
Consequently,
\[
 \mathcal{H}_{s}(y_{s}, \Lambda)
 = \big(\mathbf{Q}(0)\cdot \mathbf{Q}''(0)\big)I_{3} \leq -cI_{3}.
\]
The constant is uniform by compactness. Likewise, the radial derivative
of \(|\mathbf{Q}|^{2}/2\) is uniformly negative on each fixed annulus
\(r \leq |X| \leq R\) with \(r > 0\).
Since \(|y_{s} - \xi_{s}(\Lambda)| = O(\varepsilon^{2})\), we may replace
the profile in \eqref{eq:uniform-local-limit} by \(\mathbf{Q}\).
Hence for some fixed \(0 < r < R\)
and all small \(\varepsilon\),
\[
 D^{2}G \leq -c I_{3}/2 \quad (|X| \leq r), \qquad
 X \cdot \nabla G < 0 \quad (r \leq |X| \leq R).
\]
The maximum on \(\overline{B}_{r}\) is attained in the interior and is unique
by strict concavity. There is no other critical point in \(B_{R}\).
Denote this maximum point by \(X_{\varepsilon} = (x_{s, \varepsilon} - y_{s})/\varepsilon\).

To estimate the error in \(C^{1}\), put
\(V=\mathbf{Q}+\varepsilon\Phi\) and \(z=v-V\).
The contribution of the other center to \(W_{a}+S_{a}^{0}\)
is exponentially small on \(B_{2R}\) in the \(X\) coordinates.
By \eqref{eq:peak-profile-error} and \eqref{eq:spatial-source-projection},
\[
 \|z\|_{H^{1}(B_{2R})}\leq C_{R}\varepsilon^{2},\qquad
 \|\mathcal{P}_{s}h_{s}\|_{L^{\infty}(B_{2R})}
 \leq C_{R}|\nabla_{y}C_{s}(y_{s},\Lambda)|\leq C_{R}\varepsilon^{2},
\]
where we used \eqref{eq:uniform-estimates} for the last inequality.
Write \(M(X) = M_{\Lambda}(y_{s} + \varepsilon X)\).
Since \((M(X)-M_{\Lambda}(y_{s}))\mathbf{Q}=\varepsilon h_{s}+O_{R}(\varepsilon^{2})\),
\eqref{eq:spatial-response-equation} gives on \(B_{2R}\)
\[
 \begin{aligned}
 R_{V} &= -\Delta V + M(X)V - V^{3} \\
 &= \varepsilon(h_{s} + L_{s}\Phi) + O_{L^{\infty}}(\varepsilon^{2})
 = \varepsilon \mathcal{P}_{s} h_{s} + O_{L^{\infty}}(\varepsilon^{2}).
 \end{aligned}
\]
In the equation
\[
 -\Delta z = \big[\diag(v_{i}^{2} + v_{i} V_{i} + V_{i}^{2}) - M(X) \big]z - R_{V}
\]
the coefficient of \(z\) is uniformly bounded by \eqref{eq:global-decay}
and \eqref{eq:spatial-response-localization}. Interior \(W^{2, 6}\) estimates
and \(H^{1}(B_{2 R}) \hookrightarrow L^{6}(B_{2 R})\) therefore give
\[
 \|z\|_{C^{1}(B_{R})} \leq C_{R} \big(\|z\|_{L^{6}(B_{2 R})} + \|R_{V}\|_{L^{6}(B_{2 R})} \big)
 \leq C_{R} \varepsilon^{2} .
\]
It follows that
\[
 \nabla G = \nabla(|\mathbf{Q}|^{2}/2) + \varepsilon \nabla(\mathbf{Q} \cdot \Phi)
 + O_{L^{\infty}(B_{R})}(\varepsilon^{2}).
\]
Since \(\nabla \mathbf{Q}(0) = 0\), we have \(|\nabla G(0)| = O(\varepsilon)\).
As \(\nabla G(X_{\varepsilon}) = 0\), strict concavity gives
\[
 \frac{c}{2}|X_{\varepsilon}|^{2}
 \leq -\int_{0}^{1} X_{\varepsilon}^{T} D^{2}G(tX_{\varepsilon})X_{\varepsilon}\dd t
 = \nabla G(0)\cdot X_{\varepsilon}.
\]
Thus \(X_{\varepsilon} = O(\varepsilon)\).
The equations for \(\mathbf{Q}, \Phi\) and interior elliptic estimates give
uniform \(C^{3}\) and \(C^{2}\) bounds, respectively, on \(B_{R}\).
Expanding at the origin, we obtain
\[
 0 = \nabla G(X_{\varepsilon})
 = \mathcal{H}_{s} X_{\varepsilon} + \varepsilon b_{s}
 + O(|X_{\varepsilon}|^{2} + \varepsilon |X_{\varepsilon}| + \varepsilon^{2}).
\]
The remainder is \(O(\varepsilon^{2})\). Multiplying by
\(\mathcal{H}_{s}^{-1}\) and using
\(x_{s, \varepsilon} - y_{s} = \varepsilon X_{\varepsilon}\) gives
\eqref{eq:actual-maximum}. Substitution of \eqref{eq:explicit-spatial-shift}
and uniform continuity of \(\mathcal{H}_{s}, b_{s}\) yield
\eqref{eq:peak-displacement}.
\end{proof}

To see that the order \(\varepsilon^{2}\) for the centers in \eqref{eq:uniform-estimates} is sharp,
take \(\lambda_{2} = \lambda_{3} = 0\) in Assumption~\ref{ass:small} and choose
\(\nabla \Delta P_{3}(x_{2}) \neq 0\), for instance by taking
\(P_{3}(x_{2} + z) = c + |z|^{2} + z_{1}^{3}\) near \(z = 0\), with \(c > 0\).
A smooth cutoff in \(|z| < 1/2\) extends this potential by the
constant \(c\) outside that ball while keeping \(P_{3} \geq c\).
By local uniqueness of the radial branch through \(\mathbf{Q}_{2}^{0}\),
\(\mathbf{Q}_{2}(\cdot\,; y, \Lambda^{0}) = (0, 0, U_{P_{3}(y)})\) near \(x_{2}\).
Since \(\nabla P_{3}(x_{2}) = 0\), at \(x_{2}\) we have \(\nabla_{y}\mathbf{Q}_{2} = 0\)
and \(h_{2} = \Phi_{2} = 0\). Thus only the derivative of \(\Delta P_{3}\)
contributes to \(\nabla_{y} \mathcal{D}_{2}\) in \eqref{eq:spatial-energy-coefficient}.
Substituting \(H_{2} = \frac{1}{2}\|U_{m_{2}}\|_{2}^{2} D^{2} P_{3}(x_{2})\) in
\eqref{eq:explicit-spatial-shift} gives
\begin{equation}\label{eq:sharp-center-limit}
 \lim_{\varepsilon \rightarrow 0} \frac{y_{2, \varepsilon} - x_{2}}{\varepsilon^{2}}
 = -\frac{\int_{\mathbb{R}^{3}}|X|^{2} U_{m_{2}}^{2}}{6 \int_{\mathbb{R}^{3}} U_{m_{2}}^{2}}
  [D^{2} P_{3}(x_{2})]^{-1} \nabla \Delta P_{3}(x_{2}) \neq 0 .
\end{equation}
Since \(\Phi_{2}(\cdot\,; x_{2}, \Lambda^{0}) = 0\), we also have
\(b_{2}(x_{2}, \Lambda^{0}) = 0\). Formula~\eqref{eq:peak-displacement}
gives the same limit for \((x_{2, \varepsilon} - x_{2})/\varepsilon^{2}\).
By continuity, for small positive \(\lambda_{2}, \lambda_{3}\)
the coefficients of \(\varepsilon^{2}\) in both
\(y_{2, \varepsilon} - \xi_{2}(\lambda)\) and
\(x_{2, \varepsilon} - \xi_{2}(\lambda)\) remain nonzero.

\section*{Acknowledgements}
This work was supported by the National Natural Science Foundation
of China (Grant No.~12271539).

\section*{AI Declaration}
The authors used AI tools for exploratory discussions, literature searches and
language editing. The authors take full responsibility for the mathematical
validation, the final proof choices, and the final text.

\end{document}